\documentclass[11pt]{article}
\usepackage[a4paper,margin=2.5cm]{geometry}
\usepackage[comma, round]{natbib}
\usepackage{float}
\usepackage{amssymb}
\usepackage{amsthm}
\usepackage{amsmath}
\usepackage{titletoc}
\usepackage{mathrsfs}
\usepackage[colorlinks, allcolors=blue]{hyperref}
\usepackage{xcolor}
\usepackage{amsfonts}
\usepackage{graphicx}
\usepackage{esint}
\usepackage{bbm,bm}
\usepackage{mathtools}
\usepackage[shortlabels]{enumitem}
\usepackage{authblk}
\usepackage{aliascnt}
\usepackage[capitalize,noabbrev]{cleveref}
\usepackage[noend]{algpseudocode}
\usepackage{algorithm}
\numberwithin{equation}{section}
\numberwithin{figure}{section}

\theoremstyle{plain}
\newtheorem{thm}{Theorem}[section]
\newaliascnt{cor}{thm}
\newtheorem{cor}[cor]{Corollary}
\aliascntresetthe{cor}
\crefname{cor}{Corollary}{Corollaries}
\Crefname{cor}{Corollary}{Corollaries}

\newaliascnt{lem}{thm}
\newtheorem{lem}[lem]{Lemma}
\aliascntresetthe{lem}
\crefname{lem}{Lemma}{Lemmas}
\Crefname{lem}{Lemma}{Lemmas}
\newaliascnt{prop}{thm}
\newtheorem{prop}[prop]{Proposition}
\aliascntresetthe{prop}
\crefname{prop}{Proposition}{Propositions}
\Crefname{prop}{Proposition}{Propositions}

\theoremstyle{definition}
\newtheorem{defn}{Definition}[section]

\newtheorem{rmk}[defn]{Remark}

\newcommand{\1}{\mathbbm{1}}
\newcommand{\AW}{\mathcal{AW}}

\newcommand{\W}{\mathcal{W}}

\newcommand{\md}{\mathop{}\mathopen\mathrm{d}}
\newcommand{\E}{\mathbb{E}}

\renewcommand{\P}{\mathbb{P}}
\renewcommand{\L}{\mathcal{L}}
\newcommand{\K}{\mathcal{K}}
\newcommand{\Id}{\operatorname{Id}}

\newcommand{\cov}{\operatorname{Cov}}

\newcommand{\bc}{\mathfrak{bc}}
\newcommand{\indep}{\mathrel{\perp\mspace{-10mu}\perp}}

\DeclareMathOperator*{\argmin}{arg\,min}
\newcommand{\tr}{\operatorname{tr}}
\newcommand{\F}{\operatorname{F}}
\newcommand{\sgn}{\operatorname{sgn}}
\newcommand{\Var}{\operatorname{Var}}
\newcommand{\Cov}{\operatorname{Cov}}

\newcommand{\op}{\mathrm{op}}

\newcommand{\toP}{\xrightarrow{p}}

\newcommand{\Law}{\mathcal{L}}

\newcommand{\nocontentsline}[3]{}
\newcommand\stoptoc{%
   \let\origcontentsline\addcontentsline
   \let\addcontentsline\nocontentsline
}
\newcommand\resumetoc{%
   \let\addcontentsline\origcontentsline
}

\title{Adapted Wasserstein regression: \\a framework for time-dependent distribution-valued data}
\author{Mimosa Distefano\footnote{London School of Economics, CEP, RFBerlin, email: m.distefano@lse.ac.uk}, Yifan Jiang\footnote{Imperial College London, Department of Mathematics, email: yifan.jiang@imperial.ac.uk}, Riccardo Passeggeri\footnote{Imperial College London, Department of Mathematics, email: riccardo.passeggeri@imperial.ac.uk}, Gabriel Rioux\footnote{Purdue University, Department of Statistics, email: grioux@purdue.edu}}
\date{\today}
\begin{document}
\maketitle
\begin{abstract}
% \textcolor{cyan}{I find the time-dependent distribution-valued data in the title inaccurate, since it can also mean a distribution-valued time series $\mu_1,\dots,\mu_T$ rather than the law of stochastic processes. Some better names in my mind: Adapted Wasserstein regression: distribution-on-distribution on path space, Adapted Wasserstein regression: a framework of for distributional data on path space, Adapted Wasserstein regression: distribution-on-distribution regression for time series. }\textcolor{brown}{I understand your point. Our sample are laws of time series and not just collections of margins $\mu_1,\dots,\mu_T$. However, I would like to keep this more general title because of three reasons. First, the goal is to communicate to people in other disciplines (e.g.~econ) so a more accessible title is better. Second, we can accommodate for data that comes from margins $\mu_1,\dots,\mu_T$ in some case, for example when estimating the common slope in the panel data section. Third, we make it explicit in the introduction that our sample is made of trajectories (it is actually in italics in the intro). So I would prefer to keep this title.}

% \vskip0.5cm
% \textcolor{brown}{Concerning the abstract, I have adapted it following your comments.}\\
In many applications, the observed data are probability distributions that evolve over time. This paper develops a regression framework for this type of time-dependent law-valued data. Our central modelling choice is geometric: we use adapted Wasserstein geometry to respect the filtration of the underlying process thereby preventing early events from using future information. Our framework recovers classical mean-based methods including ordinary least squares, panel least squares, and two-way fixed-effects as limiting cases when laws collapse to point masses. With general nondegenerate laws, the estimator retains the usual mean component while adding a component which accounts for covariances and dependence. For Gaussian laws, under affine model assumptions, our framework yields an explicit and tractable regression problem, for which we establish existence and identifiability. For a regularized estimator, we prove consistency of empirical minimizers and a parametric  convergence rate for optimal values.
We also provide a subgradient optimization algorithm for solving the regression problem, extend the framework to distribution-valued panel data with fixed effects, and discuss the relevance of the framework to economics.

% \textcolor{cyan}{I feel the current abstract contains to much discussion on our results rather than a summary of what we established. I put my version below, please feel free to adapt it as you wish. Also, I am not sure if 'time series' is a more preferable term than 'stochastic process' in our context.
% \newline
% \newline
% We introduce a distribution-on-distribution regression framework for time series.
% The model fits a common nonanticipative transport map from predictor path laws to response path laws and evaluates their difference under the adapted Wasserstein distance.
% Both the regreession map and the loss respect to the information flow generated by the underlying time series.
% For Gaussian time series, under affine model assumptions the framework yields an  explicit and tractable regression problem. 
% We establish existence and identifiability under suitable conditions and recover ordinary least squares in the point-mass limit.
% For a regularized estimator, we prove consistency of empirical minimizers and a parametric  convergence rate for optimal values.
% We also provide a subgradient optimization algorithm, extend the framework to  distribution-valued panel data with fixed effects, and discuss applications in econmics. }
\end{abstract}

\tableofcontents
\section{Introduction}
\label{sec:introduction}

In many applications, data naturally take the form of probability distributions. To study the relationships between such data an appropriate regression framework, often called distribution-on-distribution regression, is required. However, since the space of probability distributions is not a vector space,  standard regression methods cannot be applied directly. One way to overcome this difficulty is to transform the distributions and map the problem into a space endowed with a linear structure, thus enabling classical regression techniques. A more natural and recent alternative is to embrace the intrinsic nonlinear geometry of the space of probability distributions and perform the regression analysis directly in the space of distributions. %where the data naturally live. 
This work follows this latter approach and extends it to distribution-valued data which evolve over time. To this end, we develop a distribution-on-distribution regression framework that uses a distance between distributions that explicitly incorporates general temporal dynamics while respecting the time flow of events, thus preventing early events from using future information. 
This framework enables us to develop new  statistical models such as distribution-on-distribution panel-data regressions.

As the underlying measurements are collected over time, the relevant statistical object is the distribution of entire \textit{trajectories}, also called paths.  Examples of such data include distributions of patient recovery paths across clinical populations, environmental trajectories across regions, and earnings histories across labour-markets. 
We develop a regression framework that combines a nonanticipative transformation of predictor paths with a distance that respects the order in which information is revealed. Formally, let predictor paths take values in $(\mathbb R^d)^T$ and response paths in $\mathbb R^T$ where $T$ is the number of time periods. For a random pair of laws $(\mu,\nu)\in\mathcal P\left((\mathbb R^d)^T\right)\times \mathcal P(\mathbb R^T)$, define the population risk 
\begin{equation}
 R(A,b)=\E\left[\AW_2^2\bigl((\Phi_{A,b})_\#\mu,\nu\bigr)\right],
 \text{ where } \Phi_{A,b}(x)=Ax+b \text{ for } (A,b)\in\mathbb L_d^T\times\mathbb R^T,
 \label{eq:intro-risk}
\end{equation}
and the expectation is over the law pair $(\mu,\nu)$. Here $\mathbb L_d^T$ is the space of $T\times dT$ block-lower-triangular matrices with $1\times d$ blocks, and $\AW_2$ denotes the adapted Wasserstein distance. The affine map $\Phi_{A,b}$ acts on every predictor law $\mu$, linking variation across observations through the common parameters $A,b$ and yielding the fitted response law $(\Phi_{A,b})_\#\mu$. When the minimum is attained, any pair of parameters
\[
 (A^\star,b^\star)\in
 \argmin_{(A,b)\in\mathbb L_d^T\times\mathbb R^T} R(A,b)
\]
defines a best-fitting regression map $\Phi_{A^\star,b^\star}$.

The timing of information enters the regression in two places. First, the block-lower-triangular structure of $A$ ensures that the fitted response at date $t$ depends only on predictor coordinates observed through that date. Second, the adapted Wasserstein distance compares the fitted and observed response laws through bicausal couplings. Under such a coupling, the conditional law of either process's history through date $t$, given the entire path of the other process, depends only on the other process's history through $t$. Hence, matching histories through date $t$ cannot use future information in either direction. Thus, nonanticipativity of the regression map $A$ (and so of the $\Phi_{A,b}$) controls which predictor coordinates enter a fitted outcome, while bicausality controls how the fitted and observed response paths are matched in the loss.

In various empirical scenarios the observation scheme has two levels. At the regression level, the data consist of pairs of path laws $(\mu_i,\nu_i)_{i=1,...,n}$, where $\mu_i$ and $\nu_i$ are laws on the path spaces \(\mathbb{R}^{dT}\) and \(\mathbb{R}^{T}\), respectively, for some $n,T\in\mathbb{N}$. At the law level, we have that each law may in turn be estimated from repeated trajectories. Indeed, the distributions of the path laws are generally unknown in practical settings when only trajectories are observed so that an estimation procedure is required. It is important to note that  individual predictor and response trajectories \textit{need not be matched}, although the laws must be paired at the regression level.

In these settings, a central question is how variations in a distribution of predictor paths are associated with variations in a distribution of response paths. 
To understand the significance of the joint law, consider the following example from economics on the earnings of two populations of workers.  In one population, workers with low earnings tend to remain at the bottom of the distribution. In the other, earnings positions change more rapidly but in such a way that the two populations have the same earnings distribution at every date. In this setting,  the persistence of individual earnings differs substantially while the earnings distribution at the population level is the same. 
%Economics provides a concrete illustration of why the joint law matters.

%We now present our framework. 

Our analysis mostly focuses on Gaussian path laws, as an explicit formula for the adapted Wasserstein distance between them is known \citep{gunasingam2024,acciaio2024}. Notably, this formula % The established Gaussian adapted-transport formula 
involves a squared discrepancy between mean paths and a covariance term involving Cholesky factorizations of the covariance matrices. Thus, $R(A,b)$ decomposes into a  mean fit and covariance alignment, which  %The operator governs both the fitted means and the propagation of innovations, while translations affect only the means.
 makes the regression loss finite-dimensional and explicit thereby enabling its analysis.%, with distributional variation represented through means and covariances.

\paragraph{Main contributions and organization.} Preliminary details  on the adapted Wasserstein distance are provided in Section 2. Section 3 introduce the distribution-on-distribution regression framework under the adapted Wasserstein distance. Further, in this section we illustrates the particular case of Gaussian laws which is analyzed in the sequel, show that classical econometric regressions are limiting cases of our framework, and provide well-posedness and identifiability results under suitable conditions. Section 4 establishes the statistical properties of a regularized version of this problem. In particular, we establish consistency of the regression parameters under suitable convergence of the law of the path laws as well as the parametric rate of convergence of the empirical loss when $n$ iid path laws are available.  When $m$ iid trajectories from $n$ iid path laws are available we demonstrate that the resulting empirical loss converges to its population counterpart in expectation at the parametric rate in $n$ and $m$. Section 5 provides an algorithm for the regularized regression problem. Section 6 focuses on panel data. We allow each unit to have its own average level and all units to share a shift at a given date, while keeping the same slope across units, and show that many of the previous results generalize to this setting. Finally, Section 7 discusses the economic relevance of this framework. All of the proofs are contained in the appendices.          

%\subsection{Motivation (to be completed by Riccardo)}
%- Time series regression
%\\- Panel data
%\\- Modern/Economic data are in the form of distribution
%\\- It generalizes the $\mathbb{R}^d$ using Dirac $\delta$s.
%\\- Generalises the previous works on distribution-on-distribution regressions by including time variable

\subsection{Relation to existing literature}

\paragraph{Regression between distributions.}
Previous works have studied distribution-on-distribution regression using optimal transport. \citet{ghodrati2022} develops this approach for univariate distributions with no temporal component, and \citet{ghodrati2024} extends it to higher dimensions. %Both focus on the static case. Our model uses adapted affine maps and a bicausal loss, and allows predictor and response paths to have different dimensions. The affine restriction makes our Gaussian analysis explicit, while 
Their approach allows  for nonlinear relationships by estimating a common optimal transport map relating predictor and response distributions. A similar idea is leveraged by \citet{tong2026} to  perform multidimensional distribution-on-distribution regression by approximating the optimal transport map via input-convex neural networks.

There is also a distinct approach which leverages the linear structure of the tangent space induced by the Wasserstein distance. In this setting, \citet{chen2023} develops distributional regression for univariate measures, including an autoregressive extension, while \citet{okano2024}  studies multivariate Gaussian distribution-on-distribution regression through Wasserstein-based matrix coordinates. \citet{petersen2019} provides a broader Fr\'echet regression framework with Euclidean predictors. \citet{leon2026} develops Wasserstein least squares for vector covariates and distributional responses, with a random-effects interpretation. % and a convex-analytic characterization. 
Namely, they estimate the law of random coefficients $B$ from targets of the form $\Law(B^\top x_i)$. 

Another line of work studies machine learning-based approaches to nonlinear measure-to-measure regression. To wit,
%whereas we estimate a deterministic adapted operator acting on observed predictor laws. Recent approaches to nonlinear measure-to-measure regression include the {\color{red} ...}, and 
\citet{vandergrift2026} proposes transformer models, which learn either a direct map between measures or a flow generated by a measure-dependent velocity field. On the approximation side, \citet{awrWang2026} shows that neural operators can approximate continuous maps between probability laws uniformly on compact families of input laws under the ordinary Wasserstein distance.

Our approach differs from these works in that both the regression map and the loss explicitly respect the timing of information from the underlying processes.

% In contrast to all these works, here we provide a canonical general regression framework that allows for the temporal evolution of the data while respecting the order in which information becomes available.

\paragraph{Distributional time series and laws of time series.} 
A number of recent works study methods for inferring the evolution of distributions. For instance, \citet{awrKarimiGeorgiou2022} considers estimating a common f map from successive distributional snapshots representing densities of particles under the Wasserstein distance.
Distribution-on-distribution regressions in the autoregressive case are proposed in  \citet{zhang2022} and \citet{chen2023}, which develop autoregression for a time-indexed sequence of univariate densities, \citet{zhu2023}, which introduces intrinsic autoregressive models for transport maps, \cite{ghodrati2024distributional}, which proposes an autoregression model using iterated transport maps,  and \citet{awrJiangBigot2026}, which models several such time series jointly. 
In contrast to these works, our distribution-on-distribution framework is not limited to the autoregressive setting.
%Notably, these works focus solely on the autoregressive case in contrast to the present paper.

Related work studies the problem of comparing stochastic processes and representations.
\citet{awrDuong2023} proposes a framework for comparing stochastic networks by aligning their conditional distributions via a  common   orthogonal transformation under the Wasserstein distance. \citet{awrNejatbakhsh2025} builds on that work by using an adapted covariance discrepancy to align two Gaussian processes via an orthogonal transformation. We instead consider a nonancipative affine map in the context of regression between stochastic processes.

% \paragraph{Adapted Gaussian geometry.} The geometry we consider here is the Adapted Gaussian geometry, which has seen much recent interest, see \citet{bartl2026,gunasingam2024, gunasingam2026, acciaio2024, acciaio2026, larsson2025} among others. Recently, \citet{mattesini2026} studied Gaussian adapted barycenters, including the distinction between unrestricted and ordinary filtered Gaussian candidates. Our predictor-dependent fitted laws are linked by one operator, so their barycenter optimization framework does not apply to our adapted regression problem.

\paragraph{Adapted Wasserstein distance.}
The adapted Wasserstein distance extends the classical Wasserstein distance to stochastic processes while capturing their temporal information structure.  \citet{backhoff-veraguas20All} established that it metrizes an adapted weak topology which is equivalent to other proposed notions of convergence, including Aldous' extended weak convergence, the Hoover--Keisler adapted distribution, and Hellwig's information topology. In stochastic programming, closely related ideas arose through the nested distance of \cite{pflug2012} for multistage stochastic optimization. The optimal transport formulation was subsequently developed through causal transport by \citet{lassalle18causal} and further studied in discrete time by \citet{backhoff-veraguas17causal}.
More recently, \citet{bartl2026,bartl25wasserstein} developed a Wasserstein geometry for general filtered processes. 

For Gaussian processes, explicit formulas for the adapted Wasserstein distance were obtained in discrete time in \citet{gunasingam2024,acciaio2024}, and in continuous time in \citet{jiang25transfer}. 
\citet{mattesini2026} study adapted Wasserstein barycenters of Gaussian processes, and \citet{awrTaghvaeiXu2026} infer a causal input--output coupling from prescribed marginal laws and a prior coupling. By contrast, our work focuses leverages the adapted Wasserstein distance as a loss within a regression framework. %In contrast with all these references, here we develop a regression framework and ask how a common transformation relates predictor and response laws across observations. We fit one nonanticipative affine map across all law pairs, using a bicausal transport loss to compare the fitted and observed response laws within each pair.

\paragraph{Distributional panels and causal designs.}
Distributional extensions of panel-data methods  %fixed-effects methods 
have recently been investigated. \citet{chernozhukov2024} construct inference for distribution and quantile effects in nonlinear panels with two-way unobserved effects. \citet{fernandez2026} develop dynamic heterogeneous distribution-regression panels, including counterfactual and stationary distributions. These approaches concern conditional distribution functions estimated from panel observations whereas our work focuses on distribution-on-distribution regression.%. Note that these works concern distribution regression, rather than distribution-on-distribution regression, which is the setting considered here. Moreover, our nuisance effects are instead translations of already specified Gaussian path laws; they affect means but leave covariance laws unchanged. Exact profiling is ordinary least-squares projection applied to this separable structure. It should not be read as a general solution to the incidental-parameter problem for distributional heterogeneity.

We also note the work of \citep{zhou2025} on geodesic difference-in-differences,  which  extends policy evaluation to outcomes valued in suitable geodesic spaces and allows for staggered adoption.
%beyond average scalar outcomes. In particular, \citet{zhou2025} provide one formulation for the geodesic treatment effects for general geodesic spaces and they also consider staggered adoption. 
However, their causal estimands and identifying assumptions are different from the best affine path-law projection studied here.

\section{Preliminaries}
We introduce the notation used throughout the paper.
Let \((\mathbb{R}^{d}, \|\cdot\|)\) be the Euclidean space and let \((\mathbb{R}^{n\times m}, \|\cdot\|_{\mathrm{F}})\) be the space of \(n\times m\) matrices equipped with the Frobenius norm  
\begin{equation*}
  \|A\|_{\mathrm{F}}= \sqrt{\sum_{i=1}^{n}\sum_{j=1}^{m}A_{ij}^{2}} \text{ for any }A=(A_{ij})  \in \mathbb{R}^{n\times m}.
\end{equation*}
We denote the operator norm of \(A\) by \(\|A\|_{\op}=\sup_{\|v\|=1}\|A v\|\).
We denote by \(\mathbb{L}^{T}_{d}\subseteq \mathbb{R}^{dT\times T}\) the space of block lower-triangle matrix with \((d\times 1)\) blocks. 
For a symmetric matrix  \(A\in \mathbb{R}^{n\times n}\), we denote its eigenvalues by \(\lambda_1(A)\leq \dots \leq \lambda_{n}(A)\) and often denotes its largest eigenvalue by \(\lambda_{\max}(A)\) and its smallest eigenvalue by \(\lambda_{\min}(A)\).
We write \(A\succ 0\) if \(A\) is positive definite.

We denote the set of probability measures on \(\mathbb{R}^{n}\) by \(\mathcal{P}(\mathbb{R}^{n})\).
The set of Gaussian distributions on \(\mathbb{R}\) is written as \(\mathcal{G}(\mathbb{R}^{n})\).
Each Gaussian distribution \(\mu\in \mathcal{G}(\mathbb{R}^{n})\) is characterized by its mean vector \(m\) and covariance matrix \(\Sigma\), and we write it as \(\mu\sim \mathcal{N}(m, \Sigma)\).
For \(\mu \in \mathcal{P}(\mathbb{R}^{n})\) and a measurable map \(\Phi:\mathbb{R}^{n}\to \mathbb{R}^{m}\), we define the pushforward  measure \(\Phi_{\#}\mu\) as 
\[\Phi_{\#}\mu(A):=\mu (\Phi^{-1}(A)).\]

Let \((\Omega,\mathcal{F},\P)\) be a probability space.
For sub \(\sigma\)-algebras \(\mathcal{F}^{1},\mathcal{F}^{2},\mathcal{F}^{3}\) of \(\mathcal{F}\), we write \( \mathcal{F}^{1}\indep_{\mathcal{F}^{3}} \mathcal{F}^{2} \) under \(\P\) if \(\mathcal{F}^{1}\) and \(\mathcal{F}^{2}\) are conditionally independent given \(\mathcal{F}^{3}\) under \(\P\).

\subsection{Adapted Wasserstein distance}
We  recall the framework of adapted Wasserstein distance from \citet{acciaio20causal}.
Let \(\mathbb{R}^{T}\) be the discrete-time path space  and set  \(\Omega^{1}=\Omega^{2}=\mathbb{R}^{T}\).
We denote  the canonical process on \(\Omega^{i}\) by \(\omega^{i}\) and its natural filtration by \(\mathbf{F}^{i}=(\mathcal{F}^{i}_{t})_{1\leq t\leq T}\) for \(i=1,2\).
We interpret \(\nu\in \mathcal{P}(\mathbb{R}^{T})\) as the law of the canonical process.

For \(\nu_{1},\nu_{2}\in \mathcal{P}(\mathbb{R}^{T})\),  \(\Pi(\nu_{1},\nu_{2})\) is the set of couplings of \((\nu_{1},\nu_{2})\), consisting of all probability measures on \(\Omega^{1}\times \Omega^{2}\) with marginals \(\nu_{1}\) and \(\nu_{2}\).
We define the adapted Wasserstein distance between \(\nu_{1}\) and \(\nu_{2}\) by 
\begin{equation*}
	\AW_{2}(\nu_{1},\nu_{2}):= \inf_{\pi\in\Pi_{\bc}(\nu_{1},\nu_{2})}\E_{\pi}\biggl[\sum_{t=1}^{T}|\omega^{1}_{t}-\omega^{2}_{t}|^{2}\biggr]^{1/2},
\end{equation*}
where \(\Pi_{\bc}(\nu_{1},\nu_{2})\)  denotes  the set of bicausal couplings:
\begin{equation*}
	\Pi_{\bc}(\nu_{1},\nu_{2}):=\left\{\pi\in \Pi(\nu_{1},\nu_{2}): \mathcal{F}_{t}^{1}\indep_{\mathcal{F}_{t}^{2}} \mathcal{F}_{T}^{2} \text{ and } \mathcal{F}_{t}^{2}\indep_{\mathcal{F}_{t}^{1}}\mathcal{F}_{T}^{1} \text{ under }\pi,\ \forall 1\leq t\leq T\right\}.
\end{equation*}

\subsection{Cholesky decomposition}

For a positive definite matrix \(\Sigma\), the Cholesky decomposition \(\K(\Sigma)=K\) is the unique lower-triangular matrix with positive diagonal such that \(KK^{\intercal}=\Sigma\).
It admits the recursive definition
\begin{equation*}
	K_{tt}=\sqrt{\Sigma_{tt}-\sum_{s=1}^{t-1}K_{ts}^{2}},
\text{
and, for \(s<t\),  }
K_{ts}=\frac{1}{K_{ss}}\biggl(\Sigma_{ts}-\sum_{r=1}^{s-1}K_{tr}K_{sr}\biggr).
\end{equation*}
This definition can be also extended to positive semi-definite matrices by setting \(K_{ts}=0\) for any \(t>s\) if \(K_{ss}=0\); see \citet[Prop. 3.14]{gunasingam2026}.
We call such a decomposition the minimal Cholesky decomposition.
We compile here a useful regularity property of the Cholesky decomposition. 

\begin{prop}
    \label[prop]{prop:derivativeLipschitz}
The Cholesky operator \(\K\) is real analytic and locally Lipschitz continuous as a function on positive definite matrices, treated as a subset of the space of symmetric matrices. Moreover, its Gateaux derivative in the direction of a symmetric matrix \(H\) is given by \(\mathcal{D}\K(\Sigma)[H]=X\), where \(X\) is the unique lower-triangular solution of
\begin{equation*}
    H = X \K(\Sigma)^{\intercal} + \K(\Sigma)X^{\intercal}.
\end{equation*}
Equivalently, we have
\(
    X= \K(\Sigma)\L(\K(\Sigma)^{-1}H (\K(\Sigma)^{\intercal})^{-1}),
\)
where \(\L\) denotes the lower triangular part of a square matrix with the convention that the diagonal is halved. Furthermore, if $\Sigma,\Sigma'$ are positive definite, 
\[
    \|\K(\Sigma)-\K(\Sigma')\|_{\mathrm{F}}\leq  \frac{\sqrt{\max\{\lambda_{\max}(\Sigma),\lambda_{\max}(\Sigma')\}}}{\min\{\lambda_{\min}(\Sigma),\lambda_{\min}(\Sigma')\}}\|\Sigma-\Sigma'\|_{\mathrm{F}}.
\]
\end{prop}
The proof of this result follows essentially from the defining property of $\mathcal K(\Sigma)$, i.e., $\mathcal K(\Sigma)\mathcal K(\Sigma)^{\intercal}=\Sigma$. Once the derivative has been derived, the statement on Lipschitz continuity follows essentially from the mean value inequality. See \cref{proof:prop:derivativeLipschitz} for details.

\section{Model setup}

We study a distribution-on-distribution regression problem for Gaussian time series under the adapted Wasserstein distance. 
We focus on  the setting in which the predictor \(\mu\) is the law of a \(d\)-dimensional Gaussian time series and the response \(\nu\) is the law of a scalar Gaussian time series.
Assume that \((\mu,\nu)\) has a joint distribution \(\P\).
The aim of the paper is to regress a response law on a predictor law in an \emph{adapted} way.
We consider adapted Wasserstein regression within adapted affine models:
\begin{equation}
	\label{eqn-optimization}
	\inf_{(A,b) \in \mathbb{L}^{T}_{d}\times \mathbb{R}^{T}} \E_{\P}\left[\AW_{2}\bigl((\Phi_{A,b})_{\#}\mu,\nu\bigr)^{2}\right],
\end{equation}
where the pair \((\mu,\nu)\) is distributed according to \(\P\), and \(\Phi_{A,b}(x)=Ax+b\).
Our goal is to learn a causal linear map \(A\) and an intercept term \(b\) that transport the input distribution \(\mu\) to the output distribution \(\nu\) as accurately as possible under the adapted Wasserstein distance.
Since adaptedness means that the output at time \(t\) may depend only on the input up to time \(t\), the set of admissible models is identified with the set of block lower-triangular matrices with $d\times 1$ blocks, denoted by \(\mathbb{L}_{d}^{T}\).

For Gaussian processes, the objective \eqref{eqn-optimization} admits an explicit expression; see \citet{acciaio2024,gunasingam2024}.
Indeed, for \(\mu=\mathcal{N}(m,\Sigma)\),
\begin{equation*}
	(\Phi_{A,b})_{\#}\mu=\mathcal{N}(Am+b, A \Sigma A^{\intercal}).
\end{equation*}
With this formula in hand, we  express the adapted regression problem as 
\begin{gather}
	\label{eqn-decom}
    \inf_{(A,b)\in\mathbb L_d^T\times \mathbb R^T} R(A,b), \text{ where }\notag\\
    \begin{aligned}
	R(A,b) & :=\E_{\P}[\AW_{2}\bigl((\Phi_{A,b})_{\#}\mu,\nu\bigr)^{2}] \notag                                                                                                                                                     \\
	       & =\E_{\P}\biggl[\|Am_{\mu}+b-m_{\nu}\|^{2}+\tr\bigl(A\Sigma_{\mu}A^{\intercal}\bigr)+\tr(\Sigma_{\nu})-2\sum_{t=1}^{T}\left|\bigl(\K(A\Sigma_{\mu}A^{\intercal})^{\intercal}\K(\Sigma_{\nu})\bigr)_{tt}\right|\biggr].
           \end{aligned}
\end{gather}
The above formula is central to the following developments, as it enables us to focus on the finite-dimensional optimization over $\mathbb L_d^T\times \mathbb R^T$. 
\begin{rmk}
	The framework extends naturally to multivariate responses. Indeed, in that case, the quantity
	\[
		\left|\bigl(\K(A\Sigma_{\mu}A^{\intercal})^{\intercal}\K(\Sigma_{\nu})\bigr)_{tt}\right|
	\]
	appearing above should be interpreted as the nuclear norm of the \((t,t)\)-th diagonal block, that is, the sum of its singular values; see \citet{acciaio2024}. This modification preserves the same structural interpretation while accommodating vector-valued responses at each time point.
We stick to the scalar case for clarity of  presentation, as it already captures the main mathematical structures.
On the other hand, going beyond Gaussian time series requires a more delicate analysis  and numerical methods for computing the adapted Wasserstein distance.
In particular, tractable formulas for the adapted Wasserstein distance are generally unavailable beyond the Gaussian setting.
\end{rmk}

In what follows, we discuss several special cases of our framework and its link to classical regression problems.

\subsection{The static case}
In the static case, \(T=1\), the response is scalar, the adaptedness constraint disappears, and the linear map \(A\) is identified with a vector in \(\mathbb{R}^{d}\).
Let
\[
	\mu = \mathcal{N}\bigl(m_{\mu},\Sigma_{\mu}\bigr), \qquad \nu = \mathcal{N}\bigl(m_{\nu},\Sigma_{\nu}\bigr),
\]
with \(m_{\mu} \in \mathbb{R}^{d}\), \(m_{\nu} \in \mathbb{R}\), \(\Sigma_{\mu} \in \mathbb{R}^{d\times d}\), and \(\Sigma_{\nu} \in \mathbb{R}\).
Then, the regression problem becomes
\begin{equation}
	\label{eqn-static-objective}
	\inf_{A \in \mathbb{R}^{d},\, b \in \mathbb{R}} \E_{\P}\Bigl[\bigl(\sqrt{A^{\intercal}\Sigma_{\mu}A} - \sqrt{\Sigma_{\nu}}\bigr)^2+\bigl(b + \langle A,m_{\mu}\rangle - m_{\nu}\bigr)^2\Bigr].
\end{equation}
For a fixed \(A\), the unique minimizer of  \eqref{eqn-static-objective} with respect to \(b\) is 
\[
	b^{*}(A)=\E_{\P}[m_{\nu} - \langle A,m_{\mu}\rangle].
\]
Hence, after profiling out the intercept, the static objective is given by
\begin{equation}
	\label{eqn-static-profiled}
	\inf_{A \in \mathbb{R}^{d}} \E_{\P}\Bigl[\bigl(\sqrt{A^{\intercal}\Sigma_{\mu}A} - \sqrt{\Sigma_{\nu}}\bigr)^2\Bigr] + \Var_{\P}\bigl(m_{\nu} - \langle A,m_{\mu}\rangle\bigr).
\end{equation}
Therefore, after optimizing over the intercept, the mean component reduces to the usual least-squares criterion, while the covariance component reflects the distributional feature.

The covariance term in \eqref{eqn-static-objective} admits a natural geometric interpretation in terms of the Bures--Wasserstein metric. Recall from \citet{dowson82Frechet} that 
\[
	d_{\mathrm{BW}}\bigl(\Sigma_1,\Sigma_2\bigr)^{2}=\tr(\Sigma_1)+\tr(\Sigma_2)-2\tr\Bigl(\bigl(\Sigma_2^{1/2}\Sigma_1\Sigma_2^{1/2}\bigr)^{1/2}\Bigr)
\]
denotes the squared Bures--Wasserstein distance between covariance matrices.
In the scalar case, covariance matrices reduce to nonnegative numbers, and the Bures--Wasserstein distance simplifies to
\[
	d_{\mathrm{BW}}\bigl(\sigma_1^2,\sigma_2^2\bigr)^{2}=\bigl(\sigma_1-\sigma_2\bigr)^2.
\]
Consequently, in our setting,
\[
	d_{\mathrm{BW}}^2\bigl(A^{\intercal}\Sigma_{\mu}A,\Sigma_{\nu}\bigr)=\bigl(\sqrt{A^{\intercal}\Sigma_{\mu}A} - \sqrt{\Sigma_{\nu}}\bigr)^2,
\]
and the static regression problem \eqref{eqn-static-objective} can be rewritten as
\begin{equation}
	\label{eqn-static-bw}
	\inf_{A \in \mathbb{R}^{d}} \E_{\P}\Bigl[d_{\mathrm{BW}}^2\bigl(A^{\intercal}\Sigma_{\mu}A,\Sigma_{\nu}\bigr) \Bigr]+ \Var_{\P}\bigl(m_{\nu} - \langle A,m_{\mu}\rangle\bigr).
\end{equation}

When the predictor is also univariate, we may obtain a closed-form solution to the regression problem as stated next.
Letting $A=a\in\mathbb R$, the objective becomes
\begin{align*}
	&\inf_{a\in \mathbb{R}}\left\{ \E_{\P}\bigl[(|a|\sqrt{\Sigma_{\mu}}-\sqrt{\Sigma_{\nu}})^{2}\bigr]+\Var_{\P}(m_{\nu}-a m_{\mu})\right\}                                                                               \\
	&= \inf_{a\in \mathbb{R}}\left\{\bigl(\E_{\P}[\Sigma_{\mu}]+\Var_{\P}(m_{\mu})\bigr)a^{2}-2\Cov_{\P}(m_{\mu},m_{\nu})a-2 \E_{\P}[\sqrt{\Sigma_{\mu}\Sigma_{\nu}}]|a|+\E_{\P}[\Sigma_{\nu}]+\Var_{\P}(m_{\nu})\right\}.
\end{align*}
Therefore, provided that $\E_{\P}[\Sigma_{\mu}]+\Var_{\P}(m_{\mu})\neq 0$,  an optimizer always exists and is given by
\begin{equation*}
	a^{*}=
	\begin{cases}
		\frac{\E_{\P}[\sqrt{\Sigma_{\mu}\Sigma_{\nu}}]+\Cov_{\P}(m_{\mu},m_{\nu})}{\E_{\P}[\Sigma_{\mu}]+\Var_{\P}(m_{\mu})},  & \text{if } \Cov_{\P}(m_{\mu},m_{\nu})\geq 0, \\[1em]
		\frac{-\E_{\P}[\sqrt{\Sigma_{\mu}\Sigma_{\nu}}]+\Cov_{\P}(m_{\mu},m_{\nu})}{\E_{\P}[\Sigma_{\mu}]+\Var_{\P}(m_{\mu})}, & \text{if } \Cov_{\P}(m_{\mu},m_{\nu})\leq 0.
	\end{cases}
\end{equation*}
Thus, the sign of the optimal coefficient is selected by the mean correlation, while covariance matching increases its magnitude. If $\E_{\P}[\Sigma_{\mu}]+\Var_{\P}(m_{\mu})= 0$, both $m_{\mu}$ and $\Sigma_{\mu}$ take the value $0$ with probability $1$, hence the objective above is constant and any choice of $a\in\mathbb R$ is optimal. 

Another tractable setting is when the covariance matrices \(\Sigma_{\mu}\) and \(\Sigma_{\nu}\) are almost surely constant under \(\P\).
For simplicity, suppose that \(\Sigma_{\mu}=\sigma_{\mu}^{2}\Id\) and \(\Sigma_{\nu}=\sigma_{\nu}^{2}\) for some \(\sigma_{\mu},\sigma_{\nu}\geq 0\).
Then, the regression problem becomes
\begin{equation*}
	\inf_{A\in \mathbb{R}^{d}}\left\{ (\sigma_{\mu}\|A\|-\sigma_{\nu})^{2}+\Var_{\P}(m_{\nu}-\langle A, m_{\mu}\rangle)\right\}.
\end{equation*}
In the special case \(\sigma_{\nu}=0\), the covariance term reduces to \(\sigma_{\mu}^{2}\|A\|^{2}\), and the resulting objective is exactly a ridge-regularized least-squares problem.

\subsection{Degenerate case}

We now consider the limiting case in which both  the predictor and response laws concentrate on atoms.
This limit clarifies the relation between adapted Wasserstein regression and ordinary least squares at the population level.

\begin{prop}\label{prop:dirac-laws}
	Suppose that, under \(\P\), the random measures \(\mu\) and \(\nu\) are almost surely concentrated on single paths, namely $\mu=\delta_{x},  \nu=\delta_{y}$, and  \(\E_{\P}[\|x\|^{2}+\|y\|^{2}]<\infty.\)
	Then its optimizer \((A^{*},b^{*})\) coincides with an optimizer of the ordinary least-squares problem under the adaptedness constraint
	\begin{equation}
		\label{eqn-ols}
		\inf_{(A,b)\in \mathbb{L}^{T}_{d}\times \mathbb{R}^{T}}\E_{\P}[\|Ax+b-y\|^{2}].
	\end{equation}
	Furthermore, suppose that a sequence of models \((\mu_{\varepsilon},\nu_{\varepsilon})\) satisfies
	\[
		\lim_{\varepsilon\to 0}\E_{\P}[\W_{2}(\mu_{\varepsilon},\mu)^{2}+\W_{2}(\nu_{\varepsilon},\nu)^{2}]=0. 	\]
	Let \((A_{\varepsilon},b_{\varepsilon})\) be an optimizer of the adapted Wasserstein regression associated to \((\mu_{\varepsilon},\nu_{\varepsilon})\), i.e.,
	\[
		(A_{\varepsilon},b_{\varepsilon})\in \argmin_{(A,b)\in \mathbb{L}^{T}_{d}\times \mathbb{R}^{T}}\E_{\P}\left[\AW_{2}\bigl((\Phi_{A,b})_{\#}\mu_{\varepsilon},\nu_{\varepsilon}\bigr)^{2}\right].
	\]
	Then any accumulation point of \((A_{\varepsilon},b_{\varepsilon})\) as \(\varepsilon\to 0\) solves the constrained ordinary least-squares problem \eqref{eqn-ols}.
\end{prop}

% \textcolor{teal}{Is it clear that a solution exists at this point?}
% \textcolor{blue}{The existence of the ordinary least-squares is clear under the finite second moment assumption. The result here is an a posteriori characterization. Of course, we can incorporate the well-posedness from the next section, but I prefer  this simpler setting as we just want to motivate the framework and link it to the classical setting.} \textcolor{teal}{It would be good to just briefly explain why $(A_{\varepsilon},b_{\varepsilon})$ exist since, in the next section, we introduce sufficient conditions for existence, but there are no assumptions here.}

We remark that this proposition gives an a posteriori characterization of the limiting behavior of optimizers, conditional on the existence of optimizers for the small noise adapted Wasserstein regressions. A simple sufficient condition for the existence of $(A_{\epsilon},b_{\epsilon})$ is established in \cref{prop:existence}.

The proof of \cref{prop:dirac-laws} relies on the definition of the adapted Wasserstein distance for the first point and, for the second point, we control $|\AW_{2}((\Phi_{A,b})_{\#}\mu_{\varepsilon},\nu_{\varepsilon})-\|Ax+b-y\||$ in terms of the $2$-Wasserstein distance between $\mu_{\varepsilon}$ and $\delta_x$ and the distance between $\nu_{\varepsilon}$ and $\delta_y$. The proof can be found in \cref{proof:prop:dirac-laws}.

\subsection{Well-posedness and identifiability}
We now establish the existence of the optimizer of the regression problem.
Recall that the objective is given by
\begin{equation*}
	R(A,b)= \E_{\P}\biggl[ \|Am_{\mu}+b-m_{\nu}\|^{2}+ \tr\bigl(A\Sigma_{\mu}A^{\intercal}\bigr) + \tr(\Sigma_{\nu}) - 2\sum_{t=1}^{T}\left|\bigl(\K(A\Sigma_{\mu}A^{\intercal})^{\intercal}\K(\Sigma_{\nu})\bigr)_{tt}\right|\biggr].
\end{equation*}

\begin{prop}
	\label{prop:existence}
	Assume that \(\Sigma_{\mu}\succ0\) \(\mathbb{P}\)-a.s.,
	\[
		\Theta_{\P}: = \cov_{\P}(m_{\mu})+\E_{\P}[\Sigma_{\mu}] \succ 0 \text{ and } \Gamma_{\P}: = \cov_{\P}(m_{\nu})+\E_{\P}[\Sigma_{\nu}]\succ0.
	\]
	If there exists \((A_{0},b_{0})\in \mathbb{L}^{T}_{d}\times \mathbb{R}^{T}\)  such that
	\begin{equation}
		\label{eqn-r0}
		r_{0}:=R(A_{0},b_{0})< \lambda_{\min}(\Gamma_{\P}),
	\end{equation}
	then there exists an optimizer of \eqref{eqn-optimization}.
\end{prop}

\cref{prop:existence} follows from the fact that, under the claimed assumptions, once we profile out the intercept the resulting objective diverges to $\infty$ as $\|A\|_{\mathrm{F}}\to \infty$. This allows us to work on a (compact) level set of the profiled objective on which the objective is shown to be continuous so that an optimizer necessarily exists, see \cref{proof:prop:existence} for the complete proof.

We now show that the regression map \((A,b)\) is identifiable under a linear model with a noisy translation.

\begin{prop}\label{prop:noisy-translation}
	Assume that there exist \(A_{0}\in \mathbb{L}^{T}_{d}\) and \(b_{0}\in \mathbb{R}^{T}\) such that
	\begin{equation}
		\label{eqn-affine}
		\nu = (\Theta_{\varepsilon}\circ \Phi_{A_{0},b_{0}})_{\#}\mu \quad \text{holds } \P \text{-a.s.,}
	\end{equation}
	where \(\Theta_{\varepsilon}: y \mapsto y+\varepsilon\) is a noisy translation with \(\E_\P[\varepsilon|\mu]=0\) and \(\E_\P[\|\varepsilon\|^{2}]<\infty\).
	If, additionally, \(\E_\P[(m_{\mu}, 1)^{\intercal}(m_{\mu}, 1)]\) is non-degenerate, then \((A_{0},b_{0})\) is the unique optimizer of \eqref{eqn-optimization}.
\end{prop}

\cref{prop:noisy-translation} follows essentially from the fact that the objective decomposes into a comparison of means and an alignment of the covariance matrices. Thus, the noisy translation affects only the mean part which is simple to analyze given its simple expression. Complete details are included in \cref{proof:prop:noisy-translation}. 
 
\section{Consistency and statistical rates}
\label{sec:statistics}
This section analyzes the properties of the adapted regression framework when we do not have direct access to the underlying distribution $\mathbb P$. 
To this end, it will be useful to first provide \emph{a priori} bounds on solutions of the regression problem provided that they exist. Throughout, we regularize the regression objective as    
\[
\begin{aligned}
R^{\rho}_{\mathbb P}(A,b)&= \E_{\mathbb P}\biggl[ \|Am_{\mu}\mspace{-2mu}+\mspace{-2mu}b\mspace{-2mu}-\mspace{-2mu}m_{\nu}\|^{2}\mspace{-2mu}+\mspace{-2mu} \tr\bigl(\Lambda_{\mu}(A,\rho)\bigr)\mspace{-2mu} +\mspace{-2mu} \tr(\Lambda_{\nu}(\rho))\mspace{-2mu} -\mspace{-2mu}
2\sum_{t=1}^{T}
\left|
\bigl(
\K(\Lambda_{\mu}(A,\rho))^{\intercal}\K(\Lambda_{\nu}(\rho))
\bigr)_{tt}
\right|\biggr],
\end{aligned}
\]
where $\Lambda_{\mu}(A,\rho)=A\Sigma_{\mu}A^{\intercal}+\rho\Id$, $\Lambda_{\nu}(\rho)=\Sigma_{\nu}+\rho\Id$ for $A\in \mathbb L_d^T$, and $\rho>0$ is a regularization parameter. This guarantees that minimizers of $R_{\mathbb P}^{\rho}$ exist and satisfy certain estimates as stated next. While the result is similar to \cref{prop:existence}, it does not require condition \eqref{eqn-r0} as the map $A\in\mathbb L_d^T\mapsto \mathcal K(\Lambda_{\mu}(A,\rho))$ is continuous, see \cref{proof:lem:minimizerProperties} for complete details. Additionally, the added regularization will enable us to use the smoothness properties from \cref{prop:derivativeLipschitz} when establishing the statistical properties of the regularized regression problem.      
\begin{prop}
    \label{lem:minimizerProperties} Suppose that
\[
\begin{gathered}
    \mathbb E_{\mathbb P}\left[ \|m_{\mu}\|^2+\|m_{\nu}\|^2+\tr(\Sigma_{\mu})+\tr(\Sigma_{\nu})  \right]<\infty \text{ and }
    \Gamma_{\mathbb P} = \cov_{\mathbb P}(m_{\mu})+\mathbb E_{\mathbb P}[\Sigma_{\mu}]\succ 0.
\end{gathered}
\]
Then,
the following assertions hold.
\begin{enumerate} 
\item
For fixed $A\in\mathbb L_d^T$, the unique minimizer of $R_{\mathbb P}^{\rho}(A,\cdot)$ is $b^{*}_{\P}(A)=\mathbb E_{\P}[m_{\nu}]-A\mathbb E_{\P}[m_{\mu}]$. 

\item Each minimizer of $R_{\mathbb P}^{\rho}(\cdot, b^{*}_{\mathbb P}(\cdot))$ over $\mathbb L_d^T$, $A^{*}_{\mathbb P}$, satisfies $\|A_{\mathbb P}^{*}\|_{\mathrm{F}}\leq \sqrt{M_{\mathbb P}^{\rho}}$, where 
\[
M_{\mathbb P}^{\rho} = \lambda_{\min}(\Gamma_{\mathbb P})^{-1}\left(4\tr(\cov_{\mathbb P}(m_{\nu})+\mathbb E_{\mathbb P}[\Lambda_{\nu}(\rho)]) +\tr(\rho\Id)\right).
\]
Moreover, $\|b^{*}_{\mathbb P}(A^{*}_{\mathbb P})\| \leq \|\mathbb E_{\P}[m_{\nu}]\|+\sqrt{M_{\mathbb P}^{\rho}}\|\mathbb E_{\P}[m_{\mu}]\|$.
\end{enumerate}
\end{prop}

\iffalse
In the sequel, it will be  convenient to assume that $\Sigma_{\nu}$ is almost surely positive definite or to regularize it as $\Lambda_{\nu}(\rho)=\Sigma_{\nu}+\rho\Id$ so that the continuity properties of the Cholesky operator as established in \cref{prop:derivativeLipschitz} can be used. We opt for the latter approach, as almost sure positive definiteness may fail to hold for practical examples.
We adopt a slight abuse of notation by reusing the previous notation with the understanding that $\Sigma_{\nu}$ is  replaced by $\Lambda_{\nu}(\rho)$. i.e., 
\[
\begin{aligned}
R^{\rho}_{\mathbb P}(A,b)\mspace{-2mu}=\mspace{-2mu} \E_{\mathbb P}\biggl[ \|Am_{\mu}+b-m_{\nu}\|^{2}\mspace{-2mu}+\mspace{-2mu} \tr\bigl(\Lambda_{\mu}(A,\rho)\bigr)\mspace{-2mu} +\mspace{-2mu} \tr(\Lambda_{\nu}(\rho))\mspace{-2mu}-\mspace{-2mu}
2\sum_{t=1}^{T}
\left|
\bigl(
\K(\Lambda_{\mu}(A,\rho))^{\intercal}\K(\Lambda_{\nu}(\rho))
\bigr)_{tt}
\right|\biggr].
\end{aligned}
\]
\textcolor{blue}{Can we unify the setup of Prop 5.1 and Prop 5.2? From the proof of Prop 5.1, it seems to me that we can directly replace all \(\Sigma_{\nu}\) by \(\Lambda_{\nu}(\rho)\). The estimates should also only differ by some constant?}
\fi

Remarkably, we may obtain an analogue of \cref{prop:noisy-translation} with this added regularization. The proof of this result is similar to that of \cref{prop:noisy-translation} and is included in \cref{proof:prop:symmetric-identification} for the sake of completeness. 

\begin{prop}%[Identification under symmetric regularization]
\label{prop:symmetric-identification}
Assume that there exist \(A_{0}\in \mathbb{L}^{T}_{d}\) and \(b_{0}\in \mathbb{R}^{T}\) such that
		\[\nu = (\Theta_{\varepsilon}\circ \Phi_{A_{0},b_{0}})_{\#}\mu \quad \text{holds } \P \text{-a.s.,} \] where \(\Theta_{\varepsilon}: y \mapsto y+\varepsilon\) is a noisy translation with \(\E_\P[\varepsilon|\mu]=0\) and \(\E_\P[\|\varepsilon\|^{2}]<\infty\) and suppose that
\[
 \E_{\mathbb P}\bigl[\|m_\mu\|^2+\|m_\nu\|^2
                         +\tr\Sigma_\mu+\tr\Sigma_\nu\bigr]<\infty.
\]
Then, for every $\rho>0$ and every
$(A,b)\in\mathbb L_d^T\times\mathbb R^T$,
\[
 \begin{aligned}
 &R_{\mathbb P}^{\rho}(A,b)-R_{\mathbb P}^{\rho}(A_0,b_0)
 \\
 &=\E_{\mathbb P}\bigl[\|(A-A_0)m_\mu+(b-b_0)\|^2\bigr]
 +\E_{\mathbb P}\left[\AW_2^2\left(
   \mathcal N(0,\Lambda_\mu(A,\rho)),
   \mathcal N(0,\Lambda_\nu(\rho))\right)\right],
 \end{aligned}
\]
and $R_{\mathbb P}^{\rho}(A_0,b_0)=\E_{\mathbb P}[\|\varepsilon\|^2]$.
In particular, $(A_0,b_0)$ minimizes $R_{\mathbb P}^{\rho}$ over $\mathbb L_d^T\times \mathbb R^T$ for every
$\rho>0$. If, additionaly,
$\E_{\mathbb P}[(m_\mu,1)^\top(m_\mu,1)]$ is positive definite,
then $(A_0,b_0)$ is the unique population minimizer for every
$\rho>0$.
\end{prop}

By leveraging \cref{lem:minimizerProperties} and the Lipschitz continuity of the Cholesky operator, we now show that if $\mathbb P_n$ is a sequence of estimators of $\mathbb P$ satisfying certain mild conditions, then a sequence of minimizers of $R_{\mathbb P_n}^{\rho}$ admits minimizers of  $R_{\mathbb P}^{\rho}$ as cluster points.

\begin{thm}
    \label{lem:clusterPoint}
Fix $\rho>0$ and suppose that $(\mathbb P_n)_{n\in\mathbb N}$ and $\mathbb P$ are such that $\lambda_{\min}(\Gamma_{\mathbb P})>0$ and 
\begin{enumerate}
\item the following vectors converge: $\mathbb E_{\mathbb P_n}[m_{\mu}]\to \mathbb E_{\mathbb P}[m_{\mu}], \mathbb E_{\mathbb P_n}[m_{\nu}]\to \mathbb E_{\mathbb P}[m_{\nu}]$, 
\item the following matrices converge:  $\mathbb E_{\mathbb P_n}[\Sigma_{\mu}]\to \mathbb E_{\mathbb P}[\Sigma_{\mu}], \mathbb E_{\mathbb P_n}[\Sigma_{\nu}]\to \mathbb E_{\mathbb P}[\Sigma_{\nu}], \cov_{\mathbb P_n}(m_{\mu})\to \cov_{\mathbb P}(m_{\mu}), \cov_{\mathbb P_n}(m_{\nu})\to \cov_{\mathbb P}(m_{\nu}),\text{ and }  \cov_{\mathbb P_n}(m_{\mu},m_{\nu})\to \cov_{\mathbb P}(m_{\mu},m_{\nu})$,
\item the following moments converge: $\mathbb E_{\mathbb P_n}[\|m_{\mu}\|^2]\to \mathbb E_{\mathbb P}[\|m_{\mu}\|^2]$, $\mathbb E_{\mathbb P_n}[\|m_{\nu}\|^2]\to \mathbb E_{\mathbb P}[\|m_{\nu}\|^2]$, and $\mathbb E_{\mathbb P_n}[\|\Sigma_{\mu}\|^3_{op}]\to \mathbb E_{\mathbb P}[\|\Sigma_{\mu}\|^3_{op}]$,  
\end{enumerate}
\iffalse 
\[  
\begin{gathered}
   \mathbb E_{\mathbb P_n}[\|m_{\mu}\|^k]\to \mathbb E_{\mathbb P}[\|m_{\mu}\|^k]<\infty, \mathbb E_{\mathbb P_n}[\|m_{\nu}\|^k]\to \mathbb E_{\mathbb P}[\|m_{\nu}\|^k]<\infty \text{   for $k=1,2$,}  
   \\,
\\  
   ,
   \\
   ,
\end{gathered} 
\]
\fi 
%Then, 
%where the limiting matrices and vectors are all well-defined and convergence of matrices is understood in the Frobenius norm,  
%\[
%    \mathbb E_{\mathbb P_n}[\|\Sigma_{\mu}\|_{\mathrm{op}}^k]\to \mathbb E_{\mathbb P}[\|\Sigma_{\mu}\|_{\mathrm{op}}^k]<\infty, \text{ for }k=1,2,3,  
%\]
%that $\Gamma_{\mathbb P_n}\to \Gamma_{\mathbb P}\succ 0$,
and that, for each fixed $A\in\mathbb L_d^T$ with $\|A\|_{\mathrm{F}}\leq 2\sqrt{M_{\mathbb P}^{\rho}}$, 
\[
    \mathbb E_{\mathbb P_n}\left[\sum_{t=1}^T|(\mathcal K(\Lambda_{\mu}(A,\rho))^{\intercal}\mathcal K(\Lambda_{\nu}(\rho)))_{tt}|\right]\to  \mathbb E_{\mathbb P}\left[\sum_{t=1}^T|(\mathcal K(\Lambda_{\mu}(A,\rho))^{\intercal}\mathcal K(\Lambda_{\nu}(\rho)))_{tt}|\right].
\]
Then, any  sequence $(A_n,b_n)_{n\in\mathbb N}$ of minimizers of $R^{\rho}_{\mathbb P_n}$ is bounded  and any cluster point of this sequence is a minimizer of $R^{\rho}_{\mathbb P}$.     
\end{thm}

The proof of this result relies on showing that the the profile objective $R_{\mathbb P_n}^{\rho}(\cdot,b^{*}_{\mathbb P_n}(\cdot))$ converges uniformly to $R_{\mathbb P}^{\rho}(\cdot,b^{*}_{\mathbb P}(\cdot))$ on a compact set containing a global minimizer of  $R_{\mathbb P}^{\rho}(\cdot,b^{*}_{\mathbb P}(\cdot))$. This enables us to prove the claimed statement on optimality of cluster points, see \cref{proof:lem:clusterPoint} for the proof. 

A simple case where the conditions of \cref{lem:clusterPoint} hold is when $\mathbb P_n$ is the empirical measure from $n$ iid samples of a population measure $\mathbb P$ as shown next, see \cref{proof:cor:empiricalConsistency} for details.

\begin{cor}
\label{cor:empiricalConsistency}
Fix $\rho>0$ and suppose that we are given iid samples  $({\mu_i},{\nu_i})_{i\in\mathbb N}$ from a population distribution $\mathbb P$ satisfying 
\[
\mathbb E_{\mathbb P}\left[\|m_{\mu}\|^2+\|m_{\nu}\|^2+\tr(\Sigma_{\nu})+\|\Sigma_{\mu}\|^3_{\mathrm{op}} \right]<\infty, \text{ and }   \lambda_{\min}(\Gamma_{\mathbb P})=\beta>0.
\]
Then, letting $\mathbb P_n$ be the empirical distribution of the first $n$ samples and $(A_n,b_n)_{n\in\mathbb N}$ be a sequence of minimizers of $R_{\mathbb P_n}^{\rho}$, we have, with probability $1$, that $(A_n,b_n)_{n\in\mathbb N}$ is eventually bounded and all of its cluster points are minimizers of $R_{\mathbb P}^{\rho}$. 
\end{cor}

We now establish expected rates of convergence for the optimal value of the objective. Transferring such rates to the slope coefficients themselves is of interest, but does not appear to be straightforward without imposing additional structure on the loss. We therefore leave this problem to follow-up work. 
\begin{thm}
\label{thm:sampleComplexity}
Fix $\rho>0$ and suppose that we are given iid samples  $({\mu_i},{\nu_i})_{i=1}^n$ from a population distribution $\mathbb P$ satisfying $\lambda_{\min}(\Gamma_{\mathbb P})=\beta>0$. Letting $\mathbb P_n$ denote the empirical distribution of the $n$ samples, we have that  
\[
\mathbb E_{\mathbb P^{\otimes n}}\Bigg[\Big|\inf_{(A,b)\in \mathbb L_d^T\times \mathbb R^T}R_{\mathbb P_n}^{\rho}(A,b)-\inf_{(A,b)\in \mathbb L_d^T\times \mathbb R^T}R_{\mathbb P}^{\rho}(A,b)\Big|\Bigg]\leq Cn^{-1/2}
\]
where $C$ is a constant depending on moments of $\mathbb P$, $T,d,\rho,$ and $\lambda_{\min}(\Gamma_{\mathbb P})$ which is finite if 
\begin{equation}\label{eq:regression-rate-moments}
\begin{gathered}
    \mathbb E_{\mathbb P}\left[\left(\|m_{\nu}\|^2+\tr(\rho\Id)+\tr(\Sigma_{\nu})\right)^2  \right]<\infty,\quad \mathbb E_{\mathbb P}\left[\|\Sigma_{\mu}\|_{\mathrm{F}}^2(\|\Sigma_{\mu}\|_{\mathrm{F}}+\rho)\tr(\Lambda_{\nu}(\rho))  \right]<\infty,\\
    \mathbb E_{\mathbb P}\left[(1+\|m_{\mu}\|)^{2}(1+\|m_{\mu}\|+\|m_{\nu}\|)^2 \right]<\infty,\quad \mathbb E_{\mathbb P}[\|m_{\mu}\|^4]<\infty 
,\text{ and } \mathbb E[\|\Sigma_{\mu}\|_{\mathrm{F}}^2]<\infty.
      \end{gathered}
\end{equation}
\end{thm}

The proof of \cref{thm:sampleComplexity} follows essentially by decomposing the expectation into an expectation over a ``good'' event where the minimum eigenvalue $\Gamma_{\mathbb P_n}$ is at least $\beta/2$ and its complement which is the ``bad'' event. The expectation over the ``good'' event can be controlled by appealing to a Rademacher symmetrization argument whereas the expectation over the ``bad'' event relies on controlling the probability that it occurs by showing that $\lambda_{\min}(\Gamma_{\mathbb P_n})\geq \beta -\|\Gamma_{\mathbb P_n}-\Gamma_{\mathbb P}\|_{\mathrm{F}}$ and controlling this latter term by appealing to Chebyshev's inequality. The proof can be found in \cref{proof:thm:sampleComplexity}.

Suppose now that, instead of accessing $n$ iid  laws $(\mu_i,\nu_i)_{i=1}^n$ directly from $\mathbb P$, we instead have access to $n$ collections of $m$ iid trajectories $(X_{i,j})_{j=1}^{m}\stackrel{iid}{\sim} \mu_i$ and $(Y_{i,j})_{j=1}^{m}\stackrel{iid}{\sim} \nu_i$ for $i=1,\dots, n$ (conditionally on the original sampled measures). Since $\mu_i,\nu_i$ are normal distributions, it is natural to approximate their mean and covariance via 
\[
\hat m_{\mu_i,m} = \frac 1m\sum_{j=1}^{m} X_{i,j}\in\mathbb R^{dT} \text{ and }  \hat \Sigma_{\mu_i,m} = \frac1{m-1}\sum_{j=1}^{m} (X_{i,j}- \hat m_{\mu_i,m})(X_{i,j}- \hat m_{\mu_i,m})^{\intercal}\in\mathbb R^{dT\times dT} 
\]
with $\hat m_{\nu_i,m}\in\mathbb R^T$ and $\hat \Sigma_{\nu_i,m}\in\mathbb R^{T\times T}$ defined analogously for each $i=1,\dots,n$. In this setting, we define $\hat{\mathbb P}_{n,m} = \frac{1}{n}\sum_{i=1}^n \delta_{(\hat \mu_{i,m},\hat \nu_{i,m})}$ where $\delta$ denotes a point mass and $\hat \mu_{i,m}=\mathcal N(\hat m_{\mu_i,m},\hat \Sigma_{\mu_i,m})$, $\hat \nu_{i,m}=\mathcal N(\hat m_{\nu_i,m},\hat \Sigma_{\nu_i,m})$ are the corresponding normal distributions with the empirical means and covariances for each $i=1,\dots,m$. This corresponds to a type of two stage sampling procedure as we do not access samples from $\mathbb P$, rather, we access approximations of samples.

We let $\mathbb Q_i\in \Pi(\mu_i,\nu_i)$ be the conditional joint distribution of a trajectory pair $(X_{i,j},Y_{i,j})$ given $(\mu_i,\nu_i)_{i=1}^n$ and assume that $(X_{i,1},Y_{i,1}),\dots,(X_{i,m},Y_{i,m})$ are iid from $\mathbb Q_i$ for each $i=1,\dots, n$, noting that $X_{i,j}$ and $Y_{i,j}$ can be correlated, but are assumed to be conditionally independent across the index $i$. Throughout,  we let $\mathbb Q_{n,m}=\otimes_{i=1}^n\mathbb Q_{i}^{\otimes m}$.   

We now record some useful formulas related to this formulation. The proof of these results follows essentially from Isserlis' theorem \cite{isserlis1918}, see \cref{proof:lem:momentsEmpirical}. 

\begin{lem}
    \label[lem]{lem:momentsEmpirical}
    In the setting described above, the following formulas hold: 
   \begin{enumerate}
       \item  $
           \mathbb E_{\mathbb Q_{n,m}}\left[\hat m_{\mu_{i,m}}\hat m_{\mu_{i,m}}^{\intercal}|(\mu_i,\nu_i)_{i=1}^n\right]=m_{\mu_i}m_{\mu_i}^{\intercal}+\Sigma_{\mu_i}/m$, and so 
           \[
               \begin{aligned}
                   \mathbb E_{\mathbb P^{\otimes n}}\left[ \mathbb E_{\mathbb Q_{n,m}}\left[\mathbb E_{\hat{\mathbb P}_{n,m}}[m_{\mu}m_{\mu}^{\intercal}]|(\mu_i,\nu_i)_{i=1}^n\right]  \right] &= \mathbb E_{\mathbb P}\left[ m_{\mu}m_{\mu}^{\intercal}+\Sigma_{\mu}/m  \right]  
               \\
               \mathbb E_{\mathbb P^{\otimes n}}\left[ \mathbb E_{\mathbb Q_{n,m}}\left[\mathbb E_{\hat{\mathbb P}_{n,m}}[\|m_{\mu}\|^2]|(\mu_i,\nu_i)_{i=1}^n\right]  \right]&= \mathbb E_{\mathbb P}\left[ \|m_{\mu}\|^2+\tr(\Sigma_{\mu})/m  \right]. 
                \end{aligned} 
           \]
       \item Let $ B_1(\mu) = \mathbb E_{\mathbb P}[3\left(\tr( \Sigma_{\mu})\right)^2]$, $B_2(\mu)
           = \mathbb E_{\mathbb P}\left[   2\left(\tr\left( \Sigma_{\mu}  \right)+ 2\|\Sigma_{\mu}\|_{\mathrm{F}}\right) \|m_{\mu}\|^2\right]$, and $B_3(\mu)=\mathbb E_{\mathbb P}\left[\|m_{\mu}\|^4   \right]$. We have that
        \begin{equation}
            \label{eq:fourthMoment}
            \mathbb E_{\mathbb P^{\otimes n}}\left[\mathbb E_{\mathbb Q_{n,m}}\left[\mathbb E_{\hat{\mathbb P}_{n,m}}[\| m_{\mu}\|^4]|(\mu_i,\nu_i)_{i=1}^n\right]\right]\leq \frac{B_1(\mu)}{m^2} + \frac{B_2(\mu)}{m} + B_3(\mu).
        \end{equation}
        \item $\mathbb E_{\mathbb Q_{n,m}}\left[\|\hat \Sigma_{\mu_i,m}-\Sigma_{\mu_i}\|^2_{\mathrm{F}}|(\mu_i,\nu_i)_{i=1}^n\right]
            = \frac{1}{m-1}\left(\tr(\Sigma_{\mu_i})^2+\|\Sigma_{\mu_i}\|^2_{\mathrm{F}}  \right)$.    
\end{enumerate}
    Analogous bounds evidently hold with $\nu$ in place of $\mu$.
\end{lem}

With \cref{lem:momentsEmpirical} in hand, we now establish a corresponding convergence rate result in this setting. Notably, this rate is parametric in both $n$ and $m$. The regularization is particularly important in this setting, as the empirical covariance matrices may fail to be positive definite even if $\Sigma_{\mu}$ and $\Sigma_{\nu}$ are positive definite with probability $1$ under $\mathbb P$. The proof of the result follows similar lines to that of \cref{thm:sampleComplexity}, but with some additional complexities stemming from the two-stage approximation, see \cref{proof:thm:sampleComplexityEmpirical}.

\begin{thm}
    \label{thm:sampleComplexityEmpirical}
    Fix $\rho>0$ and assume that the population distribution $\mathbb P$ satisfies $\lambda_{\min}(\Gamma_{\mathbb P})=\beta>0$ and that $m\geq 2$. Then, in the setting described above,
\[
   \begin{aligned}
        &\mathbb E_{\mathbb P^{\otimes n}}\Bigg[\mathbb E_{\mathbb Q_{n,m}}\Bigg[\Big|\inf_{(A,b)\in \mathbb L_d^T\times \mathbb R^T}R_{\hat{\mathbb P}_{n,m}}^{\rho}(A,b)-\inf_{(A,b)\in \mathbb L_d^T\times \mathbb R^T}R_{\mathbb P}^{\rho}(A,b)\Big| | (\mu_i,\nu_i)_{i=1}^n\Bigg]\Bigg]&\\
        &\leq C_1 n^{-1/2}+C_2(m-1)^{-1/2},
\end{aligned}
\]
where $C_1$ and $C_2$ are finite if $\mathbb E_{\mathbb P}\left[ \|\Sigma_{\nu}\|_{\mathrm{F}}^2  \right]<\infty$ and the assumptions of \cref{thm:sampleComplexity} hold.  
\end{thm}

\section{An algorithm for regularized adapted regression}
\label{sec:core-computation}
Throughout this section, we assume that $\mathbb P=\sum_{i=1}^N\beta_i \delta_{(\mu_i,\nu_i)}$ is a discrete measure on $N$ atoms $(\mu_i,\nu_i)_{i=1}^N$ where $\beta_i\geq 0$ and $\sum_{i=1}^N\beta_i =1$. With this convention we formulate an algorithm for solving the nonconvex and nonsmooth optimization problem underlying the adapted regression framework. Namely, we aim to solve $\min_{(A,b)\in \mathbb L_d^T\times \mathbb R^T} R^{\rho}_{\mathbb P}(A,b)$, \text{ where } 
\[
\begin{gathered}
R^{\rho}_{\mathbb P}(A,b)\mspace{-2mu}=\mspace{-2mu} \E_{\mathbb P}\biggl[ \|Am_{\mu}+b-m_{\nu}\|^{2}\mspace{-2mu}+\mspace{-2mu} \tr\bigl(\Lambda_{\mu}(A,\rho)\bigr)\mspace{-2mu} +\mspace{-2mu} \tr(\Lambda_{\nu}(\rho))\mspace{-2mu} -\mspace{-2mu}
2\sum_{t=1}^{T}
\left|
\bigl(
\K(\Lambda_{\mu}(A,\rho))^{\intercal}\K(\Lambda_{\nu}(\rho))
\bigr)_{tt}
\right|\biggr],
\end{gathered} 
\]
under the running assumption that $\Gamma_{\mu}=\cov_{\mathbb P}(m_{\mu})+\mathbb E_{\mathbb P}[\Sigma_{\mu}]\succ 0$ so that existence of minimizers is guaranteed by \cref{lem:minimizerProperties}. We underscore that the regularization added to $\Sigma_{\nu}$ is not strictly necessary, but is retained to match the setting of the previous section.   

To simplify the subsequent presentation, we note that we can parametrize $\mathbb L_d^T$ using the  map $z \in\mathbb R^{Td(T+1)/2}\mapsto L(z)\in \mathbb L_d^T$ which maps $z$ to an element of $\mathbb L_d^T$ by taking the first row to be the first $d$ entries of $z$, the second row to be the next $2d$ entries of $z$ and so on. With this, it suffices to solve the unconstrained minimization problem 
\[
    \min_{z\in\mathbb R^{Td(T+1)/2}} \Xi_{\mathbb P}^{\rho}(z) \text{ where }\Xi_{\mathbb P}^{\rho}(z)= R_{\mathbb P}^{\rho}(L(z),b^{*}_{\mathbb P}(L(z))).
\]
Given that $\Xi_{\mathbb P}^{\rho}$ is generally nonsmooth (due to the absolute value) and nonconvex\footnote{Indeed, if $\mathbb P$ assigns full mass to a pair of univariate Gaussians with mean $0$, variance $1$, and the covariance between their means is $0$, the objective is $z\in\mathbb R\mapsto z^2 +\rho +1+\rho -2\sqrt{(1+\rho)(z^2+\rho)}$ which is  nonconvex for $\rho> 0$ as its second derivative at $0$ is $2-2\sqrt{\rho^{-1}+1}<0$. If $\rho=0$ the objective is $z^2+1-2|z|$ which
is not convex.} we leverage the theory of Clarke subdifferentials from nonsmooth analysis
\cite{clarke1975generalized}. Precisely, the subdifferential of a locally Lipschitz function $f:\mathbb R^{d'}\to \mathbb R$ at $z\in\mathbb R^{d'}$ is given by 
\[
\partial f(z) = \mathrm{conv}\left( \left\{ \lim_{z_k\to z} \nabla f(z_k):z_k\not \in D_f\cup Q   \right\}  \right),
\]
where $Q$ is any set of Lebesgue measure $0$ and $D_f$ is the set of points at  which $f$ is not differentiable which has Lebesgue measure $0$ by Rademacher's theorem \cite[Theorem 3.2]{evans2015measure}.

The subdifferential is effectively a generalization of the gradient for Lipschitz functions. In effect, if $f$ is continuously differentiable at $z$, then $\partial f(z)=\{\nabla f(z)\}$, see the Corollary on p.33 of \cite{clarke1990optimization}. Moreover, if $f$ attains a local minimum at $z$, then $0\in\partial f(z)$ \cite[Proposition 2.3.2]{clarke1990optimization} so that the notion of a first order necessary condition transfers over to the nonsmooth case.

We first compute the Clarke 
subdifferential of $\Xi_{\mathbb P}^{\rho}$  which will enable us to formulate a subgradient method for solving this adapted regression problem. 

\begin{prop}
    \label[prop]{prop:subgradient}
    The adjoint of $L$, $L^{\ast}:\mathbb R^{T\times dT}\to \mathbb R^{Td(T+1)/2}$ extracts the (block) lower triangle of a matrix and returns the vector obtained by stacking the entries. Moreover,  the function $\Xi_{\mathbb P}^{\rho}:z\in \mathbb R^{Td(T+1)/2}\mapsto R^{\rho}_{\mathbb P}(L(z),b^{*}_{\mathbb P}(L(z)))$ admits the Clarke subdifferential 
    \[
        \partial \Xi_{\mathbb P}^{\rho}(z) =\left\{\sum_{i=1}^N\beta_i\left(-2\sum_{t=1}^T\zeta_{i,t}\nabla F_{i,t}(z)  + \nabla H_{i}(z)  \right):\zeta_{i,t} \in \mathrm{sign}(F_{i,t}(z)) \right\}, 
    \]
    where, letting $E_t=e_te_t^{\intercal}$, 
    \[
        \begin{aligned}
            F_{i,t}(z) &= \left(\mathcal K\left( L(z)\Sigma_{\mu_{i}}L(z)^{\intercal} +\rho\Id  \right)^{\intercal}\mathcal K(\Sigma_{\nu_{i}}+\rho\Id)\right)_{tt}, 
        \\
        \nabla F_{i,t}(z)&=  L^{\ast}((\mathcal K(\Lambda_{\mu_i}(L(z),\rho))^{\intercal})^{-1}\mathcal L(\mathcal K(\Lambda_{\mu_i}(L(z),\rho))^{\intercal}(\mathcal K(\Lambda_{\nu_i}(\rho))E_t))\mathcal K(\Lambda_{\mu_i}(L(z),\rho))^{-1}L(z)\Sigma_{\mu_i})
        \\
        &\hspace{-1em}+L^{\ast}\left(((\mathcal K(\Lambda_{\mu_i}(L(z),\rho))^{\intercal})^{-1}\mathcal L(\mathcal K(\Lambda_{\mu_i}(L(z),\rho))^{\intercal}(\mathcal K(\Lambda_{\nu_i}(\rho))E_t))\mathcal K(\Lambda_{\mu_i}(L(z),\rho))^{-1})^{\intercal} L(z)\Sigma_{\mu_i} \right)
        \\
        H_{i}(z) &= \|L(z)(m_{\mu_i}-\mathbb E_{\mathbb P}[m_{\mu}])+\mathbb E_{\mathbb P}[m_{\nu}]-m_{\nu_i}\|^2 + \tr(\Lambda_{\mu_i}(L(z),\rho))+\tr(\Lambda_{\nu_i}(\rho))
        \\
        \nabla H_i(z) &=  2L^{\ast}((L(z)(m_{\mu_i}-\mathbb E_{\mathbb P}[m_{\mu}])+\mathbb E_{\mathbb P}[m_{\nu}]-m_{\nu_i})(m_{\mu_i}-\mathbb E_{\mathbb P}[m_{\mu}])^{\intercal}+L(z)\Sigma_{\mu_i})  
    \end{aligned} 
    \]
    and, for $a\in\mathbb R$,
    \[
        \mathrm{sign}(a) = \begin{cases}
    1,&\text{if }a>0,
\\
-1,&\text{if }a<0,
\\
[-1,1],& \text{if } a=0.
\end{cases}
\]
\end{prop}

The proof of \cref{prop:subgradient} follows essentially by using the fact that most of the terms are smooth thanks to the regularization and by using a sum rule and a chain rule for the Clarke subdifferential, see \cref{proof:prop:subgradient} for additional details.

With the subdifferential formula from \cref{prop:subgradient} in hand, we propose a subgradient method for minimizing $\Xi_{\mathbb P}^{\rho}$ with the Armijo stepsize rule in \cref{alg:sgm}, i.e., the stepsize is halved until the objective has been decreased by a suitable amount.  
\begin{algorithm}[!t]
\caption{Subgradient method with Armijo stepsize}\label{alg:sgm}
\begin{algorithmic}[1]
    \Statex Fix $z_1\in\mathbb R^{dT(T+1)/2}$, $c\in(0,1)$, $\alpha=1$, a maximum number of steps $K\in\mathbb N$, and a stopping threshold $\epsilon\geq 0$.
    \State $R_{\max}\gets \sqrt{\frac{2 \Xi_{\mathbb P}^{\rho}(z_1)+2\tr(\Gamma_{\nu})+\tr(\rho\Id)}{\lambda_{\min}(\Gamma_{\mu})}}+1$
\For{$k=1,\dots, K$}
\State $g_k\gets \text{an element of }\partial \Xi_{\mathbb P}^{\rho}(z_k)$
\If{$\|g_k\|\leq \epsilon$}
    \State \textbf{return} $z_k$    
\EndIf
\While{$\|z_k-\alpha g_k\|\geq R_{\max}$ or $\Xi_{\mathbb P}^{\rho}(z_k-\alpha g_k)> \Xi_{\mathbb P}^{\rho}(z_k)-\alpha c\|g_k\|^2 $} 
        \State $\alpha\gets \alpha/2$
            \Comment Armijo stepsize, $\alpha$ halved until $\Xi_{\mathbb P}^{\rho}(z_k-\alpha g_k)\leq  \Xi_{\mathbb P}^{\rho}(z_k)-\alpha c\|g_k\|^2 $  
        \EndWhile
    \State $z_{k+1}\gets z_k -\alpha g_k$      
    \State $\alpha\gets2 \alpha$
\EndFor
\State \textbf{return} $z_{k+1}$
\end{algorithmic}
\end{algorithm}

We now establish that the iterates of \cref{alg:sgm} meet the stopping condition $\|g_k\|\leq \epsilon$ in a finite number of steps for any choice of $\epsilon>0$ (provided that the maximum number of steps, $K$, is sufficiently large) and that the sufficient decrease condition for the stepsize, $\Xi_{\mathbb P}^{\rho}(z_k-\alpha g_k)\leq  \Xi_{\mathbb P}^{\rho}(z_k)-\alpha c\|g_k\|^2$ is also met in a finite number of steps at each iteration. It is noteworthy that the Armijo stepsize rule is not guaranteed to converge for nonsmooth functions, as the proof
that the rule terminates relies on Lipschitz continuity of the gradient. Nevertheless, it can be shown this rule terminates in the current setting since $\Xi_{\mathbb P}^{\rho}$ is majorized at each point by a smooth function and the iterates remain bounded due to the constraint $\|z_k-\alpha g_k\|<R_{\max}$ where the definition of $R_{\max}$ stems from \eqref{eq:coercivity}. A complete proof can be found in \cref{proof:prop:core-algorithm}. 

\begin{thm}
\label[thm]{prop:core-algorithm}
    The while loop in \cref{alg:sgm} terminates in a finite number of iterations. Furthermore, after $M$ complete iterations of the for loop, the iterates $(z_k)_{k=1}^M$  of \cref{alg:sgm} satisfy    \[
        \min_{k=1}^M\|g_k\|^2 \leq C\frac{\Xi^{\rho}_{{\mathbb P}}(z_1) - \min_{\mathbb R^{dT(T+1)/2}}\Xi^{\rho}_{{\mathbb P}}}{M},
    \]
    where the constant $C$ depends on  $\mathbb P,\rho,R_{\max}$, and $c$. 
\end{thm}

Consequently, the number of iterations of \cref{alg:sgm} required to obtain a point $z_k$ for which $\mathrm{dist}(0,\partial \Xi_{\mathbb P}^{\rho}(z_k))\leq \epsilon$, called an $\epsilon$-stationary point scales as $O(1/\epsilon^2)$. 

Note that obtaining the minimum eigenvalue of $\Gamma_{\mu}$ requires $O(d^3T^3)$ operations.
Assuming that $K$ iterations of the for loop in \cref{alg:sgm} are performed and that at most $J$ iterations of the while loop are performed at each iteration of the for loop, the overall complexity of the loop in \cref{alg:sgm} is $O( K(J+1)Nd^2T^3)$. Indeed, the complexity is dominated by  computing an element of the subdifferential of $\Xi_{\mathbb P}^{\rho}$ and evaluating  $\Xi_{\mathbb P}^{\rho}$ at a point, which requires computing $N$ matrix multiplications $A\Sigma_{\mu_i}A^{\intercal}$ (for $i=1,\dots, N$) in $O(d^2T^3)$ operations each and obtaining the Cholesky decomposition of  the $2N$  symmetric and positive definite matrices $A\Sigma_{\mu_i}A^{\intercal} +\rho \Id$ and $\Sigma_{\nu_i}+\rho\Id$ which requires $O(T^3)$ operations each \cite[Section 38.5]{hogben2006handbook}. 

\section{Panel data}
\label{sec:panel-setup}

This section extends the preceding regression framework to panel data
by allowing additive unit and time effects in the intercept while
retaining a common adapted linear map $A$. These effects change the
fitted means but leave the fitted covariances unchanged. Thus, we may adopt the same strategy of profiling out the intercept in \cref{lem:minimizerProperties} to account for the effects. This observation is at the heart of the following results.  

\subsection{The adapted affine model with unit and time effects}

We focus our attention on the two-way fixed effects model (see, e.g., \cite{baltagi2021twoway}) which we define first for a finite number of pairs of Gaussian laws. Given $(\mu_i,\nu_i)_{i=1}^N$  for 
$\mu_i=\mathcal N(m_{\mu_i},\Sigma_{\mu_i})$ and
$\nu_i=\mathcal N(m_{\nu_i},\Sigma_{\nu_i})$ with
$m_{\mu_i}\in\mathbb R^{dT}$ and $m_{\nu_i}\in\mathbb R^T$, we consider added unit effects $\bm a = (a_1,\dots, a_N)\in\mathbb R^N$ and time effects $\lambda\in\mathbbm 1^{\perp}\coloneqq\{\lambda \in\mathbb R^T:\mathbbm 1^{\intercal}\lambda =0 \}$ where $\mathbbm 1\in\mathbb R^T$ is the vector of ones so that the fitted laws are given by
\[
\begin{gathered}
    \left(\Phi_{A_{\theta},b_i}\right)_{\#}\mu_i=\mathcal N(A_{\theta}m_{\mu_i}+a_i\mathbbm 1+\lambda,A_{\theta}\Sigma_{\mu_i}A_{\theta}^{\intercal}),
    \\ 
    \text{where }\Phi_{A_{\theta},b_i}=A_{\theta}(\cdot)+b_i,\quad b_i = a_i\mathbbm 1 +\lambda.
\end{gathered}
\]
Note that we write $A_{\theta}$ in place of $A$ to allow for a slightly more general framework where 
\[
A_{\theta} = \sum_{k=1}^p\theta_k B_k\text{ for $\theta\in\mathbb R^p$ and some choice of linearly independent matrices } B_1,\dots, B_p\in\mathbb L_d^T. 
\]
This framework recovers the setting $A\in\mathbb L_d^T$ studied previously when the $B_i$ matrices are taken to be a canonical basis for $\mathbb L_d^T$.
The requirement that $\lambda\in\mathbbm 1^{\perp}$ ensures that there is no ``mixing'' at the level of the unit and time effects in the sense that the addition of a constant to $a_i$ cannot be absorbed into $\lambda$ since $(a_i+c)\mathbbm 1+\lambda= a_i\mathbbm 1+c\mathbbm 1+\lambda$, but $\lambda +c\mathbbm 1\not\in \mathbbm 1^{\perp}$ unless $c=0$.

With these details in hand, the Wasserstein panel regression problem is given by
\[
    \inf_{(\theta,\bm a,\lambda)\in\mathbb R^{p}\times \mathbb R^T\times \mathbbm 1^{\perp}} \frac 1N\sum_{i=1}^N\AW\left( (\Phi_{A_{\theta},a_i\mathbbm 1+\lambda})_{\sharp}\mu_i,\nu_i\right)^2,
\]
and we define 
the regularized empirical panel risk is given by 
\[
\begin{gathered}
    R_N^{\rho,\mathrm{FE}}(\theta,\bm a,\lambda) \coloneqq\frac 1N\sum_{i=1}^N g_{A_{\theta},a_i\mathbbm 1+\lambda}(\mu_i,\nu_i),
    \\
    g_{A_{\theta},a_i\mathbbm 1+\lambda}(\mu,\nu) \coloneqq \|A_{\theta}m_{\mu}+a_i\mathbbm 1+\lambda-m_{\nu}\|^2+c_{\rho}(A_{\theta}\Sigma_{\mu}A_{\theta}^{\intercal},\Sigma_{\nu}),
    \\
   c_{\rho}(A_{\theta}\Sigma_{\mu}A_{\theta}^{\intercal},\Sigma_{\nu})\coloneqq \tr(\Lambda_{\mu}(A_{\theta},\rho))+\tr(\Lambda_{\nu}(\rho)) -2\sum_{t=1}^T
  \left|\bigl(\K(\Lambda_\mu(A_{\theta},\rho))^\top
                    \K(\Lambda_\nu(\rho))\bigr)_{tt}\right|,
\end{gathered}
\]
so that the covariance term is essentially unchanged, but we have incorporated the unit and time effects into the mean term. The superscript $\mathrm{FE}$ emphasizes that this loss is for the fixed effects setting. We preserve the regularization of the covariance matrices in this setting as we will establish analogues of the previous statistical theory. The resulting regression framework consists of solving the optimization problem 
\[
    \inf_{\theta\in\mathbb R^p,\lambda\in\mathbbm 1^{\perp}} \inf_{a_1\in\mathbb R}\cdots\inf_{a_N\in\mathbb R}  \frac 1N\sum_{i=1}^N g_{A_{\theta},a_i\mathbbm 1+\lambda}(\mu_i,\nu_i) = 
    \inf_{\theta\in\mathbb R^p,\lambda\in\mathbbm 1^{\perp}} \frac 1N\sum_{i=1}^N \inf_{a\in\mathbb R} g_{A_{\theta},a\mathbbm 1+\lambda}(\mu_i,\nu_i).
\]
Since the minimization over the unit effects can be absorbed into each summand, this provides the following natural generalization for the case where $\mathbb Q$ is an arbitrary distribution over Gaussian law pairs,
\[
    \inf_{\theta\in\mathbb R^p} \Xi_{\mathbb Q}^{\rho,\mathrm{FE}}(\theta),\quad \Xi_{\mathbb Q}^{\rho,\mathrm{FE}}(\theta)\coloneqq \inf_{\lambda\in \mathbbm 1^{\perp}} \mathbb E_{{\mathbb Q}}[ \widetilde g_{A_{\theta},\lambda}(\mu,\nu)], \quad \widetilde g_{A_{\theta},\lambda}(\mu,\nu)\coloneqq \inf_{a\in\mathbb R} g_{A_{\theta},a\mathbbm 1+\lambda}(\mu,\nu).    
\]
The loss is guaranteed to be finite once $\mathbb E_{\mathbb Q}[\|m_{\mu}\|^2+\|m_{\nu}\|^2+\tr(\Sigma_{\mu})+\tr(\Sigma_{\nu})]<\infty$.

Before moving on to the statistical properties of this regression problem, we first illustrate that this setup  recovers conventional two-way fixed-effects regression with a special choice of laws and matrices $B_1,\dots,B_p$, see \cref{proof:panel-least-squares} for the derivation.
\begin{prop}
\label{cor:panel-least-squares}
Suppose that $\mathbb Q=\frac{1}{N}\sum_{i=1}^N\delta_{(\mu_i,\nu_i)}$ where $\Sigma_{\mu_i}=\Sigma_{\nu_i}=0$ for every unit $i$. Then, for any $\rho\geq 0$, the panel risk is given by
\[
R_{\mathbb Q}^{\rho,\mathrm{FE}}(\theta,\bm a,\lambda) =\frac{1}{N}\sum_{i=1}^N \sum_{t=1}^T\left(\sum_{k=1}^p (\theta_kB_km_{\mu_i})_t+a_i+\lambda_t-(m_{{\nu_i}})_t\right)^2.
\]
In particular, if $p=d$ and we set $B_k=\Id_{T}\otimes e_k^{\intercal}$, where $\Id_{T}$ is the $T\times T$ identity matrix and $e_k\in\mathbb R^{d}$ is the $k$-th coordinate vector we have that  
\[
R_{\mathbb Q}^{\rho,\mathrm{FE}}(\theta,\bm a,\lambda) =\frac{1}{N}\sum_{i=1}^N \sum_{t=1}^T\left(\theta^{\intercal}(m_{\mu_i})_{(t-1)d+1:td}+a_i+\lambda_t-(m_{{\nu_i}})_t\right)^2,
\]
where $(m_{\mu_i})_{(t-1)d+1:td}\coloneqq ((m_{\mu_i})_{(t-1)d+1},\dots,(m_{\mu_i})_{td})\in \mathbb R^d$ which coincides with the standard two-way fixed effects model, noting that the regression parameter $\theta$ is shared across units and time periods.

Furthermore, suppose that a sequence of Gaussian law pair \((\mu^{\varepsilon}_i,\nu^{\varepsilon}_i)_{i=1}^N\) satisfies
	\[
		\lim_{\varepsilon\to 0}\frac 1N\sum_{i=1}^N\left(\W_{2}(\mu^{\varepsilon}_i,\delta_{m_{\mu_i}})^{2}+\W_{2}(\nu^{\varepsilon}_i,\delta_{m_{\nu_i}})^{2}\right)=0. 	\]
    Then, letting $\mathbb Q^{\varepsilon}=\frac{1}{N}\sum_{i=1}^N\delta_{(\mu_i^{\varepsilon},\nu_i^{\varepsilon})}$ and assuming that  $(\theta^{\varepsilon},\bm a^{\varepsilon},\lambda^{\varepsilon})$ minimizes $R_{\mathbb Q^{\varepsilon}}^{\rho,\mathrm{FE}}(\theta,\bm a,\lambda)$ over $\mathbb R^p\times \mathbb R^N\times \mathbbm 1^{\perp}$,  any accumulation point of the sequence $(\theta^{\varepsilon},\bm a^{\varepsilon},\lambda^{\varepsilon})_{\varepsilon>0}$ minimizes $R_{\mathbb Q}^{\rho,\mathrm{FE}}(\theta,\bm a,\lambda)$ over $\mathbb R^p\times \mathbb R^N\times \mathbbm 1^{\perp}$. 
\end{prop}

As in the classical adapted regression setting, we can profile out the unit and time effects by directly solving the minimization problems when $\theta$ is fixed as stated next.

\begin{prop}%[Minimization over the unit and time effects]
\label{cor:panel-fixed-effects} Fix a distribution $\mathbb Q$ on Gaussian law pairs for which $\mathbb E_{\mathbb Q}[\|m_{\mu}\|^2+\|m_{\nu}\|^2+\tr(\Sigma_{\mu})+\tr(\Sigma_{\nu})]<\infty$. Then, for any fixed $\theta\in\mathbb R^p$, $\lambda\in\mathbbm 1^{\perp}$, and Gaussian law pair $(\mu,\nu)$, 
\[
    \argmin_{a\in\mathbb R} g_{A_{\theta},a\mathbbm 1+\lambda}(\mu,\nu) = \left\{\frac{\mathbbm 1^{\intercal}(m_{\nu}-A_{\theta}m_{\mu})}{T}\right\}\text{ so } \widetilde g_{A_{\theta},\lambda}(\mu,\nu) = g_{A_{\theta},\lambda}(\mu,\nu) - \frac{(\mathbbm 1^{\intercal}(m_{\nu}-A_{\theta}m_{\mu}))^2}{T}.
\]
Furthermore, 
\begin{equation}
\label{eq.time_effect}
    \argmin_{\lambda\in\mathbbm 1^{\perp}} \mathbb E_{\mathbb Q}\left[\widetilde g_{A_{\theta},\lambda}(\mu,\nu)\right] =\left\{ \mathbb E_{\mathbb Q}[(\Id-T^{-1}\mathbbm 1\mathbbm 1^{\intercal})(m_{\nu}-A_{\theta}m_{\mu})]\right\}
\end{equation}
which leads to the following decomposition of the profiled loss 
\[
    \Xi_{\mathbb Q}^{\rho,\mathrm{FE}}(\theta)=\mathbb E_{\mathbb Q}\left[ \widetilde g_{A_{\theta},0}(\mu,\nu)\right] - \|\mathbb E_{\mathbb Q}[(\Id-T^{-1}\mathbbm 1\mathbbm 1^{\intercal})(m_{\nu}-A_{\theta}m_{\mu})]\|^2.
\]
\end{prop}

\cref{cor:panel-fixed-effects} follows by directly optimizing over one variable while keeping the others fixed and using the fact that $\lambda\in\mathbbm 1^{\perp}$, see \cref{proof:panel-fixed-effects} for details. We note that the final expression for the profiled loss, $\Xi_{\mathbb Q}^{\rho,\mathrm{FE}}$ can be written in terms of 
\[
\mathbb E_{\mathbb Q}\left[ \widetilde g_{A_{\theta},0}(\mu,\nu)\right] = \mathbb E_{\mathbb Q}\left[  g_{A_{\theta},0}(\mu,\nu)-T^{-1}(\mathbbm 1^{\intercal}(m_{\nu}-A_{\theta}m_{\mu}))^2\right],  
\]
so that 
\[
    \Xi_{\mathbb Q}^{\rho,\mathrm{FE}}(\theta) = \mathbb E_{\mathbb Q}[g_{A_{\theta},0}(\mu,\nu)-T^{-1}(\mathbbm 1^{\intercal}(m_{\nu}-A_{\theta}m_{\mu}))^2] -\|\mathbb E_{\mathbb Q}[(\Id-T^{-1}\mathbbm 1\mathbbm 1^{\intercal})(m_{\nu}-A_{\theta}m_{\mu})]\|^2. 
\]
Since $g_{A_{\theta},0}(\mu,\nu) = \|A_{\theta}m_{\mu}-m_{\nu}\|^2 +c_\rho(A_\theta\Sigma_\mu A_\theta^\top,\Sigma_\nu)$, 
we see that 
\[
\begin{aligned}
\Xi_{\mathbb Q}^{\rho,\mathrm{FE}}(\theta) &= \mathbb E_{\mathbb Q}\left[(A_{\theta}m_{\mu}-m_{\nu})^{\intercal}(\Id-T^{-1}\mathbbm 1\mathbbm 1^{\intercal})(A_{\theta}m_{\mu}-m_{\nu}) +c_\rho(A_\theta\Sigma_\mu A_\theta^\top,\Sigma_\nu)\right]
\\
&-\|\mathbb E_{\mathbb Q}[(\Id-T^{-1}\mathbbm 1\mathbbm 1^{\intercal})(m_{\nu}-A_{\theta}m_{\mu})]\|^2
\end{aligned}
\]
and, since $(\Id-T^{-1}\mathbbm 1\mathbbm 1^{\intercal})$ is a projection matrix, $(\Id-T^{-1}\mathbbm 1\mathbbm 1^{\intercal})(\Id-T^{-1}\mathbbm 1\mathbbm 1^{\intercal})=(\Id-T^{-1}\mathbbm 1\mathbbm 1^{\intercal})$ so that we have the equivalent expression.
\begin{equation}
 \Xi_{\mathbb Q}^{\rho,\mathrm{FE}}(\theta)
 =\mathbb E_{\mathbb Q}\left[
   \|(\Id-T^{-1}\mathbbm 1\mathbbm 1^{\intercal})((A_{\theta}m_{\mu}-m_{\nu})-\mathbb E_{\mathbb Q}[(A_{\theta}m_{\mu}-m_{\nu})])\|^2 
   +c_\rho(A_\theta\Sigma_\mu A_\theta^\top,\Sigma_\nu)\right].
 \label{eq:panel-residual-risk}
\end{equation}
 These expressions are similar to the terms we have analyzed previously and so it is expected that the majority of the previous results can be adapted to the fixed effects setting.

We proceed by showing that, under suitable conditions, the minimizers of  $\Xi_{\mathbb P}^{\rho,\mathrm{FE}}$  lie in a bounded set with a known radius. The proof follows similar lines to that of \cref{lem:minimizerProperties} with some    modifications to account for the added terms (post profiling), see \cref{proof:panel-existence}. 
\begin{prop}%[Unrestricted existence and boundedness]
\label{cor:panel-existence}
 Fix a distribution $\mathbb Q$ on Gaussian law pairs for which $\mathbb E_{\mathbb Q}[\|m_{\mu}\|^2+\|m_{\nu}\|^2+\tr(\Sigma_{\mu})+\tr(\Sigma_{\nu})]<\infty$. Let $\Upsilon_{\mathbb Q}$ be the matrix with entries given by 
 \[
(\Upsilon_{\mathbb Q})_{ij}=\frac 12  
\mathbb E_{\mathbb Q}\left[(m_{\mu}-\mathbb E_{\mathbb Q}[m_{\mu}])^{\intercal}B_j^{\intercal}M_T^{\intercal} M_TB_i(m_{\mu}-\mathbb E_{\mathbb Q}[m_{\mu}]) \right]+\frac 12\mathbb E_{\mathbb Q}[  \tr(B_i\Sigma_{\mu}B_j^{\intercal})],\; i,j\in\{1,\dots,p\},
 \]
 where $M_T=(\Id-T^{-1}\mathbbm 1\mathbbm 1^{\intercal})$.
 Then, if $\beta=\lambda_{\min}(\Upsilon_{\mathbb Q})>0$, every minimizer, $\theta^*$ of $\Xi_{\mathbb Q}^{\rho,\mathrm{FE}}$ satisfies    
 \[
\|\theta^{*}\|\leq\sqrt{\frac{\mathbb E_{\mathbb Q}\left[2\|m_{\nu}\|^2 +\frac{5}{2}\tr(\rho\Id)+2\tr(\Sigma_{\nu})\right]}{\beta}}\eqqcolon \sqrt{M_{\mathbb Q}^{\rho,\mathrm{FE}}}.
 \]
\iffalse Thus, under the present conditions, the unique minimizer, $\lambda^*$, of  $\mathbb E_{\mathbb Q}[\widetilde{g}_{A_{\theta^{\star}},\lambda}(\mu,\nu)]$ over $\mathbbm 1^{\perp}$ satisfies 
 \begin{align*}
     \|\lambda^{*}\|\leq \|M_T\mathbb E_{\mathbb Q}[m_{\nu}]\|+\|M_T\mathbb E_{\mathbb Q}[m_{\mu}]\| \sqrt{M_{\mathbb Q}^{\rho,\mathrm{FE}}}S_B, \text{ where $S_B = \sup_{\|\theta\|=1}\|A_{\theta}\|_{\mathrm{op}}$,} 
 \end{align*}
  and, if $\mathbb Q=\frac 1N\sum_{i=1}^N\delta_{(\mu_i,\nu_i)}$, the unique minimizer $\bm a^{*}$ of $R_N^{\rho,\mathrm{FE}}(\theta^*,\cdot,\lambda^*)$ satisfies 
 \[
\|\bm a^{*}\|\leq \sqrt{\frac{N}{T}}\left(\sqrt{\mathbb E_{\mathbb Q}[\|m_{\nu}\|^2]}+M_{\mathbb Q}^{\rho,\mathrm{FE}}S_B\sqrt{\mathbb E_{\mathbb Q}[\|m_{\mu}\|^2]}\right).
 \]\fi
\end{prop}

\subsection{Consistency and rates for the profiled risk}
Building on the results of Section~\ref{sec:statistics}, we now analyze the statistical properties of the panel regression problem. We adopt the same notation as in that section, assuming that we have access to $n$ iid samples $(\mu_i,\nu_i)_{i=1}^n$ from a population distribution $\mathbb P$. In this setting we first recover the consistency of the regression parameters. 
\begin{thm}
\label{thm:empiricalConsistencyPanel}
Fix $\rho>0$ and suppose that we are given iid samples  $({\mu_i},{\nu_i})_{i\in\mathbb N}$ from a population distribution $\mathbb P$ on Gaussian pairs satisfying 
\[
\mathbb E_{\mathbb P}\left[\|m_{\mu}\|^2+\|m_{\nu}\|^2+\tr(\Sigma_{\nu})+\|\Sigma_{\mu}\|^3_{\mathrm{op}} \right]<\infty, \text{ and }   \lambda_{\min}(\Upsilon_{\mathbb P})=\beta>0,
\]
where $\Upsilon_{\mathbb P}$ is defined in \cref{cor:panel-existence}.
Then, letting $\mathbb P_n$ be the empirical distribution of the first $n$ samples and $(\theta_n)_{n\in\mathbb N}$ be a sequence of minimizers of the profiled loss $\Xi_{\mathbb P_n}^{\rho,\mathrm{FE}}$, we have, with probability $1$, that $(\theta_n)_{n\in\mathbb N}$ is eventually bounded and all of its cluster points minimize $\Xi_{\mathbb P}^{\rho,\mathrm{FE}}$. 
\end{thm}
The proof of \cref{thm:empiricalConsistencyPanel} follows that of \cref{cor:empiricalConsistency} with minor modifications, see \cref{proof:empiricalConsistencyPanel} for complete details.

We now establish expected rates of convergence for the optimal value of the objective. In particular, the next two results give the panel analogues of
Theorems~\ref{thm:sampleComplexity} and~\ref{thm:sampleComplexityEmpirical}.
%For any distribution $\mathbb Q$ satisfying the moment condition in
%Proposition~\ref{cor:panel-fixed-effects}, write
%\[
% V_{\mathbb Q}=\inf_{\theta\in\mathbb R^p}
%                 \Xi_{\mathbb Q}^{\rho,\mathrm{FE}}(\theta),
% \qquad
% \mathcal S=\argmin_{\theta\in\mathbb R^p}
%                 \Xi_{\mathbb P}^{\rho,\mathrm{FE}}(\theta).
%\]
%The matrix $\Upsilon_{\mathbb P}$ of Proposition~\ref{cor:panel-existence}
%takes the place of $\Gamma_{\mathbb P}$ in Section~\ref{sec:statistics}.

\begin{thm}
\label{cor:panel-criterion-rate}
Fix $\rho>0$ and let $(\mu_i,\nu_i)_{i=1}^n$ be iid Gaussian law pairs
with distribution $\mathbb P$ and empirical distribution $\mathbb P_n$.
Assume that $\mathbb P$ satisfies the  moment conditions from \eqref{eq:regression-rate-moments}
and that $\beta=\lambda_{\min}(\Upsilon_{\mathbb P})>0$. Then,
\begin{equation}
 \E_{\mathbb P^{\otimes n}}\bigl[|\inf_{\theta\in\mathbb R^p}\Xi_{\mathbb P_n}^{\rho,\mathrm{FE}}(\theta)-\inf_{\theta\in\mathbb R^p}\Xi_{\mathbb P}^{\rho,\mathrm{FE}}(\theta)|\bigr]
 \leq C n^{-1/2},
 %\label{eq:panel-criterion-rate}
\end{equation}
where the constant $C$ depends only on the moments from \eqref{eq:regression-rate-moments}, $\rho$, $\beta$, the
dimensions and the matrices $B_1,\ldots,B_p$.
\end{thm}
The proof of this result uses the
same strategy as that of  Theorem~\ref{thm:sampleComplexity}
while using Proposition~\ref{cor:panel-existence} to restrict the relevant minimization problems to compact sets, see \cref{proof:panel-criterion-rate} for the complete proof.

    We proceed by analyzing the case where $m\geq  2$ iid trajectories from each of the $n$ units are available, recalling the setting and notation of \cref{thm:sampleComplexityEmpirical}. The proof of the following result  follows similar lines to that of \cref{thm:sampleComplexityEmpirical} with minor modifications to account for the slightly different structure of the profiled objective. See \cref{proof:panel-estimated-laws} for the complete proof.

\iffalse
For estimated laws, use the sampling scheme of
Theorem~\ref{thm:sampleComplexityEmpirical}. Given the $n$ law pairs,
unit $i$ supplies $m\geq2$ iid trajectory pairs with joint law
$\mathbb Q_i\in\Pi(\mu_i,\nu_i)$, independently across units
conditional on the law pairs. Let $\hat\mu_{i,m}$ and $\hat\nu_{i,m}$
be the Gaussian laws with the corresponding sample means and sample
covariances (divisor $m-1$), and set
\[
 \widehat{\mathbb P}_{n,m}
 =\frac1n\sum_{i=1}^n\delta_{(\hat\mu_{i,m},\hat\nu_{i,m})}.
\]
The response covariance moment in Theorem~\ref{thm:sampleComplexityEmpirical}
already follows from \eqref{eq:regression-rate-moments}, since
$\|\Sigma_\nu\|_{\mathrm F}\leq\tr(\Sigma_\nu)$.
The unit and time effects are fitted using these estimated laws.
The expectation below averages first over the sampled trajectories
conditional on the law pairs and then over the law pairs.
\fi
\begin{thm}
\label{cor:panel-estimated-laws}
Fix $\rho>0$ and assume the hypotheses of Theorem~\ref{cor:panel-criterion-rate} and, additionally, that $\mathbb E_{\mathbb P}\left[ \|\Sigma_{\nu}\|_{\mathrm{F}}^2  \right]<\infty$. 
Then, for finite constants $C_1,C_2$ independent of $n,m$,  
%\begin{equation}
% \E\bigl[|V_{n,m}-V|\bigr]
%       \leq C_1 n^{-1/2}+C_2(m-1)^{-1/2}.
% \label{eq:panel-estimated-rate}
%\end{equation}
%Let $n,m\to\infty$. For every $\varepsilon>0$, with probability
%tending to one, $\Xi_{\widehat{\mathbb P}_{n,m}}^{\rho,\mathrm{FE}}$
%attains its minimum on $\mathbb R^p$ and every minimizer lies within
%distance $\varepsilon$ of the population minimizer set $\mathcal S$.
\[
   \begin{aligned}
        &\mathbb E_{\mathbb P^{\otimes n}}\Bigg[\mathbb E_{\mathbb Q_{n,m}}\Bigg[\Big|\inf_{\theta\in\mathbb R^p}\Xi_{\hat{\mathbb P}_{n,m}}^{\rho,\mathrm{FE}}(\theta)-\inf_{\theta\in\mathbb R^p}\Xi_{\mathbb P}^{\rho,\mathrm{FE}}(\theta)\Big| | (\mu_i,\nu_i)_{i=1}^n\Bigg]\Bigg]\leq C_1 n^{-1/2}+C_2(m-1)^{-1/2}.
\end{aligned}
\]  
\end{thm}

\subsection{Identification after minimizing over the effects}
\label{subsec:panel-identification}

In this section we characterize when the
population criterion has a unique minimizing slope. \cref{prop:noisy-translation,prop:symmetric-identification} identify the regression map by comparing the risk at $(A,b)$ with the risk at $(A_0,b_0)$. We make the same comparison for the panel criterion
\eqref{eq:panel-residual-risk} after minimizing over the unit and time
effects. %The unit effects remove the constant component of each mean path, and the time effect centers the remaining paths across law pairs.
%The covariance comparison is the same as in
The proof follows similar lines to that of 
Proposition~\ref{prop:symmetric-identification}, see \cref{proof:panel-identification} for details.

\begin{thm}
\label{cor:panel-identification}
Under the assumptions and setting of Proposition~\ref{cor:panel-fixed-effects}
for $\mathbb Q=\mathbb P$, suppose, additionally, that there exist $\theta_0\in\mathbb R^p$,
a deterministic $\lambda_0\in\1^\perp$, a random scalar $a_0$, and a
random vector $e\in\mathbb R^T$ such that
\begin{equation}
 \begin{gathered}
 m_\nu = A_{\theta_0}m_\mu+a_0\1+\lambda_0+e\text{ and }
 \Sigma_\nu = A_{\theta_0}\Sigma_\mu A_{\theta_0}^\top
                      \quad \mathbb P\text{-a.s.},\\
 \E_{\mathbb P}[M_Te]=0 \text{ and }
 \E_{\mathbb P}[\langle M_Te,M_TB_km_\mu\rangle]=0
                      \text{ for }k=1,\dots,p.
 \end{gathered}
 \label{eq:panel-noisy-translation}
\end{equation}
Then, for any $\rho>0$, $\theta\in\mathbb R^p$ minimizes $\Xi_{\mathbb P}^{\rho,\mathrm{FE}}$ if and only if 
\[
M_T(A_{\theta}-A_{\theta_0})(m_{\mu}-\mathbb E_{\mathbb P}[m_{\mu}])=0 \text{ and } A_{\theta}\Sigma_{\mu}A_{\theta}^{\top} = \Sigma_{\nu}\text{ $\mathbb P$-a.s.} 
\]
in which case the optimal time effect is $\lambda^{*}_{\mathbb P}(\theta)=\lambda_0+M_T(A_{\theta_0}-A_{\theta})\mathbb E_{\mathbb P}[m_{\mu}]$. 
In particular, $\theta_0$ is always a  minimizer of $\Xi_{\mathbb P}^{\rho,\mathrm{FE}}$ with associated optimal time effect $\lambda^*_{\mathbb P}(\theta_0)=\lambda_0$.  Furthermore, if the matrix defined elementwise by 
\[
 \left[\tr\!\left(M_TB_j\,\Cov_{\mathbb P}(m_\mu)\,
                     B_k^\top M_T^\top\right)\right]_{j,k=1}^p
\]
is positive definite, then $\theta_0$ is the unique minimizer of $\Xi_{\mathbb P}^{\rho,\mathrm{FE}}$.
\iffalse
for every $\rho>0$ and every $\theta\in\mathbb R^p$,
\begin{equation}
 \begin{aligned}
 &\Xi_{\mathbb P}^{\rho,\mathrm{FE}}(\theta)
      -\Xi_{\mathbb P}^{\rho,\mathrm{FE}}(\theta_0)\\
 &\quad=\E_{\mathbb P}\!\left[
       \bigl\|M_T(A_\theta-A_{\theta_0})
          (m_\mu-\E_{\mathbb P}[m_\mu])\bigr\|^2\right]+\E_{\mathbb P}\!\left[\AW_2^2\!\left(
       \mathcal N(0,\Lambda_\mu(A_\theta,\rho)),
       \mathcal N(0,\Lambda_\nu(\rho))\right)\right],
 \end{aligned}
 \label{eq:panel-identification-excess}
\end{equation}
and $\Xi_{\mathbb P}^{\rho,\mathrm{FE}}(\theta_0)
=\E_{\mathbb P}\|M_Te\|^2$. The minimizing time effect at $\theta$ is
\begin{equation}
 \lambda_{\mathbb P}^*(\theta)
 =\lambda_0-M_T(A_\theta-A_{\theta_0})\E_{\mathbb P}[m_\mu].
 \label{eq:panel-identified-time-effects}
\end{equation}
In particular, $\theta_0$ minimizes $\Xi_{\mathbb P}^{\rho,\mathrm{FE}}$
for every $\rho>0$. A slope $\theta$ is also a minimizer iff
\begin{equation}
 \begin{aligned}
 M_T(A_\theta-A_{\theta_0})(m_\mu-\E_{\mathbb P}[m_\mu])&=0,\qquad
 A_\theta\Sigma_\mu A_\theta^\top&=\Sigma_\nu,
 \end{aligned}
 \qquad \mathbb P\text{-a.s.}
 \label{eq:panel-identification-equality}
\end{equation}
The set of minimizing slopes is therefore the same for every $\rho>0$.
If, in addition,
\begin{equation}
 \left[\tr\!\left(M_TB_j\,\Cov_{\mathbb P}(m_\mu)\,
                     B_k^\top M_T^\top\right)\right]_{j,k=1}^p\succ0,
 \label{eq:panel-identification-mean-design}
\end{equation}
then $\theta_0$ is the unique population minimizer for every $\rho>0$.
\fi
\end{thm}

\section{Economic relevance}
\label{sec:applications}

Adapted Wasserstein regression combines three features: the observations are pairs of complete path laws, a common adapted affine map links those laws, and the loss respects the timing of information. This section explains why this combination matters in the context of economic applications and how it differs from existing approaches.

\subsection{Economic questions about entire paths}
A key feature of our framework is the ability to capture how outcomes are linked over time. This matters because, for example, two populations with the same income distribution in every year can differ in their earnings mobility, namely in how long individuals remain at the same income rank. In addition, the persistence and predictability of outcomes have a significant impact on economic behavior. For example, income risk affects saving and wealth accumulation \citep{aiyagari1994}; the persistence of earnings shocks affects consumption and insurance \citep{blundell2008,arellano2017}; and household heterogeneity shapes monetary transmission \citep{kaplan2018}. Mathematically, consider a path $Y\sim\nu$ and deterministic weights $w\in\mathbb R^T$. We have
\begin{equation}
 \begin{aligned}
 \E[w^\top Y]&=w^\top m_\nu,\\
 \Var(w^\top Y)&=w^\top\Sigma_\nu w
 =\sum_t w_t^2\Var(Y_t)+2\sum_{s<t}w_sw_t\Cov(Y_s,Y_t).
 \end{aligned}
 \label{eq:path-aggregate-moments}
\end{equation}
The covariance terms determine how time-specific risks accumulate. In the Gaussian model, the fitted law has mean $Am_\mu+b$ and covariance $A\Sigma_\mu A^\top$. Hence, one estimated map determines fitted means and variances for every linear path aggregate. These quantities then describe distributional associations.

\subsection{What the method adds to existing approaches}

\paragraph{Beyond mean paths and separate marginal distributions.}
A regression fitted only to mean paths cannot distinguish laws with identical means but different covariances. Likewise, fitting each time's distribution or quantiles separately does not determine cross-date dependence. Without additional assumptions, such information cannot recover the cumulative variance in \eqref{eq:path-aggregate-moments} or the conditional uncertainty in the introductory example. The covariance term in \eqref{eqn-decom} incorporates this information directly into the regression criterion.

\paragraph{A regression relationship between path laws.}
Dynamic econometric models captures persistence and conditional distributions, as illustrated by the nonlinear earnings framework of \citet{arellano2017} and the dynamic distribution-regression panels of \citet{fernandez2026}. Our method addresses a distinct estimation problem. Each observation consists of a pair of path laws $(\mu_i,\nu_i)$, and the same slope operator $A$ governs the fitted mean paths and covariances across pairs. The predictor and response laws must be paired at the regression units, such as countries or population groups, but they may be estimated from separate samples of individuals. This allows us to relate path laws across groups or data sources \textit{without specifying an individual-level conditional response model}.  For example, health and income data are typically collected separately and anonymised. So, consider two distinct longitudinal datasets, one containing health data and the other income data. If both datasets cover the same population groups over a common time horizon, they could provide paired path laws at the population-group level. Then, the fitted relationship could predict each group's distribution of income trajectories from its distribution of health trajectories, without matching individuals across the two datasets. Such predictions could help assess the risk of low cumulative income and inform the planning of income support, since illness can reduce employment, hours worked, and earnings.
%By relating these joint path laws, our regression can distinguish populations with identical earnings distributions in every year but different probabilities that a worker with low earnings today will still have low earnings next year.

\paragraph{Information timing in both the fitted map and the loss.}
Distribution-on-distribution regression already uses transport maps
\citep{ghodrati2022,ghodrati2024}, and Wasserstein regression also has
autoregressive formulations \citep{chen2023,zhu2023}. Ordinary Wasserstein
distance applied to joint path laws captures temporal dependence, but
its couplings can use complete future trajectories when matching early
histories. Our framework respects information timing in two places.
The restriction $A\in\mathbb L_d^T$ ensures that each fitted outcome
depends only on current and past predictor values. Bicausality ensures
that fitted and observed response histories are matched using only the
information available through that date. This distinction matters when uncertainty is resolved over time and the comparison must respect the information available at each date.

\paragraph{Covariance information can identify slopes left open by mean regression.}
A fixed-effects regression based on mean paths alone gives the same
fit to any two slopes that produce the same means after accounting for
unit and time effects. In our model, each candidate slope $A$ also
predicts the response covariance through $A\Sigma_\mu A^\top$.
For example, two slopes may fit the same average earnings paths while
implying different earnings dispersion or persistence. The observed
covariances can then distinguish between them. In particular,
Theorem~\ref{cor:panel-identification} provides a precise condition for
when that information identifies the common adapted slope in a panel:
under its assumptions, every alternative slope that preserves the
remaining mean paths must give an incorrect covariance fit with
positive probability.

\paragraph{Fixed effects in distribution-on-distribution regression.}
\citet{chernozhukov2024} uses two-way unobserved effects to study conditional distributions of scalar outcomes and derive counterfactual distributions and quantile effects. Section~\ref{sec:panel-setup} brings the familiar fixed-effects adjustment to regression between pairs of trajectory laws. Additive unit and time effects absorb persistent level differences across units and shocks common to all units at a given time. Because these effects translate the mean paths, we can minimize over them explicitly while retaining information about dispersion and temporal dependence to estimate the common adapted slope. For point-mass observations, the criterion reduces to within least squares in the chosen design, including the usual two-way fixed-effects regression for a common contemporaneous slope.

\subsection{Implications for empirical research}

The framework is useful when the economic question concerns a relationship between laws of complete trajectories and both temporal dependence and information timing matter. The health--income application above is one example. Another is relating predictive laws of inflation paths across forecasting systems, with predictor and response laws paired for the same forecast targets and horizons. Path laws may be available directly or estimated from longitudinal data. The predictor and response laws must be paired, but the individual trajectories used to estimate them can come from different samples. Each path law may be available directly or estimated from longitudinal data. When Gaussian path laws and a common affine map are appropriate, the model relates mean paths, dispersion at each date, and dependence across dates. This makes it possible to study uncertainty about cumulative outcomes, such as total income or inflation, while respecting the information available at each date.

\section*{Conclusion}
\addcontentsline{toc}{section}{Conclusion}

We develop adapted Wasserstein regression to relate laws of complete trajectories through a common nonanticipative affine map. This enables a comparison between laws that respects the timing of information. In the Gaussian setting, we have leveraged an explicit formula for the underlying adapted Wasserstein distance which enables expressing the loss as a term involving a mean fit and a term which aligns the covariances. This provides a tractable way to relate levels, dispersion, and temporal dependence within a single regression relationship. Moreover, we have illustrated the connection between this framework and classical methods including least squares and panel least squares. As Gaussian laws converge to point masses, any accumulation point of the corresponding minimizers solves the limiting least-squares problem.

Our main results leverage this structure to establish the statistical properties of the proposed adapted regression problem and to provide an algorithm for solving the underlying optimization problem.

\iffalse
\textcolor{red}{This is what I meant by outlining future works} \textcolor{brown}{I think it is better to avoid leaving open questions, especially in this first ArXiv version. So I suggest to remove this last paragraph.}
Many natural questions stem from this initial study of the adapted regression problem. For instance, our results on the expected rate of convergence apply for the optimal value of the regression so that rates for the optimal regression parameters are still open. The difficulty in this extension is due to the fact that the optimal regression parameters are generally not available in closed form and that the regression objective is generally not convex. Another interesting direction consists of establishing similar statistical properties (e.g., consistency and rates of convergence) beyond the case of Gaussian laws studied herein. In effect, most of our analysis relies heavily on the closed form formula for Gaussian laws so that general results will likely require a substantially different approach.

\fi

\section*{AI Statement}
We acknowledge the use of ChatGPT 6.2 to check for grammatical errors, assist with the literature review, refine the wording, and to verify the correctness of the proofs. No AI tools were used to generate the ideas, directions, results, or proofs of this paper.
\bibliography{ref}

\appendix

\section{Proofs of Main Results} 
\stoptoc
\subsection{Proof of \cref{prop:derivativeLipschitz}}
\label{proof:prop:derivativeLipschitz}
Real analyticity of $\K$ follows directly from its representation. Consequently, $\K$ is differentiable and so, for any positive definite matrix $\Sigma$ and symmetric matrix $H$, 
\[
    \K(\Sigma+t H)=\K(\Sigma)+ t\mathcal D\K(\Sigma)[H]+o(t),
\]
where $t>0$ is sufficiently small that $\Sigma+t H$ is positive definite. By definition of the Cholesky operator, we further have that 
\[
    \Sigma+t H =\K(\Sigma+t H)\K(\Sigma+t H)^{\intercal} = \Sigma+ t (\mathcal D\K(\Sigma)[H])\K(\Sigma)^{\intercal} +t\K(\Sigma) (\mathcal D\K(\Sigma)[H])^{\intercal} + o(t) 
\]
whereby $\mathcal D\K(\Sigma)$ is characterized by the equation 
\[ 
H= 
(\mathcal D\K(\Sigma)[H])\K(\Sigma)^{\intercal} +\K(\Sigma) (\mathcal D\K(\Sigma)[H])^{\intercal}.
\] 

Rearranging this equation, it holds that 
\[ \K(\Sigma)^{-1}
H(\K(\Sigma)^{\intercal})^{-1}= 
\K(\Sigma)^{-1}(\mathcal D\K(\Sigma)[H]) + (\mathcal D\K(\Sigma)[H])^{\intercal}(\K(\Sigma)^{\intercal})^{-1}.
\] 
Note that $\mathcal D\K(\Sigma)[H]$ must be lower triangular since $\mathcal D\K(\Sigma)[H]= \lim_{t\downarrow 0}t^{-1}(\K(\Sigma+t H)-\K(\Sigma))$ and $\K(\Sigma+t H),\K(\Sigma)$ are both lower triangular. As the inverse of a lower triangular matrix is lower triangular and the product of lower triangular matrices is lower triangular, it follows that   
\[ \K(\Sigma)^{-1}
H(\K(\Sigma)^{\intercal})^{-1}= 
L+L^{\intercal}
\] 
for some lower triangular matrix $L$. The above equation admits the unique solution $L=\mathcal L(\K(\Sigma)^{-1}
H(\K(\Sigma)^{\intercal})^{-1})$ where $\mathcal L$ is the operator which takes a square matrix and returns its lower triangular part with the convention that its diagonal is halved. Conclude that $\K(\Sigma)^{-1}(\mathcal D\K(\Sigma)[H])=L$ so that $\mathcal D\K(\Sigma)[H]=\K(\Sigma) L$, proving the claim.

Suppose that $\Sigma,\Sigma'$ are positive definite matrices with the property that their minimal and maximal eigenvalues lie in the interval $[m,M]$ for some $0<m\leq M<\infty$. Since $\Sigma'-\Sigma$ is symmetric, the mean value inequality implies that  
\[
    \|\mathcal K(\Sigma')-\mathcal K(\Sigma)\|_{\mathrm{F}}\leq \sup_{\substack{H \text{ symmetric}\\\|H\|_{\mathrm{F}}\leq 1}}\sup_{t\in[0,1]}\|\mathcal D\mathcal K(\Sigma+t(\Sigma'-\Sigma))[H]\|_{\mathrm{F}}\|\Sigma'-\Sigma\|_{\mathrm{F}}. 
\]
Letting $\Sigma_t=\Sigma+t(\Sigma'-\Sigma)$, it holds that 
\[
\begin{aligned}
\|\mathcal D\mathcal K(\Sigma_t)[H]\|_{\mathrm{F}}= \|\K(\Sigma_t)\mathcal L(\K(\Sigma_t)^{-1}
H(\K(\Sigma_t)^{\intercal})^{-1})\|_{\mathrm{F}}&\leq\|\K(\Sigma_t)\|_{\mathrm{op}} \|\mathcal L(\K(\Sigma_t)^{-1}
H(\K(\Sigma_t)^{\intercal})^{-1})\|_{\mathrm{F}}
\\
&\leq \|\K(\Sigma_t)\|_{\mathrm{op}} \|\K(\Sigma_t)^{-1}
H(\K(\Sigma_t)^{\intercal})^{-1}\|_{\mathrm{F}}
\\
&\leq  \|\K(\Sigma_t)\|_{\mathrm{op}} \|\K(\Sigma_t)^{-1}\|_{\mathrm{op}}^2 \|
H\|_{\mathrm{F}}
\end{aligned} 
\]
where we have used the fact that $\|AB\|_{\mathrm{F}}\leq \|A\|_{\mathrm{op}}\|B\|_{\mathrm{F}}$ and that the lower triangularization operation is a contraction in the Frobenius norm.\footnote{Indeed, $\|\mathcal L(A)\|_{{F}}^2=\sum_{\substack{i,j=1\\i>j}}^TA_{ij}^2+\frac 14\sum_{\substack{i=1}}^TA_{ii}^2\leq \|A\|_{\mathrm{F}}^2$. } Now, observe that 
\[
\begin{aligned}
    \|\K(\Sigma_t)\|_{\mathrm{op}}^2 &= \lambda_{\max}(\K(\Sigma_t)\K(\Sigma_t)^{\intercal}) = \lambda_{\max}(\Sigma_t),
    \\
    \|\K(\Sigma_t)^{-1}\|_{\mathrm{op}}^2 &= \lambda_{\max}((\K(\Sigma_t)^{-1})^{\intercal}\K(\Sigma_t)^{-1}) = \lambda_{\max}((\K(\Sigma_t)(\K(\Sigma_t))^{\intercal})^{-1})=\lambda_{\max}(\Sigma_t^{-1})  
\end{aligned} 
\]
and, as such, $\|\mathcal K(\Sigma')-\mathcal K(\Sigma)\|_{\mathrm{F}}\leq\sup_{t\in[0,1]}\frac{\sqrt{\lambda_{\max}(\Sigma_t)}}{\lambda_{\min}(\Sigma_t)}\|\Sigma'-\Sigma\|_{\mathrm{F}}$. Conclude by noting that $\lambda_{\max}(\Sigma_t)\leq \max\{\lambda_{\max}(\Sigma),\lambda_{\max}(\Sigma')\}$ since $t\in (0,1)$ and $\lambda_{\min}(\Sigma_t)\geq \min\{\lambda_{\min}(\Sigma),\lambda_{\min}(\Sigma')\}>0$ noting that the minimal
eigenvalues are positive by assumption.
\qed

\subsection{Proof of \cref{prop:dirac-laws}}
\label{proof:prop:dirac-laws}
The first claim is immediate from the identity
	\[
		\AW_{2}\bigl((\Phi_{A,b})_{\#}\mu,\nu\bigr)^{2}=\|Ax+b-y\|^{2},
	\]
	which holds whenever \(\mu=\delta_x\) and \(\nu=\delta_y\) as only one coupling between these measures exist. Hence, in the degenerate case, adapted Wasserstein regression coincides exactly with the ordinary least-squares problem.

	We now prove the second claim.
	Fix a realization of the random measures and any bicausal coupling \(\pi\) between \(\xi\sim (\Phi_{A,b})_{\#}\mu_{\varepsilon}\) and \(\eta\sim \nu_{\varepsilon} \).
	By the triangle inequality we deduce that
	\begin{align*}
		|\|\xi-\eta\|_{L^{2}(\pi)}- \|Ax+b-y\|| & \leq \|\xi-Ax-b\|_{L^{2}(\pi)} +\|\eta-y\|_{L^{2}(\pi)}                                                                         \\
		    & =\biggl(\int \|Au-Ax\|^{2} \mu_{\varepsilon}(\md u)\biggr)^{1/2} + \biggl(\int \|v-y\|^{2}\nu_{\varepsilon}(\md v)\biggr)^{1/2} \\
		    & \leq \|A\|_{\op} \W_{2}(\mu_{\varepsilon},\delta_{x}) + \W_{2}(\nu_{\varepsilon},\delta_{y}).
	\end{align*}
	Therefore, we derive that
	\begin{equation}
		\label{eqn-est}
		|\AW_{2}((\Phi_{A,b})_{\#}\mu_{\varepsilon},\nu_{\varepsilon})-\|Ax+b-y\||\leq\|A\|_{\op} \W_{2}(\mu_{\varepsilon},\delta_{x}) + \W_{2}(\nu_{\varepsilon},\delta_{y}).
	\end{equation}
	This implies that
	\begin{equation}
		\label{eqn-est2}
		\inf_{(A,b)\in \mathbb{L}^{T}_{d}\times \mathbb{R}^{T}}\E_{\P}[\|Ax+b-y\|^{2}]\geq  \liminf_{\varepsilon\to 0 } \inf_{(A,b)\in \mathbb{L}^{T}_{d}\times \mathbb{R}^{T}} \E_{\P}[\AW_{2}((\Phi_{A,b})_{\#}\mu_{\varepsilon},\nu_{\varepsilon})^{2}].
	\end{equation}

	Let \((A_{\varepsilon_k},b_{\varepsilon_k})\to (A_0,b_0)\) along a convergent subsequence with \(\varepsilon_k\to 0\).
	Again, by estimate \eqref{eqn-est} we have
	\begin{equation*}
		\E_{\P}[\|A_{0}x+b_{0}-y\|^{2}]= \lim_{k\to \infty}\E_{\P}[\AW((\Phi_{A_{\varepsilon_{k}},b_{\varepsilon_{k}}})_{\#}\mu_{\varepsilon_{k}},\nu_{\varepsilon_{k}})^{2}].
	\end{equation*}
	Together with  \eqref{eqn-est2}, the accumulation point \((A_{0},b_{0})\) solves the ordinary least-squares problem.
\qed

\subsection{Proof of \cref{prop:existence}}
\label{proof:prop:existence}
For fixed \(A\), the unique minimizer of $R(A,\cdot)$ is
	\begin{equation} \label{eq:core-profile}
		b^{*}_{\mathbb P}(A)=\E_{\P}[m_{\nu}-Am_{\mu}].
	\end{equation}
	Let \(\bar{R}(A):= R(A,b^{*}_{\mathbb P}(A))\).
	We first show that \(\bar{R}\) is coercive, that is, $\lim_{\|A\|_{\mathrm{F}}\to \infty}\bar R(A)=\infty$.
	By the Cauchy-Schwarz inequality, we note that
	\begin{equation*}
		\sum_{t=1}^{T}\left|(\K(A \Sigma_{\mu}A^{\intercal})^{\intercal}\K(\Sigma_{\nu}))_{tt}\right|\leq \|\K(A \Sigma_{\mu}A^{\intercal})\|_{\F}\|\K(\Sigma_{\nu})\|_{\F}=\sqrt{\tr(A \Sigma_{\mu}A^{\intercal})\tr(\Sigma_{\nu})}.
	\end{equation*}
	This implies
    \begin{equation}
    \label{eq:coercivity}
	\begin{aligned}
		\bar{R}(A) & \geq \tr(\cov_{\P}[Am_{\mu}-m_{\nu}])+\E_{\P}\Bigl[\tr(A \Sigma_{\mu} A^{\intercal}) + \tr(\Sigma_{\nu}) -2 \sqrt{\tr(A \Sigma_{\mu}A^{\intercal})\tr(\Sigma_{\nu})}\Bigr] \\
		           & \geq \frac{1}{2}\tr(A \cov_{\P}(m_{\mu})A^{\intercal})- \tr(\cov_{\P}(m_{\nu}))+\E_{\P}\Bigl[\frac{1}{2}\tr(A \Sigma_{\mu} A^{\intercal}) -\tr(\Sigma_{\nu})\Bigr]         \\
		           & =\frac{1}{2}\tr(A \Theta_{\P} A^{\intercal})-\tr(\Gamma_{\P}).
	\end{aligned}
    \end{equation}
	As we assume that \(\Theta_{\P}\) is non-degenerate, it is direct to see that \(\bar{R}\) is coercive.

	By assumption \eqref{eqn-r0}, it suffices to optimize \(\bar{R}\) over the set \(\mathcal{A}:=\{A\in \mathbb{L}^{T}_{d}: \bar{R}(A)\leq r_{0}\}\).
	We show that \(\bar{R}\) is continuous on \(\mathcal{A}\), and hence there exists an optimizer. Without this assumption, we cannot generally guarantee continuity at a point where $A\Sigma_{\mu}A^{\intercal}$ is singular due to the Cholesky decomposition.

	Fix a unit vector \(v\in \mathbb{R}^{T}\)  and write \(\Psi_{v}:\mathbb{R}^{T}\to \mathbb{R}\) for the projection map \(x\mapsto v^{\intercal}x\). Then,
	%For any unit vector \(v\in \mathbb{R}^{T}\),
	\begin{align*}
		\AW_{2}((\Phi_{A,b^{*}(A)})_{\#}\mu,\nu)^{2} & \geq \W_{2}((\Psi_{v}\circ\Phi_{A,b^{*}(A)})_{\#}\mu,(\Psi_{v})_{\#}\nu)^{2}                                                                      \\
		                                             & \geq (v^{\intercal}( Am_{\mu}+b^{*}(A)-m_{\nu}))^{2}+(\sqrt{v^{\intercal}A \Sigma_{\mu} A^{\intercal} v}-\sqrt{v^{\intercal}\Sigma_{\nu} v})^{2}.
	\end{align*}
	Taking the expectation over \(\P\), we derive that
	\begin{equation*}
		\bar{R}(A)\geq \E_{\P} \bigl[(v^{\intercal}( Am_{\mu}+b^{*}(A)-m_{\nu}))^{2}+(\sqrt{v^{\intercal}A \Sigma_{\mu} A^{\intercal} v}-\sqrt{v^{\intercal}\Sigma_{\nu} v})^{2}\bigr].
	\end{equation*}
	By the triangle inequality, we obtain that
	\begin{equation*}
		\sqrt{v^{\intercal}A \Theta_{\P} A^{\intercal} v}\geq \sqrt{v^{\intercal}\Gamma_{\P} v} -\sqrt{\bar{R}(A)}.
	\end{equation*}
	In particular this implies that for any \(A\in \mathcal{A}\) and any unit vector \(v\in \mathbb{R}^{T}\)
	\begin{equation*}
		\lambda_{\max}(\Theta_{\P})v^{\intercal} A A^{\intercal} v \geq v^{\intercal} A \Theta_{\P}A^{\intercal} v\geq (\sqrt{\lambda_{\min}(\Gamma_{\P})}-\sqrt{r_{0}})^{2}>0.
	\end{equation*}
	Therefore, if \(A\in \mathcal{A}\), it holds that \(A\) is uniformly non-degenerate.
	The continuity of \(\bar{R}\) over \(\mathcal{A}\) then follows directly from the Lebesgue dominated convergence theorem and the continuity of the Choleksy decomposition on positive definite matrices.
\qed

\subsection{Proof of \cref{prop:noisy-translation}}
\label{proof:prop:noisy-translation}
The condition \eqref{eqn-affine} implies that, almost surely,
	\[
		\nu=\mathcal{N}(A_{0}m_{\mu}+b_{0}+\varepsilon,\, A_{0}\Sigma_{\mu}A_{0}^{\intercal}).
	\]
	In particular, we have, almost surely, that
	\[
		m_{\nu}=A_{0}m_{\mu}+b_{0}+\varepsilon, \qquad \Sigma_{\nu}=A_{0}\Sigma_{\mu}A_{0}^{\intercal}.
	\]
	Let \(A\in \mathbb{L}^{T}_{d}\) and \(b\in \mathbb{R}^{T}\).
	By \eqref{eqn-decom}, we deduce that
	\begin{align*}
		R(A,b) & = \E_\P\Bigl[\|Am_{\mu}+b-m_{\nu}\|^{2}+\AW_{2}\bigl(\mathcal{N}(0,A\Sigma_{\mu}A^{\intercal}),\mathcal{N}(0,\Sigma_{\nu})\bigr)^{2}\Bigr] \\
		       & \geq \E_\P [\|(A-A_{0}) m_{\mu} + (b-b_{0})+\varepsilon\|^{2}]                                                                             \\
		       & \geq \E_\P[\|\varepsilon\|^{2}].
	\end{align*}
	The first inequality follows from the non-negativity of \(\AW_2\); the last line follows from \(\E_\P[\varepsilon|\mu]=0\).
	Notably, \(R(A_{0},b_{0})=\E_\P[\|\varepsilon\|^{2}]\) achieves the minimum.
	In order to establish uniqueness of minimizers, one must have, almost surely,
	\begin{equation*}
		(A^{*}-A_{0}) m_{\mu} + (b^{*}-b_{0})=0.
	\end{equation*}
	Together with the non-degeneracy of \(\E_\P[(m_{\mu}, 1)^{\intercal}(m_{\mu}, 1)]\), we derive the uniqueness.
\qed

\subsection{Proof of \cref{lem:minimizerProperties}} 
\label{proof:lem:minimizerProperties}
For item 1, $\|A m_{\mu}+b-m_{\nu}\|^2=m_{\mu}^{\intercal}A^{\intercal}A m_{\mu}+2m_{\mu}^{\intercal}A^{\intercal}(b-m_{\nu})+\|b-m_{\nu}\|^2$, hence 
\[
\begin{aligned}
\mathbb E_{\P}[\|A m_{\mu}+b-m_{\nu}\|^2]&=\mathrm{tr}(A\mathbb E_{\P}[m_{\mu}m_{\mu}^{\intercal}] A^{\intercal}) +2 \mathbb E_{\P}[m_{\mu}]^{\intercal}A^{\intercal} b -2 \tr(A^{\intercal}\mathbb E_{\mathbb P}[m_{\nu}m_{\mu}^{\intercal}])
\\
&+ \|b\|^2-2 \mathbb E_{\P}[m_{\nu}]^{\intercal} b+\tr(\mathbb E_{\P}[m_{\nu}m_{\nu}^{\intercal}]). 
\end{aligned}
\]
Since $\|\mathbb E_{\mathbb P}\left[m_{\mu}m_{\mu}^{\intercal}  \right]\|_{\mathrm{F}}\leq \mathbb E_{\mathbb P}\left[\|m_{\mu}m_{\mu}^{\intercal}\|_{\mathrm{F}}  \right]=\mathbb E_{\mathbb P}\left[ \|m_{\mu}\|^2 \right]<\infty$ and similarly for the other expectations of outer products, all relevant expectations are finite. Similarly, the original objective value is finite under the integrability assumptions. 
As the above expression is strongly convex in $b$ with the unique critical point $b^{*}_{\P}(A) = \mathbb E_{\P}[m_{\nu}]-A\mathbb E_{\P}[m_{\mu}]$, this proves the first claim.

To prove item 2, we follow the proof of \cref{prop:existence} to obtain that 
\[
\begin{aligned}
&R_{\mathbb P}^{\rho}(A,b)\\&\geq \E_{\P}[\|Am_{\mu}+b-m_{\nu}\|^2]+\E_{\P}\Bigl[\tr(A \Sigma_{\mu} A^{\intercal}+\rho\Id) + \tr(\Lambda_{\nu}(\rho)) -2 \sqrt{\tr(A \Sigma_{\mu}A^{\intercal}+\rho\Id)\tr(\Lambda_{\nu}(\rho))}\Bigr]
\\
&\geq \E_{\P}[\|Am_{\mu}+b-m_{\nu}\|^2] +\frac 12 \E_{\P}\Bigl[\tr(A \Sigma_{\mu} A^{\intercal}+\rho\Id)\Bigr] -\tr\left(\E_{\P}[ \Lambda_{\nu}(\rho)]\right)
\end{aligned}
\]
so that, taking the optimal choice of $b$ from part (i), 
\[
\begin{aligned}
R_{\mathbb P}^{\rho}(A,b^{*}_{\mathbb P}(A)) &\geq \tr(A\cov_{\mathbb P}(m_{\mu})A^{\intercal})+ \tr(\cov_{\mathbb P}(m_{\nu}))-2 \mathbb E_{\mathbb P}\Bigl[\left(A(m_{\mu}-\mathbb E_{\mathbb P}[m_{\mu}])\right)^{\intercal}(m_{\nu}-\mathbb E_{\mathbb P}[m_{\nu}])\Bigr]
\\
&+ \frac 12 \E_{\P}\Bigl[\tr(A \Sigma_{\mu} A^{\intercal}+\rho\Id)\Bigr] -\tr\left(\E_{\P}[ \Lambda_{\nu}(\rho)]\right)
\\
&\geq \frac 12 \tr(A\left(\cov_{\mathbb P}(m_{\mu})+\E_{\P}[\Sigma_{\mu}]\right)A^{\intercal})-\tr(\cov_{\P}(m_{\nu})) + \frac 12 \tr(\rho\Id) -\tr(\mathbb E_{\P}[\Lambda_{\nu}(\rho)]), 
\end{aligned}
\]
using the fact that $a^{\intercal}b\leq \|a\|\|b\|=\|a/\sqrt 2\|\|\sqrt 2b\|\leq \frac{1}{2}(\frac 12 \|a\|^2+2\|b\|^2)$.
Since $\Gamma_{\mathbb P} = \cov_{\mathbb P}(m_{\mu})+\E_{\P}[\Sigma_{\mu}]$ is positive definite, we further obtain that 
\[
R_{\mathbb P}^{\rho}(A,b^{*}_{\mathbb P}(A))\geq \frac 12 \lambda_{\min}(\Gamma_{\mathbb P})\|A\|_{\mathrm{F}}^2-\tr(\cov_{\P}(m_{\nu})) + \frac 12 \tr(\rho\Id) -\tr(\mathbb E_{\P}[\Lambda_{\nu}(\rho)]).
\]
Now, setting $A=0$, say, 
\begin{equation}
\label{eq:simpleBound}
R_{\mathbb P}^{\rho}(0,b_{\mathbb P}^{*}(0)) \leq  \tr(\cov_{\mathbb P}(m_{\nu})) +\tr(\rho\Id) +\tr(\mathbb E_{\mathbb P}[\Lambda_{\nu}(\rho)]).  
\end{equation}
Combining these two inequalities, we have that a minimizer, $A^{*}_{\mathbb P}$, of $R_{\mathbb P}^{\rho}(\cdot, b_{\mathbb P}^{*}(\cdot))$ necessarily satisfies 
\[
\frac 12 \lambda_{\min}(\Gamma_{\mathbb P})\|A^{*}_{\mathbb P}\|_{\mathrm{F}}^2-\tr(\cov_{\P}(m_{\nu})) + \frac 12 \tr(\rho\Id) -\tr(\mathbb E_{\P}[\Lambda_{\nu}(\rho)])\leq \tr(\cov_{\mathbb P}(m_{\nu})) +\tr(\rho\Id) +\tr(\mathbb E_{\mathbb P}[\Lambda_{\nu}(\rho)]) 
\]
whereby 
\[
\|A^{*}_{\mathbb P}\|_{\mathrm{F}}^2\leq \lambda_{\min}(\Gamma_{\mathbb P})^{-1}\left(4\tr(\cov_{\mathbb P}(m_{\nu})) +\tr(\rho\Id) +4\tr(\mathbb E_{\mathbb P}[\Lambda_{\nu}(\rho)])\right) = M^{\rho}_{\mathbb P}
\]
and, as such, 
\[
\|b^{*}_{\mathbb P}(A^{*}_{\mathbb P})\|\leq \|\mathbb E_{\mathbb P}[m_{\nu}]\|+ \|\mathbb E_{\mathbb P}[m_{\mu}]\|\sqrt{M_{\mathbb P}^{\rho}}. 
\]
\qed

\subsection{Proof of \cref{prop:symmetric-identification}}
\label{proof:prop:symmetric-identification}
Following \eqref{eqn-decom},
	\begin{align*}
		R_{\mathbb P}^{\rho}(A,b) & = \E_\P\Bigl[\|Am_{\mu}+b-m_{\nu}\|^{2}+\AW_{2}\bigl(\mathcal{N}(0,\Lambda_{\mu}(A,\rho)),\mathcal{N}(0,\Lambda_{\nu}(\rho))\bigr)^{2}\Bigr].
	\end{align*}
As in Proposition~\ref{prop:noisy-translation}, the specification
implies that
\[
 m_\nu=A_0m_\mu+b_0+\varepsilon,
 \qquad \Sigma_\nu=A_0\Sigma_\mu A_0^\top
 \quad\mathbb P\text{-almost surely}.
\]
Consequently $\Lambda_\mu(A_0,\rho)=\Lambda_\nu(\rho)$ and we deduce that
$R_{\mathbb P}^{\rho}(A_0,b_0)=\E_{\mathbb P}[\|\varepsilon\|^2]$.
For arbitrary $(A,b)$, set $v=(A-A_0)m_\mu+(b-b_0)$.
This vector is a square-integrable function of $\mu$, hence
\[
 \E_{\mathbb P}[\langle v,\varepsilon\rangle]
 =\E_{\mathbb P}[\langle v,
                      \E_{\mathbb P}[\varepsilon\mid\mu]\rangle]=0.
\]
Expanding $\|Am_\mu+b-m_\nu\|^2=\|v-\varepsilon\|^2$  we obtain that
\[
	R_{\mathbb P}^{\rho}(A,b)-R_{\mathbb P}^{\rho}(A_0,b_0) = \E_\P\Bigl[\|v\|^2+\AW_{2}\bigl(\mathcal{N}(0,\Lambda_{\mu}(A,\rho)),\mathcal{N}(0,\Lambda_{\nu}(\rho))\bigr)^{2}\Bigr],
\]  
proving the claimed formula. The proof of uniqueness under the non-degeneracy condition therefore follows exactly as in the proof of \cref{prop:noisy-translation}.% Evidently, this gap is nonnegative and vanishes if and only if $\mathbb E_{\mathbb P}[\|v\|^2] = 0$ and the expectation of the squared adapted Wasserstein term is also $0$. Note, however that 
%\[
    %\mathbb E_{\mathbb P}[\|v\|^2] = \tr\left( \mathbb E_{\mathbb P}[(A-A_0)m_{\mu}m_{\mu}^{\intercal}(A-A_0)^{\intercal} + (b-b_0)(b-b_0)^{\intercal} ]\right) 
%\]
%
%
\iffalse 
Both terms on the right-hand side of
\eqref{eq:symmetric-identification-excess} are nonnegative.
For uniqueness, write $Z=(m_\mu^\top,1)^\top$ and
$D=[A-A_0\;\;b-b_0]$. Then
\[
 \E_{\mathbb P}[\|v\|^2]
 =\tr\bigl(D\E_{\mathbb P}[ZZ^\top]D^\top\bigr)>0
 \quad\text{whenever }D\ne0,
\]
by positive definiteness of the augmented mean second-moment matrix.
Thus every $(A,b)\ne(A_0,b_0)$ has strictly larger risk, for each
$\rho>0$.
\fi
\qed

\subsection{Proof of \cref{lem:clusterPoint}}
\label{proof:lem:clusterPoint} 
From item 2 in \cref{lem:minimizerProperties}, there is no loss of generality in minimizing $R_{\mathbb P_n}^{\rho}(\cdot,b^{*}_{\P_n}(\cdot))$ over $\mathbb L_{d}^T\cap \mathbb B_{\sqrt{M_{\mathbb P_n}^{\rho}}}$, where $\mathbb B_{r}$ is the closed ball of radius $r>0$ in the Frobenius norm.  Since  
\[
M_{\mathbb P_n}^{\rho} = \lambda_{\min}\left(\cov_{\mathbb P_n}(m_{\mu})+\mathbb E_{\mathbb P_n}[\Sigma_{\mu}]  \right)^{-1}\left( 4\tr(\cov_{\mathbb P_n}(m_{\nu})+\mathbb E_{\mathbb P_n}[\Lambda_{\nu}(\rho)])+\tr(\rho\Id) \right)
\]
we have, under the present conditions, that $M_{\mathbb P_n}^{\rho}\to M_{\mathbb P}^{\rho}$ as $n\to \infty$ with the convention that $M_{\mathbb P_n}^{\rho}=+\infty$ if $\lambda_{\min}\left(\cov_{\mathbb P_n}(m_{\mu})+\mathbb E_{\mathbb P_n}[\Sigma_{\mu}]  \right)=0$. 

To prove the claimed result, we leverage the following technical lemma which is proved in \cref{proof:lem:pointwiseLipschitz}. 

\begin{lem}
    \label[lem]{lem:pointwiseLipschitz}
    In the setting of \cref{lem:clusterPoint}, $R_{\mathbb P_n}^{\rho}(\cdot,b^{*}_{\mathbb P_n}(\cdot))$ converges pointwise to $R_{\mathbb P}^{\rho}(\cdot,b^{*}_{\mathbb P}(\cdot))$ on $\mathbb B _R\cap\mathbb L_d^T$  where $R=2\sqrt{M_{\mathbb P}^{\rho}}$ and, for every $n\in\mathbb N$ sufficiently large,   
    \[
        |R_{\mathbb P_n}^{\rho}(A,b^{*}_{\mathbb P_n}(A))-R_{\mathbb P_n}^{\rho}(A',b^{*}_{\mathbb P_n}(A'))|\leq L\|A-A'\|_{\mathrm{F}}\text{ for each }A,A'\in \mathbb L_d^T\cap  \mathbb B_R, 
    \]
    for a fixed constant $L\geq 0$.
\end{lem}

Since $M_{\mathbb P_n}^{\rho}\to M_{\mathbb P}^{\rho}$, all minimizers of $R^{\rho}_{\P_n}(\cdot,b^{*}_{\mathbb P_n}(\cdot))$ and $R^{\rho}_{\P}(\cdot,b^{*}_{\mathbb P}(\cdot))$  lie in $\mathbb B_{R}$ for $R=2\sqrt{M_{\mathbb P}^{\rho}}$ once $n$ is sufficiently large.  
Corollary 1.8.6 in \cite{bogachev2020real} then asserts that $R^{\rho}_{\P_n}(\cdot,b^{*}_{\mathbb P_n}(\cdot))$ converges uniformly to $R^{\rho}_{\P}(\cdot,b^{*}_{\mathbb P}(\cdot))$ on $\mathbb L_d^T\cap \mathbb B_{R}$. Setting 
\[
\begin{aligned}
F_n\left( A \right)&=
\begin{cases}
    R^{\rho}_{\P_n}(A,b^{*}_{\mathbb P_n}(A)), &\text{if } A\in \mathbb L_{d}^T\cap \mathbb B_{R},
   \\
   +\infty,&\text{otherwise,}
\end{cases} 
\\
F(A)&=
\begin{cases}
    R^{\rho}_{\P}(A,b^{*}_{\mathbb P}(A)), &\text{if } A\in \mathbb L_{d}^T\cap \mathbb B_{R},
   \\
   +\infty,&\text{otherwise,}
\end{cases}   
\end{aligned}
\]
we may apply  Proposition 7.15 (b) and Theorem 7.33 in \cite{rockafellar1998variational} to obtain that any   cluster point of minimizers of $F_n$ is a minimizer of $F$ and that the optimal values converge; the same implications hold, therefore, for $R^{\rho}_{\P_n}(\cdot,b^{*}_{\mathbb P_n}(\cdot))$ and $R^{\rho}_{\P}(\cdot,b^{*}_{\mathbb P}(\cdot))$ since their
respective minimizers all lie in $\mathbb B_{R}$ for large enough $n$.

Now, if $(A_{n'},b_{n'})$ is a subsequence of minimizers of $R_{\mathbb P_n}^{\rho}$ for which $A_{n'}\to A$, $A$ minimizes $R_{\mathbb P}^{\rho}(\cdot,b^{*}_{\mathbb P}(\cdot))$ as noted above. Thus,    $b_{n'}=\mathbb E_{\mathbb P_{n'}}[m_{\nu}]-A_{n'}\mathbb E_{\mathbb P_{n'}}[m_{\mu}]\to \mathbb E_{\mathbb P}[m_{\nu}]-A\mathbb E_{\mathbb P}[m_{\mu}]=b_{\mathbb P}^{*}(A)$ as desired. 
\qed

\subsection{Proof of \cref{cor:empiricalConsistency}}
\label{proof:cor:empiricalConsistency}
The law of large numbers implies that conditions 1-3 of \cref{lem:clusterPoint} hold almost surely. Letting 
$
\mathcal F = \left\{ (\Sigma_1,\Sigma_2)\mapsto \sum_{t=1}^T|(\mathcal K(A\Sigma_1A^{\intercal}+ \rho\Id)^{\intercal}\mathcal K(\Sigma_{2}+\rho\Id))_{tt}|   : A\in\mathbb L_d^T, \|A\|_{\mathrm{F}}\leq 2\sqrt{M_{\mathbb P}^{\rho}} \right\},
$
we now show that $\mathcal F$ is $\mathbb P$-Glivenko-Cantelli so that a uniform law of large numbers holds for the class $\mathcal F$. To this end, recall from the proof of \cref{lem:pointwiseLipschitz} 
that 
\begin{equation}
\label{eq:abstractLipschitiz}
\begin{aligned}
&
\left|\sum_{t=1}^T|(\mathcal K(A\Sigma_{1}A^{\intercal}+\rho\Id)^{\intercal}\mathcal K(\Sigma_{2}+\rho\Id))_{tt}|-\sum_{t=1}^T|(\mathcal K(A'\Sigma_{1}(A')^{\intercal}+\rho\Id)^{\intercal}\mathcal K(\Sigma_{2}+\rho\Id))_{tt}|\right|
\\
&\leq \frac{4\sqrt{M_{\mathbb P}^{\rho}}}{\rho}\|\mathcal K(\Sigma_{2}+\rho\Id)\|_{\mathrm{F}}\|\Sigma_{1}\|_{\mathrm{op}}{\sqrt{4M_{\mathbb P}^{\rho}\|\Sigma_{1}\|_{\mathrm{op}}+\rho}}\|A-A'\|_{\mathrm{F}}.
\\
&=: G(\Sigma_1,\Sigma_2)\|A-A'\|_{\mathrm{F}}
\end{aligned}
\end{equation}
Applying Theorem 2.7.11 in \cite{vaart1996weak}, for any $\varepsilon>0$,
\[
 N_{[\;]}(2\epsilon\|G\|_{L^1(\mathbb P)},\mathcal F,\|\cdot\|_{L^1(\mathbb P)})\leq N(\epsilon,\mathbb B_{2\sqrt{M_{\mathbb P}^{\rho}}},\|\cdot\|_{\mathrm{F}})
\]
where,  for $\delta>0$, $N_{[\;]}(\delta,\mathcal F,\|\cdot\|_{L^1(\mathbb P)})$ is the $\delta$-bracketing number of the class $\mathcal F$ relative to the $L^1(\mathbb P)$ norm (i.e., the minimum number of sets of the form $[l,u]=\{f\in L^1(\mathbb P):l\leq f\leq u\}$ with $\|u-l\|_{L^1(\mathbb P)\mathbb P}<\delta$ required to cover $\mathcal F$) and $N(\delta,\mathbb B_{2\sqrt{M_{\mathbb P}^{\rho}}},\|\cdot\|_{\mathrm{F}})$ is the $\delta$-covering number of the ball of radius $R = 2\sqrt{M_{\mathbb P}^{\rho}}$ relative to
$\|\cdot\|_{\mathrm{F}}$ (i.e., the minimum number of balls of radius $\delta$ needed to cover $\mathbb B_{R}$ in the Frobenius norm). 
We note, moreover, that 
\[
 \|G\|_{L^1(\mathbb P)} \leq {4\sqrt{M_{\mathbb P}^{\rho}}}\rho^{-1} \sqrt{\mathbb E_{\mathbb P}[\tr(\Sigma_{\nu}+\rho\Id)]}\sqrt{\mathbb E_{\mathbb P}\left[ \|\Sigma_{\mu}\|_{\mathrm{op}}^2(R^2\|\Sigma_{\mu}\|_{\mathrm{op}}+\rho)\right]}<\infty   
\]
by assumption. 

If $\|G\|_{L^1(\mathbb P)}\neq 0$,   
we may apply the following well-known bound on covering numbers for balls of radius $r>0$ in a Euclidean space $\mathbb R^{p}$ (cf. e.g., Lemma 4.14 in \cite{Massart2007})   
\begin{equation}
 \label{eq:covering}
N(\epsilon, \mathbb B_r^{p},\|\cdot\|)\leq\begin{cases} \left(2\frac{r}{\epsilon}+1\right)^{p},&\text{if }\epsilon\leq r,
    \\
    1,&\text{otherwise,}
\end{cases} 
\end{equation}
to obtain that 
\[
N_{[\;]}(\epsilon,\mathcal F,\|\cdot\|_{L^1(\mathbb P)})\leq N\left( \frac{\epsilon}{2\|G\|_{L^1(\mathbb P)}},\mathbb B_{R},\|\cdot\|_{\mathrm{F}}\right)<\infty 
\]
for any choice of $\epsilon>0$ so that, by Theorem 2.4.1 in \cite{vaart1996weak} $\mathcal F$ is $\mathbb P$-Glivenko-Cantelli whereby 
\[
    \sup_{\substack{A\in\mathbb L_d^T\\\|A\|_{\mathrm{F}}\leq 2\sqrt{M_{\mathbb P}^{\rho}}}}\left|\mathbb E_{\mathbb P_n}\left[\sum_{t=1}^T|(\mathcal K(\Lambda_{\mu}(A,\rho))^{\intercal}\mathcal K(\Lambda_{\nu}(\rho)))_{tt}|\right]- \mathbb E_{\mathbb P}\left[\sum_{t=1}^T|(\mathcal K(\Lambda_{\mu}(A,\rho))^{\intercal}\mathcal K(\Lambda_{\nu}(\rho)))_{tt}|\right]\right|\to 0,
\]
with probability $1$, recalling the definition on p. 81 of \cite{vaart1996weak}. This establishes the final assumption of \cref{lem:clusterPoint} and hence proves the claimed result. 

On the other hand, if $\|G\|_{L^1(\mathbb P)}= 0$, it holds that $G=0$ with probability $1$. Therefore, the class $\mathcal F$ consists of one function up to equality $\mathbb P$-a.e. In this case, the convergence of the terms involving Cholesky factorizations follows from the standard law of large numbers.  
\qed

\subsection{Proof of \cref{thm:sampleComplexity}}
\label{proof:thm:sampleComplexity}
Throughout we adopt the notation 
\[
    g_{A,b}({\mu},{\nu}) = \|Am_{\mu}+b-m_{\nu}\|^{2}+ \tr\bigl(\Lambda_{\mu}(A,\rho)\bigr) + \tr(\Lambda_{\nu}(\rho)) -
2\sum_{t=1}^{T}
\left|
\bigl(
\K(\Lambda_{\mu}(A,\rho))^{\intercal}\K(\Lambda_{\nu}(\rho))
\bigr)_{tt}
\right|.  
\]
We begin by introducing the event 
\[
    \mathcal E_n=\left\{ \lambda_{\min}(\Gamma_{\mathbb P_n}) \geq \beta/2,\mathbb E_{\mathbb P_n}[\|m_{\mu}\|^2]\leq C_{\mu},\mathbb E_{\mathbb P_n}[\|m_{\nu}\|^2+\tr(\Lambda_{\nu}(\rho))]\leq C_{\nu}  \right\}
\]
where $C_{\mu} = 2\mathbb E_{\mathbb P}[\|m_{\mu}\|^2]$ and $C_{\nu}=2\mathbb E_{\mathbb P}[\|m_{\nu}\|^2+\tr(\Lambda_{\nu}(\rho))]$ and decomposing the expectation as  
\[
    \begin{aligned}
        \mathbb E_{\mathbb P^{\otimes n}}\Bigg[\Big|\inf_{(A,b)\in \mathbb L_d^T\times \mathbb R^T}R_{\mathbb P_n}^{\rho}(A,b)-\inf_{(A,b)\in \mathbb L_d^T\times \mathbb R^T}R_{\mathbb P}^{\rho}(A,b)\Big|\Bigg]&\\
        &\hspace{-7em}= \mathbb E_{\mathbb P^{\otimes n}}\Bigg[\Big|\inf_{(A,b)\in \mathbb L_d^T\times \mathbb R^T}R_{\mathbb P_n}^{\rho}(A,b)-\inf_{(A,b)\in \mathbb L_d^T\times \mathbb R^T}R_{\mathbb P}^{\rho}(A,b)\Big|\mathbbm 1_{\mathcal E_n}\Bigg] 
    \\&\hspace{-7em}+ \mathbb E_{\mathbb P^{\otimes n}}\Bigg[\Big|\inf_{(A,b)\in \mathbb L_d^T\times \mathbb R^T}R_{\mathbb P_n}^{\rho}(A,b)-\inf_{(A,b)\in \mathbb L_d^T\times \mathbb R^T}R_{\mathbb P}^{\rho}(A,b)\Big|\mathbbm 1_{\mathcal E^c_n}\Bigg].
\end{aligned} 
\]
We begin by analyzing the first term on the right-hand side. On $\mathcal E_n$, \cref{lem:minimizerProperties} asserts that a pair, $\left(A^{*}_{\mathbb P_n},b^{*}_{\mathbb P_n}(A^{*}_{\mathbb P_n})\right)$, minimizing   $R^{\rho}_{\mathbb P_n}$ is such that 
\[
    \begin{aligned}
        \|A^{*}_{\mathbb P_n}\|_{\mathrm{F}}^2&\leq {\frac{2}{\beta}(4\tr(\cov_{\mathbb P_n}(m_{\nu})+\mathbb E_{\mathbb P_n}[\Lambda_{\nu}(\rho)])+\tr(\rho\Id))}
        \\
        &\leq  {\frac{2}{\beta}(4\mathbb E_{\mathbb P_n}[\|m_{\nu}\|^2]+4\mathbb E_{\mathbb P_n}[\tr(\Lambda_{\nu}(\rho))]+\tr(\rho\Id))}
    \\
    &\leq \frac{2}{\beta}\left(4C_{\nu}+\tr(\rho\Id)  \right)
    \eqqcolon (K_{\beta}^{\rho})^2
    \end{aligned}
\]
\[
    \begin{aligned}
    \|b^{*}_{\mathbb P_n}(A^{*}_{\mathbb P_n})\|\leq \|\mathbb E_{\mathbb P_n}[m_{\nu}]\|+{K_{\beta}^{\rho}} \|\mathbb E_{\mathbb P_n}[m_{\mu}]\| 
    &\leq \sqrt{\mathbb E_{\mathbb P_n}\big [\|m_{\nu}\|^2\big]} +{K_{\beta}^{\rho}}  \sqrt{\mathbb E_{\mathbb P_n}\big [\|m_{\mu}\|^2\big]}
    \\
    &\leq \sqrt{C_{\nu}}+{K_{\beta}^{\rho}}\sqrt{C_{\mu}} \eqqcolon D_{\beta}^{\rho}.
    \end{aligned}
\]
By the same calculation, we also have that a pair $\left(A^{*}_{\mathbb P},b^{*}_{\mathbb P}(A^{*}_{\mathbb P})\right)$, minimizing   $R^{\rho}_{\mathbb P}$ also satisfies the above bounds. Therefore, 
\[
\begin{aligned}
&\left|\inf_{(A,b)\in \mathbb L_d^T\times \mathbb R^T}R_{\mathbb P_n}^{\rho}(A,b)-\inf_{(A,b)\in \mathbb L_d^T\times \mathbb R^T}R_{\mathbb P}^{\rho}(A,b)\right|\mathbbm 1_{\mathcal E_n}
\\
&=\left|\inf_{\substack{(A,b)\in\mathbb L_{d}^T\cap \mathbb B_{K_{\beta}^{\rho}}\times \mathbb B_{D_{\beta}^{\rho}}}} R_{\mathbb P_n}^{\rho}(A,b)-\inf_{\substack{(A,b)\in\mathbb L_{d}^T\cap \mathbb B_{K_{\beta}^{\rho}}\times \mathbb B_{D_{\beta}^{\rho}}}} R_{\mathbb P}^{\rho}(A,b)\right|\mathbbm 1_{\mathcal E_n}
\\
&\leq\sup_{\substack{(A,b)\in\mathbb L_{d}^T\cap \mathbb B_{K_{\beta}^{\rho}}\times \mathbb B_{D_{\beta}^{\rho}}}} \left| \frac 1n \sum_{i=1}^n g_{A,b}({\mu_i},{\nu_i})-\mathbb E_{\mathbb P}\left[g_{A,b}({\mu},{\nu})\right]\right| 
\end{aligned}
\]
It follows from a symmetrization argument (see \cref{proof:lem:symmetrization}) that the expectation of the above display can be controlled as follows.
\begin{lem}
    \label[lem]{lem:symmetrization}
    Under the present assumptions,  
\begin{equation}
\label{eq:goodEventTotal} 
\begin{aligned}
    \mathbb E_{\mathbb P\otimes n}\left[\left|\inf_{(A,b)\in \mathbb L_d^T\times \mathbb R^T}R_{\mathbb P_n}^{\rho}(A,b)-\inf_{(A,b)\in \mathbb L_d^T\times \mathbb R^T}R_{\mathbb P}^{\rho}(A,b)\right|\mathbbm1_{\mathcal E_n}  \right]\leq 2(C_1+C_2)n^{-1/2}.
\end{aligned}
\end{equation}
where 
\[
\begin{aligned}
    C_1&= \sqrt{\mathbb E_{\mathbb P}\left[ \left(\|m_{\nu_1}\|^2+\tr(\rho\Id)+\tr(\Lambda_{\nu_1}(\rho))  \right)^2  \right]},\\
    C_2&= {64\sqrt{2}\sqrt{2\mathbb E_{\mathbb P}\left[ \zeta_1^2\right]}}\sqrt{Td(T+1)/2+T}\sqrt{(K_{\beta}^{\rho})^2+(D_{\beta}^{\rho})^2},\\
    \zeta_{1}&= 2\Big(2 K_{\beta}^{\rho}\|\Sigma_{\mu_1}\|_{\mathrm{op}}\rho^{-1}{\sqrt{(K_{\beta}^{\rho})^2\|\Sigma_{\mu_1}\|_{\mathrm{F}}+\rho}}\|\mathcal K(\Lambda_{\nu_1}(\rho))\|_{\mathrm{F}}
\\
&+
(1+\|m_{\mu_1}\|)(K_{\beta}^{\rho}\|m_{\mu_1}\|+D_\beta^{\rho}+\|m_{\nu_1}\|)+K_{\beta}^{\rho}\|\Sigma_{\mu_1}\|_{\mathrm{F}}
   \Big).
\end{aligned}
\]
In particular, $\mathbb E_{\mathbb P}\left[ \zeta_1^2\right]<\infty$ if, for instance,    
\begin{equation}
\label{eq:finitenessConstants}
\begin{aligned}
    \mathbb E_{\mathbb P}\left[\|\Sigma_{\mu}\|_{\mathrm{F}}^2(\|\Sigma_{\mu}\|_{\mathrm{F}}+\rho)\tr(\Lambda_{\nu}(\rho))  \right]<\infty, \mathbb E[\|\Sigma_{\mu}\|_{\mathrm{F}}^2]<\infty,
    \\
    \mathbb E_{\mathbb P}\left[(1+\|m_{\mu}\|)^2(\|m_{\mu}\|+1+\|m_{\nu}\|)^2 \right]<\infty.
\end{aligned}    
\end{equation}
\end{lem}

We conclude by controlling 
\[
\mathbb E_{\mathbb P\otimes n}\Bigg[\left|\inf_{(A,b)\in \mathbb L_d^T\times \mathbb R^T}R_{\mathbb P_n}^{\rho}(A,b)-\inf_{(A,b)\in \mathbb L_d^T\times \mathbb R^T}R_{\mathbb P}^{\rho}(A,b)\right|\mathbbm 1_{\mathcal E_n^c}\Bigg]
\]
where we recall that 
\[
    \mathcal E_n^c=\{ 0\leq \lambda_{\min}(\Gamma_{\mathbb P_n}) < \beta/2\}\cup\{\mathbb E_{\mathbb P_n}[\|m_{\mu}\|^2]> C_{\mu}\}\cup\{\mathbb E_{\mathbb P_n}[\|m_{\nu}\|^2+\tr(\Lambda_{\nu}(\rho))]> C_{\nu}  \}
\]
for $C_{\mu} = 2\mathbb E_{\mathbb P}[\|m_{\mu}\|^2]$ and $C_{\nu}=2\mathbb E_{\mathbb P}[\|m_{\nu}\|^2+\tr(\Lambda_{\nu}(\rho))]$. To this effect, we prove the following bounds on the probability of each event in \cref{proof:lem:probBounds}.  
\begin{lem}
    \label[lem]{lem:probBounds}
    It holds that 
    \begin{enumerate}
        \item $\mathbb P\left(0\leq \lambda_{\min}(\Gamma_{\mathbb P_n}) < \beta/2  \right)\leq \frac{16}{n \beta^2}\mathbb E_{\mathbb P}[\|Z_{\mu}-\mathbb E_{\mathbb P}[Z_{\mu}]\|_{\mathrm{F}}^2] + \frac{4}{n\beta}\mathbb E_{\mathbb P}\left[\|m_{\mu}-\mathbb E_{\mathbb P}[m_{\mu}]\|^2   \right]$, where  we set $Z_{\mu}=(m_{\mu}-\mathbb E_{\mathbb P}[m_{\mu}])(m_{\mu}-\mathbb E_{\mathbb P}[m_{\mu}])^{\intercal}+\Sigma_{\mu}$, 
        \item $\mathbb P\left(\mathbb E_{\mathbb P_n}[\|m_{\mu}\|^2]> C_{\mu}  \right)\leq \frac{\mathbb E_{\mathbb P}[\|m_{\mu}\|^4]}{n (\mathbb E_{\mathbb P}[\|m_{\mu}\|^2])^2}\mathbbm 1_{\mathbb E_{\mathbb P}[\|m_{\mu}\|^2]\neq 0}$, where the final term is understood to be $0$ if $\mathbb E_{\mathbb P}[\|m_{\mu}\|^2]=0$,
        \item $\mathbb P\left(\mathbb E_{\mathbb P_n}[\|m_{\nu}\|^2+\tr(\Lambda_{\nu}(\rho))]> C_{\nu}\right)\leq \frac{\mathbb E_{\mathbb P}\big[\left(\|m_{\nu}\|^2+\tr(\Lambda_{\nu}(\rho))\right)^2\big]}{n (\mathbb E_{\mathbb P}[\|m_{\nu}\|^2+\tr(\Lambda_{\nu}(\rho))])^2} $.
    \end{enumerate}
\end{lem}
Applying \cref{lem:probBounds}, it holds that   
\begin{equation}
    \label{eq:badEventConstant}
    \begin{aligned}
        \mathbb P\left(\mathcal E_n^c \right) \leq \Bigg({\frac{16}{\beta^2}\mathbb E_{\mathbb P}[\|Z_{\mu}-\mathbb E_{\mathbb P}[Z_{\mu}]\|_{\mathrm{F}}^2] + \frac{4}{\beta}\mathbb E_{\mathbb P}\left[\|m_{\mu}-\mathbb E_{\mathbb P}[m_{\mu}]\|^2   \right]}+\frac{\mathbb E_{\mathbb P}[\|m_{\mu}\|^4]}{(\mathbb E_{\mathbb P}[\|m_{\mu}\|^2])^2}\mathbbm 1_{\mathbb E_{\mathbb P}[\|m_{\mu}\|^2]\neq 0}&\\&\hspace{-13em} +\frac{\mathbb E_{\mathbb P}\big[\left(\|m_{\nu}\|^2+\tr(\Lambda_{\nu}(\rho))\right)^2\big]}{(\mathbb E_{\mathbb P}[\|m_{\nu}\|^2+\tr(\Lambda_{\nu}(\rho))])^2}\Bigg)n^{-1}. 
    \end{aligned} 
\end{equation}
Now, remark that 
\[
    \begin{gathered}
    0\leq \inf_{(A,b)\in \mathbb L_d^T\times \mathbb R^T}R_{\mathbb P_n}^{\rho}(A,b)\leq \mathbb E_{\mathbb P_n}[g_{0,0}(\mu,\nu)]\leq \mathbb E_{\mathbb P_n}\left[\|m_{\nu}\|^2+\tr(\rho\Id)+\tr(\Lambda_{\nu}(\rho))  \right]  
    \\
    0\leq\inf_{(A,b)\in \mathbb L_d^T\times \mathbb R^T}R_{\mathbb P}^{\rho}(A,b)\leq \mathbb E_{\mathbb P}[g_{0,0}(\mu,\nu)]\leq \mathbb E_{\mathbb P}\left[\|m_{\nu}\|^2+\tr(\rho\Id)+\tr(\Lambda_{\nu}(\rho))  \right]
\end{gathered}. 
\]
 Altogether, 
\begin{equation}
    \label{eq:diffControl}
    \begin{aligned}
        &\mathbb E_{\mathbb P^{\otimes n}}\Bigg[\Big|\inf_{(A,b)\in \mathbb L_d^T\times \mathbb R^T}R_{\mathbb P_n}^{\rho}(A,b)-\inf_{(A,b)\in \mathbb L_d^T\times \mathbb R^T}R_{\mathbb P}^{\rho}(A,b)\Big|^2\Bigg]
    \\
    & \leq 
    \mathbb E_{\mathbb P^{\otimes n}}\Bigg[\Big(\inf_{(A,b)\in \mathbb L_d^T\times \mathbb R^T}R_{\mathbb P_n}^{\rho}(A,b)\Big)^2+\Big(\inf_{(A,b)\in \mathbb L_d^T\times \mathbb R^T}R_{\mathbb P}^{\rho}(A,b)\Big)^2\Bigg] 
\\
&\leq \mathbb E_{\mathbb P^{\otimes n}}\Bigg[\mathbb E_{\mathbb P_n}\Big[\left(\|m_{\nu}\|^2+\tr(\rho\Id)+\tr(\Lambda_{\nu}(\rho))  \right)^2\Big]+\mathbb E_{\mathbb P}\Big[\left(\|m_{\nu}\|^2+\tr(\rho\Id)+\tr(\Lambda_{\nu}(\rho))  \right)^2\Big]\Bigg]
\\
&
=2 \mathbb E_{\mathbb P}\left[\left(\|m_{\nu}\|^2+\tr(\rho\Id)+\tr(\Lambda_{\nu}(\rho))\right)^2  \right]. 
    \end{aligned} 
\end{equation}
Consequently, applying \eqref{eq:badEventConstant},    
\[
\begin{aligned}
   \mathbb E_{\mathbb P^{\otimes n}}\left[\left|\inf_{(A,b)\in \mathbb L_d^T\times \mathbb R^T}R_{\mathbb P_n}^{\rho}(A,b)-\inf_{(A,b)\in \mathbb L_d^T\times \mathbb R^T}R_{\mathbb P}^{\rho}(A,b)\right|\mathbbm1_{\mathcal E_n^c}  \right]&
   \\
   &\hspace{-8em}\leq \sqrt{2 \mathbb E_{\mathbb P}\left[\left(\|m_{\nu}\|^2+\tr(\rho\Id)+\tr(\Lambda_{\nu}(\rho))\right)^2  \right]C_3}n^{-1/2},
\end{aligned}
\] 
where $C_3$ is the upper bound from \eqref{eq:badEventConstant}. Combining this with \eqref{eq:goodEventTotal}, we have that 
\[
\begin{aligned}
   \mathbb E_{\mathbb P^{\otimes n}}\left[\left|\inf_{(A,b)\in \mathbb L_d^T\times \mathbb R^T}R_{\mathbb P_n}^{\rho}(A,b)-\inf_{(A,b)\in \mathbb L_d^T\times \mathbb R^T}R_{\mathbb P}^{\rho}(A,b)\right|\right]&
   \\
   &\hspace{-14em}\leq \left(2(C_1+C_2)+\sqrt{2 \mathbb E_{\mathbb P}\left[\left(\|m_{\nu}\|^2+\tr(\rho\Id)+\tr(\Lambda_{\nu}(\rho))\right)^2  \right]C_3}\right)n^{-1/2},
\end{aligned}
\] 
so that the claimed bound holds with 
\[
C=2(C_1+C_2)+\sqrt{2 \mathbb E_{\mathbb P}\left[\left(\|m_{\nu}\|^2+\tr(\rho\Id)+\tr(\Lambda_{\nu}(\rho))\right)^2  \right]C_3},
\]
where $C_1$ and $C_2$ are as defined after \eqref{eq:goodEventTotal} and so $C$ is finite once 
\[
\begin{aligned}
    {\mathbb E_{\mathbb P}\left[ \left(\|m_{\nu}\|^2+\tr(\rho\Id)+\tr(\Lambda_{\nu}(\rho))  \right)^2  \right]}&<\infty
    \\
    \mathbb E_{\mathbb P}\left[ \zeta_1^2\right]&<\infty \text{, see the sufficient conditions in \eqref{eq:finitenessConstants}},
    \\
    \mathbb E_{\mathbb P}[\|Z_{\mu}-\mathbb E_{\mathbb P}[Z_{\mu}]\|^2_{\mathrm{F}}]&<\infty\text{ where } Z_{\mu}=(m_{\mu}-\mathbb E_{\mathbb P}[m_{\mu}]) (m_{\mu}-\mathbb E_{\mathbb P}[m_{\mu}])^{\intercal}+\Sigma_{\mu},
    \\
    \mathbb E_{\mathbb P}[\|m_{\mu}-\mathbb E_{\mathbb P}[m_{\mu}]\|^2]&<\infty,\mathbb E_{\mathbb P}[\|m_{\mu}\|^4]<\infty,\mathbb E_{\mathbb P}[(\|m_{\nu}\|^2+\tr(\Lambda_{\nu}(\rho)))^2]<\infty. 
\end{aligned}
\]
All but the conditions $\mathbb E[\|Z_{\mu}-\mathbb E_{\mathbb P}[Z_{\mu}]\|^2_{\mathrm{F}}]<\infty,\mathbb E[\|m_{\mu}-\mathbb E_{\mathbb P}[m_{\mu}]\|^2]<\infty$, and $\mathbb E_{\mathbb P}[(\|m_{\nu}\|^2+\tr(\Lambda_{\nu}(\rho)))^2]<\infty$ are explicitly assumed in the theorem statement. However,
\[
    \mathbb E[\|Z_{\mu}-\mathbb E_{\mathbb P}[Z_{\mu}]\|^2_{\mathrm{F}}]\leq 2\left(\mathbb E[\|m_{\mu}-\mathbb E_{\mathbb P}[m_{\mu}]\|^4] +\mathbb E_{\mathbb P}[\|\Sigma_{\mu}\|^2_{\mathrm{F}}]  \right)\leq 16\mathbb E_{\mathbb P}[\|m_{\mu}\|^4] + 2\mathbb E_{\mathbb P}[\|\Sigma_{\mu}\|^2_{\mathrm{F}}] <\infty  
\]
since these two moments are assumed to be finite and we have used the inequality $\|a+b\|^p\leq 2^{p-1}(\|a\|^p+\|b\|^p)$ for $p\geq 1$ and Jensen's inequality. Similarly,  
\[
\mathbb E_{\mathbb P}[(\|m_{\nu}\|^2+\tr(\Lambda_{\nu}(\rho)))^2]\leq \mathbb E_{\mathbb P}[(\|m_{\nu}\|^2+\tr(\rho\Id)+\tr(\Lambda_{\nu}(\rho)))^2]<\infty
\]
by assumption, proving the claimed result.
\qed

\subsection{Proof of \cref{thm:sampleComplexityEmpirical}}
\label{proof:thm:sampleComplexityEmpirical}
   We first work on an event where $\lambda_{\min}(\Gamma_{\hat{\mathbb P}_{n,m}}),\mathbb E_{\hat{\mathbb P}_{n,m}}[\|m_{\mu}\|^2],$ and $\mathbb E_{\hat{\mathbb P}_{n,m}}[\|m_{\nu}\|^2+\tr(\Lambda_{\nu}(\rho))]$ are bounded so that we may apply \cref{lem:minimizerProperties} to guarantee that the different solutions lie in a compact set.

 To this end, we introduce the event 
\[
    \mathcal E_{n,m}=\left\{
    \lambda_{\min}(\Gamma_{\hat{\mathbb P}_{n,m}})\geq \beta/2,\mathbb E_{\hat{\mathbb P}_{n,m}}[\|m_{\mu}\|^2]\leq C_{\mu},\mathbb E_{\hat{\mathbb P}_{n,m}}[\|m_{\nu}\|^2+\tr(\Lambda_{\nu}(\rho))]\leq C_{\nu}\right\} 
\]
for $C_{\mu}=2\mathbb E_{\mathbb P}[\|m_{\mu}\|^2+\tr(\Sigma_{\mu})]$ and $C_{\nu}=4\mathbb E_{\mathbb P}\left[\|m_{\nu}\|^2+\tr(\Lambda_{\nu}(\rho))  \right]$ which is similar to $\mathcal E_n$ from the proof of \cref{thm:sampleComplexity} but accounts for the biased moments derived in \cref{lem:momentsEmpirical}. We decompose the expectation as 
\begin{equation}
    \label{eq:decompExpectation}
    \begin{aligned}
        \mathbb E_{\mathbb P^{\otimes n}}\Bigg[\mathbb E_{\mathbb Q_{n,m}}\Bigg[\Big|\inf_{(A,b)\in \mathbb L_d^T\times \mathbb R^T}R_{\hat{\mathbb P}_{n,m}}^{\rho}(A,b)-\inf_{(A,b)\in \mathbb L_d^T\times \mathbb R^T}R_{\mathbb P}^{\rho}(A,b)\Big| | (\mu_i,\nu_i)_{i=1}^n\Bigg]\Bigg]&\\
        &\hspace{-28em}=       \mathbb E_{\mathbb P^{\otimes n}}\Bigg[\mathbb E_{\mathbb Q_{n,m}}\Bigg[\Big|\inf_{(A,b)\in \mathbb L_d^T\times \mathbb R^T}R_{\hat{\mathbb P}_{n,m}}^{\rho}(A,b)-\inf_{(A,b)\in \mathbb L_d^T\times \mathbb R^T}R_{\mathbb P}^{\rho}(A,b)\Big|\mathbbm 1_{\mathcal E_{n,m}}|(\mu_i,\nu_i)_{i=1}^n\Bigg]\Bigg]
        \\
&\hspace{-28em}+       \mathbb E_{\mathbb P^{\otimes n}}\Bigg[\mathbb E_{\mathbb Q_{n,m}}\Bigg[\Big|\inf_{(A,b)\in \mathbb L_d^T\times \mathbb R^T}R_{\hat{\mathbb P}_{n,m}}^{\rho}(A,b)-\inf_{(A,b)\in \mathbb L_d^T\times \mathbb R^T}R_{\mathbb P}^{\rho}(A,b)\Big|\mathbbm 1_{\mathcal E_{n,m}^c}|(\mu_i,\nu_i)_{i=1}^n\Bigg]\Bigg],
\end{aligned} 
\end{equation}
and separately control the two rightmost terms. 

On $\mathcal E_{n,m}$, \cref{lem:minimizerProperties} asserts that a pair, $\left(A^{*}_{\hat{\mathbb P}_{n,m}},b^{*}_{\hat{\mathbb P}_{n,m}}(A^{*}_{\hat{\mathbb P}_{n,m}})\right)$, minimizing   $R^{\rho}_{\hat{\mathbb P}_{n,m}}$ satisfies 
\[
    \begin{aligned}
        \|A^{*}_{\hat{\mathbb P}_{n,m}}\|_{\mathrm{F}}^2\leq \frac{2}{\beta}\left(4C_{\nu}+\tr(\rho\Id)  \right)
        \eqqcolon (K_{\beta}^{\rho})^2,
    \end{aligned}
\]
\[
    \begin{aligned}
        \|b^{*}_{\hat{\mathbb P}_{n,m}}(A^{*}_{\hat{\mathbb P}_{n,m}})\|\leq \sqrt{C_{\nu}}+{K_{\beta}^{\rho}}\sqrt{C_{\mu}} \eqqcolon D_{\beta}^{\rho}.
    \end{aligned}
\]
and a pair, $\left(A^{*}_{\mathbb P},b^{*}_{\mathbb P}(A^{*}_{\mathbb P})\right)$, minimizing   $R^{\rho}_{\mathbb P}$ also satisfies the above bounds so that 
\[
    \begin{aligned}
        &\mathbb E_{\mathbb P^{\otimes n}}\Bigg[\mathbb E_{\mathbb Q_{n,m}}\Bigg[\Big|\inf_{(A,b)\in \mathbb L_d^T\times \mathbb R^T}R_{\hat{\mathbb P}_{n,m}}^{\rho}(A,b)-\inf_{(A,b)\in \mathbb L_d^T\times \mathbb R^T}R_{\mathbb P}^{\rho}(A,b)\Big|\mathbbm 1_{\mathcal E_{n,m}}| (\mu_i,\nu_i)_{i=1}^n\Bigg]\Bigg]
        \\
        &\leq \mathbb E_{\mathbb P^{\otimes n}}\Bigg[\mathbb E_{\mathbb Q_{n,m}}\Bigg[\sup_{(A,b)\in \mathbb L_d^T\cap \mathbb B_{K_{\beta}^{\rho}}\times \mathbb B_{D_{\beta}^{\rho}}}\Big|R_{\hat{\mathbb P}_{n,m}}^{\rho}(A,b)-R_{\mathbb P}^{\rho}(A,b)\Big|\mathbbm 1_{\mathcal E_{n,m}}| (\mu_i,\nu_i)_{i=1}^n\Bigg]\Bigg]. 
    \end{aligned}
\]
We prove the following bound on this term in \cref{proof:lem:goodEventEmpirical} using the above inequality.
\begin{lem}
    \label[lem]{lem:goodEventEmpirical}  
    In the current setting, 
    \[
        \begin{aligned}
            \mathbb E_{\mathbb P^{\otimes n}}\Bigg[\mathbb E_{\mathbb Q_{n,m}}\Bigg[\Big|\inf_{(A,b)\in \mathbb L_d^T\times \mathbb R^T}R_{\hat{\mathbb P}_{n,m}}^{\rho}(A,b)-\inf_{(A,b)\in \mathbb L_d^T\times \mathbb R^T}R_{\mathbb P}^{\rho}(A,b)\Big|\mathbbm 1_{\mathcal E_{n,m}}| (\mu_i,\nu_i)_{i=1}^n\Bigg]\Bigg]&\\&\hspace{-15em}\leq K_1(m) n ^{-1/2}+K_2m^{-1}+ K_3(m)(m-1)^{-1/2},
    \end{aligned} 
    \]
    where $K_1(m),K_2,$ and $K_3(m)$ are given explicitly in \eqref{eq:goodEventFinal}. Moreover, $K_1(m)\leq K_1(2)$, $K_3(m)\leq K_3(2)$, and $K_1(2),K_2,$ and $K_3(2)$ are finite.
\end{lem}

It remains to control the other term involving the complement of $\mathcal E_{n,m}$. We adopt a similar strategy to the proof of \cref{thm:sampleComplexity}. First,  
\begin{equation}
    \label{eq:probBadEvent}
    \begin{aligned}
    \mathbb P\left( \mathcal E_{n,m}^c  \right) &\leq \mathbb P\left(\lambda_{\min}\left(\Gamma_{\hat{\mathbb P}_{n,m}}\right) <\beta/2   \right) + \mathbb P\left( \mathbb E_{\hat{\mathbb P}_{n,m}}[\|m_{\mu}\|^2]>C_{\mu}  \right)
    \\
    &+ \mathbb P\left( \mathbb E_{\hat{\mathbb P}_{n,m}}[\|m_{\nu}\|^2+\tr(\Lambda_{\nu}(\rho))]>C_{\nu}  \right).
    \end{aligned}
    \end{equation} 
    We prove the following estimates in \cref{proof:lem:badEventBnds}. 

    \begin{lem}
        \label[lem]{lem:badEventBnds}
        In the setting described above, it holds that 
        \begin{enumerate}
            \item $ \mathbb P\left( \mathbb E_{\hat{\mathbb P}_{n,m}}[\|m_{\mu}\|^2]>C_{\mu}  \right)\leq  \frac{1}{n}\frac{B_1(\mu)/m^2+B_2(\mu)/m+B_3(\mu)}{{(\mathbb E_{\mathbb P}[\|m_{\mu}\|^2+\tr(\Sigma_{\mu})])^2}}\mathbbm 1_{\mathbb E_{\mathbb P}\left[\|m_{\mu}\|^2+\tr(\Sigma_{\mu})  \right]\neq 0}$, where the final term is understood to be $0$ if $\mathbb E_{\mathbb P}\left[\|m_{\mu}\|^2+\tr(\Sigma_{\mu})  \right]= 0$, 
            \item $    \mathbb P\left( \mathbb E_{\hat{\mathbb P}_{n,m}}[\|m_{\nu}\|^2+\tr(\Lambda_{\nu}(\rho))]>C_{\nu}  \right)\leq \frac{1}{n}\frac{{B_1(\nu)}/{m^2}+{B_2(\nu)}/{m}+B_3(\nu)+2T\left( \frac{T+1}{m-1}+1 \right)\mathbb E_{\mathbb P}[\|\Sigma_{\nu}\|_{\mathrm{F}}^2]+2\rho^2T^2}{{2(\mathbb E_{\mathbb P}[\|m_{\nu}\|^2+\tr(\Lambda_{\nu}(\rho))])^2}}$
            \item $\mathbb P\left( \lambda_{\min}(\Gamma_{\hat{\mathbb P}_{n,m}}) < \beta/2   \right)
\leq \frac{12}{\beta^2}\left(\frac{E_1(m)}{n}+\frac{E_2}{m^2}+\frac {E_3(m)}{n^2}\right)$
       where
        \[
            \begin{aligned}
                E_1(m) &=  2\left( \frac{B_1(\mu)}{m^2}+\frac{B_2(\mu)}{m}+B_3(\mu)  \right) +6\|\mathbb E_{\mathbb P}[m_{\mu}]\|^2\left(\tr(\Cov_{\mathbb P}(m_{\mu}))+\frac 1 {m} \mathbb E_{\mathbb P}[\tr(\Sigma_{\mu})]\right)
                \\
                &+\left({\frac 1{m-1}\mathbb E_{\mathbb P}[\tr(\Sigma_{\mu})^2+\|\Sigma_{\mu}\|^2_{\mathrm{F}}]+\mathbb E_{\mathbb P}[\|\Sigma_{\mu}-\mathbb E_{\mathbb P}[\Sigma_{\mu}]\|^2_{\mathrm{F}}]} \right),
                \\
                E_2&= 2\|\mathbb E_{\mathbb P}[\Sigma_{\mu}]\|_{\mathrm{F}}^2,
                \\
                E_3(m)&= 72\left(\frac 1{m^2}\mathbb E_{\mathbb P}[\left(\tr( \Sigma_{\mu})\right)^2]+\frac 2{m^2}\mathbb E_{\mathbb P}[\tr(\Sigma^2_{\mu})]+\mathbb E_{\mathbb P}\left[\| m_{\mu}-\mathbb E_{{\mathbb
 P}}[m_{\mu}]\|^4\right]\right).  
            \end{aligned} 
        \]
        \end{enumerate}
        Moreover, all of the expectations and constants above are finite.
   \end{lem}

     %Inserting \eqref{eq:empBound1}, \eqref{eq:empBound2}, and the above display into \eqref{eq:probBadEvent}, we obtain that 
\iffalse
    \[
    \mathbb P\left(\mathcal E_{n,m}^c  \right)\leq \frac{L_1'}{n}+\frac{L'_2}{m}
\]
 for some finite constants $L_1',L_2'$. Conclude that 
\fi 
With the above result in hand we obtain that  
 \[
     \begin{aligned}
    &\mathbb E_{\mathbb P^{\otimes n}}\Bigg[\mathbb E_{\mathbb Q_{n,m}}\Bigg[\Big|\inf_{(A,b)\in \mathbb L_d^T\times \mathbb R^T}R_{\hat{\mathbb P}_{n,m}}^{\rho}(A,b)-\inf_{(A,b)\in \mathbb L_d^T\times \mathbb R^T}R_{\mathbb P}^{\rho}(A,b)\Big|\mathbbm 1_{\mathcal E_{n,m}^c}|(\mu_i,\nu_i)_{i=1}^n\Bigg]\Bigg]
    \\
    &\leq  \sqrt{\mathbb E_{\mathbb P^{\otimes n}}\Bigg[\mathbb E_{\mathbb Q_{n,m}}\Bigg[\Big|\inf_{(A,b)\in \mathbb L_d^T\times \mathbb R^T}R_{\hat{\mathbb P}_{n,m}}^{\rho}(A,b)-\inf_{(A,b)\in \mathbb L_d^T\times \mathbb R^T}R_{\mathbb P}^{\rho}(A,b)\Big|^2|(\mu_i,\nu_i)_{i=1}^n\Bigg]\Bigg]}\sqrt{\mathbb P({\mathcal E_{n,m}^c})}
    \\
    &\leq \sqrt{S_{\nu}  + H_{\nu}(m)}\sqrt{\frac{\ell_1(m)}{n}+\frac{\ell_2}{m^2}+\frac{\ell_3(m)}{n^2}
}
\end{aligned} 
\]
where $S_{\nu}=\mathbb E_{\mathbb P}\left[\left(\|m_{\nu}\|^2+\tr(\rho\Id)+\tr(\Lambda_{\nu}(\rho))\right)^2   \right]$ and 
\[
    H_{\nu}(m)= 3 \left( \frac{B_1(\nu)}{m^2}+\frac{B_2(\nu)}{m}+B_3(\nu) +  2T\left(\left(\frac{T+1}{m-1}+1  \right)\mathbb E_{\mathbb P}[\|\Sigma_{\nu}\|_{\mathrm{F}}^2]+\rho^2T\right) +\tr(\rho\Id)^2  \right)
\]
which satisfies $H_{\nu}(m)\leq H_{\nu}(2)<\infty$ for any $m\geq 2$.
This final bound follows from a similar argument as in \eqref{eq:diffControl} to control the expectation, viz.
\[
    \begin{gathered}
    0\leq \inf_{(A,b)\in \mathbb L_d^T\times \mathbb R^T}R_{\mathbb P}^{\rho}(A,b)\leq \mathbb E_{\mathbb P}[g_{0,0}(\mu,\nu)]\leq \mathbb E_{\mathbb P}\left[\|m_{\nu}\|^2+\tr(\rho\Id)+\tr(\Lambda_{\nu}(\rho))  \right]  
    \\
    0\leq \inf_{(A,b)\in \mathbb L_d^T\times \mathbb R^T}R_{\hat{\mathbb P}_{n,m}}^{\rho}(A,b)\leq \mathbb E_{\hat{\mathbb P}_{n,m}}[g_{0,0}(\mu,\nu)]\leq \mathbb E_{\hat{\mathbb P}_{n,m}}\left[\|m_{\nu}\|^2+\tr(\rho\Id)+\tr(\Lambda_{\nu}(\rho))  \right]
\end{gathered} 
\]
so that  
\begin{equation}
\label{eq:riskBounds}
   \begin{aligned}
       &\mathbb E_{\mathbb P^{\otimes n}}\Bigg[\mathbb E_{\mathbb Q_{n,m}}\Bigg[\Big|\inf_{(A,b)\in \mathbb L_d^T\times \mathbb R^T}R_{\hat{\mathbb P}_{n,m}}^{\rho}(A,b)-\inf_{(A,b)\in \mathbb L_d^T\times \mathbb R^T}R_{\mathbb P}^{\rho}(A,b)\Big|^2|(\mu_i,\nu_i)_{i=1}^n\Bigg]\Bigg]
\\
&\leq \mathbb E_{\mathbb P^{\otimes n}}\Bigg[\mathbb E_{\mathbb Q_{n,m}}\Bigg[\mathbb E_{\hat{\mathbb P}_{n,m}}\Big[\left(\|m_{\nu}\|^2+\tr(\rho\Id)+\tr(\Lambda_{\nu}(\rho))  \right)^2\Big]|(\mu_i,\nu_i)_{i=1}^n\Bigg]\Bigg]+S_{\nu}
\\
&
\leq3\mathbb E_{\mathbb P^{\otimes n}}\Bigg[\mathbb E_{\mathbb Q_{n,m}}\Bigg[\mathbb E_{\hat{\mathbb P}_{n,m}}\Big[\|m_{\nu}\|^4+\tr(\rho\Id)^2+\tr(\Lambda_{\nu}(\rho))^2  \Big]|(\mu_i,\nu_i)_{i=1}^n\Bigg]\Bigg]+S_{\nu}
\\
&\leq H_{\nu}(m)+S_{\nu}
    \end{aligned} 
\end{equation}
where we recall from \eqref{eq:traceBound} that 
\[
    \mathbb E_{\mathbb P^{\otimes n}}\left[\mathbb E_{\mathbb Q_{n,m}}\left[    \mathbb E_{\hat{\mathbb P}_{n,m}}[\tr(\Lambda_{\nu}(\rho))^2]|(\mu_i,\nu_i)_{i=1}^n\right]\right]\leq 2T\left(\left(\frac{T+1}{m-1}+1  \right)\mathbb E_{\mathbb P}[\|\Sigma_{\nu}\|_{\mathrm{F}}^2]+\rho^2T\right)
\]
and from \eqref{eq:fourthMoment} that  
$           \mathbb E_{\mathbb P^{\otimes n}}\left[\mathbb E_{\mathbb Q_{n,m}}\left[\mathbb E_{\hat{\mathbb P}_{n,m}}[\| m_{\nu}\|^4]|(\mu_i,\nu_i)_{i=1}^n\right]\right]\leq \frac{B_1(\nu)}{m^2} + \frac{B_2(\nu)}{m} + B_3(\nu).$
Note that we have also defined 
\begin{equation}
    \label{eq:constants}
    \begin{aligned}
        \ell_1(m)&= \frac{B_1(\mu)/m^2+B_2(\mu)/m+B_3(\mu)}{{(\mathbb E_{\mathbb P}[\|m_{\mu}\|^2+\tr(\Sigma_{\mu})])^2}}\mathbbm 1_{\mathbb E_{\mathbb P}\left[\|m_{\mu}\|^2+\tr(\Sigma_{\mu})  \right]\neq 0}
        \\
        &+
        \frac{{B_1(\nu)}/{m^2}+{B_2(\nu)}/{m}+B_3(\nu)+2T\left( \frac{T+1}{m-1}+1 \right)\mathbb E_{\mathbb P}[\|\Sigma_{\nu}\|_{\mathrm{F}}^2]+2\rho^2T^2}{{2(\mathbb E_{\mathbb P}[\|m_{\nu}\|^2+\tr(\Lambda_{\nu}(\rho))])^2}}
        \\
        &+\frac{24}{\beta^2}\left( \frac{B_1(\mu)}{m^2}+\frac{B_2(\mu)}{m}+B_3(\mu)  \right) +\frac{72}{\beta^2}\|\mathbb E_{\mathbb P}[m_{\mu}]\|^2\left(\tr(\Cov_{\mathbb P}(m_{\mu}))+\frac 1 {m} \mathbb E_{\mathbb P}[\tr(\Sigma_{\mu})]\right)
        \\
        &+\frac{12}{\beta^2}\left({\frac 1{m-1}\mathbb E_{\mathbb P}[\tr(\Sigma_{\mu})^2+\|\Sigma_{\mu}\|^2_{\mathrm{F}}]+\mathbb E_{\mathbb P}[\|\Sigma_{\mu}-\mathbb E_{\mathbb P}[\Sigma_{\mu}]\|^2_{\mathrm{F}}]} \right),
        \\
    \ell_2&= \frac{24}{\beta^2}\|\mathbb E_{\mathbb P}[\Sigma_{\mu}]\|_{\mathrm{F}}^2,
        \\
        \ell_3(m)&= \frac{864}{\beta^2}\left(\frac 1{m^2}\mathbb E_{\mathbb P}[\tr( \Sigma_{\mu})^2]+\frac 2{m^2}\mathbb E_{\mathbb P}[\tr(\Sigma^2_{\mu})]+\mathbb E_{\mathbb P}\left[\| m_{\mu}-\mathbb E_{{\mathbb
 P}}[m_{\mu}]\|^4\right]\right).
    \end{aligned}
\end{equation}
Inserting the bounds from \cref{lem:goodEventEmpirical,lem:badEventBnds} into \eqref{eq:decompExpectation}, we obtain that 
\[
    \begin{aligned}
        &\mathbb E_{\mathbb P^{\otimes n}}\Bigg[\mathbb E_{\mathbb Q_{n,m}}\Bigg[\Big|\inf_{(A,b)\in \mathbb L_d^T\times \mathbb R^T}R_{\hat{\mathbb P}_{n,m}}^{\rho}(A,b)-\inf_{(A,b)\in \mathbb L_d^T\times \mathbb R^T}R_{\mathbb P}^{\rho}(A,b)\Big| | (\mu_i,\nu_i)_{i=1}^n\Bigg]\Bigg]&\\
        &\leq        \mathbb E_{\mathbb P^{\otimes n}}\Bigg[\mathbb E_{\mathbb Q_{n,m}}\Bigg[\Big|\inf_{(A,b)\in \mathbb L_d^T\times \mathbb R^T}R_{\hat{\mathbb P}_{n,m}}^{\rho}(A,b)-\inf_{(A,b)\in \mathbb L_d^T\times \mathbb R^T}R_{\mathbb P}^{\rho}(A,b)\Big|\mathbbm 1_{\mathcal E_{n,m}}|(\mu_i,\nu_i)_{i=1}^n\Bigg]\Bigg]
        \\
&+       \mathbb E_{\mathbb P^{\otimes n}}\Bigg[\mathbb E_{\mathbb Q_{n,m}}\Bigg[\Big|\inf_{(A,b)\in \mathbb L_d^T\times \mathbb R^T}R_{\hat{\mathbb P}_{n,m}}^{\rho}(A,b)-\inf_{(A,b)\in \mathbb L_d^T\times \mathbb R^T}R_{\mathbb P}^{\rho}(A,b)\Big|\mathbbm 1_{\mathcal E_{n,m}^c}|(\mu_i,\nu_i)_{i=1}^n\Bigg]\Bigg]
\\
&\leq \frac{K_1(m)}{\sqrt n}+\frac{K_2}{m}+ \frac{K_3(m)}{\sqrt{m-1}}
+\sqrt{S_{\nu}+H_{\nu}(m)}\sqrt{\frac{\ell_1(m)}{n}+\frac{\ell_2}{m^2}+\frac{\ell_3(m)}{n^2}
}
\\
&\leq  \frac{K_1(2)}{\sqrt n}+\frac{K_2}{m}+ \frac{K_3(2)}{\sqrt{m-1}}
+\sqrt{S_{\nu}+H_{\nu}(2)}\sqrt{\frac{\ell_1(2)}{n}+\frac{\ell_2}{m^2}+\frac{\ell_3(2)}{n^2}
}
\end{aligned} 
\]
The claimed result then holds by noting that all of the constants in the above bound are finite under the present assumptions.
\qed

\subsection{Proof of \cref{prop:subgradient}}
\label{proof:prop:subgradient}
   Observe first that 
    \[
        \begin{aligned}
            &\mathbb E_{\mathbb P}\left[ \|L(z+h)(m_{\mu}-\mathbb E_{\mathbb P}[m_{\mu}])+\mathbb E_{\mathbb P}[m_{\nu}]-m_{\nu}\|^2- \|L(z)(m_{\mu}-\mathbb E_{\mathbb P}[m_{\mu}])+\mathbb E_{\mathbb P}[m_{\nu}]-m_{\nu}\|^2  \right]
        \\
        &=\mathbb E_{\mathbb P}\left[ 2(m_{\mu}-\mathbb E_{\mathbb P}[m_{\mu}])^{\intercal}L(h)^{\intercal}(L(z)(m_{\mu}-\mathbb E_{\mathbb P}[m_{\mu}])+\mathbb E_{{\mathbb P}}[m_{\nu}]-m_{\nu}) +\|L(h)(m_{\mu}-\mathbb E_{\mathbb P}[m_{\mu}])\|^2   \right] 
\\
&=2\tr\left( L(h)^{\intercal}\mathbb E_{\mathbb P}\left[(L(z)(m_{\mu}-\mathbb E_{\mathbb P}[m_{\mu}])+\mathbb E_{\mathbb P}[m_{\nu}]-m_{\nu})(m_{\mu}-\mathbb E_{\mathbb P}[m_{\mu}])^{\intercal}\right]\right) +\mathbb E_{\mathbb P}[\|L(h)(m_{\mu}-\mathbb E_{\mathbb P}[m_{\mu}])\|^2]    
\\
&=2h^{\intercal}L^{\ast}\left(\mathbb E_{\mathbb P}\left[(L(z)(m_{\mu}-\mathbb E_{\mathbb P}[m_{\mu}])+\mathbb E_{\mathbb P}[m_{\nu}]-m_{\nu})(m_{\mu}-\mathbb E_{\mathbb P}[m_{\mu}])^{\intercal}\right]\right) +\mathbb E_{\mathbb P}[\|L(h)(m_{\mu}-\mathbb E_{\mathbb P}[m_{\mu}])\|^2],
\end{aligned} 
    \]
    where $L^{\ast}$ is the adjoint of $L$, defined by the property that 
    \[
        \tr(L(z)^{\intercal} W) = \sum_{i=1}^T\sum_{j=1}^{dT} L(z)_{ij}W_{ij} =  z^{\intercal} L^{\ast}(W) ,    
\]
that is, $L^{\ast}(W)$ extracts the (block) lower triangle of $W$ and stacks it into a vector.
Conclude that the gradient of $z\mapsto \mathbb E_{\mathbb P}[\|L(z)(m_{\mu}-\mathbb E_{\mathbb P}[m_{\mu}])+\mathbb E_{\mathbb P}[m_{\nu}]-m_{\nu}\|^2]$ is 
\[
    z\mapsto 2L^{\ast}\left(\mathbb E_{\mathbb P}\left[(L(z)(m_{\mu}-\mathbb E_{\mathbb P}[m_{\mu}])+\mathbb E_{\mathbb P}[m_{\nu}]-m_{\nu})(m_{\mu}-\mathbb E_{\mathbb P}[m_{\mu}])^{\intercal}\right]\right).
\]
Similarly, 
\[
    \begin{aligned}
        &\mathbb E_{\mathbb P}\left[\tr( L(z+h)\Sigma_{\mu}L(z+h)^{\intercal})- \tr(L(z)\Sigma_{\mu}L(z)^{\intercal})\right]
    \\
    &= \mathbb E_{\mathbb P}[\tr( L(h)\Sigma_{\mu}L(z)^{\intercal})] +\mathbb E_{\mathbb P}[ \tr( L(z)\Sigma_{\mu}L(h)^{\intercal})] + \mathbb E_{\mathbb P}[\tr( L(h)\Sigma_{\mu}L(h)^{\intercal})]
    \\
&= \tr( (L(z)\mathbb E_{\mathbb P}[\Sigma_{\mu}])^{\intercal}L(h)) + \tr(L(h)^{\intercal} L(z)\mathbb E_{\mathbb P}[\Sigma_{\mu}]) + \tr( L(h)\mathbb E_{\mathbb P}[\Sigma_{\mu}]L(h)^{\intercal})
    \end{aligned}
\]
so that the gradient of $z\mapsto \mathbb E_{\mathbb P}[\tr(\Lambda_{\mu}(L(z),\rho))]$ is $2L^{\ast}\left(L(z)\mathbb E_{\mathbb P}[\Sigma_{\mu}]\right)$. Altogether, this shows that 
\[
    \nabla \left( \sum_{i=1}^N\beta_i H_i(z)\right) = \sum_{i=1}^N  \beta_i\nabla H_i(z), 
\]
where $H_i$ and $\nabla H_i$ are as defined in the statement of the proposition.

Fixing a pair $(\mu,\nu)$ it remains to differentiate the function 
\[
    F^{(\mu,\nu)}_t:z\mapsto \left(\mathcal K\left( L(z)\Sigma_{\mu}L(z)^{\intercal} +\rho\Id  \right)^{\intercal}\mathcal K(\Sigma_{\nu}+\rho\Id)\right)_{tt}. 
\]
By \cref{prop:derivativeLipschitz}, for any positive definite matrix $\Sigma$ and any symmetric matrix $H$, 
\begin{equation}
    \label{eq:derivativeCholeskyProof}
    \mathcal{D}\K(\Sigma)[H]= \K(\Sigma)\L(\K(\Sigma)^{-1}H (\K(\Sigma)^{\intercal})^{-1}).
\end{equation}
Consequently, the following expansion holds 
\[
    \begin{aligned}
        &\mathcal K(L(z+th)\Sigma_{\mu}L(z+th)^{\intercal}+\rho\Id)
        \\
        &=  \mathcal K(L(z)\Sigma_{\mu}L(z)^{\intercal} + t\left(L(h)\Sigma_{\mu}L(z)^{\intercal}+L(z)\Sigma_{\mu}L(h)^{\intercal}\right)+t^2L(h)\Sigma_{\mu}L(h)^{\intercal}  +\rho\Id) 
        \\
        &=  \mathcal K(\Lambda_{\mu}(L(z),\rho)) + t\mathcal{D}\K(\Lambda_{\mu}(L(z),\rho))[L(h)\Sigma_{\mu}L(z)^{\intercal}+L(z)\Sigma_{\mu}L(h)^{\intercal}] + o(t).
    \end{aligned}
\]
Throughout, we set  $M\coloneqq L(h)\Sigma_{\mu}L(z)^{\intercal}+L(z)\Sigma_{\mu}L(h)^{\intercal}$ which is symmetric. As  
\[
    \begin{aligned}
        F_t^{(\mu,\nu)}(z)=\tr\Big(\mathcal K\left( L(z)\Sigma_{\mu}L(z)^{\intercal} +\rho\Id  \right)^{\intercal}\mathcal K(\Sigma_{\nu}+\rho\Id)e_te_t^{\intercal}  \Big),
\end{aligned}
\]
it holds that the directional derivative of $F_t^{(\mu,\nu)}$ at $z$ in the direction $h$ is  
\begin{equation}
    \label{eq:directionalDerivativeF}
    \begin{aligned}
        \mathcal D(F_t^{(\mu,\nu)})(z)[h]&= \tr\Big(\mathcal{D}\K(\Lambda_{\mu}(L(z),\rho))[M]^{\intercal}\mathcal K(\Sigma_{\nu}+\rho\Id)e_te_t^{\intercal}  \Big)
        \\
        &= \tr\Big(M^{\intercal} \mathcal{D}\K(\Lambda_{\mu}(L(z),\rho))^{\ast}(\mathcal K(\Sigma_{\nu}+\rho\Id)e_te_t^{\intercal})  \Big). 
    \end{aligned}
\end{equation}
It remains, therefore, to compute the adjoint of the derivative operator. Recalling \eqref{eq:derivativeCholeskyProof}, for any $T\times T$ matrices $C$, $\Sigma$, and $H$, where $\Sigma$ is positive definite and $H$ is symmetric,  
\[
    \begin{aligned}
        &\tr\left( C^{\intercal}\mathcal D \mathcal K(\Sigma)[H] \right)
        \\
        &=\tr\left( C^{\intercal}\K(\Sigma)\L(\K(\Sigma)^{-1}H (\K(\Sigma)^{\intercal})^{-1}) \right)
        \\
        &= \tr\left( (\L^{\ast} (\K(\Sigma)^{\intercal} C))^{\intercal}\K(\Sigma)^{-1}H (\K(\Sigma)^{\intercal})^{-1} \right)
        \\
        &= \tr\left( ((\K(\Sigma)^{\intercal})^{-1}\L^{\ast} (\K(\Sigma)^{\intercal} C)\K(\Sigma)^{-1})^{\intercal}H  \right),
    \end{aligned}
\]
the adjoint of $\mathcal L$ can be computed as 
\[
    \tr(B^{\intercal}\mathcal L(A))= \sum_{i,j=1}^{T} B_{ij} (\mathcal L(A))_{ij} =  \sum_{\substack{i,j=1\\i>j}}^{T} B_{ij} A_{ij} + \frac 12 \sum_{\substack{i,j=1\\i=j}}^{T} B_{ij} A_{ij}= \tr(\mathcal L(B)^{\intercal}A), 
\]
that is, $\mathcal L$ is self-adjoint. Note that since the domain of $\mathcal D\mathcal K(\Sigma)$ is the space of symmetric matrices, the codomain of its adjoint must consist of symmetric matrices. Notably, for any $D\in\mathbb R^{T\times T}$, $\tr(D^{\intercal}H)=\sum_{i,j=1}^T D_{ij}H_{ij} = \frac 12 \sum_{i,j=1}^T\left( D_{ij}H_{ij} + D_{ji}H_{ij} \right)=\tr(\mathrm{sym}(D)^{\intercal}H)$ where $\mathrm{sym}(D)=\frac 12(D+D^{\intercal})$ is a symmetrized matrix whose Frobenius
product with any symmetric matrix agrees with that of $D$ itself. Therefore, 
\[
    \mathcal D\mathcal K(\Sigma)^{\ast}(C)= \mathrm{sym}((\K(\Sigma)^{\intercal})^{-1}\L(\K(\Sigma)^{\intercal} C)\K(\Sigma)^{-1}), 
\]
but we can neglect the symmetrization operation when taking the inner product with a symmetric matrix. Applying this fact in \eqref{eq:directionalDerivativeF} yields that  
\[
    \begin{aligned}
        &\mathcal D(F_t^{(\mu,\nu)})(z)[h]
\\
&= \tr\Big(M^{\intercal} 
(\K(\Lambda_{\mu}(L(z),\rho))^{\intercal})^{-1}\L(\K(\Lambda_{\mu}(L(z),\rho))^{\intercal} (\mathcal K(\Sigma_{\nu}+\rho\Id)e_te_t^{\intercal}))\K(\Lambda_{\mu}(L(z),\rho))^{-1}\Big)
\end{aligned}
\]
since $M$ is symmetric. Conclude that  
\[
    \begin{aligned}
        &\nabla F^{(\mu,\nu)}_t(z)
        \\
        &=  L^{\ast}((\mathcal K(\Lambda_{\mu}(L(z),\rho))^{\intercal})^{-1}\mathcal L(\mathcal K(\Lambda_{\mu}(L(z),\rho))^{\intercal}(\mathcal K(\Sigma_{\nu}+\rho\Id)e_te_t^{\intercal}))\mathcal K(\Lambda_{\mu}(L(z),\rho))^{-1}L(z)\Sigma_{\mu})
        \\
        &+L^{\ast}\left(((\mathcal K(\Lambda_{\mu}(L(z),\rho))^{\intercal})^{-1}\mathcal L(\mathcal K(\Lambda_{\mu}(L(z),\rho))^{\intercal}(\mathcal K(\Sigma_{\nu}+\rho\Id)e_te_t^{\intercal}))\mathcal K(\Lambda_{\mu}(L(z),\rho))^{-1})^{\intercal} L(z)\Sigma_{\mu} \right).
    \end{aligned}
    \]
    Note that $|\cdot|$ is regular in the sense of Definition 2.3.4 in \cite{clarke1990optimization} since it is convex (see Proposition 2.3.6 in \citet{clarke1990optimization}) and $F^{(\mu,\nu)}_t$ is continuously differentiable, hence strictly differentiable by the Corollary on p. 32 of \citet{clarke1990optimization}, so that the composition $G^{(\mu,\nu)}_t=|\cdot|\circ F^{(\mu,\nu)}_t$ admits the Clarke subdifferential 
\[
    \partial G^{(\mu,\nu)}_t(z)=\left\{ \zeta_t\nabla F^{(\mu,\nu)}_t(z):\zeta_t \in \mathrm{sign}(F^{(\mu,\nu)}_t(z))  \right\},
\]
and $G^{(\mu,\nu)}_t$ is also regular as follows from the chain rule in Theorem 2.3.10 of
    \cite{clarke1990optimization}. Since each $G_t$ is regular  the subdifferential sum rule \cite[Corollary 3, p. 40]{clarke1990optimization} applies: 
    \[
        \partial\left(
\sum_{t=1}^{T}
\left|
\bigl(
    \K(\Lambda_{\mu}(L(\cdot),\rho))^{\intercal}\K(\Lambda_{\nu}(\rho))
\bigr)_{tt}
\right|\right)(z) = \left\{ \sum_{t=1}^T\zeta_t\nabla F^{(\mu,\nu)}_t(z):\zeta_t \in \mathrm{sign}(F_t^{(\mu,\nu)}(z))  \right\}.
\]
 Since $\mathbb P$ is supported on a finite number of atoms, $(\mu_i,\nu_i)_{i=1}^N$, the same sum rule asserts that 
\[
    \partial \mathbb E_{\mathbb P}\left[\sum_{t=1}^{T}
\left|
\bigl(
    \K(\Lambda_{\mu}(L(\cdot),\rho))^{\intercal}\K(\Lambda_{\nu}(\rho))
\bigr)_{tt}
\right|  \right](z) = \left\{ \sum_{i=1}^N\beta_i\sum_{t=1}^T\zeta_t^i\nabla F^{(\mu_i,\nu_i)}_t(z):\zeta_t^i \in \mathrm{sign}(F_t^{(\mu_i,\nu_i)}(z))  \right\}.
\]
The claimed formula for the subdifferential of $ \Xi_{\mathbb P}^{\rho}(z)$ then follows by applying the sum rule in  Corollary 2 on p. 39 of \cite{clarke1990optimization}, noting that $H_i$ is smooth.   
\qed

\subsection{Proof of \cref{prop:core-algorithm}}
\label{proof:prop:core-algorithm}
We first prove a simple adaptation of the descent lemma \cite[Lemma 1.2.3]{nesterov2018lectures}. Suppose that $f:\mathbb R^d\to\mathbb \mathbb R$ is continuously differentiable with Lipschitz continuous gradient  on the line connecting $x,y\in\mathbb R^d$, $[x,y]\coloneqq \left\{ tx+(1-t)y:t\in[0,1]  \right\}$. Then, letting $L_f(x,y)$ denote the Lipschitz constant of $\nabla f$ on $[x,y]$,  the mean value theorem asserts that
    \[
        \begin{aligned}
        |f(y)-f(x)-\nabla f(x)^{\intercal}(y-x)|&= \left|\int_0^1 \nabla f(x+t(y-x))^{\intercal}(y-x)dt - \nabla f(x)^{\intercal}(y-x)\right|
        \\
            &\leq \int_0^1 \|\nabla f(x+t(y-x))- \nabla f(x)\|\|y-x\|dt
        \\
        &\leq \frac{1}{2}L_f(x,y)\|x-y\|^2
        \end{aligned} 
    \]

    Using this version of the descent lemma and recalling that 
    \[
        g_k = \sum_{i=1}^N\beta_i\left(-2\sum_{t=1}^T\zeta_{i,t,k}\nabla F_{i,t}(z_k)  + \nabla H_{i}(z_k)  \right)\text{ for some choice of }\zeta_{i,t,k} \in \mathrm{sign}(F_{i,t}(z_k)), 
    \]    
    we have that
    \[
    \begin{aligned}
        &\Xi_{\mathbb P}^{\rho}(z_k-\alpha g_k)\\
        &=  \sum_{i=1}^N\beta_i H_i(z_k-\alpha g_k) -2\sum_{i=1}^N\beta_i\sum_{t=1}^T|F_{i,t}(z_k-\alpha g_k)|
        \\
        &\leq \sum_{i=1}^N\beta_i H_i(z_k-\alpha g_k) -2\sum_{i=1}^N\beta_i\sum_{t=1}^T\zeta_{i,t,k}F_{i,t}(z_k-\alpha g_k)        
        \\
        &\leq \sum_{i=1}^N\beta_i \left(H_i(z_k) - \alpha \nabla H_i(z_k)^{\intercal} g_k +\alpha^2\frac{L_{H_i}(z_k,z_{k}-\alpha g_k)}{2}\|g_k\|^2  \right)
        \\
        &+\sum_{i=1}^N\beta_i\sum_{t=1}^T\left(-2\zeta_{i,t,k}F_{i,t}(z_k)+2\zeta_{i,t,k} \alpha \nabla F_{i,t}(z_k)^{\intercal} g_k +|\zeta_{i,t,k}|\alpha^2{L_{F_{i,t}}(z_k,z_{k}-\alpha g_k)}\|g_k\|^2 \right)
        \\
    &\leq \Xi_{\mathbb P}^{\rho}(z_k)+\alpha\left(\frac{\alpha\left(\sum_{i=1}^N\beta_i\left(L_{H_i}(z_k,z_{k}-\alpha g_k)+  2\sum_{t=1}^T L_{F_{i,t}}(z_k,z_{k}-\alpha g_k) \right)  \right)}{2}-1  \right)\|g_k\|^2 
\end{aligned}
\]
noting that, since $H_i$ and $F_{i,t}$ are smooth, their gradients are Lipschitz continuous on any compact set with constants $L_{H_i}$ and $L_{F_{i,t}}$. It follows that, once 
\[
    \alpha'\leq (1-c)\left(\frac{2}{\sum_{i=1}^N\beta_i\left(L_{H_i}(z_k,z_{k}-\alpha' g_k)+  2\sum_{t=1}^T L_{F_{i,t}}(z_k,z_{k}-\alpha' g_k) \right) }  \right), 
\]
$\Xi_{\mathbb P}^{\rho}(z_k-\alpha' g_k)\leq \Xi_{\mathbb P}^{\rho}(z_k) -\alpha' c\|g_k\|^2$ so that the sufficient decrease condition in Armijo's stepsize rule is met for this choice of $\alpha'$.  We now show that such an $\alpha'$ is eventually met, i.e., $\alpha'> 0$.

If $\alpha^{(0)}$ is the first value of $\alpha$ in the while loop for which $\|z_k-\alpha g_k\|\leq R_{\max}$ and we let $\alpha^{(r)}=\alpha^{(0)}/2^r$ (the value of $\alpha$ at the $r$-th iteration of the while loop) it holds that $[z_k,z_k-\alpha^{(r)}g_k]\subset
[z_k,z_k-\alpha^{(0)}g_k]$ so that the relevant Lipschitz constants on $[z_k,z_k-\alpha^{(0)}g_k]$  always dominate those on $[z_k,z_k-\alpha^{(r)}g_k]$. Finally, since $\|z_k\|, \|z_k-\alpha g_k\|\leq R_{\max}$ by construction, we may bound the sums of Lipschitz constants by one finite global constant $L_{\max}$ which holds for every choice of $k$. This implies that the upper bound on $\alpha'$ never degenerates to $0$.

We now establish that such an $\alpha^{(0)}$ exists at each iteration. Starting from $z_1$, we recall from \eqref{eq:coercivity} that, for each $z\in\mathbb R^{dT(T+1)/2}$, 
\[
    \begin{aligned}
    &R^{\rho}_{\mathbb P}(L(z),b^{*}_{\mathbb P}(L(z)))
        \\
        & \geq \frac{1}{2}\tr(L(z) \cov_{\P}(m_{\mu})L(z)^{\intercal})- \tr(\cov_{\P}(m_{\nu}))+\E_{\P}\Bigl[\frac{1}{2}\tr(L(z) \Sigma_{\mu} L(z)^{\intercal}+\rho\Id) -\tr(\Sigma_{\nu}+\rho\Id)\Bigr]         \\
        & \geq \frac{1}{2}\|L(z)\|_{\mathrm{F}}^2\lambda_{\min}(\Gamma_{\mu})-\tr(\Gamma_{\nu})-\frac 12\tr(\rho\Id)
        \\
        &= \frac{1}{2}\|z\|^2\lambda_{\min}(\Gamma_{\mu})-\tr(\Gamma_{\nu})-\frac 12\tr(\rho\Id)
    \end{aligned}
\]
whereby 
\begin{equation}
    \label{eq:boundz1}
    \|z_1\|\leq \sqrt{\frac{2 \Xi_{\mathbb P}^{\rho}(z_1)+2\tr(\Gamma_{\nu})+\tr(\rho\Id)}{\lambda_{\min}(\Gamma_{\mu})}}< \sqrt{\frac{2 \Xi_{\mathbb P}^{\rho}(z_1)+2\tr(\Gamma_{\nu})+\tr(\rho\Id)}{\lambda_{\min}(\Gamma_{\mu})}}+1\eqqcolon R_{\max}.
\end{equation}
We now show that the norm of any $g_k$ is bounded by an absolute constant provided that $z_k$ is an element of the ball of radius ${R_{\max}}$. In effect, if $z,z'$ are elements of the ball of radius ${R_{\max}}$, 
\[
    \begin{aligned}
    \left|\Xi_{\mathbb P}^{\rho}(z)-\Xi_{\mathbb P}^{\rho}(z')\right|&\leq\sum_{i=1}^N\beta_i |H_i(z)-H_i(z')| +\sum_{i=1}^N\beta_i\sum_{t=1}^T2||F_{i,t}(z')|-|F_{i,t}(z)||
    \\
    &\leq  \sum_{i=1}^N\beta_i |H_i(z)-H_i(z')| +\sum_{i=1}^N\beta_i\sum_{t=1}^T2|F_{i,t}(z')-F_{i,t}(z)| 
\leq S\|z-z'\|,
\end{aligned}
\]
where $S<\infty$ is derived from the fact that $H_i,F_{i,t}$ are smooth, hence Lipschitz continuous on that ball. Applying Proposition 2.1.2 in \cite{clarke1990optimization}, we obtain that $\|g_1\|\leq S$. From \eqref{eq:boundz1} 
\[
    \|z_1-\alpha g_1\|\leq \|z_1\|+\alpha S<{R_{\max}}\text{ once } 0<\alpha S<1  
\]
From the above deliberations, the sufficient decrease condition is eventually met and  
\[
    \Xi_{\mathbb P}^{\rho}(z_2)\leq \Xi_{\mathbb P}^{\rho}(z_1)-\alpha c\|g_1\|^2 <  \Xi_{\mathbb P}^{\rho}(z_1)  
\]
where the inequality is strict unless $\|g_1\|=0$, but in that case the algorithm terminates early. Thus, if we progress to the second iteration, 
\[
    \|z_2\| \leq \sqrt{\frac{2 \Xi_{\mathbb P}^{\rho}(z_2)+2\tr(\Gamma_{\nu})+\tr(\rho\Id)}{\lambda_{\min}(\Gamma_{\mu})}}<\sqrt{\frac{2 \Xi_{\mathbb P}^{\rho}(z_1)+2\tr(\Gamma_{\nu})+\tr(\rho\Id)}{\lambda_{\min}(\Gamma_{\mu})}} = R_{\max}-1,
\]
where we have used the estimate \eqref{eq:boundz1} with $z_2$ in place of $z_1$.
It follows by induction that $\|z_k\|<R_{\max}-1$ for each $k>1$ and that there always exists some $\alpha>0$ sufficiently small that $\|z_k-\alpha g_k\|<R_{\max}$.

Conclude by noting that, if $\alpha_k$ denotes the stepsize taken at each iteration, and $M$ complete iterations of the for loop are complete, 
\[
    c \sum_{k=1}^M \alpha_k\|g_k\|^2 \leq \Xi^{\rho}_{{\mathbb P}}(z_1) - \Xi^{\rho}_{{\mathbb P}}(z_{M+1}) \leq \Xi^{\rho}_{{\mathbb P}}(z_1) - \min_{\mathbb R^{dT(T+1)/2}}\Xi^{\rho}_{{\mathbb P}}. 
\]
Furthermore, $\alpha_k$ can be bounded below by noting that, from the previous deliberations, as soon as $\alpha\leq \min\{\frac{2(1-c)}{L_{\max}},\frac{1}{S}\}$ $\|z_k-\alpha g_k\|<R_{\max}$ and the sufficient decrease condition is met.  Moreover, since we initialize at $\alpha =1$,  $\alpha_k\geq \min\{1,\frac{1-c}{L_{\max}},\frac{1}{2S}\}$, whereby 
\[
    \min_{k=1}^M\|g_k\|^2 \leq \frac{1}{c\min\{1,\frac{1-c}{L_{\max}},\frac{1}{2S}\} }\frac{\Xi^{\rho}_{{\mathbb P}}(z_1) - \min_{\mathbb R^{dT(T+1)/2}}\Xi^{\rho}_{{\mathbb P}}}{M}.
\]
\qed 

\subsection{Proof of \cref{cor:panel-least-squares}}
\label{proof:panel-least-squares}

    When $\rho>0$, the claimed formula for the risk follows directly from the definition noting that $c_{\rho}(0,0)=0$. The specific expression when $B_k=\Id_T\otimes e_k^{\intercal}$ follows by noting that 
    \[
    \sum_{k=1}^p\theta_k (\Id_T\otimes e_k^{\intercal})m_{\mu_i} =\left(  \Id_T\otimes \left(\sum_{k=1}^p\theta_ke_k^{\intercal}\right)\right)m_{\mu_i} =\left( \Id_T\otimes \theta^{\intercal}\right) m_{\mu_i}, 
    \]
    so that the claimed expression follows by noting that 
    \[
\Id_T\otimes \theta^{\intercal}=\begin{pmatrix} \theta^{\intercal} & \bm 0^{\intercal} &\cdots &\bm 0^{\intercal}
\\
\bm 0^{\intercal} & \theta^{\intercal} &\cdots &\bm 0^{\intercal}
\\
\vdots&\vdots &\ddots&\vdots
\\
\bm 0^{\intercal} & \bm 0^{\intercal} &\cdots &\bm \theta^{\intercal}
\end{pmatrix}\in\mathbb R^{T\times dT}.
    \]
 For the convergence result, for any $i\in\{1,\dots, N\}$, 
 \[
    \mathcal W_2(\mu_i^{\varepsilon},\delta_{m_{\mu_i}})^2 = \int \| x-m_{\mu_i}\|^2 d\mu_i^{\varepsilon}\to 0, 
 \]
 so that $m_{\mu_i}^{\varepsilon}\to m_{\mu_i}$ and $\Sigma_{\mu_i^{\varepsilon}}\to 0$ and, by symmetry, $m_{\nu_i}^{\varepsilon}\to m_{\nu_i}$ and $\Sigma_{\nu_i^{\varepsilon}}\to 0$ so that $c_{\rho}(A_{\theta}\Sigma_{\mu_i^{\varepsilon}}A_{\theta}^{\intercal},\Sigma_{\nu_i^{\varepsilon}})\to 0$ uniformly in the choice of $\theta$ varying in any compact subset of $\mathbb R^p$ (recalling \cref{prop:derivativeLipschitz}). Similarly, 
 $
        \|A_{\theta}m_{\mu_i^{\varepsilon}}+a_i\mathbbm 1 +\lambda-m_{\nu_i^{\varepsilon}}\|^2\to \|A_{\theta}m_{\mu_i}+a_i\mathbbm 1 +\lambda-m_{\nu_i}\|^2
 $ uniformly on compact sets. With this, if $(\theta^0,\bm a^0,\lambda^0)$ is an accumulation point of the sequence $(\theta^{\varepsilon},\bm a^{\varepsilon},\lambda^{\varepsilon})_{\varepsilon>0}$, there is a subsequence $\varepsilon'$ along which $(\theta^{\varepsilon'},\bm a^{\varepsilon'},\lambda^{\varepsilon'})\to (\theta^{0},\bm a^{0},\lambda^{0})$ and   
\[
 R^{\rho,\mathrm{FE}}_{\mathbb Q^{\varepsilon'}}(\theta,\bm a,\lambda)\geq 
    R^{\rho,\mathrm{FE}}_{\mathbb Q^{\varepsilon'}}(\theta^{\varepsilon'},\bm a^{\varepsilon'},\lambda^{\varepsilon'})\text{ for any $(\theta,\bm a,\lambda)\in\mathbb R^p\times \mathbb R^N\times \mathbbm 1^{\perp}$}.   
\]
Taking limits on both sides we see that $R_{\mathbb Q}^{\rho,\mathrm{FE}} (\theta,\bm a,\lambda)\geq R_{\mathbb Q}^{\rho,\mathrm{FE}} (\theta^0,\bm a^0,\lambda^0)$ for any $(\theta,\bm a,\lambda)\in\mathbb R^p\times \mathbb R^N\times \mathbbm 1^{\perp}$ so that $(\theta^0,\bm a^0,\lambda^0)$ minimizes $R_{\mathbb Q}^{\rho,\mathrm{FE}}$ over $\mathbb R^p\times \mathbb R^N\times \mathbbm 1^{\perp}$.

When $\rho=0$, the claimed formulas follow from the fact that the independent coupling is the only bicausal coupling between Dirac masses. As for the convergence result, the proof follows from the same logic as the proof of \cref{prop:dirac-laws} and is omitted for brevity.  

\qed

\subsection{Proof of \cref{cor:panel-fixed-effects}}
\label{proof:panel-fixed-effects}

We begin by solving the minimization problem 
\[
   \widetilde g_{A_{\theta},\lambda}(\mu,\nu) = \inf_{a\in\mathbb R} g_{A_{\theta},a\mathbbm 1+\lambda}(\mu,\nu) = \inf_{a\in\mathbb R}   \{ \|A_{\theta}m_{\mu}+a\mathbbm 1+\lambda-m_{\nu}\|^2+c_{\rho}(A_{\theta}\Sigma_{\mu}A_{\theta}^{\intercal},\Sigma_{\nu})\}
\]
where $\theta\in\mathbb R^p$, $\lambda \in\mathbbm 1^{\perp}$, and $(\mu,\nu)$ is a fixed law pair. The optimization problem is strongly convex and smooth in $a$ so that its unique minimizer is the unique $0$ of the derivative of the objective: 
\[
    2\mathbbm 1^{\intercal}(A_{\theta}m_{\mu}+a\mathbbm 1+\lambda-m_{\nu}) =0.
\]
Since $\lambda^{\intercal}\mathbbm 1=0$, the unique minimizer is given by 
\[
    a^{*}= T^{-1}\mathbbm 1^{\intercal}(m_{\nu}-A_{\theta}m_{\mu}).
\]
It follows that 
\[
\begin{aligned}
\widetilde g_{A_{\theta},\lambda}(\mu,\nu) &= g_{A_{\theta},\lambda}(\mu,\nu) +2a^{*}\mathbbm 1^{\intercal}(A_{\theta}m_{\mu}+\lambda-m_{\nu}) + (a^{*})^2T
\\
&=g_{A_{\theta},\lambda}(\mu,\nu) -T^{-1}\left(\mathbbm 1^{\intercal}(m_{\nu}-A_{\theta}m_{\mu})\right)^2.
\end{aligned}
\]
\newline
For the second claim, we now solve 
$
    \inf_{\lambda\in\mathbbm 1^{\perp}}  \mathbb E_{\mathbb Q}[\widetilde g_{A_{\theta},\lambda}(\mu,\nu)].
$ From the above decomposition and the integrability assumptions, it suffices to minimize $\mathbb E_{\mathbb Q}[\|A_{\theta}m_{\mu}+\lambda-m_{\nu}\|^2]$ over $\mathbbm 1^{\perp}$.
Note that 
\[
\mathbb E_{\mathbb Q}[\|A_{\theta}m_{\mu}+\lambda-m_{\nu}\|^2] = \mathbb E_{\mathbb Q}[\|A_{\theta}m_{\mu}-m_{\nu} - \mathbb E_{\mathbb Q}[A_{\theta}m_{\mu}-m_{\nu}]\|^2+\|\lambda +\mathbb E_{\mathbb Q}[A_{\theta}m_{\mu}-m_{\nu}]\|^2], 
\]
since the cross term vanishes. The minimizer of the rightmost term over $\mathbbm 1^{\perp}$ is simply the orthogonal projection of $-\mathbb E_{\mathbb Q}[A_{\theta}m_{\mu}-m_{\nu}]$ onto $\mathbbm 1^{\perp}$, i.e., 
\[
\lambda^* = -\mathbb E_{\mathbb Q}[A_{\theta}m_{\mu}-m_{\nu}] + T^{-1} \mathbb E_{\mathbb Q}[A_{\theta}m_{\mu}-m_{\nu}]^{\intercal}\mathbbm 1 \mathbbm 1 = (\Id-T^{-1}\mathbbm 1\mathbbm 1^{\intercal})\mathbb E_{\mathbb Q}[m_{\nu}-A_{\theta}m_{\mu}],
\]
as claimed. Conclude that 
\[
\begin{aligned}
    \inf_{\lambda\in\mathbbm 1^{\perp}}  \mathbb E_{\mathbb Q}[\widetilde g_{A_{\theta},\lambda}(\mu,\nu)] &=\mathbb E_{\mathbb Q}[ g_{A_{\theta},\lambda^*}(\mu,\nu) -T^{-1}\left(\mathbbm 1^{\intercal}(m_{\nu}-A_{\theta}m_{\mu})\right)^2] 
    \\
    &=\mathbb E_{\mathbb Q}[ g_{A_{\theta},0}(\mu,\nu) +2\mathbb E_{\mathbb Q}[A_{\theta}m_{\mu}-m_{\nu}]^{\intercal}\lambda^*+\|\lambda^*\|^2 -T^{-1}\left(\mathbbm 1^{\intercal}(m_{\nu}-A_{\theta}m_{\mu})\right)^2].
\end{aligned}
\]
Since $(\Id-T^{-1}\mathbbm 1\mathbbm 1^{\intercal})$ is an orthogonal projection, it is idempotent so that we arrive at the desired formula
\[
   \inf_{\lambda\in\mathbbm 1^{\perp}}  \mathbb E_{\mathbb Q}[\widetilde g_{A_{\theta},\lambda}(\mu,\nu)] =\mathbb E_{\mathbb Q}[ g_{A_{\theta},0}(\mu,\nu) -\|\lambda^*\|^2 -T^{-1}\left(\mathbbm 1^{\intercal}(m_{\nu}-A_{\theta}m_{\mu})\right)^2].
\]
\qed

\subsection{Proof of Proposition~\ref{cor:panel-existence}}
\label{proof:panel-existence}

Leveraging the representation from \eqref{eq:panel-residual-risk}, we have that 
\[
\begin{aligned}
\Xi_{\mathbb Q}^{\rho,\mathrm{FE}}(\theta)
 &=\mathbb E_{\mathbb Q}\left[
   \|(\Id-T^{-1}\mathbbm 1\mathbbm 1^{\intercal})((A_{\theta}m_{\mu}-m_{\nu})-\mathbb E_{\mathbb Q}[(A_{\theta}m_{\mu}-m_{\nu})])\|^2 
   +c_\rho(A_\theta\Sigma_\mu A_\theta^\top,\Sigma_\nu)\right]
   \\
   &\geq \frac{1}{2}\mathbb E_{\mathbb Q}\left[ \|(\Id-T^{-1}\mathbbm 1\mathbbm 1^{\intercal})A_{\theta}(m_{\mu}-\mathbb E_{\mathbb Q}[m_{\mu}])\|^2\right] -\mathbb E_{\mathbb Q}\left[ \|(\Id-T^{-1}\mathbbm 1\mathbbm 1^{\intercal})(m_{\nu}-\mathbb E_{\mathbb Q}[m_{\nu}])\|^2\right]
   \\
   &+\mathbb E_{\mathbb Q}\left[c_\rho(A_\theta\Sigma_\mu A_\theta^\top,\Sigma_\nu)\right].
\end{aligned}
\]
Recall from the proof of \cref{lem:minimizerProperties} that 
\[
\mathbb E_{\mathbb Q}\left[c_\rho(A_\theta\Sigma_\mu A_\theta^\top,\Sigma_\nu)\right]\geq 
\frac 12 \E_{\mathbb Q}\Bigl[\tr(A_{\theta} \Sigma_{\mu} A^{\intercal}_{\theta}+\rho\Id)\Bigr] -\tr\left(\E_{\mathbb Q}[ \Sigma_{\nu}+\rho\Id]\right).
\]
Combining the two displayed equations and setting $M_T=(\Id-T^{-1}\mathbbm 1\mathbbm 1^{\intercal})$, we see that 
\[
\Xi_{\mathbb Q}^{\rho,\mathrm{FE}}(\theta) \geq \theta^{\intercal}\Upsilon_{\mathbb Q} \theta + C_{\mathbb Q}(\rho),
\]
where, for $i,j\in\{1,\dots,p\}$,
\[\begin{aligned}
    (\Upsilon_{\mathbb Q})_{ij}
    &=\frac 12 \mathbb E_{\mathbb Q}\left[(m_{\mu}-\mathbb E_{\mathbb Q}[m_{\mu}])^{\intercal}B_j^{\intercal}M_T^{\intercal} M_TB_i(m_{\mu}-\mathbb E_{\mathbb Q}[m_{\mu}]) \right]+\frac 12\mathbb E_{\mathbb Q}[  \tr(B_i\Sigma_{\mu}B_j^{\intercal})],
    \\
    C_{\mathbb Q}(\rho) &= -\mathbb E_{\mathbb Q}[\|M_T(m_{\nu}-\mathbb E_{\mathbb Q}[m_{\nu}])\|^2]-\frac{1}{2}\tr(\rho\Id) -\tr(\mathbb E_{\mathbb Q}[\Sigma_{\nu}]).
\end{aligned}
\]
Indeed, since $A_{\theta}=\sum_{k=1}^p \theta_k B_k$, $\tr(M_TA_{\theta}uv^{\intercal})=\sum_{k=1}^p \theta_k(v^{\intercal}M_TB_ku)$ for compatible vectors $u,v$ and $\tr(M_TA_{\theta}RA_{\theta}^{\intercal})=\tr(M_TA_{\theta}RA_{\theta}^{\intercal}M_T^{\intercal})=\sum_{k=1}^p\sum_{k'=1}^p\theta_k\theta_{k'}\tr(M_TB_k R B_{k'}^{\intercal}M_T^{\intercal})$ for any compatible matrix $R$.

As we assume that  $\beta=\lambda_{\min}(\Upsilon_{\mathbb Q})>0$, we have that 
\[
\Xi_{\mathbb Q}^{\rho,\mathrm{FE}}(\theta) \geq \|\theta\|^2\beta + C_{\mathbb Q}(\rho)
\]
so that $\Xi_{\mathbb Q}^{\rho,\mathrm{FE}}(\theta)$ is coercive. It is easy to see that it is continuous in $\theta$ under the present assumptions so that a minimizer exists. Moreover, using  \eqref{eq:panel-residual-risk} again, it holds that
\[
\begin{aligned}
    \Xi_{\mathbb Q}^{\rho,\mathrm{FE}}(0) &=\mathbb E_{\mathbb Q}[\|M_T(m_{\nu}-\mathbb E_{\mathbb Q}[m_{\nu}])\|^2+c_{\rho}(0,\Sigma_{\nu})]
    \\
    &\leq  \mathbb E_{\mathbb Q}\left[\|m_{\nu}\|^2 +\tr(\rho\Id)+\tr(\Sigma_{\nu}+\rho\Id)\right],
\end{aligned}
\]
where we have used the fact that $\mathbb E_{\mathbb Q}[\|M_T(m_{\nu}-\mathbb E_{\mathbb Q}[m_{\nu}])\|^2]\leq \mathbb E_{\mathbb Q}[\|M_Tm_{\nu}\|^2]\leq \mathbb E_{\mathbb Q}[\|m_{\nu}\|^2]  $ where we have used the fact that $M_T$ is a projection matrix and hence has maximum eigenvalue at most $1$.
Conclude that a minimizer, $\theta^*$ of $\Xi_{\mathbb Q}^{\rho,\mathrm{FE}}$ satisfies 
\[
\|\theta^{*}\|^2\beta + C_{\mathbb Q}(\rho)\leq \Xi_{\mathbb Q}^{\rho,\mathrm{FE}}(0) \leq  \mathbb E_{\mathbb Q}\left[\|m_{\nu}\|^2 +\tr(\rho\Id)+\tr(\Sigma_{\nu}+\rho\Id)\right] 
\]
so that we necessarily have that
\[
\begin{aligned}
    \|\theta^*\|&\leq \sqrt{\frac{\mathbb E_{\mathbb Q}\left[\|m_{\nu}\|^2 +\tr(\rho\Id)+\tr(\Sigma_{\nu}+\rho\Id)\right]-C_{\mathbb Q}(\rho)}{\beta}}
    \\
    &\leq \sqrt{\frac{\mathbb E_{\mathbb Q}\left[2\|m_{\nu}\|^2 +\frac{5}{2}\tr(\rho\Id)+2\tr(\Sigma_{\nu})\right]}{\beta}}.
    \end{aligned}
\]

\iffalse

As for $\lambda^*$, the unique minimizer of  $\mathbb E_{\mathbb Q}[\widetilde{g}_{A_{\theta^{\star}},\lambda}(\mu,\nu)]$ over $\mathbbm 1^{\perp}$,  we have from \cref{cor:panel-fixed-effects} that $\lambda^{*} = \mathbb E_{\mathbb Q}[M_T(m_{\nu}-A_{\theta^{*}} m_{\mu})]$ for some choice of $\theta^*$. Therefore,  
\[
   \|\lambda^{*}\|\leq  \|M_T\mathbb E_{\mathbb Q}[m_{\nu}]\|
  + 
   \|M_T\mathbb E_{\mathbb Q}[A_{\theta^{*}} m_{\mu}]\|\leq \|M_T\mathbb E_{\mathbb Q}[m_{\nu}]\|
  + 
   \|\theta^{*}\|S_{B}\|M_T\mathbb E_{\mathbb Q}[m_{\mu}]\|, 
\]
so that the claimed result follows by applying the previous bound on $\|\theta^{*}\|$. Finally, when $\mathbb Q=\frac 1N\sum_{i=1}^N\delta_{(\mu_i,\nu_i)}$,  \cref{cor:panel-fixed-effects} implies that the $i$-th component of $\bm a^{*}$, $a_i^{*}$ is such that $a_i^{*}=T^{-1}\mathbbm 1^{\intercal}(m_{\nu_i}-A_{\theta^*}m_{\mu_i})$. Thus, 
\[
    \|\bm a^{\star}\|=\sqrt{\sum_{i=1}^N(a_i^{*})^2} \leq \sqrt{\frac{N}{T}}\left( \sqrt{\mathbb E_{\mathbb P}[\|m_{\nu}\|^2]}+S_BM_{\mathbb Q}^{\rho,\mathrm{FE}}\sqrt{\mathbb E_{\mathbb Q}[\|m_{\mu}\|^2]} \right).
\]
\fi
\qed

\subsection{Proof of \cref{thm:empiricalConsistencyPanel}}
\label{proof:empiricalConsistencyPanel}

From \cref{cor:panel-existence}, there is no loss of generality in minimizing $\Xi_{\mathbb P_n}^{\rho,\mathrm{FE}}$ over the ball of radius $\sqrt{M_{\mathbb P_n}^{\rho,\mathrm{FE}}}$ in $\mathbb R^p$.  As before, the law of large numbers implies that $M_{\mathbb P_n}^{\rho,\mathrm{FE}}\to M_{\mathbb P}^{\rho,\mathrm{FE}}$ almost surely with the understanding that $M_{\mathbb P_n}^{\rho,\mathrm{FE}}=+\infty$ if its denominator is $0$. Therefore once $n$ is sufficiently large, all minimizers of $\Xi_{\mathbb P_n}^{\rho,\mathrm{FE}}$ lie in the ball of radius $2\sqrt{M_{\mathbb P}^{\rho,\mathrm{FE}}}$ in $\mathbb R^p$ with probability one.   Recall that 
\[
\Xi_{\mathbb Q}^{\rho,\mathrm{FE}}(\theta) = \mathbb E_{\mathbb Q}[g_{A_{\theta},0}(\mu,\nu)-T^{-1}(\mathbbm 1^{\intercal}(m_{\nu}-A_{\theta}m_{\mu}))^2] -\|\mathbb E_{\mathbb Q}[(\Id-T^{-1}\mathbbm 1\mathbbm 1^{\intercal})(m_{\nu}-A_{\theta}m_{\mu})]\|^2
\]
for any joint law $\mathbb Q$.
We now show that $\Xi_{\mathbb Q}^{\rho,\mathrm{FE}}$ is Lipschitz continuous on the ball of radius $2\sqrt{M_{\mathbb P}^{\rho,\mathrm{FE}}}$ with a constant that depends on $\mathbb Q$. To this end, set $M_T=\Id-T^{-1}\mathbbm 1\mathbbm 1^{\intercal}$ and observe that, for each $\theta,\theta'$ with norm at most $2\sqrt{M_{\mathbb P}^{\rho,\mathrm{FE}}}$, 
\[
\begin{aligned}
   &\left|\|\mathbb E_{\mathbb Q}[M_T(m_{\nu}-A_{\theta}m_{\mu})]\|^2-\|\mathbb E_{\mathbb Q}[M_T(m_{\nu}-A_{\theta'}m_{\mu})]\|^2\right|
   \\
   &\leq \|\mathbb E_{\mathbb Q}[M_T(A_{\theta'}m_{\mu}-A_{\theta}m_{\mu})]\| 
   \left|\|\mathbb E_{\mathbb Q}[M_T(m_{\nu}-A_{\theta}m_{\mu})]\|+\|\mathbb E_{\mathbb Q}[M_T(m_{\nu}-A_{\theta'}m_{\mu})]\|\right| 
   \\
    &\leq \|\theta-\theta'\|S_B\|\mathbb E_{\mathbb Q}[m_{\mu}]\|\times 2\sup_{\|\theta\|\leq 2\sqrt{M_{\mathbb P}^{\rho,\mathrm{FE}}}} 
   \|\mathbb E_{\mathbb Q}[M_T(m_{\nu}-A_{\theta}m_{\mu})]\| 
   \\
   &\leq 2\|\theta-\theta'\|S_B\|\mathbb E_{\mathbb Q}[m_{\mu}]\|\left( \|\mathbb E_{\mathbb Q}[m_{\nu}]\|+ 2S_B\sqrt{M_{\mathbb P}^{\rho,\mathrm{FE}}}\|\mathbb E_{\mathbb Q}[m_{\mu}]\|\right),
\end{aligned}
\]
where $S_B=\sup_{\|\theta\|=1}\|A_{\theta}\|_{\mathrm{op}}$
recalling that $M_T$ is a projection matrix
and, similarly, 
\[
\begin{aligned} 
 &\left|\mathbb E_{\mathbb Q}[(\mathbbm 1^{\intercal}(m_{\nu}-A_{\theta}m_{\mu}))^2]-\mathbb E_{\mathbb Q}[(\mathbbm 1^{\intercal}(m_{\nu}-A_{\theta'}m_{\mu}))^2]\right| 
   \\
   &\leq \left|\mathbb E_{\mathbb Q}\left[\left(\mathbbm 1^{\intercal}(m_{\nu}-A_{\theta}m_{\mu})-\mathbbm 1^{\intercal}(m_{\nu}-A_{\theta'}m_{\mu})\right)\left(\mathbbm 1^{\intercal}(m_{\nu}-A_{\theta}m_{\mu})+\mathbbm 1^{\intercal}(m_{\nu}-A_{\theta'}m_{\mu})\right)\right]\right|
   \\
   &\leq \sqrt{\mathbb E_{\mathbb Q}\left[\left(\mathbbm 1^{\intercal}(A_{\theta'}-A_{\theta})m_{\mu}\right)^2\right]}\sqrt{\mathbb E_{\mathbb Q}\left[\left(\mathbbm 1^{\intercal}(m_{\nu}-A_{\theta}m_{\mu})+\mathbbm 1^{\intercal}(m_{\nu}-A_{\theta'}m_{\mu})\right)^2\right]}
   \\
   &\leq \sqrt{\mathbb E_{\mathbb Q}\left[\left(T\|\theta-\theta'\|S_B\|m_{\mu}\|\right)^2\right]}\sqrt{\mathbb E_{\mathbb Q}\left[\left(T(\|m_{\nu}\|+S_B\|\theta\|\|m_{\mu}\|)+T(\|m_{\nu}\|+S_B\|\theta'\|\|m_{\mu}\|)^2\right)\right]}
   \\
   &\leq T\|\theta-\theta'\|S_B\sqrt{\mathbb E_{\mathbb Q}\left[\|m_{\mu}\|^2\right]}\sqrt{ 8T^2(\mathbb E_{\mathbb Q}[\|m_{\nu}\|^2]+4S_B^2{M_{\mathbb P}^{\rho,\mathrm{FE}}}\mathbb E_{\mathbb Q}[\|m_{\mu}\|^2]}. 
\end{aligned}
\]
Finally, 
\[
\begin{aligned}
    &\left|\mathbb E_{\mathbb Q}[g_{A_{\theta,0}}(\mu,\nu)]- \mathbb E_{\mathbb Q}[g_{A_{\theta',0}}(\mu,\nu)]\right| 
    \\
    &=  \left|\mathbb E_{\mathbb Q}[\|A_{\theta}m_{\mu}-m_{\nu}\|^2 +c_{\rho}\left( A_{\theta}\Sigma_{\mu}A_{\theta}^{\intercal},\Sigma_{\nu}\right)]-\mathbb E_{\mathbb Q}[\|A_{\theta'}m_{\mu}-m_{\nu}\|^2 +c_{\rho}\left( A_{\theta'}\Sigma_{\mu}A_{\theta'}^{\intercal},\Sigma_{\nu}\right)]\right|
    \\
    &\leq \sqrt{\mathbb E_{\mathbb Q}[\|A_{\theta}m_{\mu}-A_{\theta'}m_{\mu}\|^2]} \sqrt{\mathbb E_{\mathbb Q}\left[\left(\|A_{\theta}m_{\mu}-m_{\nu}\|+\|A_{\theta'}m_{\mu}-m_{\nu}\|\right)^2\right]}
    \\
    &+ \left|\mathbb E_{\mathbb Q}[c_{\rho}\left( A_{\theta}\Sigma_{\mu}A_{\theta}^{\intercal},\Sigma_{\nu}\right)- c_{\rho}\left( A_{\theta'}\Sigma_{\mu}A_{\theta'}^{\intercal},\Sigma_{\nu}\right)]\right|
    \\
    &\leq 2\|\theta-\theta'\|S_B\sqrt{\mathbb E_{\mathbb Q}[\|m_{\mu}\|^2]}\left(\sqrt{\mathbb E_{\mathbb Q}[\|m_{\nu}\|^2]}+2S_B\sqrt{{M_{\mathbb P}^{\rho,\mathrm{FE}}}}\sqrt{\mathbb E_{\mathbb Q}[\|m_{\mu}\|^2]}\right) 
    \\
    &+ \left|\mathbb E_{\mathbb Q}[c_{\rho}\left( A_{\theta}\Sigma_{\mu}A_{\theta}^{\intercal},\Sigma_{\nu}\right)- c_{\rho}\left( A_{\theta'}\Sigma_{\mu}A_{\theta'}^{\intercal},\Sigma_{\nu}\right)]\right|.
\end{aligned}
\]
Following the proof of \cref{cor:empiricalConsistency}, specifically \eqref{eq:abstractLipschitiz}, 
\[
\begin{aligned}
    &\left|\mathbb E_{\mathbb Q}[c_{\rho}\left( A_{\theta}\Sigma_{\mu}A_{\theta}^{\intercal},\Sigma_{\nu}\right)- c_{\rho}\left( A_{\theta'}\Sigma_{\mu}A_{\theta'}^{\intercal},\Sigma_{\nu}\right)]\right|
    \\
    &\leq \left|\mathbb E_{\mathbb Q}[\tr(\Lambda_{\mu}(A_{\theta},\rho))-\tr(\Lambda_{\mu}(A_{\theta'},\rho))]\right|
    \\
    &+\left|\mathbb E_{\mathbb Q}\left[2\sum_{t=1}^T
  \left|\bigl(\K(\Lambda_\mu(A_{\theta'},\rho))^\top
                    \K(\Lambda_\nu(\rho))\bigr)_{tt}\right|-2\sum_{t=1}^T
  \left|\bigl(\K(\Lambda_\mu(A_{\theta},\rho))^\top
                    \K(\Lambda_\nu(\rho))\bigr)_{tt}\right|\right] \right|
    \\
    &\leq \|A_{\theta}-A_{\theta'}\|_{\mathrm F}\mathbb E_{\mathbb Q}[\|\Sigma_{\mu}A_{\theta}^{\intercal}\|_{\mathrm{F}}+\|A_{\theta'}\Sigma_{\mu}\|_{\mathrm{F}}]
    +2\mathbb E_{\mathbb Q}[G(\Sigma_{\mu},\Sigma_{\nu})]\|A_{\theta}-A_{\theta'}\|_{\mathrm F},
\end{aligned}
\]
with the obvious modifications to the constants in $G$ for the current setting
and we note that 
\[
\|A_{\theta}-A_{\theta'}\|_{\mathrm F} = \left\|\sum_{k=1}^p(\theta_k-\theta_k')B_k\right\|_{\mathrm{F}}\leq\sum_{k=1}^p|\theta_k-\theta_k'|\|B_k\|_{\mathrm{F}}\leq \sqrt{p}\|\theta-\theta'\|\max_{k=1}^p\|B_k\|_{\mathrm{F}}, 
\]
using the fact that $\|\theta-\theta'\|_1\leq\sqrt{p}\|\theta-\theta'\|$.

The above analysis implies that $\Xi_{\mathbb Q}^{\rho,\mathrm{FE}}$ is Lipschitz continuous on the ball of radius $2\sqrt{M_{\mathbb P}^{\rho, \mathrm{FE}}}$ with a constant that depends on $\mathbb Q$ only through $\mathbb E_{\mathbb Q}[\|m_{\mu}\|^2],\mathbb E_{\mathbb Q}[\|m_{\nu}\|^2],{\mathbb E_{\mathbb Q}[\tr(\Sigma_{\nu})]},$ and ${\mathbb E_{\mathbb Q}\left[ \|\Sigma_{\mu}\|_{\mathrm{op}}^3\right]}$. Therefore, since all of the constants are finite when $\mathbb Q=\mathbb P$ by assumption, we obtain that, with probability $1$, that $\Xi_{\mathbb P_n}^{\rho,\mathrm{FE}}$ is eventually equi-Lipschitz (via the law of large numbers) and converges pointwise to $\Xi_{\mathbb P}^{\rho,\mathrm{FE}}$ so that we may use the same logic as in the proof of \cref{lem:clusterPoint} to show that the cluster points of a sequence of minimizers of $\Xi_{\mathbb P_n}^{\rho,\mathrm{FE}}$ is a minimizer of $\Xi_{\mathbb P}^{\rho,\mathrm{FE}}$.  

\qed

\subsection{Proof of \cref{cor:panel-criterion-rate}}
\label{proof:panel-criterion-rate}

Following the proof of { \cref{thm:sampleComplexity}} we introduce the event
\[
\mathcal E_n = \left\{\lambda_{\min}(\Upsilon_{\mathbb P_n})\geq {\beta}/{2},\mathbb E_{\mathbb P_n}[\|m_{\mu}\|^2]\leq C_{\mu},\mathbb E_{\mathbb P_n}[\|m_{\nu}\|^2+\tr(\Lambda_{\nu}(\rho)){}]\leq C_\nu\right\},
\]
where $C_{\mu}=2\mathbb E_{\mathbb P}[\|m_{\mu}\|^2]$ and $C_{\nu}=2\mathbb E_{\mathbb P}[\|m_{\nu}\|^2+\tr(\Lambda_{\nu}(\rho))]$. We decompose the expectation as 
\[
\begin{aligned}
\E_{\mathbb P^{\otimes n}}\bigl[|\inf_{\theta\in\mathbb R^p}\Xi_{\mathbb P_n}^{\rho,\mathrm{FE}}(\theta)-\inf_{\theta\in\mathbb R^p}\Xi_{\mathbb P}^{\rho,\mathrm{FE}}(\theta)|\bigr]
\\
&=\E_{\mathbb P^{\otimes n}}\bigl[|\inf_{\theta\in\mathbb R^p}\Xi_{\mathbb P_n}^{\rho,\mathrm{FE}}(\theta)-\inf_{\theta\in\mathbb R^p}\Xi_{\mathbb P}^{\rho,\mathrm{FE}}(\theta)|\mathbbm 1_{\mathcal E_n}\bigr]
\\
&+\E_{\mathbb P^{\otimes n}}\bigl[|\inf_{\theta\in\mathbb R^p}\Xi_{\mathbb P_n}^{\rho,\mathrm{FE}}(\theta)-\inf_{\theta\in\mathbb R^p}\Xi_{\mathbb P}^{\rho,\mathrm{FE}}(\theta)|\mathbbm 1_{\mathcal E_n^c}\bigr].
\end{aligned}
\]

On $\mathcal E_n$, we have from \cref{cor:panel-existence} that all minimizers of $\Xi_{\mathbb P_n}^{\rho,\mathrm{FE}}(\theta)$ and $\Xi_{\mathbb P}^{\rho,\mathrm{FE}}(\theta)$ lie in a fixed ball of radius $R$ in $\mathbb R^p$ which we denote by $\mathbb B_R$. Conclude that 
\[
\E_{\mathbb P^{\otimes n}}\left[|\inf_{\theta\in\mathbb R^p}\Xi_{\mathbb P_n}^{\rho,\mathrm{FE}}(\theta)-\inf_{\theta\in\mathbb R^p}\Xi_{\mathbb P}^{\rho,\mathrm{FE}}(\theta)|\mathbbm 1_{\mathcal E_n}\right]\leq \E_{\mathbb P^{\otimes n}}\left[\sup_{\theta\in \mathbb B_R}|\Xi_{\mathbb P_n}^{\rho,\mathrm{FE}}(\theta)-\Xi_{\mathbb P}^{\rho,\mathrm{FE}}(\theta)|\mathbbm 1_{\mathcal E_n}\right].
\]
Since, for any law $\mathbb Q$, 
\[
\Xi_{\mathbb Q}^{\rho,\mathrm{FE}}(\theta) = \mathbb E_{\mathbb Q}[g_{A_{\theta},0}(\mu,\nu)-T^{-1}(\mathbbm 1^{\intercal}(m_{\nu}-A_{\theta}m_{\mu}))^2] -\|\mathbb E_{\mathbb Q}[(\Id-T^{-1}\mathbbm 1\mathbbm 1^{\intercal})(m_{\nu}-A_{\theta}m_{\mu})]\|^2, 
\]
we see that 
\[
\begin{aligned}
&\E_{\mathbb P^{\otimes n}}\left[\sup_{\theta\in \mathbb B_R}|\Xi_{\mathbb P_n}^{\rho,\mathrm{FE}}(\theta)-\Xi_{\mathbb P}^{\rho,\mathrm{FE}}(\theta)|\mathbbm 1_{\mathcal E_n}\right]
\\
&\leq \E_{\mathbb P^{\otimes n}}\left[\sup_{\theta\in \mathbb B_R}|\mathbb E_{\mathbb P_n}[g_{A_{\theta},0}(\mu,\nu)]-\mathbb E_{\mathbb P}[g_{A_{\theta},0}(\mu,\nu)]|\mathbbm 1_{\mathcal E_n}\right]
\\
&+\E_{\mathbb P^{\otimes n}}\left[\sup_{\theta\in \mathbb B_R}|\mathbb E_{\mathbb P_n}[T^{-1}(\mathbbm 1^{\intercal}(m_{\nu}-A_{\theta}m_{\mu}))^2]-\mathbb E_{\mathbb P}[T^{-1}(\mathbbm 1^{\intercal}(m_{\nu}-A_{\theta}m_{\mu}))^2]|\mathbbm 1_{\mathcal E_n}\right]
\\
&+\E_{\mathbb P^{\otimes n}}\left[\sup_{\theta\in \mathbb B_R}|\|\mathbb E_{\mathbb P_n}[(\Id-T^{-1}\mathbbm 1\mathbbm 1^{\intercal})(m_{\nu}-A_{\theta}m_{\mu})]\|^2-\|\mathbb E_{\mathbb P}[(\Id-T^{-1}\mathbbm 1\mathbbm 1^{\intercal})(m_{\nu}-A_{\theta}m_{\mu})]\|^2|\mathbbm 1_{\mathcal E_n}\right]
\end{aligned}
\]
Applying the same steps as in the proof of \cref{lem:symmetrization}, the term involving expectations of $g_{A_{\theta},0}$ is of order $Cn^{-1/2}$ for a finite positive constant $C$. For the other terms, observe first that if $\theta \in\mathbb B_R$, 
\[
\begin{aligned}
&\mathbb E_{\mathbb P_n}[(\mathbbm 1^{\intercal}(m_{\nu}-A_{\theta}m_{\mu}))^2]-\mathbb E_{\mathbb P}[(\mathbbm 1^{\intercal}(m_{\nu}-A_{\theta}m_{\mu}))^2]
\\
&= \tr\left(\left(\mathbb E_{\mathbb P_n}[m_{\nu}m_{\nu}^{\intercal}]-\mathbb E_{\mathbb P}[m_{\nu}m_{\nu}^{\intercal}]\right)\mathbbm 1\mathbbm 1^{\intercal}\right)
\\
&- \tr\left(\left(\mathbb E_{\mathbb P_n}[m_{\nu}m_{\mu}^{\intercal}]-\mathbb E_{\mathbb P}[m_{\nu}m_{\mu}^{\intercal}]\right)A_{\theta}^{\intercal}\mathbbm 1\mathbbm 1^{\intercal}\right)
\\
&- \tr\left(\left(\mathbb E_{\mathbb P_n}[m_{\mu}m_{\nu}^{\intercal}]-\mathbb E_{\mathbb P}[m_{\mu}m_{\nu}^{\intercal}]\right)\mathbbm 1\mathbbm 1^{\intercal}A_{\theta}\right)
\\
&+ \tr\left(\left(\mathbb E_{\mathbb P_n}[m_{\mu}m_{\mu}^{\intercal}]-\mathbb E_{\mathbb P}[m_{\mu}m_{\mu}^{\intercal}]\right)A_{\theta}^{\intercal}\mathbbm 1\mathbbm 1^{\intercal}A_{\theta}\right)
\end{aligned}
\]
and $\|\mathbbm 1\mathbbm 1^{\intercal}\|_{\mathrm{F}} = T$, $\|A_{\theta}^{\intercal}\mathbbm 1\mathbbm 1^{\intercal}\|_{\mathrm{F}} = \sqrt T\|A_{\theta}^{\intercal}\mathbbm 1\|\leq \sqrt T\|\theta\|_1\max_{k=1}^p\|B_k^{\intercal}\mathbbm 1\|\leq \sqrt T\sqrt{p}\max_{k=1}^p\|B_k^{\intercal}\mathbbm 1\| R$,  and $\|A_{\theta}^{\intercal}\mathbbm 1\mathbbm 1^{\intercal}A_{\theta}\|_{\mathrm{F}} = \|\mathbbm 1^{\intercal}A_{\theta}\|^2\leq pR^2(\max_{k=1}^p\|B_k^{\intercal}\mathbbm 1\|)^2$, where these final bounds are independent of $\theta$, and  
\[
\begin{aligned}
\mathbb E_{\mathbb P^{\otimes n}}\left[ \|\mathbb E_{\mathbb P_n}[m_{\nu}m_{\nu}^{\intercal}]-\mathbb E_{\mathbb P}[m_{\nu}m_{\nu}^{\intercal}]\|_{\mathrm{F}}\right]&\leq n^{-1/2} \sqrt{\mathbb E_{\mathbb P}[\|m_{\nu}\|^4]},
\\
\mathbb E_{\mathbb P^{\otimes n}}\left[ \|\mathbb E_{\mathbb P_n}[m_{\nu}m_{\mu}^{\intercal}]-\mathbb E_{\mathbb P}[m_{\nu}m_{\mu}^{\intercal}]\|_{\mathrm{F}}\right]&\leq n^{-1/2} \sqrt{\mathbb E_{\mathbb P}[\|m_{\mu}\|^2\|m_{\nu}\|^2]}\leq n^{-1/2}\left(\mathbb E_{\mathbb P}[\|m_{\mu}\|^4]\mathbb E_{\mathbb P}[\|m_{\nu}\|^4]\right)^{1/4},
\\
\mathbb E_{\mathbb P^{\otimes n}}\left[ \|\mathbb E_{\mathbb P_n}[m_{\mu}m_{\mu}^{\intercal}]-\mathbb E_{\mathbb P}[m_{\mu}m_{\mu}^{\intercal}]\|_{\mathrm{F}}\right]&\leq n^{-1/2} \sqrt{\mathbb E_{\mathbb P}[\|m_{\mu}\|^4]},
\end{aligned}
\]
as follows from the Cauchy-Schwarz inequality. By using the triangle inequality, we see that 
\[
\begin{aligned}
&\E_{\mathbb P^{\otimes n}}\left[\sup_{\theta\in \mathbb B_R}|\mathbb E_{\mathbb P_n}[T^{-1}(\mathbbm 1^{\intercal}(m_{\nu}-A_{\theta}m_{\mu}))^2]-\mathbb E_{\mathbb P}[T^{-1}(\mathbbm 1^{\intercal}(m_{\nu}-A_{\theta}m_{\mu}))^2]|\mathbbm 1_{\mathcal E_n}\right]
\\
&\leq n^{-1/2}\left( \sqrt{\E_{\P}[\|m_{\nu}\|^4]} + 2 T^{-1/2}C_1\left(\mathbb E_{\mathbb P}[\|m_{\mu}\|^4]\mathbb E_{\mathbb P}[\|m_{\nu}\|^4]\right)^{1/4} + (C_1)^2T^{-1} \sqrt{\E_{\P}[\|m_{\mu}\|^4]}   \right) 
\end{aligned}
\]
where $C_1=\sqrt p R\max_{k=1}^p\|B_k^{\intercal}\mathbbm 1\|$ so that this term is also of order $n^{-1/2}$ under the current assumptions. 

Finally, recalling that $M_T = \Id-T^{-1}\mathbbm 1\mathbbm 1^{\intercal}$, for any $\theta\in\mathbb B_R$,  \[\begin{aligned}
&
\|\mathbb E_{\mathbb P_n}[(\Id-T^{-1}\mathbbm 1\mathbbm 1^{\intercal})(m_{\nu}-A_{\theta}m_{\mu})]\|^2-\|\mathbb E_{\mathbb P}[(\Id-T^{-1}\mathbbm 1\mathbbm 1^{\intercal})(m_{\nu}-A_{\theta}m_{\mu})]\|^2
\\
&= (\mathbb E_{\mathbb P_n}[m_{\nu}-A_{\theta}m_{\mu}]-\mathbb E_{\mathbb P}[m_{\nu}-A_{\theta}m_{\mu}])^{\intercal}M_T\mathbb E_{\mathbb P_n}[m_{\nu}-A_{\theta}m_{\mu}]
\\
&+\mathbb E_{\mathbb P}[m_{\nu}-A_{\theta}m_{\mu}]^{\intercal}M_T  (\mathbb E_{\mathbb P_n}[m_{\nu}-A_{\theta}m_{\mu}]-\mathbb E_{\mathbb P}[m_{\nu}-A_{\theta}m_{\mu}])
\end{aligned}
\]
where we observe that 
\[
\begin{aligned}
   &|(\mathbb E_{\mathbb P_n}[m_{\nu}-A_{\theta}m_{\mu}]-\mathbb E_{\mathbb P}[m_{\nu}-A_{\theta}m_{\mu}])^{\intercal}M_T\mathbb E_{\mathbb P_n}[m_{\nu}-A_{\theta}m_{\mu}]|
   \\
   &\leq \|\mathbb E_{\mathbb P_n}[m_{\nu}-A_{\theta}m_{\mu}]-\mathbb E_{\mathbb P}[m_{\nu}-A_{\theta}m_{\mu}]\|\| \mathbb E_{\mathbb P_n}[m_{\nu}-A_{\theta}m_{\mu}]\|
   \\
   &\leq \left(\|\mathbb E_{\mathbb P_n}[m_{\nu}]-\mathbb E_{\mathbb P}[m_{\nu}]\|+\|\theta\|\sup_{\|\theta\|=1}\|A_{\theta}\|_{\mathrm{op}}\|\mathbb E_{\mathbb P_n}[m_{\mu}]-\mathbb E_{\mathbb P}[m_{\mu}]\| \right)\| \mathbb E_{\mathbb P_n}[m_{\nu}-A_{\theta}m_{\mu}]\|. 
\end{aligned}
\]
Taking the expectation over samples in the above display,
using the fact that the second moments of $\mathbb P_n$ are bounded on $\mathcal E_n$, and applying the Cauchy-Schwarz inequality, we obtain that 
\[
\begin{aligned}
&\E_{\mathbb P^{\otimes n}}\left[\sup_{\theta\in \mathbb B_R}|\|\mathbb E_{\mathbb P_n}[(\Id-T^{-1}\mathbbm 1\mathbbm 1^{\intercal})(m_{\nu}-A_{\theta}m_{\mu})]\|^2-\|\mathbb E_{\mathbb P}[(\Id-T^{-1}\mathbbm 1\mathbbm 1^{\intercal})(m_{\nu}-A_{\theta}m_{\mu})]\|^2|\mathbbm 1_{\mathcal E_n}\right]\\
&\leq 2n^{-1/2}\left(\sqrt{\mathbb E_{\mathbb P}[\|m_{\nu}\|^2]} +R \sup_{\|\theta\|=1}\|A_{\theta}\|_{\mathrm{op}}\sqrt{\mathbb E_{\mathbb P}[\|m_{\mu}\|^2]}\right)\left(\sqrt{C_{\nu}}+R\sup_{\|\theta\|=1}\|A_{\theta}\|_{\mathrm{op}}\sqrt{C_{\mu}}\right).
\end{aligned}
\]
Putting these estimates together, it holds that 
\begin{equation}
     \label{eq:panel-observed-good-event-bound}
\E_{\mathbb P^{\otimes n}}\left[|\inf_{\theta\in\mathbb R^p}\Xi_{\mathbb P_n}^{\rho,\mathrm{FE}}(\theta)-\inf_{\theta\in\mathbb R^p}\Xi_{\mathbb P}^{\rho,\mathrm{FE}}(\theta)|\mathbbm 1_{\mathcal E_n}\right]\leq C''n^{-1/2},
\end{equation}
where $C''$ is a finite positive constant that is independent of $n$.

    We proceed by bounding the expectation restricted to $\mathcal E_n^c$. The approach is similar to that in \cref{thm:sampleComplexity}. As before, we note that 
    \[
        0\leq \inf_{\theta\in\mathbb R^p}\Xi_{\mathbb Q}^{\rho,\mathrm{FE}}(\theta)\leq \Xi_{\mathbb Q}^{\rho,\mathrm{FE}}(0)\leq \mathbb E_{\mathbb Q}\left[ \|m_{\nu}\|^2+\tr(\Sigma_{\nu})\right] + 2 \tr(\rho\Id) 
    \] 
    so that 
    \[
|\inf_{\theta\in\mathbb R^p}\Xi_{\mathbb P_n}^{\rho,\mathrm{FE}}(\theta)-\inf_{\theta\in\mathbb R^p}\Xi_{\mathbb P}^{\rho,\mathrm{FE}}(\theta)|\leq \max\left\{\mathbb E_{\mathbb P_n}\left[ \|m_{\nu}\|^2+\tr(\Sigma_{\nu})\right],\mathbb E_{\mathbb P}\left[ \|m_{\nu}\|^2+\tr(\Sigma_{\nu})\right] \right\} + 2 \tr(\rho\Id),
    \]
    and
    \[
    \begin{aligned}
\left(\inf_{\theta\in\mathbb R^p}\Xi_{\mathbb P_n}^{\rho,\mathrm{FE}}(\theta)-\inf_{\theta\in\mathbb R^p}\Xi_{\mathbb P}^{\rho,\mathrm{FE}}(\theta)\right)^2&
\\
&\hspace{-5em}\leq2 \max\left\{(\mathbb E_{\mathbb P_n}\left[ \|m_{\nu}\|^2+\tr(\Sigma_{\nu})\right])^2,(\mathbb E_{\mathbb P}\left[ \|m_{\nu}\|^2+\tr(\Sigma_{\nu})\right])^2 \right\} + 8 \tr(\rho\Id)^2
\\&\hspace{-5em}\leq2 \left(\mathbb E_{\mathbb P_n}\left[( \|m_{\nu}\|^2+\tr(\Sigma_{\nu}))^2\right]+\mathbb E_{\mathbb P}\left[( \|m_{\nu}\|^2+\tr(\Sigma_{\nu}))^2\right] \right) + 8 \tr(\rho\Id)^2,
    \end{aligned} 
    \]
    where we have applied Jensen's inequality in the final bound.
   By the Cauchy-Schwarz inequality and using the above bound, the remaining term is bounded as 
    \[
    \E_{\mathbb P^{\otimes n}}\left[|\inf_{\theta\in\mathbb R^p}\Xi_{\mathbb P_n}^{\rho,\mathrm{FE}}(\theta)-\inf_{\theta\in\mathbb R^p}\Xi_{\mathbb P}^{\rho,\mathrm{FE}}(\theta)|\mathbbm 1_{\mathcal E_n^c}\right] \leq \sqrt{4\mathbb E_{\mathbb P}[(\|m_{\nu}\|^2+\tr(\Sigma_{\nu}))^2 ]+8\tr(\rho\Id)^2} \sqrt{\mathbb P^{\otimes n}(\mathcal E_n^c)}.
    \] 
    It remains to show that $\mathbb P^{\otimes n}(\mathcal E_n^c)\leq C'''/n$ to prove the claim for some finite positive constant $C'''$. As before, this is accomplished by noting that 
    \[
  \mathcal E_n^c=\{ 0\leq \lambda_{\min}(\Upsilon_{\mathbb P_n}) < \beta/2\}\cup\{\mathbb E_{\mathbb P_n}[\|m_{\mu}\|^2]> C_{\mu}\}\cup\{\mathbb E_{\mathbb P_n}[\|m_{\nu}\|^2+\tr(\Lambda_{\nu}(\rho))]> C_{\nu}  \}
    \]
    and separately bounding the probability of each event so that the claimed result follows by the union bound.

First, recall from \cref{lem:probBounds} that 
\[
\begin{aligned}
 \mathbb P^{\otimes n}\left(\mathbb E_{\mathbb P_n}[\|m_{\mu}\|^2]> C_{\mu}  \right)&\leq \frac{\mathbb E_{\mathbb P}[\|m_{\mu}\|^4]}{n (\mathbb E_{\mathbb P}[\|m_{\mu}\|^2])^2}\mathbbm 1_{\mathbb E_{\mathbb P}[\|m_{\mu}\|^2]\neq 0}
 \\
 \mathbb P^{\otimes n}\left(\mathbb E_{\mathbb P_n}[\|m_{\nu}\|^2+\tr(\Lambda_{\nu}(\rho))]> C_{\nu}\right)&\leq \frac{\mathbb E_{\mathbb P}\big[\left(\|m_{\nu}\|^2+\tr(\Lambda_{\nu}(\rho))\right)^2\big]}{n (\mathbb E_{\mathbb P}[\|m_{\nu}\|^2+\tr(\Lambda_{\nu}(\rho))])^2} .
\end{aligned}
\]
It remains to control the probability that $0\leq \lambda_{\min}(\Upsilon_{\mathbb P_n}) < \beta/2$. To this end, recall that, for any $\mathbb Q$, 
$\Upsilon_{\mathbb Q}$ is the matrix with entries given by 
 \[
(\Upsilon_{\mathbb Q})_{ij}=\frac 12  
\mathbb E_{\mathbb Q}\left[(m_{\mu}-\mathbb E_{\mathbb Q}[m_{\mu}])^{\intercal}B_j^{\intercal}M_T^{\intercal} M_TB_i(m_{\mu}-\mathbb E_{\mathbb Q}[m_{\mu}]) \right]+\frac 12\mathbb E_{\mathbb Q}[  \tr(B_i\Sigma_{\mu}B_j^{\intercal})],
 \]
 for $i,j\in\{1,\dots,p\}$, 
 where $M_T=(\Id-T^{-1}\mathbbm 1\mathbbm 1^{\intercal})$. Remark that 
 \[
 \begin{aligned}
        (\Upsilon_{\mathbb P_n})_{ij} &= \frac 12  
\mathbb E_{\mathbb P_n}\left[(m_{\mu}-\mathbb E_{\mathbb P}[m_{\mu}])^{\intercal}B_j^{\intercal}M_T^{\intercal} M_TB_i(m_{\mu}-\mathbb E_{\mathbb P}[m_{\mu}]) \right]+\frac 12\mathbb E_{\mathbb P_n}[  \tr(B_i\Sigma_{\mu}B_j^{\intercal})]
\\
&-\frac 12  
(\mathbb E_{\mathbb P}[m_{\mu}]-\mathbb E_{\mathbb P_n}[m_{\mu}])^{\intercal}B_j^{\intercal}M_T^{\intercal} M_TB_i(\mathbb E_{\mathbb P}[m_{\mu}]-\mathbb E_{\mathbb P_n}[m_{\mu}]) 
\end{aligned} 
 \]
 so that, using the same strategy as in the proof of \cref{lem:probBounds}, 
 \[
    \mathbb P^{\otimes n}(\{\lambda_{\min}(\Upsilon_{\mathbb P_n})<\beta/2\})\leq \mathbb P^{\otimes n}(\{\|\Upsilon_{\mathbb P_n}-\Upsilon_{\mathbb P}\|_{\mathrm F}>\beta/2\})\leq \mathbb P^{\otimes n}(p\|\Upsilon_{\mathbb P_n}-\Upsilon_{\mathbb P}\|_{\infty}>\beta/2\}) 
 \]
 using the fact that the componentwise $2$-norm is bounded by $p$ times the componentwise  $\infty$-norm which we have denoted by $\|\cdot\|_{\infty}$. Finally, letting 
 \[
 S_{ij,\mu,\mathbb P} = \frac 12  
(m_{\mu}-\mathbb E_{\mathbb P}[m_{\mu}])^{\intercal}B_j^{\intercal}M_T^{\intercal} M_TB_i(m_{\mu}-\mathbb E_{\mathbb P}[m_{\mu}]) +\frac 12  \tr(B_i\Sigma_{\mu}B_j^{\intercal}), 
 \]
 we have by Chebyshev's inequality that 
 \[
 \begin{aligned}
 \mathbb P^{\otimes n}\left( p|\mathbb E_{\mathbb P_n}[S_{ij,\mu,\mathbb P}]-\mathbb E_{\mathbb P}[S_{ij,\mu,\mathbb P}]|>\beta/4\right) &\leq \frac{16p^2}{n\beta^2}{ \mathbb E_{\mathbb P}[(S_{ij,\mu,\mathbb P}-\mathbb E_{\mathbb P}[S_{ij,\mu,\mathbb P}])^2 }]
    \end{aligned} 
 \]
 and, observing that
 \[
\left|
(\mathbb E_{\mathbb P}[m_{\mu}]-\mathbb E_{\mathbb P_n}[m_{\mu}])^{\intercal}B_j^{\intercal}M_T^{\intercal} M_TB_i(\mathbb E_{\mathbb P}[m_{\mu}]-\mathbb E_{\mathbb P_n}[m_{\mu}])\right|\leq \sigma_{\max}(B_j^{\intercal}M_{T}^{\intercal}M_TB_i)\|\mathbb E_{\mathbb P_n}[m_{\mu}]-{\mathbb E_{\mathbb P}[m_{\mu}]}\|^2,  
 \] 
 where $\sigma_{\max}$ is the largest singular value of the input matrix, 
 we have, similarly, that 
 \[
 \begin{aligned}
 &\mathbb P^{\otimes n}\left( \left|\frac p2  
(\mathbb E_{\mathbb P}[m_{\mu}]-\mathbb E_{\mathbb P_n}[m_{\mu}])^{\intercal}B_j^{\intercal}M_T^{\intercal} M_TB_i(\mathbb E_{\mathbb P}[m_{\mu}]-\mathbb E_{\mathbb P_n}[m_{\mu}])\right|>\beta/4\right)\\
&\leq \frac{2p}{n\beta}{ \sigma_{\max}(B_j^{\intercal}M_{T}^{\intercal}M_TB_i)\mathbb E_{\mathbb P}\left[\|m_{\mu}-{\mathbb E_{\mathbb P}[m_{\mu}]}\|^2\right] }.
    \end{aligned} 
 \]
 Applying the union bound over $i,j\in\{1,\dots, p\}$ we see that $\mathbb P^{\otimes n}(\{\lambda_{\min}(\Upsilon_{\mathbb P_n})<\beta/2\})$ is also of order $n^{-1}$ which proves the claimed result.

\qed

\subsection{Proof of Theorem~\ref{cor:panel-estimated-laws}}
\label{proof:panel-estimated-laws}

   We again work on an event where $\lambda_{\min}(\Upsilon_{\hat{\mathbb P}_{n,m}}),\mathbb E_{\hat{\mathbb P}_{n,m}}[\|m_{\mu}\|^2],$ and $\mathbb E_{\hat{\mathbb P}_{n,m}}[\|m_{\nu}\|^2+\tr(\Lambda_{\nu}(\rho))]$ are bounded so that we may apply \cref{cor:panel-existence} to work on compact sets. By analogy with the proof of  \cref{thm:sampleComplexityEmpirical},  let 
\[
    \mathcal E_{n,m}=\left\{
    \lambda_{\min}(\Upsilon_{\hat{\mathbb P}_{n,m}})\geq \beta/2,\mathbb E_{\hat{\mathbb P}_{n,m}}[\|m_{\mu}\|^2]\leq C_{\mu},\mathbb E_{\hat{\mathbb P}_{n,m}}[\|m_{\nu}\|^2+\tr(\Lambda_{\nu}(\rho))]\leq C_{\nu}\right\} 
\]
for $C_{\mu}=2\mathbb E_{\mathbb P}[\|m_{\mu}\|^2+\tr(\Sigma_{\mu})]$ and $C_{\nu}=4\mathbb E_{\mathbb P}\left[\|m_{\nu}\|^2+\tr(\Lambda_{\nu}(\rho))  \right]$. We have that 
\begin{equation}
    \label{eq:decompExpectation2}
    \begin{aligned}
        \mathbb E_{\mathbb P^{\otimes n}}\Bigg[\mathbb E_{\mathbb Q_{n,m}}\Bigg[\Big|\inf_{\theta\in\mathbb R^p}\Xi_{\hat{\mathbb P}_{n,m}}^{\rho,\mathrm{FE}}(\theta)-\inf_{\theta\in\mathbb R^p}\Xi_{\mathbb P}^{\rho,\mathrm{FE}}(\theta)\Big| | (\mu_i,\nu_i)_{i=1}^n\Bigg]\Bigg]&\\
        &\hspace{-18em}=       \mathbb E_{\mathbb P^{\otimes n}}\Bigg[\mathbb E_{\mathbb Q_{n,m}}\Bigg[\Big|\inf_{\theta\in\mathbb R^p}\Xi_{\hat{\mathbb P}_{n,m}}^{\rho,\mathrm{FE}}(\theta)-\inf_{\theta\in\mathbb R^p}\Xi_{\mathbb P}^{\rho,\mathrm{FE}}(\theta)\Big|\mathbbm 1_{\mathcal E_{n,m}}|(\mu_i,\nu_i)_{i=1}^n\Bigg]\Bigg]
        \\
&\hspace{-18em}+       \mathbb E_{\mathbb P^{\otimes n}}\Bigg[\mathbb E_{\mathbb Q_{n,m}}\Bigg[\Big|\inf_{\theta\in\mathbb R^p}\Xi_{\hat{\mathbb P}_{n,m}}^{\rho,\mathrm{FE}}(\theta)-\inf_{\theta\in\mathbb R^p}\Xi_{\mathbb P}^{\rho,\mathrm{FE}}(\theta)\Big|\mathbbm 1_{\mathcal E_{n,m}^c}|(\mu_i,\nu_i)_{i=1}^n\Bigg]\Bigg],
\end{aligned} 
\end{equation}
and separately control the two rightmost terms starting with the first.

On $\mathcal E_{n,m}$, each minimizer of $\Xi^{\rho,\mathrm{FE}}_{\hat {\mathbb P}_{n,m}}$ and $\Xi^{\rho,\mathrm{FE}}_{ {\mathbb P}}$ lies in a ball of radius $R>0$ in $\mathbb R^p$, recalling \cref{cor:panel-existence}. Hence
\[
    \begin{aligned}
        &\mathbb E_{\mathbb P^{\otimes n}}\Bigg[\mathbb E_{\mathbb Q_{n,m}}\Bigg[\Big|\inf_{\theta\in\mathbb R^p}\Xi_{\hat{\mathbb P}_{n,m}}^{\rho,\mathrm{FE}}(\theta)-\inf_{\theta\in\mathbb R^p}\Xi_{\mathbb P}^{\rho,\mathrm{FE}}(\theta)\Big|\mathbbm 1_{\mathcal E_{n,m}}|(\mu_i,\nu_i)_{i=1}^n\Bigg]\Bigg]
        \\
        &\leq \mathbb E_{\mathbb P^{\otimes n}}\Bigg[\mathbb E_{\mathbb Q_{n,m}}\Bigg[\sup_{\theta\in\mathbb B_R}\Big|\Xi_{\hat{\mathbb P}_{n,m}}^{\rho,\mathrm{FE}}(\theta)-\Xi_{\mathbb P}^{\rho,\mathrm{FE}}(\theta)\Big|\mathbbm 1_{\mathcal E_{n,m}}|(\mu_i,\nu_i)_{i=1}^n\Bigg]\Bigg]. 
    \end{aligned}
\]
Using the decomposition 
\[
    \Xi_{\mathbb Q}^{\rho,\mathrm{FE}}(\theta) = \mathbb E_{\mathbb Q}[g_{A_{\theta},0}(\mu,\nu)-T^{-1}(\mathbbm 1^{\intercal}(m_{\nu}-A_{\theta}m_{\mu}))^2] -\|\mathbb E_{\mathbb Q}[(\Id-T^{-1}\mathbbm 1\mathbbm 1^{\intercal})(m_{\nu}-A_{\theta}m_{\mu})]\|^2. 
\] which holds for any joint law $\mathbb Q$ 
and noting that 
\[
\mathbb E_{\mathbb P^{\otimes n}}\Bigg[\mathbb E_{\mathbb Q_{n,m}}\Bigg[\sup_{\theta\in\mathbb B_R}\Big|\mathbb E_{\hat{\mathbb P}_{n,m}}[g_{A_{\theta},0}(\mu,\nu)]-\mathbb E_{{\mathbb P}}[g_{A_{\theta},0}(\mu,\nu)]\Big|\mathbbm 1_{\mathcal E_{n,m}}|(\mu_i,\nu_i)_{i=1}^n\Bigg]\Bigg]\leq K_1n^{-1/2}+K_2(m-1)^{-1/2}
\]
as follows from the proof of \cref{lem:goodEventEmpirical},
it remains to control the terms
\[
\begin{gathered}
 \mathbb E_{\mathbb P^{\otimes n}}\Bigg[\mathbb E_{\mathbb Q_{n,m}}\Bigg[\sup_{\theta\in\mathbb B_R}\Big|\mathbb E_{\hat{\mathbb P}_{n,m}}[(\mathbbm 1^{\intercal}(m_{\nu}-A_{\theta}m_{\mu}))^2]-\mathbb E_{{\mathbb P}}[(\mathbbm 1^{\intercal}(m_{\nu}-A_{\theta}m_{\mu}))^2]\Big|\mathbbm 1_{\mathcal E_{n,m}}|(\mu_i,\nu_i)_{i=1}^n\Bigg]\Bigg]
 \\
\mathbb E_{\mathbb P^{\otimes n}}\Bigg[\mathbb E_{\mathbb Q_{n,m}}\Bigg[\sup_{\theta\in\mathbb B_R}
\left| \|\mathbb E_{\hat{\mathbb P}_{n,m}}[M_T(m_{\nu}-A_{\theta}m_{\mu})]\|^2 - \|\mathbb E_{\mathbb P}[M_T(m_{\nu}-A_{\theta}m_{\mu})]\|^2\right|\mathbbm 1_{\mathcal E_{n,m}}|(\mu_i,\nu_i)_{i=1}^n\Bigg]\Bigg]
\end{gathered}
\]
where $M_T=\Id-T^{-1}\mathbbm 1\mathbbm 1^{\intercal}$.
For the top term, 
\[
    \left(\mathbbm 1^{\intercal}(m_{\nu}-A_{\theta}m_{\mu})\right)^2 = \mathbbm 1^{\intercal}m_{\nu} m_{\nu}^{\intercal} \mathbbm 1 -2 \mathbbm 1^{\intercal} m_{\nu}m_{\mu}^{\intercal}A_{\theta}^{\intercal}\mathbbm1 + 1^{\intercal} A_{\theta}m_{\mu}m_{\mu}^{\intercal}A_{\theta}^{\intercal}\mathbbm1     
\] 
so that 
\[
\begin{aligned} 
 &\mathbb E_{\mathbb P^{\otimes n}}\Bigg[\mathbb E_{\mathbb Q_{n,m}}\Bigg[\sup_{\theta\in\mathbb B_R}\Big|\mathbb E_{\hat{\mathbb P}_{n,m}}[(\mathbbm 1^{\intercal}(m_{\nu}-A_{\theta}m_{\mu}))^2]-\mathbb E_{{\mathbb P}}[(\mathbbm 1^{\intercal}(m_{\nu}-A_{\theta}m_{\mu}))^2]\Big|\mathbbm 1_{\mathcal E_{n,m}}|(\mu_i,\nu_i)_{i=1}^n\Bigg]\Bigg]
 \\
 &\leq T\mathbb E_{\mathbb P^{\otimes n}}\Bigg[\mathbb E_{\mathbb Q_{n,m}}\Bigg[\sup_{\theta\in\mathbb B_R}\Big|\left\|\mathbb E_{\hat{\mathbb P}_{n,m}}[m_{\nu}m_{\nu}^{\intercal}]-\mathbb E_{{\mathbb P}}[m_{\nu}m_{\nu}^{\intercal}]\right\|_{\mathrm F}\Big|\mathbbm 1_{\mathcal E_{n,m}}|(\mu_i,\nu_i)_{i=1}^n\Bigg]\Bigg]
 \\
 &+2TRS_B\mathbb E_{\mathbb P^{\otimes n}}\Bigg[\mathbb E_{\mathbb Q_{n,m}}\Bigg[\sup_{\theta\in\mathbb B_R}\Big|\left\|\mathbb E_{\hat{\mathbb P}_{n,m}}[m_{\nu}m_{\mu}^{\intercal}]-\mathbb E_{{\mathbb P}}[m_{\nu}m_{\mu}^{\intercal}]\right\|_{\mathrm F}\Big|\mathbbm 1_{\mathcal E_{n,m}}|(\mu_i,\nu_i)_{i=1}^n\Bigg]\Bigg]
 \\&+TR^2S_B^2
 \mathbb E_{\mathbb P^{\otimes n}}\Bigg[\mathbb E_{\mathbb Q_{n,m}}\Bigg[\sup_{\theta\in\mathbb B_R}\Big|\left\|\mathbb E_{\hat{\mathbb P}_{n,m}}[m_{\mu}m_{\mu}^{\intercal}]-\mathbb E_{{\mathbb P}}[m_{\mu}m_{\mu}^{\intercal}]\right\|_{\mathrm F}\Big|\mathbbm 1_{\mathcal E_{n,m}}|(\mu_i,\nu_i)_{i=1}^n\Bigg]\Bigg],
\end{aligned}
\]
where we have used the shorthand $S_B=\sup_{\|\theta\|=1}\|A_{\theta}\|_{\mathrm{op}}$.
Applying the bounds on the expectations from \cref{lem:simpleMomentBounds} we see that this term is of order $O(n^{-1/2}+(m-1)^{-1})$. For the remaining difference of norms of expectations, 
\[
\begin{aligned}
    &\left| \|\mathbb E_{\hat{\mathbb P}_{n,m}}[(\Id-T^{-1}\mathbbm 1\mathbbm 1^{\intercal})(m_{\nu}-A_{\theta}m_{\mu})]\|^2 - \|\mathbb E_{\mathbb P}[(\Id-T^{-1}\mathbbm 1\mathbbm 1^{\intercal})(m_{\nu}-A_{\theta}m_{\mu})]\|^2\right|
    \\
    &\leq  \left| \|\mathbb E_{\hat{\mathbb P}_{n,m}}[M_T(m_{\nu}-A_{\theta}m_{\mu})]-\mathbb E_{{\mathbb P}}[M_T(m_{\nu}-A_{\theta}m_{\mu})]\|\right.
    \\
    &\hspace{8em}\left.\times\|\mathbb E_{\hat{\mathbb P}_{n,m}}[M_T(m_{\nu}-A_{\theta}m_{\mu})]+\mathbb E_{{\mathbb P}}[M_T(m_{\nu}-A_{\theta}m_{\mu})]\|\right|
    \\
    &\leq  \|M_T\|_{\mathrm{op}}\left( \|\mathbb E_{\hat{\mathbb P}_{n,m}}[m_{\nu}]-\mathbb E_{{\mathbb P}}[m_{\nu}]\|+RS_B\|\mathbb E_{\hat{\mathbb P}_{n,m}}[m_{\mu}]-\mathbb E_{{\mathbb P}}[m_{\mu}]\|\right)
    \\
    &\hspace{8em}\times\|M_T\|_{\mathrm{op}}\left( (\|\mathbb E_{\hat{\mathbb P}_{n,m}}[m_{\nu}]\|+\|\mathbb E_{{\mathbb P}}[m_{\nu}]\|)+RS_B(\|\mathbb E_{\hat{\mathbb P}_{n,m}}[m_{\mu}]\|+\|\mathbb E_{{\mathbb P}}[m_{\mu}]\|)\right).
\end{aligned}
\]
Since $\|\mathbb E_{\hat{\mathbb P}_{n,m}}[m_{\nu}]\|\leq \sqrt{C_{\nu}}$ and $\|\mathbb E_{\hat{\mathbb P}_{n,m}}[m_{\mu}]\|\leq \sqrt{C_{\mu}}$ on $\mathcal E_{n,m}$, the term on the last line is a finite constant on $\mathcal E_{n,m}$ so that, applying the results of \cref{proof:lem:simpleMomentBounds} again it holds that
\[
\begin{aligned}
&
\mathbb E_{\mathbb P^{\otimes n}}\Bigg[\mathbb E_{\mathbb Q_{n,m}}\Bigg[\sup_{\theta\in\mathbb B_R}
\left| \|\mathbb E_{\hat{\mathbb P}_{n,m}}[M_T(m_{\nu}-A_{\theta}m_{\mu})]\|^2 - \|\mathbb E_{\mathbb P}[M_T(m_{\nu}-A_{\theta}m_{\mu})]\|^2\right|\mathbbm 1_{\mathcal E_{n,m}}|(\mu_i,\nu_i)_{i=1}^n\Bigg]\Bigg]
\\
&\leq K_3n^{-1/2}+K_4(m-1)^{-1/2}
\end{aligned}
\]
Conclude that the expectation over $\mathcal E_{n,m}$ in \cref{eq:decompExpectation2} scales as $C_1n^{-1/2}+C_2(m-1)^{-1/2}$.

It remains to control the expectation over $\mathcal E_{n,m}^c$ in \cref{eq:decompExpectation2}. As in the proof of \cref{cor:panel-criterion-rate}, 
    \[
        0\leq \inf_{\theta\in\mathbb R^p}\Xi_{\mathbb Q}^{\rho,\mathrm{FE}}(\theta)\leq \Xi_{\mathbb Q}^{\rho,\mathrm{FE}}(0)\leq \mathbb E_{\mathbb Q}\left[ \|m_{\nu}\|^2+\tr(\Lambda_{\nu}(\rho))+\tr(\rho\Id)\right]  
    \] 
    for any choice of joint law $\mathbb Q$. Therefore, applying the bounds in \eqref{eq:riskBounds}, we have that
    \[
\mathbb E_{\mathbb P^{\otimes n}}\Bigg[\mathbb E_{\mathbb Q_{n,m}}\Bigg[\Big|\inf_{\theta\in\mathbb R^p}\Xi_{\hat{\mathbb P}_{n,m}}^{\rho,\mathrm{FE}}(\theta)-\inf_{\theta\in\mathbb R^p}\Xi_{\mathbb P}^{\rho,\mathrm{FE}}(\theta)\Big|\mathbbm 1_{\mathcal E_{n,m}^c}|(\mu_i,\nu_i)_{i=1}^n\Bigg]\Bigg]\leq \sqrt{S_{\nu}+H_{\nu}(m)}\sqrt{\mathbb P(\mathcal E_{n,m}^c)}
    \]
    and it suffices to show that $\mathbb P(\mathcal E_{n,m}^c)$ scales as $O(n^{-1}+(m-1)^{-1})$.  As 
    \[
        \mathcal E_{n,m}^c=\left\{
    \lambda_{\min}(\Upsilon_{\hat{\mathbb P}_{n,m}})< \beta/2\right\}\cup\{\mathbb E_{\hat{\mathbb P}_{n,m}}[\|m_{\mu}\|^2]> C_{\mu}\}\cup \{\mathbb E_{\hat{\mathbb P}_{n,m}}[\|m_{\nu}\|^2+\tr(\Lambda_{\nu}(\rho))]>C_{\nu}\}  
    \]
    we will apply the union bound, noting that we have already shown in \cref{lem:badEventBnds} that 
    \[
    \begin{aligned}
    \mathbb P\left( \{\mathbb E_{\hat{\mathbb P}_{n,m}}[\|m_{\mu}\|^2]>C_{\mu}\}  \right)&=O(n^{-1})
    \\
    \mathbb P\left( \{\mathbb E_{\hat{\mathbb P}_{n,m}}[\|m_{\nu}\|^2+\tr(\Lambda_{\nu}(\rho))]>C_{\nu}\}  \right)&=O(n^{-1}).
    \end{aligned} 
    \]
    It remains, therefore, to control $\mathbb P\left(\left\{
    \lambda_{\min}(\Upsilon_{\hat{\mathbb P}_{n,m}})< \beta/2\right\}\right)$.

We recall from the proof of \cref{cor:panel-criterion-rate} that
 \[
    \mathbb P(\{\lambda_{\min}(\Upsilon_{\hat{\mathbb P}_{n,m}})<\beta/2\})\leq \mathbb P(\{\|\Upsilon_{\hat{\mathbb P}_{n,m}}-\Upsilon_{\mathbb P}\|_{\mathrm F}>\beta/2\})\leq \mathbb P(p\|\Upsilon_{\hat{\mathbb P}_{n,m}}-\Upsilon_{\mathbb P}\|_{\infty}>\beta/2\}), 
 \]
 and that 
 \[
 \begin{aligned}
        (\Upsilon_{\hat{\mathbb P}_{n,m}})_{ij} &= \frac 12  
\mathbb E_{\hat{\mathbb P}_{n,m}}\left[(m_{\mu}-\mathbb E_{\mathbb P}[m_{\mu}])^{\intercal}B_j^{\intercal}M_T^{\intercal} M_TB_i(m_{\mu}-\mathbb E_{\mathbb P}[m_{\mu}]) \right]+\frac 12\mathbb E_{\hat{\mathbb P}_{n,m}}[  \tr(B_i\Sigma_{\mu}B_j^{\intercal})]
\\
&-\frac 12  
(\mathbb E_{\mathbb P}[m_{\mu}]-\mathbb E_{\hat{\mathbb P}_{n,m}}[m_{\mu}])^{\intercal}B_j^{\intercal}M_T^{\intercal} M_TB_i(\mathbb E_{\mathbb P}[m_{\mu}]-\mathbb E_{\hat{\mathbb P}_{n,m}}[m_{\mu}]). 
\end{aligned} 
 \]
Letting,
 \[
 S_{ij,\mu,\mathbb P} = \frac 12  
(m_{\mu}-\mathbb E_{\mathbb P}[m_{\mu}])^{\intercal}B_j^{\intercal}M_T^{\intercal} M_TB_i(m_{\mu}-\mathbb E_{\mathbb P}[m_{\mu}]) +\frac 12  \tr(B_i\Sigma_{\mu}B_j^{\intercal}), 
 \]
 we have by Markov's inequality that 
 \[
 \begin{aligned}
 &
 \mathbb P\left( p|\mathbb E_{\hat{\mathbb P}_{n,m}}[S_{ij,\mu,\mathbb P}]-\mathbb E_{\mathbb P}[S_{ij,\mu,\mathbb P}]|>\beta/4\right)
\\
&\hspace{8em}\leq \frac{16p^2}{\beta^2}{ \mathbb E_{\mathbb P^{\otimes n}}\left[\mathbb E_{\mathbb Q_{n,m}}\left[(\mathbb E_{\hat{\mathbb P}_{n,m}}[S_{ij,\mu,\mathbb P}]-\mathbb E_{\mathbb P}[S_{ij,\mu,\mathbb P}])^2|(\mu_i,\nu_i)_{i=1}^n\right]\right] }.
    \end{aligned} 
 \]
 Now, 
 \[
 \begin{aligned}
 &2\left(\mathbb E_{\hat{\mathbb P}_{n,m}}[S_{ij,\mu,\mathbb P}]-\mathbb E_{\mathbb P}[S_{ij,\mu,\mathbb P}]\right)
\\
&=\tr(B_{j}^{\intercal}B_i(\mathbb E_{\hat{\mathbb P}_{n,m}}[\Sigma_{\mu}]-\mathbb E_{\mathbb P}[\Sigma_{\mu}]))
 \\
 &+\tr\left(B_j^{\intercal}M_T^{\intercal} M_TB_i\left(\mathbb E_{\hat{\mathbb P}_{n,m}}\left[(m_{\mu}-\mathbb E_{\mathbb P}[m_{\mu}])(m_{\mu}-\mathbb E_{\mathbb P}[m_{\mu}])^{\intercal}\right]
 -\mathbb E_{\mathbb P}\left[(m_{\mu}-\mathbb E_{\mathbb P}[m_{\mu}])(m_{\mu}-\mathbb E_{\mathbb P}[m_{\mu}])^{\intercal}\right]\right)\right)
    \end{aligned} 
 \]
 whereby 
 \[
 \begin{aligned}
&\frac{1}{4}\mathbb E_{\mathbb P^{\otimes n}}\left[\mathbb E_{\mathbb Q_{n,m}}\left[(\mathbb E_{\hat{\mathbb P}_{n,m}}[S_{ij,\mu,\mathbb P}]-\mathbb E_{\mathbb P}[S_{ij,\mu,\mathbb P}])^2|(\mu_i,\nu_i)_{i=1}^n\right]\right]
\\
&\leq 
2\|B_j^{\intercal}B_i\|_{\mathrm{F}}^2\mathbb E_{\mathbb P^{\otimes n}}\left[\mathbb E_{\mathbb Q_{n,m}}\left[\|\mathbb E_{\hat{\mathbb P}_{n,m}}[\Sigma_{\mu}]-\mathbb E_{\mathbb P}[\Sigma_{\mu}]\|_{\mathrm{F}}^2|(\mu_i,\nu_i)_{i=1}^n\right]\right]
\\
&+ 2\|B_j^{\intercal}M_T^{\intercal}M_TB_i\|_{\mathrm{F}}^2\mathbb E_{\mathbb P^{\otimes n}}\left[\mathbb E_{\mathbb Q_{n,m}}\left[\|\mathbb E_{\hat{\mathbb P}_{n,m}}[(m_{\mu}-\mathbb E_{\mathbb P}[m_{\mu}])(m_{\mu}-\mathbb E_{\mathbb P}[m_{\mu}])^{\intercal}]\right.\right.
\\
&\hspace{18em}\left.\left.-\mathbb E_{\mathbb P}[(m_{\mu}-\mathbb E_{\mathbb P}[m_{\mu}])(m_{\mu}-\mathbb E_{\mathbb P}[m_{\mu}])^{\intercal}]\|_{\mathrm{F}}^2|(\mu_i,\nu_i)_{i=1}^n\right]\right]
\\
&\leq 
2\|B_j^{\intercal}B_i\|_{\mathrm{F}}^2\mathbb E_{\mathbb P^{\otimes n}}\left[\mathbb E_{\mathbb Q_{n,m}}\left[\|\mathbb E_{\hat{\mathbb P}_{n,m}}[\Sigma_{\mu}]-\mathbb E_{\mathbb P}[\Sigma_{\mu}]\|_{\mathrm{F}}^2|(\mu_i,\nu_i)_{i=1}^n\right]\right]
\\
&+ 6\|B_j^{\intercal}M_T^{\intercal}M_TB_i\|_{\mathrm{F}}^2\mathbb E_{\mathbb P^{\otimes n}}\left[\mathbb E_{\mathbb Q_{n,m}}\left[\|\mathbb E_{\hat{\mathbb P}_{n,m}}[m_{\mu}m_{\mu}^{\intercal}]-\mathbb E_{{\mathbb P}}[m_{\mu}m_{\mu}^{\intercal}]\|_{\mathrm F}^2\right.\right.
\\
&\hspace{5em}\left.\left. 
+ \|(\mathbb E_{\hat{\mathbb P}_{n,m}}[m_{\mu}]-\mathbb E_{{\mathbb P}}[m_{\mu}])\mathbb E_{\mathbb P}[m_{\mu}]^{\intercal}\|_{\mathrm F}^2
+\|\mathbb E_{\mathbb P}[m_{\mu}](\mathbb E_{\hat{\mathbb P}_{n,m}}[m_{\mu}]-\mathbb E_{{\mathbb P}}[m_{\mu}])^{\intercal}\|_{\mathrm F}^2|(\mu_i,\nu_i)_{i=1}^n\right]\right]. 
\end{aligned} 
 \]
 Since $\|(\mathbb E_{\hat{\mathbb P}_{n,m}}[m_{\mu}]-\mathbb E_{{\mathbb P}}[m_{\mu}])\mathbb E_{\mathbb P}[m_{\mu}]^{\intercal}\|_{\mathrm F}^2
=\|\mathbb E_{\mathbb P}[m_{\mu}](\mathbb E_{\hat{\mathbb P}_{n,m}}[m_{\mu}]-\mathbb E_{{\mathbb P}}[m_{\mu}])^{\intercal}\|_{\mathrm F}^2=\|\mathbb E_{\mathbb P}[m_{\mu}]\|^2\|\mathbb E_{\hat{\mathbb P}_{n,m}}[m_{\mu}]-\mathbb E_{{\mathbb P}}[m_{\mu}])\|_{\mathrm F}^2 $ the terms in the above display scale as $O(n^{-1}+(m-1)^{-1})$ as shown in the proof of \cref{lem:badEventBnds}.
 Finally, since
 \[
 \begin{aligned}
&\left|
(\mathbb E_{\mathbb P}[m_{\mu}]-\mathbb E_{\hat{\mathbb P}_{n,m}}[m_{\mu}])^{\intercal}B_j^{\intercal}M_T^{\intercal} M_TB_i(\mathbb E_{\mathbb P}[m_{\mu}]-\mathbb E_{\hat{\mathbb P}_{n,m}}[m_{\mu}])\right|
\\
&\hspace{9em}\leq \sigma_{\max}(B_j^{\intercal}M_{T}^{\intercal}M_TB_i)\|\mathbb E_{\hat{\mathbb P}_{n,m}}[m_{\mu}]-{\mathbb E_{\mathbb P}[m_{\mu}]}\|^2,  
    \end{aligned} 
 \] 
 where $\sigma_{\max}$ is the largest singular value of the input matrix, we have that
 \[
 \begin{aligned}
 &\mathbb P\left( \left|\frac p2  
(\mathbb E_{\mathbb P}[m_{\mu}]-\mathbb E_{\hat{\mathbb P}_{n,m}}[m_{\mu}])^{\intercal}B_j^{\intercal}M_T^{\intercal} M_TB_i(\mathbb E_{\mathbb P}[m_{\mu}]-\mathbb E_{\hat{\mathbb P}_{n,m}}[m_{\mu}])\right|>\beta/4\right)\\
&\leq \frac{2p}{\beta}{ \sigma_{\max}(B_j^{\intercal}M_{T}^{\intercal}M_TB_i)\mathbb E_{\mathbb P^{\otimes n}}\left[\mathbb E_{\mathbb Q_{n,m}}\left[\|\mathbb E_{\hat{\mathbb P}_{n,m}}[m_{\mu}]-{\mathbb E_{\mathbb P}[m_{\mu}]}\|^2|(\mu_i,\nu_i)_{i=1}^n\right]\right] },
    \end{aligned} 
 \]
 where this final term is also of order $O(n^{-1}+(m-1)^{-1})$ as shown in the proof of \cref{lem:badEventBnds}. In sum,
 applying the union bound over $i,j\in\{1,\dots, p\}$ we see that $\mathbb P(\{\lambda_{\min}(\Upsilon_{\hat{\mathbb P}_{n,m}})<\beta/2\})$ is also of order $n^{-1}+(m-1)^{-1}$ which proves the claimed result.  \qed

\subsection{Proof of Theorem~\ref{cor:panel-identification}}
\label{proof:panel-identification}

\begin{proof}
Fix $\rho>0$ and recall that $M_T=(\Id-T^{-1}\mathbbm 1\mathbbm 1^{\intercal})$. We first derive an expression for the optimal time effect $\lambda^{*}_{\mathbb P}(\theta)$ for any fixed $\theta\in\mathbb R^p$, recalling from \eqref{eq.time_effect} that 
\[
    \lambda^{*}_{\mathbb P}(\theta) =\mathbb E_{\mathbb P}[M_T(m_{\nu}-A_{\theta}m_{\mu})]. 
\]
Since $M_T\mathbbm 1=0$ and $M_T\lambda_0=\lambda_0$, we have $\mathbb P$-almost surely that 
\[
    M_Tm_{\nu}= M_TA_{\theta_0}m_{\mu}+\lambda_0+M_Te \text{ whereby }  M_T(m_{\nu}-A_{\theta}m_{\mu})= M_T(A_{\theta_0}-A_{\theta})m_{\mu}+\lambda_0+M_Te, 
\]
from the condition on the mean \eqref{eq:panel-noisy-translation}.
Taking expectations on both sides of this last expression and using the fact that $\mathbb E_{\mathbb P}[M_Te]=0$ by assumption, it holds that 
\[
    \lambda^*_{\mathbb P}(\theta)=\mathbb E_{\mathbb P}[M_T(m_{\nu}-A_{\theta}m_{\mu})] = \lambda_0 + M_T(A_{\theta_0}-A_{\theta})\mathbb E_{\mathbb P}[m_{\mu}].
\]
Inserting this into the expression for the profiled loss in \eqref{eq:panel-residual-risk}, it holds that
\[
\begin{aligned}
 \Xi_{\mathbb P}^{\rho,\mathrm{FE}}(\theta)
 &=\mathbb E_{\mathbb P}\left[
   \|M_T((A_{\theta}m_{\mu}-m_{\nu})-\mathbb E_{\mathbb P}[(A_{\theta}m_{\mu}-m_{\nu})])\|^2 
   +c_\rho(A_\theta\Sigma_\mu A_\theta^\top,\Sigma_\nu)\right]
    \\
    &= \mathbb E_{\mathbb P}\left[
   \|-\lambda_0-M_Te+\lambda_0+M_T(A_{\theta_0}-A_{\theta})(\mathbb E_{\mathbb P}[m_{\mu}]-m_{\mu})\|^2 
   +c_\rho(A_\theta\Sigma_\mu A_\theta^\top,\Sigma_\nu)\right]
   \\
   &=\mathbb E_{\mathbb P}\left[
   \|M_T(A_{\theta_0}-A_{\theta})(\mathbb E_{\mathbb P}[m_{\mu}]-m_{\mu})-M_Te\|^2 
   +c_\rho(A_\theta\Sigma_\mu A_\theta^\top,\Sigma_\nu)\right].
\end{aligned}
\]
Remark that 
\[
\begin{aligned}
    &\mathbb E_{\mathbb P}\left[ -2 \langle M_Te, M_T(A_{\theta_0}-A_{\theta})(\mathbb E_{\mathbb P}[m_{\mu}]-m_{\mu})\rangle  \right] 
    \\ 
    &= \mathbb E_{\mathbb P}\left[ -2 \langle M_Te, M_T\sum_{k=1}^p(\theta_0-\theta)_kB_k(\mathbb E_{\mathbb P}[m_{\mu}]-m_{\mu})\rangle  \right]
    \\
    &=-2\sum_{k=1}^p(\theta_0-\theta)_k\mathbb E_{\mathbb P}\left[ \langle M_Te,M_TB_k(\mathbb E_{\mathbb P}[m_{\mu}]-m_{\mu})\rangle\right]
    \\
    &= 0,
\end{aligned}
\]
where we have used the fact that, by assumption, $\mathbb E_{\mathbb P}\left[ \langle M_Te, M_TB_km_{\mu}\rangle\right]=0$ for each $k=1,\dots, p$ and that $\mathbb E_{\mathbb P}[M_Te]=0$.
From this, we see that
\[
\Xi_{\mathbb P}^{\rho,\mathrm{FE}}(\theta)=\mathbb E_{\mathbb P}\left[
   \|M_T(A_{\theta_0}-A_{\theta})(\mathbb E_{\mathbb P}[m_{\mu}]-m_{\mu})\|^2+\|M_Te\|^2 
   +c_\rho(A_\theta\Sigma_\mu A_\theta^\top,\Sigma_\nu)\right]
\]
and, in particular,
$\Xi_{\mathbb P}^{\rho,\mathrm{FE}}(\theta_0) = \mathbb E_{\mathbb P}[\|M_Te\|^2]$ since $\Sigma_{\nu}=A_{\theta_0}\Sigma_{\mu}A_{\theta_0}^{\top}$ $\mathbb P$-almost surely. Therefore, for any $\theta\in\mathbb R^p$,
\begin{equation}
\label{eq:diff}
\Xi_{\mathbb P}^{\rho,\mathrm{FE}}(\theta)-\Xi_{\mathbb P}^{\rho,\mathrm{FE}}(\theta_0) = \mathbb E_{\mathbb P}\left[
   \|M_T(A_{\theta_0}-A_{\theta})(\mathbb E_{\mathbb P}[m_{\mu}]-m_{\mu})\|^2 
   +c_\rho(A_\theta\Sigma_\mu A_\theta^\top,\Sigma_\nu)\right].
\end{equation}
This difference is nonnegative since it is the expectation of two expressions. This shows that $\theta_0$ is a minimizer of $\Xi_{\mathbb P}^{\rho,\mathrm{FE}}$ for any choice of $\rho>0$, proving the first claim. Now, recall that
\[
c_\rho(A_\theta\Sigma_\mu A_\theta^\top,\Sigma_\nu) = \AW_2^2(\mathcal N(0,\Lambda_{\mu}(A_{\theta},\rho)),\mathcal N(0,\Lambda_{\nu}(\rho))).
\]
We see that the covariance term in \eqref{eq:diff} is $0$ if and only if $\Lambda_{\mu}(A_{\theta},\rho) = \Lambda_{\nu}(\rho)$ $\mathbb P$-almost surely, that is, $A_\theta\Sigma_\mu A_\theta^\top=\Sigma_\nu$ $\mathbb P$-almost surely. The remaining term is $0$ if and only if  
\[
M_T(A_{\theta_0}-A_{\theta})(\mathbb E_{\mathbb P}[m_{\mu}]-m_{\mu}) = 0 \text{ $\mathbb P$-almost surely}.
\]
This proves the second claim on characterizing the minimizers of $\Xi_{\mathbb P}^{\rho,\mathrm{FE}}$. Finally, note that 
\[
    M_T(A_{\theta_0}-A_{\theta})(\mathbb E_{\mathbb P}[m_{\mu}]-m_{\mu})=\sum_{k=1}^p(\theta_0-\theta)_k M_T B_k (\mathbb E_{\mathbb P}[m_{\mu}]-m_{\mu}) 
\]
so that 
\[
\begin{aligned}
    &\mathbb E_{\mathbb P}\left[ \|M_T(A_{\theta_0}-A_{\theta})(\mathbb E_{\mathbb P}[m_{\mu}]-m_{\mu})\|^2\right] 
    \\
    &= \sum_{k=1}^p\sum_{k'=1}^p(\theta_0-\theta)_k\tr\left(M_T B_k \mathbb E_{\mathbb P}[(\mathbb E_{\mathbb P}[m_{\mu}]-m_{\mu})(\mathbb E_{\mathbb P}[m_{\mu}]-m_{\mu})^{\top}]B_{k'}^{\top}M_T^{\top}\right)(\theta_0-\theta)_{k'}
    \\
    &= (\theta_0-\theta)^{\top}\left(\tr\left(M_T B_k \mathbb E_{\mathbb P}[(\mathbb E_{\mathbb P}[m_{\mu}]-m_{\mu})(\mathbb E_{\mathbb P}[m_{\mu}]-m_{\mu})^{\top}]B_{k'}^{\top}M_T^{\top}\right)\right)_{k,k'=1}^p(\theta_0-\theta),  
    \end{aligned}
\]
so that $\mathbb E_{\mathbb P}\left[ \|M_T(A_{\theta_0}-A_{\theta})(\mathbb E_{\mathbb P}[m_{\mu}]-m_{\mu})\|^2\right]=0$ if and only if \[
\theta_0-\theta\in\mathrm{ker}\left(\left(\tr\left(M_T B_k \mathbb E_{\mathbb P}[(\mathbb E_{\mathbb P}[m_{\mu}]-m_{\mu})(\mathbb E_{\mathbb P}[m_{\mu}]-m_{\mu})^{\top}]B_{k'}^{\top}M_T^{\top}\right)\right)_{k,k'=1}^p\right).
\]
Under the assumption that the above matrix is positive definite, the only minimizer of $\Xi_{\mathbb P}^{\rho,\mathrm{FE}}$ is $\theta_0$ as claimed.
\end{proof}
\resumetoc
\section{Proofs of Auxiliary Results}
\label{sec:proofs}
\stoptoc
\subsection{Proof of \cref{lem:pointwiseLipschitz}}
\label{proof:lem:pointwiseLipschitz}  
We first establish that the sequence of functions $R^{\rho}_{\mathbb P_n}(\cdot,b^{*}_{\mathbb P_n}(\cdot))$ is equi-Lipschitz on $\mathbb L_{d}^T\cap \mathbb B_r$ for any fixed $r>0$. For any $A,A'\in \mathbb L_{d}^T\cap \mathbb B_{r}$, 
\[
\begin{aligned}
&\left|\mathbb E_{\mathbb P_n}\left[\|Am_{\mu} + b_{\mathbb P_n}^{*}(A)-m_{\nu}\|^2 \right] -\mathbb E_{\mathbb P_n}\left[\|A'm_{\mu} + b_{\mathbb P_n}^{*}(A')-m_{\nu}\|^2 \right] \right|
\\
&\hspace{5em}\leq \left.\mathbb E_{\mathbb P_n}\left[\left|\left(\|Am_{\mu} + b_{\mathbb P_n}^{*}(A)-m_{\nu}\|+\|A'm_{\mu} + b_{\P_n}^{*}(A')-m_{\nu}\|\right)\right.\right.\right.\times
\\
&\hspace{6em}\left.\left.\left. \left(\|Am_{\mu} + b_{\P_n}^{*}(A)-m_{\nu}\|-\|A'm_{\mu} + b_{\P_n}^{*}(A')-m_{\nu}\|\right)\right| \right] \right.
\\
 &\hspace{5em}\leq \mathbb E_{\mathbb P_n}\left[\|Am_{\mu} + b_{\P_n}^{*}(A)-m_{\nu}\| \|(A-A')(m_{\mu}-\mathbb E_{\mathbb P_n}[m_{\mu}])\|\right]
 \\&\hspace{6em}+\mathbb E_{\mathbb P_n}\left[
 \|A'm_{\mu} + b_{\P_n}^{*}(A')-m_{\nu}\| \|(A-A')(m_{\mu}-\mathbb E_{\mathbb P_n}[m_{\mu}])\|\right]
   \\
     &\hspace{5em} \leq  \|A-A'\|_{\mathrm{F}}\sqrt{\mathbb E_{\mathbb P_n}\left[\|Am_{\mu} + b_{\P_n}^{*}(A)-m_{\nu}\|^2\right]}\sqrt{\mathbb E_{\mathbb P_n}\left[ \|m_{\mu}-\mathbb E_{\mathbb P_n}[m_{\mu}]\|^2\right]}
      \\&\hspace{6em}+\|A-A'\|_{\mathrm{F}}\sqrt{\mathbb E_{\mathbb P_n}\left[\|A'm_{\mu} + b_{\P_n}^{*}(A')-m_{\nu}\|^2\right]}\sqrt{\mathbb E_{\mathbb P_n}\left[ \|m_{\mu}-\mathbb E_{\mathbb P_n}[m_{\mu}]\|^2\right]}  
      \\
      &\hspace{5em} \leq  {\sqrt 2}\|A-A'\|_{\mathrm{F}} \sqrt{\tr(\Cov_{\mathbb P_n}[m_{\mu}])} \left(\sqrt{\tr(A\Cov_{\mathbb P_n}[m_{\mu}]A^{\intercal})+\tr(\Cov_{\mathbb P_n}[m_{\nu}])} \right.\\&\hspace{6em}+\left.\sqrt{\tr(A'\Cov_{\mathbb P_n}[m_{\mu}](A')^{\intercal})+\tr(\Cov_{\mathbb P_n}[m_{\nu}])}\right)
      \\ 
      &\hspace{5em}\leq 2\sqrt 2\|A-A'\|_{\mathrm{F}} \sqrt{\tr(\Cov_{\mathbb P_n}[m_{\mu}])} \left(\sqrt{r^2\|\Cov_{\mathbb P_n}[m_{\mu}]\|_{\mathrm F}+\tr(\Cov_{\mathbb P_n}[m_{\nu}])}\right), 
\end{aligned}
\]
where we have applied the reverse triangle inequality in the second inequality, the Cauchy-Schwarz inequality in the third inequality, and the fourth inequality is due to the fact that $\|a+b\|^2\leq 2(\|a\|^2+\|b\|^2)$. Since $\Cov_{\mathbb P_n}[m_{\mu}]\to \Cov_{\mathbb P}[m_{\mu}]$ and $\Cov_{\mathbb P_n}[m_{\nu}]\to \Cov_{\mathbb P}[m_{\nu}]$ in Frobenius norm, there is a constant $L_1>0$ for which 
\[
\left|\mathbb E_{\mathbb P_n}\left[\|Am_{\mu} + b_{\mathbb P_n}^{*}(A)-m_{\nu}\|^2 \right] -\mathbb E_{\mathbb P_n}\left[\|A'm_{\mu} + b_{\mathbb P_n}^{*}(A')-m_{\nu}\|^2 \right] \right|\leq L_1 \|A-A'\|_{\mathrm{F}}
\]
for each $n\in\mathbb N$. Similarly, 
\[
\begin{aligned}
\left|\mathbb E_{\mathbb P_n}[\tr(A\Sigma_{\mu}A^{\intercal})]-\mathbb E_{\mathbb P_n}[ \tr(A'\Sigma_{\mu}(A')^{\intercal})]\right| \leq \|A-A'\|_{{F}} \|\mathbb E_{\mathbb P_n}[\Sigma_{\mu}]\|_{\mathrm{F}}(\|A\|_{\mathrm{F}}+\|A'\|_{\mathrm{F}}),  
\end{aligned}
\]
so that $A\mapsto \mathbb E_{\mathbb P_n}\tr(A\Sigma_{\mu}A^{\intercal})$ is also Lipschitz continuous on $\mathbb L_{d}^T\cap \mathbb B_r$ with a constant $L_2$ which can be chosen to be independent of $n$, since $\mathbb E_{\mathbb P_n}[\Sigma_{\mu}]\to \mathbb E_{\mathbb P}[\Sigma_{\mu}]$. Finally, 
\[
\begin{aligned}
&
\left|\mathbb E_{\mathbb P_n}\left[\sum_{t=1}^T|(\mathcal K(A\Sigma_{\mu}A^{\intercal}+\rho\Id)^{\intercal}\mathcal K(\Lambda_{\nu}(\rho)))_{tt}|\right]-\mathbb E_{\mathbb P_n}\left[\sum_{t=1}^T|(\mathcal K(A'\Sigma_{\mu}(A')^{\intercal}+\rho\Id)^{\intercal}\mathcal K(\Lambda_{\nu}(\rho)))_{tt}|\right]\right|
\\
&\leq \mathbb E_{\mathbb P_n}\left[\sum_{t=1}^T|(\mathcal K(A\Sigma_{\mu}A^{\intercal}+\rho\Id)^{\intercal}\mathcal K(\Lambda_{\nu}(\rho)))_{tt}-(\mathcal K(A'\Sigma_{\mu}(A')^{\intercal}+\rho\Id)^{\intercal}\mathcal K(\Lambda_{\nu}(\rho)))_{tt}|\right]
\\
&= \mathbb E_{\mathbb P_n}\left[\sum_{t=1}^T|\langle(\mathcal K(A\Sigma_{\mu}A^{\intercal}+\rho\Id)-\mathcal K(A'\Sigma_{\mu}(A')^{\intercal}+\rho\Id))_{\cdot t},(\mathcal K(\Lambda_{\nu}(\rho)))_{\cdot t}\rangle|\right]
\\ 
&\leq  
\mathbb E_{\mathbb P_n}\left[\sum_{t=1}^T\|(\mathcal K(A\Sigma_{\mu}A^{\intercal}+\rho\Id)-\mathcal K(A'\Sigma_{\mu}(A')^{\intercal}+\rho\Id))_{\cdot t}\|\|(\mathcal K(\Lambda_{\nu}(\rho)))_{\cdot t}\|\right]
\\
&\leq \mathbb E_{\mathbb P_n}\left[\|\mathcal K(A\Sigma_{\mu}A^{\intercal}+\rho\Id)-\mathcal K(A'\Sigma_{\mu}(A')^{\intercal}+\rho\Id)\|_{\mathrm{F}}\|\mathcal K(\Lambda_{\nu}(\rho))\|_{\mathrm{F}} \right], 
\end{aligned}
\]
where the first inequality is due to the triangle inequality, and the second and third are due to the Cauchy-Schwarz inequality; 
\[
\begin{aligned}
&\sum_{t=1}^T\|(\mathcal K(A\Sigma_{\mu}A^{\intercal}+\rho\Id)-\mathcal K(A'\Sigma_{\mu}(A')^{\intercal}+\rho\Id))_{\cdot t}\|\|(\mathcal K(\Lambda_{\nu}(\rho)))_{\cdot t}\|
\\
&\leq \sqrt{\sum_{t=1}^T\|(\mathcal K(A\Sigma_{\mu}A^{\intercal}+\rho\Id)-\mathcal K(A'\Sigma_{\mu}(A')^{\intercal}+\rho\Id))_{\cdot t}\|^2\sum_{t=1}^T\|(\mathcal K(\Lambda_{\nu}(\rho)))_{\cdot t}\|^2}
\\
&= \|\mathcal K(A\Sigma_{\mu}A^{\intercal}+\rho\Id)-\mathcal K(A'\Sigma_{\mu}(A')^{\intercal}+\rho\Id)\|_{\mathrm{F}}\|\mathcal K(\Lambda_{\nu}(\rho))\|_{\mathrm{F}}.
\end{aligned}
\]
Applying 
\cref{prop:derivativeLipschitz} in the preceding display, we obtain that 
\[
\begin{aligned}
&
\left|\mathbb E_{\mathbb P_n}\left[\sum_{t=1}^T|(\mathcal K(A\Sigma_{\mu}A^{\intercal}+\rho\Id)^{\intercal}\mathcal K(\Lambda_{\nu}(\rho)))_{tt}|\right]-\mathbb E_{\mathbb P_n}\left[\sum_{t=1}^T|(\mathcal K(A'\Sigma_{\mu}(A')^{\intercal}+\rho\Id)^{\intercal}\mathcal K(\Lambda_{\nu}(\rho)))_{tt}|\right]\right|
\\
&\leq \mathbb E_{\P_n}\left[\|\mathcal K(\Lambda_{\nu}(\rho))\|_{\mathrm{F}}\frac{\sqrt{\max_{S\in \{A,A'\}}\left\{\lambda_{\max}(S\Sigma_{\mu}S^{\intercal}+\rho\Id)\right\}}}{\min_{S\in \{A,A'\}}\left\{\lambda_{\min}(S\Sigma_{\mu}S^{\intercal}+\rho\Id)\right\}}\|A\Sigma_{\mu}A^{\intercal}-A'\Sigma_{\mu}(A')^{\intercal}\|_{\mathrm{F}}\right]. 
\end{aligned}
\]
For any $A\in\mathbb L_d^T\cap\mathbb B_r$, $\lambda_{\max}(A\Sigma_{\mu}A^{\intercal}+\rho\Id)\leq r^2\lambda_{\max}(\Sigma_{\mu})+\rho$ and $\lambda_{\min}(A\Sigma_{\mu}A^{\intercal}+\rho\Id)\geq \rho$. Now,
\[
\|A\Sigma_{\mu}A^{\intercal}-A'\Sigma_{\mu}(A')^{\intercal}\|_{\mathrm{F}} \leq 2r\|\Sigma_{\mu}\|_{\mathrm{op}}\|A-A'\|_{\mathrm{F}},
\]
whereby
\[
\begin{aligned}
&
\left|\mathbb E_{\mathbb P_n}\left[\sum_{t=1}^T|(\mathcal K(A\Sigma_{\mu}A^{\intercal}+\rho\Id)^{\intercal}\mathcal K(\Lambda_{\nu}(\rho)))_{tt}|\right]-\mathbb E_{\mathbb P_n}\left[\sum_{t=1}^T|(\mathcal K(A'\Sigma_{\mu}(A')^{\intercal}+\rho\Id)^{\intercal}\mathcal K(\Lambda_{\nu}(\rho)))_{tt}|\right]\right|
\\
&\leq \mathbb E_{\P_n}\left[\frac{2r}{\rho}\|\mathcal K(\Lambda_{\nu}(\rho))\|_{\mathrm{F}}\|\Sigma_{\mu}\|_{\mathrm{op}}{\sqrt{r^2\lambda_{\max}(\Sigma_{\mu})+\rho}}\|A-A'\|_{\mathrm{F}}\right]
\\
&\leq   \frac{2r}{\rho}\sqrt{\mathbb E_{\P_n}\left[\tr(\Lambda_{\nu}(\rho))\right]}\sqrt{\mathbb E_{\P_n}\left[\|\Sigma_{\mu}\|_{\mathrm{op}}^2(r^2\|\Sigma_{\mu}\|_{\mathrm{op}}+\rho)\right]} \|A-A'\|_{\mathrm{F}}.
\end{aligned}
\]
Since $\mathbb E_{\P_n}\left[\tr(\Lambda_{\nu}(\rho))\right]\to \mathbb E_{\P}\left[\tr(\Lambda_{\nu}(\rho))\right]$  and  $\mathbb E_{\P_n}\left[\|\Sigma_{\mu}\|_{\mathrm{op}}^3\right]\to \mathbb
E_{\P}\left[\|\Sigma_{\mu}\|_{\mathrm{op}}^3\right]$, this term is also Lipschitz continuous noting, in addition, that $\mathbb E_{\P_n}\left[\|\Sigma_{\mu}\|_{\mathrm{op}}^2\right]\leq (\mathbb E_{\P_n}\left[\|\Sigma_{\mu}\|_{\mathrm{op}}^3\right])^{2/3}$ which is uniformly bounded since $\mathbb E_{\P_n}\left[\|\Sigma_{\mu}\|_{\mathrm{op}}^3\right]$ is uniformly bounded as noted above.

We now establish the pointwise convergence of $R^{\rho}_{\mathbb P_n}(\cdot,b^{*}_{\mathbb P_n}(\cdot))$ to  $R^{\rho}_{\mathbb P}(\cdot,b^{*}_{\mathbb P}(\cdot))$ on $\mathbb B_R\cap \mathbb L_{d}^T$ where $R=2\sqrt{M_{\mathbb P}^{\rho}}$. First, for any fixed $r>0$ and 
 any $A\in\mathbb B_r\cap \mathbb L_{d}^T$, 
\[
\begin{aligned}
&\left|\mathbb E_{\mathbb P_n}\left[\|Am_{\mu} + b^{*}_{\mathbb P_n}(A)-m_{\nu}\|^2 \right] -\mathbb E_{\mathbb P}\left[\|Am_{\mu} + b^{*}_{\mathbb P}(A)-m_{\nu}\|^2 \right] \right|
\\
& = \left|\tr(A\cov_{\mathbb P_n}(m_{\mu})A^{\intercal})-2 (\mathbb E_{\mathbb P_n}[(Am_{\mu})^{\intercal}m_{\nu}]-\mathbb E_{\mathbb P_n}[Am_{\mu}]^{\intercal}\mathbb E_{\mathbb P_n}[m_{\nu}])+\tr(\cov_{\mathbb P_n}(m_{\nu}))\right.
\\
&\hspace{5em}-\left.\tr(A\cov_{\mathbb P}(m_{\mu})A^{\intercal})+2 (\mathbb E_{\mathbb P}[(Am_{\mu})^{\intercal}m_{\nu}]-\mathbb E_{\mathbb P}[(Am_{\mu})]^{\intercal}\mathbb E_{\mathbb P}[m_{\nu}])-\tr(\cov_{\mathbb P}(m_{\nu}))\right|
\\
&\leq  \left|\tr(A(\cov_{\mathbb P_n}(m_{\mu})-\cov_{\mathbb P}(m_{\mu}))A^{\intercal})\right|+2|\tr(A^{\intercal}(\cov_{\mathbb P_n}(m_{\nu},m_{\mu})-\cov_{\mathbb P}(m_{\nu},m_{\mu})))|
\\
&+|\tr(\cov_{\mathbb P_n}(m_{\nu})-\cov_{\mathbb P}(m_{\nu}))|,
\end{aligned}
\]
where the right-hand side converges to $0$ under the present assumptions. 
Now,  
\[
\begin{aligned}
    |\mathbb E_{\mathbb P_n}[\tr(A\Sigma_{\mu}A^{\intercal}+\rho\Id)]-\mathbb E_{\mathbb P}[\tr(A\Sigma_{\mu}A^{\intercal}+\rho\Id)]| &= |\tr(A(\mathbb E_{\mathbb P_n}[\Sigma_{\mu}]-\mathbb E_{\mathbb P}[\Sigma_{\mu}])A^{\intercal})| 
    \\
    |\mathbb E_{\mathbb P_n}[\tr(\Lambda_{\nu}(\rho))]-\mathbb E_{\mathbb P}[\tr(\Lambda_{\nu}(\rho))]| &= |\tr(\mathbb E_{\mathbb P_n}[\Lambda_{\nu}(\rho)]-\mathbb E_{\mathbb P}[\Lambda_{\nu}(\rho)])|
\end{aligned}
\]
where both terms on the right-hand side converge to $0$.
Finally, since  
\[
\mathbb E_{\mathbb P_n}\left[\sum_{t=1}^T|(\mathcal K(\Lambda_{\mu}(A,\rho))^{\intercal}\mathcal K(\Lambda_{\nu}(\rho)))_{tt}|\right]\to  \mathbb E_{\mathbb P}\left[\sum_{t=1}^T|(\mathcal K(\Lambda_{\mu}(A,\rho))^{\intercal}\mathcal K(\Lambda_{\nu}(\rho)))_{tt}|\right],
\]
for each $A\in \mathbb L_d^T\cap \mathbb B_R$ with $R=2\sqrt{M_{\mathbb P}^{\rho}}$
we have that $R^{\rho}_{\P_n}(A,b_{\P_n}^{*}(A))\to R^{\rho}_{\P}(A,b^{*}_{\P}(A))$ pointwise on $\mathbb L_d^T\cap \mathbb B_R$ as claimed.
\qed

\subsection{Proof of \cref{lem:symmetrization}}
\label{proof:lem:symmetrization}
Let $(\mu_i',\nu_i')_{i=1}^n$ be an independent copy of the samples. Then, following the proof of Lemma 2.3.1 in \cite{vaart1996weak}, it holds that  
\[
\begin{aligned}
\sup_{\substack{(A,b)\in\mathbb L_{d}^T\cap \mathbb B_{K_{\beta}^{\rho}}\times \mathbb B_{D_{\beta}^{\rho}}}}
\left| \frac 1n \sum_{i=1}^n g_{A,b}({\mu_i},{\nu_i})-\mathbb E_{\mathbb P}\left[g_{A,b}({\mu},{\nu})\right]\right|&\\&\hspace{-7em}\leq \mathbb E_{\mathbb P'^{\otimes n}}\Bigg[\sup_{\substack{(A,b)\in\mathbb L_{d}^T\cap \mathbb B_{K_{\beta}^{\rho}}\times\mathbb B_{D_{\beta}^{\rho}}}}\left| \frac 1n \sum_{i=1}^n g_{A,b}({\mu_i},{\nu_i})-g_{A,b}({\mu_i'},{\nu_i'})\right|\Bigg]
\end{aligned}
\]
where $\mathbb E_{\mathbb P'^{\otimes n}}$ denotes the expectation over the copy of the samples.
Now, let $\{\varepsilon_i\}_{i=1}^n$ be a collection of $n$ iid Rademacher variables which is independent of the samples and their copy. Following still the  Rademacher symmetrization argument from Lemma 2.3.1 in \cite{vaart1996weak}, the expectation of any function $f( (\mu_1,\nu_1),\dots,(\mu_n,\nu_n),(\mu_1',\nu_1'),\dots,(\mu_n',\nu_n'))$ is invariant under permutations of the $2n$ pairs of measures whereby 
\[
\begin{aligned}
    \mathbb E_{\mathbb P^{\otimes n}}\left[\left|\inf_{(A,b)\in \mathbb L_d^T\times \mathbb R^T}R_{\mathbb P_n}^{\rho}(A,b)-\inf_{(A,b)\in \mathbb L_d^T\times \mathbb R^T}R_{\mathbb P}^{\rho}(A,b)\right| \mathbbm1_{\mathcal E_n} \right]&\\ 
    &\hspace{-14em}\leq \mathbb E_{\varepsilon,\mathbb P^{\otimes n},\mathbb P'^{\otimes n}} \Bigg[\sup_{\substack{(A,b)\in\mathbb L_{d}^T\cap \mathbb B_{K_{\beta}^{\rho}}\times \mathbb B_{D_{\beta}^{\rho}}}}\left| \frac 1n \sum_{i=1}^n
    \varepsilon_i\left(g_{A,b}({\mu_i},{\nu_i})-g_{A,b}({\mu_i'},{\nu_i'})\right)\right|\Bigg]
    \\
    &\hspace{-14em}\leq 2\mathbb E_{\varepsilon,\mathbb P^{\otimes n}} \Bigg[\sup_{\substack{(A,b)\in\mathbb L_{d}^T\cap \mathbb B_{K_{\beta}^{\rho}}\times \mathbb B_{D_{\beta}^{\rho}}}}\left| \frac 1n \sum_{i=1}^n
    \varepsilon_ig_{A,b}({\mu_i},{\nu_i})\right|\Bigg],
\end{aligned}
\]
where the final inequality follows from the triangle inequality. Applying the triangle inequality again, we obtain that 
\begin{equation}
\label{eq:expectationDecompositionGood}
\begin{aligned}
    &\mathbb E_{\mathbb P^{\otimes n}}\left[\left|\inf_{(A,b)\in \mathbb L_d^T\times \mathbb R^T}R_{\mathbb P_n}^{\rho}(A,b)-\inf_{(A,b)\in \mathbb L_d^T\times \mathbb R^T}R_{\mathbb P}^{\rho}(A,b)\right|\mathbbm 1_{\mathcal E_n}  \right]\\ 
    &\leq 2\mathbb E_{\varepsilon,\mathbb P^{\otimes n}} \Bigg[\sup_{\substack{(A,b)\in\mathbb L_{d}^T\cap \mathbb B_{K_{\beta}^{\rho}}\times \mathbb B_{D_{\beta}^{\rho}}}}\left| \frac 1n \sum_{i=1}^n
    \varepsilon_i\left(g_{A,b}({\mu_i},{\nu_i})-g_{0,0}({\mu_i},{\nu_i})\right)\right|\Bigg]
    +2\mathbb E_{\varepsilon,\mathbb P^{\otimes n}} \Bigg[\left| \frac 1n \sum_{i=1}^n
    \varepsilon_ig_{0,0}({\mu_i},{\nu_i})\right|\Bigg].
\end{aligned}
\end{equation}
It remains to control the two expectations on the right-hand side. For each $(A,b)\in \mathbb L_{d}^T\cap \mathbb B_{K_{\beta}^{\rho}}\times \mathbb B_{D_{\beta}^{\rho}}$, let $W_{A,b,i}=\varepsilon_i g_{A,b}(\mu_i,\nu_i)$ and observe that $\mathbb E_{\varepsilon}[W_{A,b,i}]=0$. The second term is bounded via the Cauchy-Schwarz inequality as 
\[
\begin{aligned}
\mathbb E_{\varepsilon,\mathbb P^{\otimes n}} \Bigg[\left| \frac 1n \sum_{i=1}^n
\varepsilon_ig_{0,0}({\mu_i},{\nu_i})\right|\Bigg]
&\leq \sqrt{\mathbb E_{\varepsilon,\mathbb P^{\otimes n}} \Bigg[\left| \frac 1n \sum_{i=1}^n
\varepsilon_ig_{0,0}({\mu_i},{\nu_i})\right|^2\Bigg]}=n^{-1/2}\sqrt{\mathbb E_{\varepsilon,\mathbb P} \Big[\left|g_{0,0}({\mu},{\nu})\right|^2\Big]}. 
\end{aligned}
\]
Given that 
\begin{equation}
\label{eq:g0control}
\begin{aligned}
    0\leq g_{0,0}(\mu,\nu)
\leq \|m_{\nu}\|^2+\tr(\rho\Id)+\tr(\Sigma_{\nu}),
\end{aligned}
\end{equation}
we see that 
\begin{equation}
\label{eq:goodEventBd1}
\mathbb E_{\varepsilon,\mathbb P^{\otimes n}} \Bigg[\left| \frac 1n \sum_{i=1}^n
\varepsilon_ig_{0,0}({\mu_i},{\nu_i})\right|\Bigg]\leq C_1n^{-1/2}, C_1= \sqrt{\mathbb E_{\mathbb P}\left[ \left(\|m_{\nu}\|^2+\tr(\rho\Id)+\tr(\Lambda_{\nu}(\rho))  \right)^2  \right]}
\end{equation}
where $C_1$ is finite under the theorem's assumptions. 

As for the first term, we note that $\frac{1}{n}\sum_{i=1}^n\left(W_{A,b,i}-W_{A',b',i}  \right)$ is such that 
\[
\begin{aligned}
\mathbb E_{\varepsilon}\left[ e^{\lambda \frac{1}{n}\sum_{i=1}^n\left(W_{A,b,i}-W_{A',b',i}  \right)}  \right] &=  \prod_{i=1}^n\mathbb E_{\varepsilon}\left[ e^{\lambda \frac{1}{n}\left(W_{A,b,i}-W_{A',b',i}  \right)}  \right] 
\\
&= \prod_{i=1}^n\frac{1}{2}\left( e^{\lambda \frac{1}{n}\left(g_{A,b}(\mu_i,\nu_i)-g_{A',b'}(\mu_i,\nu_i)  \right)}+e^{-\lambda \frac{1}{n}\left(g_{A,b}(\mu_i,\nu_i)-g_{A',b'}(\mu_i,\nu_i)  \right)}  \right)
\\
&= \prod_{i=1}^n\cosh\left( \lambda \frac{1}{n}\left(g_{A,b}(\mu_i,\nu_i)-g_{A',b'}(\mu_i,\nu_i)  \right)  \right)
\\
&\leq e^{\frac{\lambda^2}{2}\frac{1}{n^2} \sum_{i=1}^n \left(g_{A,b}(\mu_i,\nu_i)-g_{A',b'}(\mu_i,\nu_i)  \right)^2} 
\end{aligned}
\]
and so $\left\{\frac{1}{n}\sum_{i=1}^nW_{A,b,i}:(A,b)\in\mathbb L_{d}^T\cap \mathbb B_{K_{\beta}^{\rho}}\times \mathbb B_{D_{\beta}^{\rho}}\right\}$ is a sub-Gaussian process relative to the pseudo-metric $d_n/\sqrt n$ conditional on the samples, where 
\[
d_n\left( (A,b),(A',b')  \right)  = \sqrt{\frac{1}{n}\sum_{i=1}^n\left(g_{A,b}(\mu_i,\nu_i)-g_{A',b'}(\mu_i,\nu_i)  \right)^2 }
\]
according to Definition 5.16 in \cite{wainwright2019high}.
With this, we obtain from Dudley's entropy bound (cf. e.g., Theorem 5.22 in \cite{wainwright2019high}) that 
\begin{equation}
\label{eq:dudley}
\begin{aligned}
&\mathbb E_{\varepsilon} \Bigg[\sup_{\substack{(A,b)\in\mathbb L_{d}^T\cap \mathbb B_{K_{\beta}^{\rho}}\times \mathbb B_{D_{\beta}^{\rho}}}}\left| \frac 1n \sum_{i=1}^n
    \varepsilon_i\left(g_{A,b}({\mu_i},{\nu_i})-g_{0,0}({\mu_i},{\nu_i})\right)\right|\Bigg]
    \\
    &\leq \mathbb E_{\varepsilon} \Bigg[\sup_{\substack{(A,b),(A',b')\in\mathbb L_{d}^T\cap \mathbb B_{K_{\beta}^{\rho}}\times \mathbb B_{D_{\beta}^{\rho}}}} \frac 1n \sum_{i=1}^n
    \varepsilon_i\left(g_{A,b}({\mu_i},{\nu_i})-g_{A',b'}({\mu_i},{\nu_i})\right)\Bigg] 
    \\
    &\leq  32 \int_0^{D_n/\sqrt n}\sqrt{\log N(\epsilon,\mathbb L_{d}^T\cap \mathbb B_{K_{\beta}^{\rho}}\times \mathbb B_{D_{\beta}^{\rho}},d_n/\sqrt n)}d\epsilon
\end{aligned}
\end{equation}
where $D_n= \sup_{\substack{(A,b),(A',b')\in\mathbb L_{d}^T\cap \mathbb B_{K_{\beta}^{\rho}}\times \mathbb B_{D_{\beta}^{\rho}}}}d_n\left((A,b),(A',b')\right)$ and $N(\epsilon,\mathbb L_{d}^T\cap \mathbb B_{K_{\beta}^{\rho}}\times \mathbb B_{D_{\beta}^{\rho}},d_n/\sqrt n)$ is the $\epsilon$ covering number of $\mathbb L_{d}^T\cap \mathbb B_{K_{\beta}^{\rho}}\times \mathbb B_{D_{\beta}^{\rho}}$ relative to the pseudo-metric $d_n/\sqrt n$.  To control the covering number, we show that $d_n$ can be bounded in terms of a norm on $(A,b)$ in \cref{proof:lem:LipschitzBounds}.
\begin{lem}
    \label[lem]{lem:LipschitzBounds}  
    $
        \left|g_{A,b}(\mu_1,\nu_1)- g_{A',b'}(\mu_1,\nu_1)\right| \leq \zeta_{1}\left( \|A-A'\|_{\mathrm{F}}+\|b-b'\|\right),
    $ for any $(A,b),(A',b')\in\mathbb L_{d}^T\cap \mathbb B_{K_{\beta}^{\rho}}\times \mathbb B_{D_{\beta}^{\rho}}$, where 
\begin{equation}
\label{eq:zetaDef}
\begin{aligned}
    \zeta_{1}&= 2\Big( 2K_{\beta}^{\rho}\|\Sigma_{\mu_1}\|_{\mathrm{op}}\rho^{-1}{\sqrt{(K_{\beta}^{\rho})^2\|\Sigma_{\mu_1}\|_{\mathrm{F}}+\rho}}\|\mathcal K(\Lambda_{\nu_1}(\rho))\|_{\mathrm{F}}
\\
&+
(1+\|m_{\mu_1}\|)(K_{\beta}^{\rho}\|m_{\mu_1}\|+D_\beta^{\rho}+\|m_{\nu_1}\|)+K_{\beta}^{\rho}\|\Sigma_{\mu_1}\|_{\mathrm{F}}
   \Big)
\end{aligned}
\end{equation}
and so $d_n( (A,b),(A',b'))\leq \sqrt{\frac 2n\sum_{i=1}^n \zeta_{i}^2}\sqrt{\|A-A'\|_{\mathrm{F}}^2+\|b-b'\|^2}\eqqcolon \varkappa_nd'((A,b ),(A',b'))$, where  $d'$ can be identified with a Euclidean distance on $\mathbb R^{Td(T+1)/2+T}$. 
%\begin{equation}
%\label{eq:distComparison}
%\begin{aligned}
%,
%\end{aligned}
%\end{equation} 
\end{lem}

%, noting that $\mathbb L_d^T$ can be embedded into $\mathbb R^{Td(T+1)/2}$ due to its block lower triangular structure. 
Returning to \eqref{eq:dudley},  
\[ 
\begin{aligned}
&\mathbb E_{\varepsilon} \Bigg[\sup_{\substack{(A,b)\in\mathbb L_{d}^T\cap \mathbb B_{K_{\beta}^{\rho}}\times \mathbb B_{D_{\beta}^{\rho}}}}\left| \frac 1n \sum_{i=1}^n
    \varepsilon_i\left(g_{A,b}({\mu_i},{\nu_i})-g_{0,0}({\mu_i},{\nu_i})\right)\right|\Bigg]
    \\
    &\leq  32 \int_0^{D_n/\sqrt n}\sqrt{\log N(\epsilon,\mathbb L_{d}^T\cap \mathbb B_{K_{\beta}^{\rho}}\times \mathbb B_{D_{\beta}^{\rho}},d_n/\sqrt n)}d\epsilon
    \\
    &\leq 32 \int_0^{D_n/\sqrt n}\sqrt{\log N(\epsilon,\mathbb L_{d}^T\cap \mathbb B_{K_{\beta}^{\rho}}\times \mathbb B_{D_{\beta}^{\rho}},\varkappa_nd'/\sqrt n)}d\epsilon,
\end{aligned}
\]
where we have used the fact that any $\varepsilon$-cover of $\mathbb L_{d}^T\cap \mathbb B_{K_{\beta}^{\rho}}\times \mathbb B_{D_{\beta}^{\rho}}$ relative to $\varkappa_nd'/\sqrt n$  is also an $\epsilon$-cover relative to $d_n/\sqrt n$ due to \cref{lem:LipschitzBounds}. Since $\mathbb L_{d}^T\cap \mathbb B_{K_{\beta}^{\rho}}\times \mathbb B_{D_{\beta}^{\rho}}$ can be identified with a subset of the  ball of radius $\sqrt{(K_{\beta}^{\rho})^2+(D_{\beta}^{\rho})^2}$ relative to
$d'$, we may apply the bound on covering numbers from \eqref{eq:covering} and 
the inequality $\log(1+x)\leq x$ for $x>-1$ to obtain that 
\begin{equation}
\label{eq:goodEventBd2}
\begin{aligned}
&\mathbb E_{\varepsilon} \Bigg[\sup_{\substack{(A,b)\in\mathbb L_{d}^T\cap \mathbb B_{K_{\beta}^{\rho}}\times \mathbb B_{D_{\beta}^{\rho}}}}\left| \frac 1n \sum_{i=1}^n
    \varepsilon_i\left(g_{A,b}({\mu_i},{\nu_i})-g_{0,0}({\mu_i},{\nu_i})\right)\right|\Bigg]
   \\
    &\leq 32 \int_0^{D_n/\sqrt n}\sqrt{\log N(\epsilon,\mathbb L_{d}^T\cap \mathbb B_{K_{\beta}^{\rho}}\times \mathbb B_{D_{\beta}^{\rho}},\varkappa_nd'/\sqrt n)}d\epsilon
    \\
    &=32\frac{\varkappa_n}{\sqrt n} \int_0^{D_n/\varkappa_n}\sqrt{\log N(\epsilon,\mathbb L_{d}^T\cap \mathbb B_{K_{\beta}^{\rho}}\times \mathbb B_{D_{\beta}^{\rho}},d')}d\epsilon
    \\
    &\leq 32\frac{\varkappa_n}{\sqrt n}\sqrt{Td(T+1)/2+T} \int_0^{\min\left\{ D_n/\varkappa_n,\sqrt{(K_{\beta}^{\rho})^2+(D_{\beta}^{\rho})^2}\right\}}\sqrt{\frac{2 \sqrt{(K_{\beta}^{\rho})^2+(D_{\beta}^{\rho})^2}}{\epsilon}}d\epsilon
    \\
    &=64\frac{\varkappa_n}{\sqrt n}\sqrt{Td(T+1)/2+T} \sqrt{2 \sqrt{(K_{\beta}^{\rho})^2+(D_{\beta}^{\rho})^2}\min\left\{ D_n/\varkappa_n,\sqrt{(K_{\beta}^{\rho})^2+(D_{\beta}^{\rho})^2}\right\}}
    \\
    &\leq {64\sqrt{2}\varkappa_n}\sqrt{Td(T+1)/2+T}\sqrt{(K_{\beta}^{\rho})^2+(D_{\beta}^{\rho})^2}n^{-1/2} 
\end{aligned}
\end{equation}
In sum, combining \eqref{eq:expectationDecompositionGood}, \eqref{eq:goodEventBd1}, and \eqref{eq:goodEventBd2} and using the fact that 
$\mathbb E_{\mathbb P^{\otimes n}}[\varkappa_n]\leq \sqrt{2\mathbb E_{\mathbb P}\left[ \zeta_1^2\right]}$,
 we obtain that 
\[
%\label{eq:goodEventTotal} 
\begin{aligned}
    \mathbb E_{\mathbb P\otimes n}\left[\left|\inf_{(A,b)\in \mathbb L_d^T\times \mathbb R^T}R_{\mathbb P_n}^{\rho}(A,b)-\inf_{(A,b)\in \mathbb L_d^T\times \mathbb R^T}R_{\mathbb P}^{\rho}(A,b)\right|\mathbbm1_{\mathcal E_n}  \right]\leq 2(C_1+C_2)n^{-1/2}.
\end{aligned}
\]
where 
\[
\begin{aligned}
    C_1&= \sqrt{\mathbb E_{\mathbb P}\left[ \left(\|m_{\nu_1}\|^2+\tr(\rho\Id)+\tr(\Lambda_{\nu_1}(\rho))  \right)^2  \right]}
    \\
    C_2&= {64\sqrt{2}\sqrt{2\mathbb E_{\mathbb P}\left[ \zeta_1^2\right]}}\sqrt{Td(T+1)/2+T}\sqrt{(K_{\beta}^{\rho})^2+(D_{\beta}^{\rho})^2}
\end{aligned}
\]
and $\zeta_1$ is defined in  \eqref{eq:zetaDef} and satisfies 
%\[
%\begin{aligned}
%    \zeta_{1}&= 2\Big(2 K_{\beta}^{\rho}\|\Sigma_{\mu_1}\|_{\mathrm{op}}\rho^{-1}{\sqrt{(K_{\beta}^{\rho})^2\|\Sigma_{\mu_1}\|_{\mathrm{F}}+\rho}}\|\mathcal K(\Sigma_{\nu_1})\|_{\mathrm{F}}
%\\
%&+
%(1+\|m_{\mu_1}\|)(K_{\beta}^{\rho}\|m_{\mu_1}\|+D_\beta^{\rho}+\|m_{\nu_1}\|)+K_{\beta}^{\rho}\|\Sigma_{\mu_1}\|_{\mathrm{F}}
%   \Big)
%\end{aligned}
%\]
%so that 
\[
\begin{aligned}
    \zeta_{1}^2&\leq  12\Big( 4(K_{\beta}^{\rho}\|\Sigma_{\mu_1}\|_{{F}}\rho^{-1})^2\left({{(K_{\beta}^{\rho})^2\|\Sigma_{\mu_1}\|_{\mathrm{F}}+\rho}}\right)\tr(\Lambda_{\nu_1}(\rho))
\\
&+
(1+\|m_{\mu_1}\|)^2(K_{\beta}^{\rho}\|m_{\mu_1}\|+D_\beta^{\rho}+\|m_{\nu_1}\|)^2+(K_{\beta}^{\rho})^2\|\Sigma_{\mu_1}\|_{\mathrm{F}}^2
   \Big).
\end{aligned}
\]
Consequently, $\mathbb E_{\mathbb P}[\zeta_1^2]<\infty$ if, for instance, 
\[
%\label{eq:finitenessConstants}
\begin{aligned}
    \mathbb E_{\mathbb P}\left[\|\Sigma_{\mu}\|_{\mathrm{F}}^2(\|\Sigma_{\mu}\|_{\mathrm{F}}+\rho)\tr(\Lambda_{\nu}(\rho))  \right]<\infty, \mathbb E[\|\Sigma_{\mu}\|_{\mathrm{F}}^2]<\infty,
    \\
    \mathbb E_{\mathbb P}\left[(1+\|m_{\mu}\|)^2(\|m_{\mu}\|+1+\|m_{\nu}\|)^2 \right]<\infty,
\end{aligned}    
\]
which are finite under the given assumptions.

\subsection{Proof of \cref{lem:LipschitzBounds}}
\label{proof:lem:LipschitzBounds}
The proof follows similar lines to the proof of \cref{lem:clusterPoint}. In effect,  
\[
    \begin{aligned}
    &\left|\|A m_{\mu_1}+b-m_{\nu_1}\|^2-\|A' m_{\mu_1}+b'-m_{\nu_1}\|^2\right| 
    \\
    &=  \left|\|A m_{\mu_1}+b-m_{\nu_1}\|-\|A' m_{\mu_1}+b'-m_{\nu_1}\|\right|  \left|\|A m_{\mu_1}+b-m_{\nu_1}\|+\|A' m_{\mu_1}+b'-m_{\nu_1}\|\right|
    \\
    &\leq \|(A-A') m_{\mu_1}+b-b'\|  \left|\|A m_{\mu_1}+b-m_{\nu_1}\|+\|A' m_{\mu_1}+b'-m_{\nu_1}\|\right|\\ 
    &\leq 2(\|A-A'\|_{\mathrm{F}}\|m_{\mu_1}\|+\|b-b'\| ) \left(K_{\beta}^{\rho} \|m_{\mu_1}\|+D_{\beta}^{\rho}+\|m_{\nu_1}\|\right),      
\end{aligned} 
\]
\[
\begin{aligned}
\left|\tr(A\Sigma_{\mu_1}A^{\intercal}- A'\Sigma_{\mu_1}(A')^{\intercal})\right| &\leq \|A-A'\|_{{F}} \|\Sigma_{\mu_1}\|_{\mathrm{F}}(\|A\|_{\mathrm{F}}+\|A'\|_{\mathrm{F}})
\\
&\leq 2 K_{\beta}^{\rho} \|A-A'\|_{{F}} \|\Sigma_{\mu_1}\|_{\mathrm{F}} , 
\end{aligned}
\]
and 
\[
\begin{aligned}
&
\left|\sum_{t=1}^T|(\mathcal K(\Lambda_{\mu_1}(A,\rho))^{\intercal}\mathcal K(\Lambda_{\nu_1}(\rho)))_{tt}|-\sum_{t=1}^T|(\mathcal K(\Lambda_{\mu_1}(A',\rho))^{\intercal}\mathcal K(\Lambda_{\nu_1}(\rho)))_{tt}|\right|
\\
&\leq \sum_{t=1}^T|(\mathcal K(\Lambda_{\mu_1}(A,\rho))^{\intercal}\mathcal K(\Lambda_{\nu_1}(\rho)))_{tt}-(\mathcal K(\Lambda_{\mu_1}(A',\rho))^{\intercal}\mathcal K(\Lambda_{\nu_1}(\rho)))_{tt}|
\\
&= \sum_{t=1}^T|\langle\left(\mathcal K(\Lambda_{\mu_1}(A,\rho))-\mathcal K(\Lambda_{\mu_1}(A',\rho))\right)_{\cdot t},(\mathcal K(\Lambda_{\nu_1}(\rho)))_{\cdot t}\rangle|    \\ 
&\leq  
\sum_{t=1}^T\|\left(\mathcal K(\Lambda_{\mu_1}(A,\rho))-\mathcal K(\Lambda_{\mu_1}(A',\rho))\right)_{\cdot t}\|\|(\mathcal K(\Lambda_{\nu_1}(\rho)))_{\cdot t}\|
\\
&\leq \|\mathcal K(\Lambda_{\mu_1}(A,\rho))-\mathcal K(\Lambda_{\mu_1}(A',\rho))\|_{\mathrm{F}}\|(\mathcal K(\Lambda_{\nu_1}(\rho)))\|_{\mathrm{F}} 
\end{aligned}
\]
so that, by \cref{prop:derivativeLipschitz}, we obtain that 
\[
\begin{aligned}
&
\left|\sum_{t=1}^T|(\mathcal K(\Lambda_{\mu_1}(A,\rho))^{\intercal}\mathcal K(\Lambda_{\nu_1}(\rho)))_{tt}|-\sum_{t=1}^T|(\mathcal K(\Lambda_{\mu_1}(A',\rho))^{\intercal}\mathcal K(\Lambda_{\nu_1}(\rho)))_{tt}|\right|
\\
&\leq \frac{\sqrt{\max\left\{\lambda_{\max}(\Lambda_{\mu_1}(A,\rho)),\lambda_{\max}(\Lambda_{\mu_1}(A',\rho))\right\}}}{\min\left\{\lambda_{\min}(\Lambda_{\mu_1}(A,\rho)),\lambda_{\min}(\Lambda_{\mu_1}(A',\rho))\right\}}\|\mathcal K(\Lambda_{\nu_1}(\rho))\|_{\mathrm{F}} \|\Lambda_{\mu_1}(A,\rho)-\Lambda_{\mu_1}(A',\rho)\|_{\mathrm{F}}
\\
&\leq \rho^{-1}{\sqrt{\max\left\{\lambda_{\max}(\Lambda_{\mu_1}(A,\rho)),\lambda_{\max}(\Lambda_{\mu_1}(A',\rho))\right\}}}\|\mathcal K(\Lambda_{\nu_1}(\rho))\|_{\mathrm{F}} \|A\Sigma_{\mu_1}A^{\intercal}-A' \Sigma_{\mu_1}(A')^{\intercal}\|_{\mathrm{F}}
\\
&\leq 2K_{\beta}^{\rho}\|\Sigma_{\mu_1}\|_{\mathrm{op}}\rho^{-1}{\sqrt{\max\left\{\lambda_{\max}(\Lambda_{\mu_1}(A,\rho)),\lambda_{\max}(\Lambda_{\mu_1}(A',\rho))\right\}}}\|\mathcal K(\Lambda_{\nu_1}(\rho))\|_{\mathrm{F}} \|A-A'\|_{\mathrm{F}}.
\end{aligned}
\]
As $\lambda_{\max}\left( \Lambda_{\mu_1}(A,\rho) \right)\leq (K_{\beta}^{\rho})^2\|\Sigma_{\mu_1}\|_{\mathrm{F}}+\rho$, we have that
\[
\left|g_{A,b}(\mu_1,\nu_1)- g_{A',b'}(\mu_1,\nu_1)\right| \leq \zeta_{1}\left( \|A-A'\|_{\mathrm{F}}+\|b-b'\|\right)
\]

\subsection{Proof of \cref{lem:probBounds}}
\label{proof:lem:probBounds}
We begin by controlling $\mathbb P\left(\mathbb E_{\mathbb P_n}[\|m_{\mu}\|^2]> C_{\mu}  \right)$. As
\[
    \mathbb E_{\mathbb P_n}[\|m_{\mu}\|^2]\leq C_{\mu}/2 + \left|\mathbb E_{\mathbb P_n}[\|m_{\mu}\|^2]- \mathbb E_{\mathbb P}[\|m_{\mu}\|^2]\right| 
\] 
we may apply Chebyshev's inequality to obtain that 
\[
    \begin{aligned}
        \mathbb P\left( \mathbb E_{\mathbb P_n}[\|m_{\mu}\|^2]> C_{\mu}  \right)\leq \mathbb P\left(\left| \mathbb E_{\mathbb P_n}[\|m_{\mu}\|^2]-\mathbb E_{\mathbb P}[\|m_{\mu}\|^2]\right|> C_{\mu}/2  \right)&\leq \frac{\Var_{\mathbb P}(\mathbb E_{\mathbb P_n}[\|m_{\mu}\|^2])}{(\mathbb E_{\mathbb P}[\|m_{\mu}\|^2])^2}
    \\
    &\leq \frac{\mathbb E_{\mathbb P}[\|m_{\mu}\|^4]}{n (\mathbb E_{\mathbb P}[\|m_{\mu}\|^2])^2},
    \end{aligned} 
\]
provided that $\mathbb E_{\mathbb P}[\|m_{\mu}\|^2]\neq 0$.
If, on the other hand, $\mathbb E_{\mathbb P}\left[\|m_{\mu}\|^2  \right]=0$, $\mathbb P\left(\|m_{\mu}\|=0  \right)=1$ and so $\mathbb P\left( \mathbb E_{\mathbb P_n}[\|m_{\mu}\|^2]>0\right)=0$. 
We obtain by a similar calculation that 
\[
\mathbb P\left(\{\mathbb E_{\mathbb P_n}[\|m_{\nu}\|^2+\tr(\Lambda_{\nu}(\rho))]> C_{\nu}  \}  \right)\leq \frac{\mathbb E_{\mathbb P}[\left(\|m_{\nu}\|^2+\tr(\Lambda_{\nu}(\rho))\right)^2]}{n (\mathbb E_{\mathbb P}[\|m_{\nu}\|^2+\tr(\Lambda_{\nu}(\rho))])^2} 
\]
where we note that $\mathbb E_{\mathbb P}[\|m_{\nu}\|^2+\tr(\Lambda_{\nu}(\rho))]>0$.

As for the bound on the probability involving the minimum eigenvalue, 
\[
    \begin{aligned}
   \lambda_{\min}(\Gamma_{\mathbb P_n}) \geq \lambda_{\min}(\Gamma_{\mathbb P_n}-\Gamma_{\mathbb P})+\lambda_{\min}(\Gamma_{\mathbb P}) &\geq  \beta - \left|\lambda_{\min}(\Gamma_{\mathbb P_n}-\Gamma_{\mathbb P})\right|
   \\
   &\geq  \beta - \left\|\Gamma_{\mathbb P_n}-\Gamma_{\mathbb P}\right\|_{\mathrm{F}},
\end{aligned}
\]
and we may decompose $\Gamma_{\mathbb P_n}-\Gamma_{\mathbb P}$ as 
\[
\begin{aligned}
    \Gamma_{\mathbb P_n}- \Gamma_{\mathbb P} &= \mathbb E_{\mathbb P_n}[(m_{\mu}-\mathbb E_{\mathbb P}[m_{\mu}])(m_{\mu}-\mathbb E_{\mathbb P}[m_{\mu}])^{\intercal}] - \mathbb E_{\mathbb P}[(m_{\mu}-\mathbb E_{\mathbb P}[m_{\mu}])(m_{\mu}-\mathbb E_{\mathbb P}[m_{\mu}])^{\intercal}]  
    \\
    &+ \mathbb E_{\mathbb P_n}[\Sigma_{\mu}]-\mathbb E_{\mathbb P}[\Sigma_{\mu}]   -(\mathbb E_{\mathbb P}[m_{\mu}]-\mathbb E_{\mathbb P_n}[m_{\mu}])(\mathbb E_{\mathbb P}[m_{\mu}]-\mathbb E_{\mathbb P_n}[m_{\mu}])^{\intercal}.
\end{aligned}
\]
Conclude that 
\[
    \begin{gathered}
        \left\|\Gamma_{\mathbb P_n}-\Gamma_{\mathbb P}\right\|_{\mathrm{F}} \leq \|R_n\|_{\mathrm{F}}+\|\mathbb E_{\mathbb P}[m_{\mu}]-\mathbb E_{\mathbb P_n}[m_{\mu}]\|^2, \text{ for } 
    \\
    R_n=\mathbb E_{\mathbb P_n}[(m_{\mu}-\mathbb E_{\mathbb P}[m_{\mu}])(m_{\mu}-\mathbb E_{\mathbb P}[m_{\mu}])^{\intercal}+\Sigma_{\mu}] - \mathbb E_{\mathbb P}[(m_{\mu}-\mathbb E_{\mathbb P}[m_{\mu}])(m_{\mu}-\mathbb E_{\mathbb P}[m_{\mu}])^{\intercal}+\Sigma_{\mu}].
    \end{gathered}
\]
Applying Chebyshev's inequality again, we obtain that  
\[
\begin{aligned}
    \mathbb P\left(\{ \lambda_{\min}(\Gamma_{\mathbb P_n})<\beta/2\}  \right) &\leq \mathbb P\left( \{\|R_n\|_{\mathrm{F}}+\|\mathbb E_{\mathbb P}[m_{\mu}]-\mathbb E_{\mathbb P_n}[m_{\mu}]\|^2>\beta/2\}  \right)
\\
&\leq  \mathbb P\left( \{\|R_n\|_{\mathrm{F}}>\beta /4\}\cup\{\|\mathbb E_{\mathbb P}[m_{\mu}]-\mathbb E_{\mathbb P_n}[m_{\mu}]\|^2>\beta/4\}  \right)
\\
&\leq \frac{16}{\beta^2}\mathbb E_{\mathbb P}[\|R_n\|_{\mathrm{F}}^2] + \frac{4}{\beta}\mathbb E_{\mathbb P}\left[\|\mathbb E_{\mathbb P}[m_{\mu}]-\mathbb E_{\mathbb P_n}[m_{\mu}]\|^2   \right]
\\
&=  \frac{16}{n \beta^2}\mathbb E_{\mathbb P}[\|Z_{\mu}-\mathbb E_{\mathbb P}[Z_{\mu}]\|_{\mathrm{F}}^2] + \frac{4}{n\beta}\mathbb E_{\mathbb P}\left[\|m_{\mu}-\mathbb E_{\mathbb P}[m_{\mu}]\|^2   \right],
\end{aligned}
\]
where $Z_{\mu}=(m_{\mu}-\mathbb E_{\mathbb P}[m_{\mu}])(m_{\mu}-\mathbb E_{\mathbb P}[m_{\mu}])^{\intercal}+\Sigma_{\mu}$.

\subsection{Proof of \cref{lem:momentsEmpirical}}
\label{proof:lem:momentsEmpirical}
For the first item, 
    \[
        \begin{aligned}
            \mathbb E_{\mathbb Q_n}^{\otimes m}\left[ \frac 1m \sum_{j=1}^m X_{i,j}\frac 1m \sum_{j=1}^m X_{i,j}^{\intercal} |(\mu_i,\nu_i)_{i=1}^n\right] &= \frac{1}{m^2}\mathbb E_{\mathbb Q_n}^{\otimes m}\left[ \sum_{\substack{j,k=1\\j\neq k}}^m X_{i,j}X_{i,k}^{\intercal} +\sum_{\substack{j=1}}^m X_{i,j}X_{i,j}^{\intercal} |(\mu_i,\nu_i)_{i=1}^n\right]
            \\
            &= \frac 1{m^2}m\left(m-1  \right) m_{\mu_i}m_{\mu_i}^{\intercal} + \frac 1{m^2}m\left( \Sigma_{\mu_i}+ m_{\mu_i}m_{\mu_i}^{\intercal}\right), 
        \end{aligned} 
    \]
    proving the first claimed formula. Taking expectations, $\mathbb E_{\mathbb P^{\otimes n}}\left[ \mathbb E_{\mathbb Q_n}^{\otimes m}\left[\mathbb E_{\hat{\mathbb P}_{n,m}}[m_{\mu}m_{\mu}^{\intercal}]|(\mu_i,\nu_i)_{i=1}^n\right]  \right] = \mathbb E_{\mathbb P}\left[ m_{\mu}m_{\mu}^{\intercal}+\Sigma_{\mu}/m  \right]$ and, taking the trace of the displayed equation prior to taking the expectation, it holds that $
    \mathbb E_{\mathbb P^{\otimes n}}\left[ \mathbb E_{\mathbb Q_n}^{\otimes m}\left[\mathbb E_{\hat{\mathbb P}_{n,m}}[\|m_{\mu}\|^2]|(\mu_i,\nu_i)_{i=1}^n\right]  \right]= \mathbb E_{\mathbb P}\left[ \|m_{\mu}\|^2+\tr(\Sigma_{\mu})/m  \right]$.  

    As for the second point, Isserlis' theorem \cite{isserlis1918} asserts that a sample $(Y_1,\dots, Y_k)$ from a centered Gaussian $\mathcal N(0,\Sigma)$ satisfies  
\begin{equation} 
\mathbb E\Bigg[\Big(\sum_{i=1}^kY_i^2\Big)^2\Bigg] =\sum_{\substack{i,j=1}}^k \mathbb E\Big[Y_i^2Y_j^2\Big]=  \sum_{\substack{i,j=1}}^k\left(\mathbb E[Y_i^2]\mathbb E[Y_j^2] + 2 (\mathbb E[Y_iY_j])^2\right)= \left(\tr( \Sigma)\right)^2+2\tr(\Sigma^2)
\end{equation}
thus $\mathbb E_{\mathbb Q_{n,m}}[\|\frac{1}{m}\sum_{j=1}^mX_{i,j}-m_{\mu_i}\|^4|(\mu_i,\nu_i)_{i=1}^n]=\frac 1{m^2}\left(\tr( \Sigma_{\mu_i})\right)^2+\frac 2{m^2}\tr(\Sigma^2_{\mu_i})$ and so 
\begin{equation}
    \label{eq:momentDecomposition}
\begin{aligned}
& \mathbb E_{\mathbb Q_{n,m}}\Bigg[\Big\|\frac{1}{m}\sum_{j=1}^mX_{i,j}\Big\|^4|(\mu_i,\nu_i)_{i=1}^n\Bigg]
\\
&=  \mathbb E_{\mathbb Q_{n,m}}\Bigg[\Bigg(\Big\|\frac{1}{m}\sum_{j=1}^mX_{i,j}-m_{\mu_i}\Big\|^2+ 2\Big \langle \frac{1}{m}\sum_{j=1}^mX_{i,j}-m_{\mu_i} ,m_{\mu_i}\Big\rangle +\|m_{\mu_i}\|^2\Bigg)^2|(\mu_i,\nu_i)_{i=1}^n\Bigg]
\\ 
&=  \mathbb E_{\mathbb Q_{n,m}}\Bigg[\Big\|\frac{1}{m}\sum_{j=1}^mX_{i,j}-m_{\mu_i}\Big\|^4 + 2\Big\|\frac{1}{m}\sum_{j=1}^mX_{i,j}-m_{\mu_i}\Big\|^2\|m_{\mu_i}\|^2 + \|m_{\mu_i}\|^4 
        \\
    &\hspace{12em}+4 \Big \langle \frac{1}{m}\sum_{j=1}^mX_{i,j}-m_{\mu_i} ,m_{\mu_i}\Big\rangle \Big \langle \frac{1}{m}\sum_{j=1}^mX_{i,j}-m_{\mu_i} ,m_{\mu_i}\Big\rangle|(\mu_i,\nu_i)_{i=1}^n\Bigg],
    \\
 \\ 
 &= \frac 1{m^2} \left(\tr( \Sigma_{\mu_i})\right)^2+\frac 2{m^2}\tr(\Sigma^2_{\mu_i}) +\frac 2{m}\tr\left( \Sigma_{\mu_i}  \right) \|m_{\mu_i}\|^2+\|m_{\mu_i}\|^4 + \frac 4{m} m_{\mu_i}^{\intercal}\Sigma_{\mu_i}m_{\mu_i}   
\end{aligned}
\end{equation}
where we have used the fact that odd maps of mean-zero Gaussian vectors integrate to $0$ by symmetry in the third line. Since $m_{\mu_i}^{\intercal}\Sigma_{\mu_i}m_{\mu_i}\leq \|\Sigma_{\mu_i}\|_{\mathrm{F}}\|m_{\mu_i}\|^2$ and, as $\Sigma_{\mu_i}$ is positive semidefinite, $\tr(\Sigma_{\mu_i}^2)=\sum_{j=1}^{dT} \lambda_j(\Sigma_{\mu_i})^2\leq \tr(\Sigma_{\mu_i})^2$, where $\lambda_j(\Sigma_{\mu_i})$ denotes the $j$-th eigenvalue of $\Sigma_{\mu_i}$.  It follows that 
\[
    \begin{aligned}
        \mathbb E_{\mathbb P^{\otimes n}}\left[\mathbb E_{\mathbb Q_n}^{\otimes m}\left[\mathbb E_{\hat{\mathbb P}_{n,m}}[\| m_{\mu}\|^4]|(\mu_i,\nu_i)_{i=1}^n\right]\right]&\\&
        \hspace{-5em}
        \leq \mathbb E_{\mathbb P}\left[  \frac 3{m^2} \left(\tr( \Sigma_{\mu})\right)^2 +\frac 2{m}\left(\tr\left( \Sigma_{\mu}  \right)+ 2\|\Sigma_{\mu}\|_{\mathrm{F}}\right) \|m_{\mu}\|^2+\|m_{\mu}\|^4 \right].  
    \end{aligned}
\]

The final equality follows from the fact that if $Y_1,\dots,Y_k$ are iid from $\mathcal N(0,\Sigma)$ then  
\[
    \begin{aligned}
    \Cov\left(\sum_{i=1}^kY_{i,s} Y_{i,t},\sum_{j=1}^kY_{j,u} Y_{j,v} \right)&=  k \Cov\left(Y_{1,s} Y_{1,t},Y_{1,u} Y_{1,v}\right)
    \\
    &= k(\mathbb E[Y_{1,s} Y_{1,u}]\mathbb E[Y_{1,t} Y_{1,v}] + \mathbb E[Y_{1,s} Y_{1,v}]\mathbb E[Y_{1,t} Y_{1,u}]),
\end{aligned} 
\]
as follows from the independence of the samples and Isserlis' theorem \cite{isserlis1918};
\[
    \mathbb E[Y_{1,s} Y_{1,t}Y_{1,u} Y_{1,v}] =  \mathbb E[Y_{1,s} Y_{1,t}]\mathbb E[Y_{1,u} Y_{1,v}] + \mathbb E[Y_{1,s} Y_{1,u}]\mathbb E[Y_{1,t} Y_{1,v}] + \mathbb E[Y_{1,s} Y_{1,v}]\mathbb E[Y_{1,t} Y_{1,u}].
\]
%That is, the covariance of $kl$ and $mn$ entries from the Wishart distribution $\mathscr W(\Sigma,m,dT)$ satisfy the above condition.
%Since $(m-1)\hat \Sigma_{\mu_i,m}=\sum_{j=1}^m(X_{i,j}-\hat m_{\mu_i,m})(X_{i,j}-\hat m_{\mu_i,m})^{\intercal}$ is distributed according to $\mathscr W(\Sigma_{\mu_i},m-1,dT)$ 
Since $(m-1)\hat \Sigma_{\mu_i,m}\stackrel{d}=\sum_{j=1}^{m-1}Z'_{i,j}(Z'_{i,j})^{\intercal}$  where $Z'_{i,1},\dots,Z'_{i,m-1} \stackrel{iid}\sim\mathcal N(0,\Sigma_{\mu_i})$  (conditionally on $(\mu_i,\nu_i)$), we therefore have that  
\[
\begin{aligned}
\mathbb E\left[\|\hat \Sigma_{\mu_i,m}-\Sigma_{\mu_i}\|^2_{\mathrm{F}}|(\mu_i,\nu_i)_{i=1}^n\right] &=  \sum_{r,s=1}^{dT}\Var((\hat \Sigma_{\mu_i,m})_{r,s})
\\
&= \frac 1{(m-1)^2}\sum_{r,s=1}^{dT}\Cov\left( \sum_{j=1}^{m-1} \left(Z'_{i,j}\right)_r(Z'_{i,j})_s,  \sum_{j=1}^{m-1} \left(Z'_{i,j}\right)_r(Z'_{i,j})_s \right)
\\
&=  \frac{1}{(m-1)^2} \left((m-1)\sum_{r,s=1}^{dT}\left((\Sigma_{\mu_i})_{r,r}(\Sigma_{\mu_i})_{s,s}+(\Sigma_{\mu_i})_{r,s}^2\right) \right)
\\
&= \frac{1}{m-1}\left(\tr(\Sigma_{\mu_i})^2+\|\Sigma_{\mu_i}\|^2_{\mathrm{F}}  \right).
\end{aligned}
\]

\subsection{Proof of \cref{lem:goodEventEmpirical}}
\label{proof:lem:goodEventEmpirical}
By expanding the squared norm term, we see that 
\[
    \begin{aligned}
        \|Am_{\mu}+b-m_{\nu}\|^2- \|Am_{\mu}'+b-m_{\nu}'\|^2\hspace{-5em}&
        \\
        &=\|Am_{\mu}\|^2 +2\langle Am_{\mu},b-m_{\nu}\rangle+\|b\|^2-2\langle b,m_{\nu}\rangle+\|m_{\nu}\|^2
        \\
        &- \|Am_{\mu}'\|^2 -2\langle Am_{\mu}',b-m_{\nu}'\rangle-\|b\|^2+2\langle b,m_{\nu}'\rangle-\|m_{\nu}'\|^2
        \\
        &= \tr(A(m_{\mu}m_{\mu}^{\intercal}- m_{\mu}'(m_{\mu}')^{\intercal})A^{\intercal})+2\langle A(m_{\mu}-m_{\mu}'),b\rangle 
        \\
        &- 2 \tr(A(m_{\mu}m_{\nu}^{\intercal}-m_{\mu}'(m_{\nu}')^{\intercal}))-2 \langle b, m_{\nu}-m_{\nu}'\rangle + \|m_{\nu}\|^{2}-\|m_{\nu}'\|^{2}
    \end{aligned} 
\] so that 
\begin{equation}
    \label{eq:goodEvent}
    \begin{aligned}
        &\mathbb E_{\mathbb P^{\otimes n}}\Bigg[\mathbb E_{\mathbb Q_{n,m}}\Bigg[\Big|\inf_{(A,b)\in \mathbb L_d^T\times \mathbb R^T}R_{\hat{\mathbb P}_{n,m}}^{\rho}(A,b)-\inf_{(A,b)\in \mathbb L_d^T\times \mathbb R^T}R_{\mathbb P}^{\rho}(A,b)\Big|\mathbbm 1_{\mathcal E_{n,m}}|(\mu_i,\nu_i)_{i=1}^n\Bigg]\Bigg]
        \\
        &\leq \mathbb E_{\mathbb P^{\otimes n}}\Bigg[\mathbb E_{\mathbb Q_{n,m}}\Bigg[
        (K_{\beta}^{\rho})^2\|\mathbb E_{\hat{\mathbb P}_{n,m}}[m_{\mu}m_{\mu}^{\intercal}]-\mathbb E_{{\mathbb P} }[m_{\mu}m_{\mu}^{\intercal}]\|_{\mathrm{F}} + 2D_{\beta}^{\rho}K_{\beta}^{\rho}\|\mathbb E_{\hat{\mathbb P}_{n,m}}[m_{\mu}]-\mathbb E_{{\mathbb P}}[m_{\mu}]\| 
        \\
        &+ 2K_{\beta}^{\rho} \|\mathbb E_{\hat{\mathbb P}_{n,m}}[m_{\mu}m_{\nu}^{\intercal}]-\mathbb E_{{\mathbb P}}[m_{\mu}m_{\nu}^{\intercal}]\|_{\mathrm{F}}+ 2D_{\beta}^{\rho}\|\mathbb E_{\hat{\mathbb P}_{n,m}}[m_{\nu}]-\mathbb E_{{\mathbb P}}[m_{\nu}]\|
        \\
        &+\left|\mathbb E_{\hat{\mathbb P}_{n,m}}[\|m_{\nu}\|^2]-\mathbb E_{{\mathbb P}}[\|m_{\nu}\|^2]\right| + (K_{\beta}^{\rho})^2\|\mathbb E_{\hat{\mathbb P}_{n,m}}[\Sigma_{\mu}]-\mathbb E_{{\mathbb P}}[\Sigma_{\mu}]\|_{\mathrm{F}}+\left|\mathbb E_{\hat{\mathbb P}_{n,m}}[\tr(\Sigma_{\nu})]-\mathbb E_{{\mathbb P}}[\tr(\Sigma_{\nu})]\right| 
        \\
&+2\sup_{(A,b)\in \mathbb L_d^T\cap \mathbb B_{K_{\beta}^{\rho}}\times \mathbb B_{D_{\beta}^{\rho}}}\left|\mathbb E_{\hat{\mathbb P}_{n,m}}\left[\sum_{t=1}^T|(\mathcal K(\Lambda_{\mu}(A,\rho))^{\intercal}\mathcal K(\Lambda_{\nu}(\rho)))_{tt}|\right]\right.\\&\hspace{18em}\left.-\mathbb E_{{\mathbb P}}\left[\sum_{t=1}^T|(\mathcal K(\Lambda_{\mu}(A,\rho))^{\intercal}\mathcal K(\Lambda_{\nu}(\rho)))_{tt}|\right]\right|(\mu_i,\nu_i)_{i=1}^n\Bigg]\Bigg]. 
    \end{aligned}
\end{equation}
The terms involving simple moments can be controlled as follows, see \cref{proof:lem:simpleMomentBounds} for details. 
\begin{lem}
    \label[lem]{lem:simpleMomentBounds} 
    The following bounds hold:  
    \begin{enumerate}
        \item $\mathbb E_{\mathbb P^{\otimes n}}\Big[\mathbb E_{\mathbb Q_{n,m}}\Big[\|\mathbb E_{\hat{\mathbb P}_{n,m}}[m_{\mu}]-\mathbb E_{{\mathbb P}}[m_{\mu}]\| | (\mu_i,\nu_i)_{i=1}^{n}\Big]\Big]
            \leq \frac 1{\sqrt n} \sqrt{\frac 1m\mathbb E_{\mathbb P}[\tr(\Sigma_{\mu})]+\tr(\cov_{\mathbb P}(m_{\mu}))}$, and  $\mathbb E_{\mathbb P^{\otimes n}}\Big[\mathbb E_{\mathbb Q_{n,m}}\Big[\|\mathbb E_{\hat{\mathbb P}_{n,m}}[m_{\nu}]-\mathbb E_{{\mathbb P}}[m_{\nu}]\| | (\mu_i,\nu_i)_{i=1}^{n}\Big]\Big]\leq \frac 1{\sqrt n} \sqrt{\frac 1m\mathbb E_{\mathbb P}[\tr(\Sigma_{\nu})]+\tr(\cov_{\mathbb P}(m_{\nu}))}$,
        \item Letting $V_1=\mathbb E_{\mathbb P}[\tr(\Sigma_{\mu})^2+\|\Sigma_{\mu}\|^2_{\mathrm{F}}]$ and $V_2=\mathbb E_{\mathbb P}[\|\Sigma_{\mu}-\mathbb E_{\mathbb P}[\Sigma_{\mu}]\|^2_{\mathrm{F}}]$, we have that \[\mathbb E_{\mathbb P^{\otimes n}}\Big[\mathbb E_{\mathbb Q_{n,m}}\Big[\|\mathbb E_{\hat{\mathbb P}_{n,m}}[\Sigma_{\mu}]-\mathbb E_{{\mathbb P}}[\Sigma_{\mu}]\|_{\mathrm{F}} | (\mu_i,\nu_i)_{i=1}^{n}\Big]\Big]
        \leq \frac 1{\sqrt n}\sqrt{\frac 1{m-1}V_1+V_2},\] 
\item $\mathbb E_{\mathbb P^{\otimes n}}\Big[\mathbb E_{\mathbb Q_{n,m}}\Big[|\mathbb E_{\hat{\mathbb P}_{n,m}}[\tr(\Sigma_{\nu})]-\mathbb E_{{\mathbb P}}[\tr(\Sigma_{\nu})]| | (\mu_i,\nu_i)_{i=1}^{n}\Big]\Big]
    \leq\frac 1{\sqrt n}\sqrt{\Var_{\mathbb P}(\tr(\Sigma_{\nu}))+\frac{2}{m-1}\mathbb E_{\mathbb P}[\tr(\Sigma_{\nu}^2)]}$,
\item letting $T_m(\mu)=\frac{B_1(\mu)}{m^2}+\frac{B_2(\mu)}m+B_3(\mu)$ with the constants defined in Item 2 of \cref{lem:momentsEmpirical}, $\mathbb E_{\mathbb P^{\otimes n}}\Big[\mathbb E_{\mathbb Q_{n,m}}\left[
        \|\mathbb E_{\hat{\mathbb P}_{n,m}}[m_{\mu}m_{\mu}^{\intercal}]-\mathbb E_{{\mathbb P} }[m_{\mu}m_{\mu}^{\intercal}]\|_{\mathrm{F}}|(\mu_i,\nu_i)_{i=1}^n\right]\Big]
        \leq \frac{1}{\sqrt n}\sqrt{T_m(\mu)}
        +\frac 1m  \big\|\mathbb E_{\mathbb P}[\Sigma_{\mu}]\big\|_{\mathrm{F}},$

    \item 
    $\mathbb E_{\mathbb P^{\otimes n}}\Big[\mathbb E_{\mathbb Q_{n,m}}\left[
    \|\mathbb E_{\hat{\mathbb P}_{n,m}}[m_{\mu}m_{\nu}^{\intercal}]-\mathbb E_{{\mathbb P} }[m_{\mu}m_{\nu}^{\intercal}]\|_{\mathrm{F}}|(\mu_i,\nu_i)_{i=1}^n\right]\Big]\leq \frac{\left(T_m(\mu)T_m(\nu)\right)^{1/4}}{\sqrt n}+\frac{\sqrt{\mathbb E_{\mathbb P}[\tr(\Sigma_{\mu})]\mathbb E_{\mathbb P}[\tr(\Sigma_{\nu})]}}m,$
\item $\mathbb E_{\mathbb P^{\otimes n}}\Big[\mathbb E_{\mathbb Q_{n,m}}\left[
        \big|\mathbb E_{\hat{\mathbb P}_{n,m}}[\|m_{\nu}\|^2]-\mathbb E_{{\mathbb P} }[\|m_{\nu}\|^2]\big||(\mu_i,\nu_i)_{i=1}^n\right]\Big]
        \leq \frac{1}{\sqrt n}\sqrt{T_m(\nu)}
        + \frac 1m|\mathbb E[\tr(\Sigma_{\nu})]|.$
\end{enumerate}
\end{lem}

As for the term involving Cholesky factorizations, 
\begin{equation}
    \label{eq:CholeskyDecompInit}
    \begin{aligned}
        &\left|\mathbb E_{\hat{\mathbb P}_{n,m}}\left[\sum_{t=1}^T|(\mathcal K(\Lambda_{\mu}(A,\rho))^{\intercal}\mathcal K(\Lambda_{\nu}(\rho)))_{tt}|\right]-\mathbb E_{{\mathbb P}}\left[\sum_{t=1}^T|(\mathcal K(\Lambda_{\mu}(A,\rho))^{\intercal}\mathcal K(\Lambda_{\nu}(\rho)))_{tt}|\right]\right|
   \\
   &\leq \left|\mathbb E_{\hat{\mathbb P}_{n,m}}\left[\sum_{t=1}^T|(\mathcal K(\Lambda_{\mu}(A,\rho))^{\intercal}\mathcal K(\Lambda_{\nu}(\rho)))_{tt}|\right]-\frac 1n \sum_{i=1}^n\sum_{t=1}^T|(\mathcal K(\Lambda_{\mu_i}(A,\rho))^{\intercal}\mathcal K(\Lambda_{\nu_i}(\rho)))_{tt}| \right|
   \\
   &+\left|\frac 1n \sum_{i=1}^n\sum_{t=1}^T|(\mathcal K(\Lambda_{\mu_i}(A,\rho))^{\intercal}\mathcal K(\Lambda_{\nu_i}(\rho)))_{tt}|-\mathbb E_{{\mathbb P}}\left[\sum_{t=1}^T|(\mathcal K(\Lambda_{\mu}(A,\rho))^{\intercal}\mathcal K(\Lambda_{\nu}(\rho)))_{tt}|\right] \right|. 
    \end{aligned} 
\end{equation}
The final term can be analyzed by following the same rationale as in the proof of \cref{lem:symmetrization} which yields that 
\begin{equation}
    \label{eq:CholeskyDecomp2}
    \begin{aligned}
    &\mathbb E_{\mathbb P^{\otimes n}}\left[\sup_{(A,b)\in \mathbb L_d^T\cap  \mathbb B_{K_{\beta}^{\rho}}\times \mathbb B_{D_{\beta}^{\rho}}}\left|\frac 1n \sum_{i=1}^n\sum_{t=1}^T|(\mathcal K(\Lambda_{\mu_i}(A,\rho))^{\intercal}\mathcal K(\Lambda_{\nu_i}(\rho)))_{tt}|\right.\right.
    \\
    &\hspace{15em}\left.\left.-\mathbb E_{{\mathbb P}}\left[\sum_{t=1}^T|(\mathcal K(\Lambda_{\mu}(A,\rho))^{\intercal}\mathcal K(\Lambda_{\nu}(\rho)))_{tt}|\right] \right|  \right]
        \\
        &\leq  2\alpha n^{-1/2}+ 2\sqrt{\mathbb E_{\mathbb P}\left[\Big|\sum_{t=1}^T|(\mathcal K(\Lambda_{\mu}(0,\rho))^{\intercal}\mathcal K(\Lambda_{\nu}(\rho)))_{tt}|\Big|^2  \right]}n^{-1/2}
    \end{aligned}    
\end{equation}
where 
\[
    \begin{aligned}
    \alpha &=  64 \sqrt{2}\sqrt{12\mathbb E_{\mathbb P}[\zeta^2]}\sqrt{dT(T+1)/2}{K_{\beta}^{\rho}}
    \\
    \zeta(\mu,\nu) &=  2K_{\beta}^{\rho}\|\Sigma_{\mu}\|_{\mathrm{op}}\rho^{-1} \sqrt{(K_{\beta}^{\rho})^2\|\Sigma_{\mu}\|_{\mathrm{F}}+\rho} \|\mathcal K\Lambda_{\nu}(\rho)\|_{\mathrm{F}}
    \end{aligned}
\] 
so that $\alpha<\infty$, following the same logic as the proof of \cref{lem:symmetrization}.
Conclude by noting that 
\[
    \begin{aligned}
\mathbb E_{\mathbb P}\left[\Big|\sum_{t=1}^T|(\mathcal K(\Lambda_{\mu}(0,\rho))^{\intercal}\mathcal K(\Lambda_{\nu}(\rho)))_{tt}|\Big|^2  \right]&\leq \mathbb E_{\mathbb P}\left[\|\mathcal K(\Lambda_{\mu}(0,\rho))\|^2_{\mathrm{F}}\|\mathcal K(\Lambda_{\nu}(\rho))\|^2_{\mathrm{F}}  \right]
\\
&= \mathbb E_{\mathbb P}\left[\tr(\rho\Id)\tr(\Lambda_{\nu}(\rho))  \right]
\end{aligned}
\]
which is finite.
For the remaining term, we show in \cref{proof:lem:choleskyBound} that the following result holds.
\begin{lem}
    \label[lem]{lem:choleskyBound} Letting $S_l(m)=1+\sqrt{\frac{l+1}{m-1}}$, we have that
\[
    \begin{aligned}
    &\mathbb E_{\mathbb P^{\otimes n}}\left[\mathbb E_{\mathbb Q_{n,m}}\left[\sup_{(A,b)\in \mathbb L_d^T\cap \mathbb B_{K_{\beta}^{\rho}}\times \mathbb B_{D_{\beta}^{\rho}}}\left|\sum_{t=1}^T|(\mathcal K(A\hat \Sigma_{\mu_i,m}A^{\intercal}+\rho\Id)^{\intercal}\mathcal K(\hat \Sigma_{\nu_i,m}+\rho\Id))_{tt}|\right.\right.\right.
\\
&\hspace{16em}\left.\left.\left.-\sum_{t=1}^T|(\mathcal K(\Lambda_{\mu_i}(A,\rho))^{\intercal}\mathcal K(\Lambda_{\nu_i}(\rho)))_{tt}|\right||(\mu_i,\nu_i)_{i=1}^n\right]\right] 
    \\
    &\leq (m-1)^{-1/2}\left(\frac{\sqrt{{dT+1}}(K_{\beta}^{\rho})^2 }{\rho}L_1(m)+\frac{\sqrt{T+1}}{\rho}L_2(m)  \right)
\end{aligned}
\]
where 
\[
    \begin{aligned}
        L_1(m) &= \sqrt{{{(K_{\beta}^{\rho})^2\left(1+\sqrt{\frac{dT+1}{m-1}}\right)\mathbb E_{\mathbb P}\left[ \tr(\Lambda_{\nu}(\rho))\|\Sigma_{\mu}\|_{\mathrm{F}}\right]+\rho\mathbb E_{\mathbb P}\left[ \tr(\Lambda_{\nu}(\rho))\right] }}}\sqrt{\mathbb E_{\mathbb P}[\|\Sigma_{\mu}\|_{\mathrm{F}}^2]}
        \\
        L_2(m) &= \sqrt{\mathbb E_{\mathbb P}\left[\left((K_{\beta}^{\rho})^2S_{dT}(m)\|\Sigma_{\mu}\|_{\mathrm{F}} +\rho T\right)\left(S_{T}(m)\|\Sigma_{\nu}\|_{\mathrm{F}}+\rho \right)\right]}\sqrt{\mathbb E_{\mathbb P}[\|\Sigma_{\nu}\|_{\mathrm{F}}^2]}.  
\end{aligned}
\]
\end{lem}

Inserting the bounds in \cref{lem:simpleMomentBounds} into \eqref{eq:goodEvent} and applying the above bounds for the term involving Cholesky decompositions, we obtain that 
\[
    %\label{eq:goodEventFinal}
    \begin{aligned}
        &\mathbb E_{\mathbb P^{\otimes n}}\Bigg[\mathbb E_{\mathbb Q_{n,m}}\Bigg[\Big|\inf_{(A,b)\in \mathbb L_d^T\times \mathbb R^T}R_{\hat{\mathbb P}_{n,m}}^{\rho}(A,b)-\inf_{(A,b)\in \mathbb L_d^T\times \mathbb R^T}R_{\mathbb P}^{\rho}(A,b)\Big|\mathbbm 1_{\mathcal E_{n,m}}|(\mu_i,\nu_i)_{i=1}^n\Bigg]\Bigg]
        \\
        &\leq (K_{\beta}^{\rho})^2\left(n^{-1/2}\sqrt{T_m(\mu)}+m^{-1} \|\mathbb E_{\mathbb P}[\Sigma_{\mu}]\|_{\mathrm{F}}\right) + 2D_{\beta}^{\rho}K_{\beta}^{\rho}n^{-1/2}\sqrt{m^{-1}\mathbb E_{\mathbb P}[\tr(\Sigma_{\mu})] +\tr(\Cov_{\mathbb P}(m_{\mu}))}
        \\
        &+ 2D_{\beta}^{\rho}n^{-1/2}\sqrt{m^{-1}\mathbb E_{\mathbb P}[\tr(\Sigma_{\nu})] +\tr(\Cov_{\mathbb P}(m_{\nu}))}+2K_{\beta}^{\rho}\left(\frac{\left(T_m(\mu)T_m(\nu)\right)^{1/4}}{\sqrt n}+\frac{\sqrt{\mathbb E_{\mathbb P}[\tr(\Sigma_{\mu})]\mathbb E_{\mathbb P}[\tr(\Sigma_{\nu})]}}m\right)
        \\
        &+ n^{-1/2}\sqrt{T_m(\nu)}+m^{-1}|\mathbb E[\tr(\Sigma_{\nu})]| +
        (K_{\beta}^{\rho})^2n^{-1/2}\sqrt{(m-1)^{-1}V_1+V_2}
        \\
        &+n^{-1/2}\sqrt{\Var_{\mathbb P}\left(\tr(\Sigma_{\nu})  \right)+\frac 2{m-1}\mathbb E_{\mathbb P}\left[\tr(\Sigma_{\nu}^2)  \right]}
        +4\alpha n^{-1/2}+ 4\sqrt{\mathbb E_{\mathbb P}\left[\tr(\rho\Id)\tr(\Lambda_{\nu}(\rho))  \right]}n^{-1/2}
        \\
        &+2(m-1)^{-1/2}\left(\frac{\sqrt{{dT+1}}(K_{\beta}^{\rho})^2 }{\rho}L_1(m)+\frac{\sqrt{T+1}}{\rho}L_2(m)  \right),  
    \end{aligned}
\]
proving the claimed result with 
\begin{equation}
    \label{eq:goodEventFinal}
    \begin{aligned}
        K_1(m) &= (K_{\beta}^{\rho})^2\sqrt{T_m(\mu)}+2D_{\beta}^{\rho}K_{\beta}^{\rho}\sqrt{m^{-1}\mathbb E_{\mathbb P}[\tr(\Sigma_{\mu})]+\tr(\Cov_{\mathbb P}(m_{\mu}))}+ 2K_{\beta}^{\rho}{\left(T_m(\mu)T_m(\nu)\right)^{1/4}}  
        \\
&+2D_{\beta}^{\rho}\sqrt{m^{-1}\mathbb E_{\mathbb P}[\tr(\Sigma_{\nu})] +\tr(\Cov_{\mathbb P}(m_{\nu}))}+ \sqrt{T_m(\nu)}        + \sqrt{\Var_{\mathbb P}\left(\tr(\Sigma_{\nu})  \right)+\frac 2{m-1}\mathbb E_{\mathbb P}\left[\tr(\Sigma_{\nu}^2)  \right]} 
\\
&+ (K_{\beta}^{\rho})^2\sqrt{\frac{\mathbb E_{\mathbb P}[\tr(\Sigma_{\mu})^2+\|\Sigma_{\mu}\|^2_{\mathrm{F}}]}{m-1}+\mathbb E_{\mathbb P}[\|\Sigma_{\mu}-\mathbb E_{\mathbb P}[\Sigma_{\mu}]\|^2_{\mathrm{F}}]} + 4\alpha +4\sqrt{\mathbb E_{\mathbb P}\left[\tr(\rho\Id)\tr(\Lambda_{\nu}(\rho))  \right]}
\\
        K_2 &=(K_{\beta}^{\rho})^2 \|\mathbb E_{\mathbb P}[\Sigma_{\mu}]\|_{\mathrm{F}} +  
        2K_{\beta}^{\rho}\sqrt{\mathbb E_{\mathbb P}[\tr(\Sigma_{\mu})]\mathbb E_{\mathbb P}[\tr(\Sigma_{\nu})]}+|\mathbb E_{\mathbb P}[\tr(\Sigma_{\nu})]| 
\\
K_3(m)&= 2\left(\frac{\sqrt{{dT+1}}(K_{\beta}^{\rho})^2 }{\rho}L_1(m)+\frac{\sqrt{T+1}}{\rho}L_2(m)  \right).  
    \end{aligned} 
\end{equation}

Conclude by noting that  $T_m(\mu)\leq B_{1}(\mu)+B_2(\mu)+B_3(\mu)$ since $m\geq 2$  
and 
\begin{equation}
    \label{eq:Bfinite}
    \begin{aligned}
        B_1(\mu)&=3\mathbb E_{\mathbb P}\left[ \tr(\Sigma_{\mu})^2  \right] \leq 3dT\mathbb E_{\mathbb P}\left[ \|\Sigma_{\mu}\|^2_{\mathrm{F}}  \right]<\infty, 
        \\
        B_2(\mu)&=2\mathbb E_{\mathbb P}\left[(\tr(\Sigma_{\mu})+2\|\Sigma_{\mu}\|_{\mathrm{F}})\|m_{\mu}\|^2  \right]\leq 2\left(2+dT\right)\mathbb E_{\mathbb P}\left[\|\Sigma_{\mu}\|_{\mathrm{F}}\|m_{\mu}\|^2  \right]
        \\
        &\leq 2\left(2+dT\right)\sqrt{\mathbb E_{\mathbb P}\left[\|\Sigma_{\mu}\|_{\mathrm{F}}^2\right]}\sqrt{\mathbb E_{\mathbb P}\left[\|m_{\mu}\|^4  \right]}<\infty 
        \\
        B_3(\mu)&=\mathbb E_{\mathbb P}\left[ \|m_{\mu}\|^4 \right]<\infty,
    \end{aligned}
\end{equation}
where the finiteness of the different moments  follows from the assumptions in the statement of \cref{thm:sampleComplexityEmpirical}. To see that the remaining expectations are finite, observe that 
\begin{equation}
    \label{eq:Mfinite}
    \begin{aligned}
    \mathbb E_{\mathbb P}\left[ \tr(\Sigma_{\mu}) \right]&\leq dT \mathbb E_{\mathbb P}[\|\Sigma_{\mu}\|_{\mathrm{F}}]\leq dT\sqrt{\mathbb E_{\mathbb P}\left[\|\Sigma_{\mu}\|_{\mathrm{F}}^2  \right]}<\infty,
    \\
    \mathbb E_{\mathbb P}\left[  \tr(\Sigma_{\nu}) \right]&\leq\sqrt{\mathbb E_{\mathbb P}\left[  \tr(\Sigma_{\nu})^2 \right]}\leq \sqrt{\mathbb E_{\mathbb P}\left[  \left(\|m_{\nu}\|^2+\tr(\rho\Id)+\tr(\Sigma_{\nu})\right)^2 \right]}<\infty 
        \\
        \mathbb E_{\mathbb P}\left[\tr(\Cov_{\mathbb P}(m_{\mu}))  \right] &\leq \mathbb E_{\mathbb P}\left[\|m_{\mu}\|^2  \right]\leq\sqrt{\mathbb E_{\mathbb P}\left[\|m_{\mu}\|^4  \right]}<\infty
        \\
\mathbb E_{\mathbb P}\left[\tr(\Cov_{\mathbb P}(m_{\nu}))  \right]&\leq
        \mathbb E_{\mathbb P}\left[\|m_{\nu}\|^2  \right]\leq \mathbb E_{\mathbb P}\left[(1+\|m_{\mu}\|)^2(1+\|m_{\mu}\|+\|m_{\nu}\|)^2  \right]<\infty
        \\
    \mathbb E_{\mathbb P}\left[\|\Sigma_{\mu}-\mathbb E_{\mathbb P}[\Sigma_{\mu}]\|_{\mathrm{F}}^2  \right]&\leq \mathbb E_{\mathbb P}\left[\|\Sigma_{\mu}\|^2_{\mathrm{F}}  \right]<\infty
    \\
    \Var_{\mathbb P}\left(\tr(\Sigma_{\nu})  \right)&\leq \mathbb E_{\mathbb P}\left[ \tr(\Sigma_{\nu})^2  \right]\leq {\mathbb E_{\mathbb P}\left[  \left(\|m_{\nu}\|^2+\tr(\rho\Id)+\tr(\Sigma_{\nu})\right)^2 \right]}<\infty
    \\
    \|\mathbb E_{\mathbb P}[\Sigma_{\mu}]\|_{\mathrm{F}}&\leq \mathbb E_{\mathbb P}[\|\Sigma_{\mu}\|_{\mathrm{F}}]<\infty 
\\
\mathbb E_{\mathbb P}\left[\tr(\Sigma_{\nu}^2)  \right]&\leq T\mathbb E\left[\tr(\Sigma_{\nu})^2  \right]<\infty
    \end{aligned}
\end{equation}
where the final inequality follows from the fact that $\tr(\Sigma_{\nu}^2)\leq \sum_{j=1}^T\lambda_j(\Sigma_{\nu}^2)=\sum_{j=1}^T\lambda_j(\Sigma_{\nu})^2\leq \tr(\Sigma_{\nu})^2$ noting that $\Sigma_{\nu}$ is always positive semidefinite. Furthermore, $L_1(m)\leq L_1(2)<\infty$ and $L_2(m)\leq L_2(2)<\infty$, where these final constants are finite due to the above arguments.

\subsection{Proof of \cref{lem:simpleMomentBounds}}
\label{proof:lem:simpleMomentBounds}
First, 
\begin{equation}
    \label{eq:goodbnd1}
    \begin{aligned}
    &\mathbb E_{\mathbb P^{\otimes n}}\Big[\mathbb E_{\mathbb Q_{n,m}}\Big[\|\mathbb E_{\hat{\mathbb P}_{n,m}}[m_{\mu}]-\mathbb E_{{\mathbb P}}[m_{\mu}]\| | (\mu_i,\nu_i)_{i=1}^{n}\Big]\Big]
    \\
    &\leq \sqrt{\mathbb E_{\mathbb P^{\otimes n}}\Big[\mathbb E_{\mathbb Q_{n,m}}\Big[\|\mathbb E_{\hat{\mathbb P}_{n,m}}[m_{\mu}]-\mathbb E_{{\mathbb P}}[m_{\mu}]\|^2| (\mu_i,\nu_i)_{i=1}^{n}\Big]\Big]}
    \\
    &= \sqrt{\mathbb E_{\mathbb P^{\otimes n}}\Big[\mathbb E_{\mathbb Q_{n,m}}\Big[\Big\|\frac{1}{n}\sum_{i=1}^n\Big(\frac 1m \sum_{j=1}^mX_{i,j}-m_{\mu_i}\Big)\Big\|^2| (\mu_i,\nu_i)_{i=1}^{n}\Big]\Big] + \mathbb E_{\mathbb P^{\otimes n}}\Big[ \Big\| \frac 1 n\sum_{i=1}^nm_{\mu_i}-\mathbb E_{\mathbb P}[m_{\mu}]  \Big\|^2\Big]} 
    \\
    &=\frac 1{\sqrt n} \sqrt{\frac 1m\mathbb E_{\mathbb P}[\tr(\Sigma_{\mu})]+\tr(\cov_{\mathbb P}(m_{\mu}))}.
\end{aligned} 
\end{equation}
A corresponding bound therefore holds for $\mathbb E_{\mathbb P^{\otimes n}}\Big[\mathbb E_{\mathbb Q_{n,m}}\Big[\|\mathbb E_{\hat{\mathbb P}_{n,m}}[m_{\nu}]-\mathbb E_{{\mathbb P}}[m_{\nu}]\| | (\mu_i,\nu_i)_{i=1}^{n}\Big]\Big]$. 
Next,  
\begin{equation}
    \label{eq:goodbnd2}
    \begin{aligned}
    &\mathbb E_{\mathbb P^{\otimes n}}\Big[\mathbb E_{\mathbb Q_{n,m}}\Big[\|\mathbb E_{\hat{\mathbb P}_{n,m}}[\Sigma_{\mu}]-\mathbb E_{{\mathbb P}}[\Sigma_{\mu}]\|_{\mathrm{F}} | (\mu_i,\nu_i)_{i=1}^{n}\Big]\Big]
    \\
    &\leq \sqrt{\mathbb E_{\mathbb P^{\otimes n}}\Big[\mathbb E_{\mathbb Q_{n,m}}\Big[\|\mathbb E_{\hat{\mathbb P}_{n,m}}[\Sigma_{\mu}]-\mathbb E_{{\mathbb P}}[\Sigma_{\mu}]\|_{\mathrm{F}}^2| (\mu_i,\nu_i)_{i=1}^{n}\Big]\Big]}
    \\
    &= \sqrt{\mathbb E_{\mathbb P^{\otimes n}}\Big[\mathbb E_{\mathbb Q_{n,m}}\Big[\Big\|\frac 1 n\sum_{i=1}^n\left(\hat{\Sigma}_{\mu_i,m}-\Sigma_{\mu_i}\right)\Big\|_{\mathrm{F}}^2+\Big\|\frac 1 n\sum_{i=1}^n\left(\Sigma_{\mu_i}-\mathbb E_{\mathbb P}[\Sigma_{\mu}]\right)\Big\|_{\mathrm{F}}^2| (\mu_i,\nu_i)_{i=1}^{n}\Big]\Big]} 
  %  \\
  %  &= \frac 1{\sqrt n} \sqrt{\frac 1m\mathbb E_{\mathbb P^{\otimes n}}\Big[\mathbb E_{\mathbb Q_{n,m}}\Big[\Big\|\frac 1 n\sum_{i=1}^n\left(\hat{\Sigma}_{\mu_i,m}-\Sigma_{\mu_i}\right)\Big\|_{\mathrm{F}}^2+\Big\|\frac 1 n\sum_{i=1}^n\left(\Sigma_{\mu_i}-\mathbb E_{\mathbb P}[\Sigma_{\mu}]\right)\Big\|_{\mathrm{F}}^2| (\mu_i,\nu_i)_{i=1}^{n}\Big]\Big]} 
    \\
&= \frac 1{\sqrt n}\sqrt{\frac 1{m-1}\mathbb E_{\mathbb P}[\tr(\Sigma_{\mu})^2+\|\Sigma_{\mu}\|^2_{\mathrm{F}}]+\mathbb E_{\mathbb P}[\|\Sigma_{\mu}-\mathbb E_{\mathbb P}[\Sigma_{\mu}]\|^2_{\mathrm{F}}]}
\end{aligned} 
\end{equation}
where we have applied Item 3 in \cref{lem:momentsEmpirical}.

Since  $\mathbb E_{\mathbb Q_{n,m}}\Big[\hat \Sigma_{\nu_i,m} | (\mu_i,\nu_i)_{i=1}^{n}\Big]=\Sigma_{\nu_i}$ the law of total variance yields that 
\begin{equation}
\label{eqn:goodbnd3}
    \begin{aligned}
        &\mathbb E_{\mathbb P^{\otimes n}}\Big[\mathbb E_{\mathbb Q_{n,m}}\Big[|\mathbb E_{\hat{\mathbb P}_{n,m}}[\tr(\Sigma_{\nu})]-\mathbb E_{{\mathbb P}}[\tr(\Sigma_{\nu})]| | (\mu_i,\nu_i)_{i=1}^{n}\Big]\Big]
    \\
    &\leq \sqrt{\mathbb E_{\mathbb P^{\otimes n}}\Big[\mathbb E_{\mathbb Q_{n,m}}\Big[|\mathbb E_{\hat{\mathbb P}_{n,m}}[\tr(\Sigma_{\nu})]-\mathbb E_{{\mathbb P}}[\tr(\Sigma_{\nu})]|^2| (\mu_i,\nu_i)_{i=1}^{n}\Big]\Big]}
    \\ 
    &=\frac 1{\sqrt n}\sqrt{\Var_{\mathbb P}(\tr(\Sigma_{\nu}))+\frac{2}{m-1}\mathbb E_{\mathbb P}[\tr(\Sigma_{\nu}^2)]}.
\end{aligned} 
\end{equation}

Furthermore, 
\[
    \begin{aligned} 
        &\mathbb E_{\mathbb P^{\otimes n}}\Big[\mathbb E_{\mathbb Q_{n,m}}\left[
        \|\mathbb E_{\hat{\mathbb P}_{n,m}}[m_{\mu}m_{\nu}^{\intercal}]-\mathbb E_{{\mathbb P} }[m_{\mu}m_{\nu}^{\intercal}]\|_{\mathrm{F}}|(\mu_i,\nu_i)_{i=1}^n\right]\Big]
        \\  
        &\leq \sqrt{\mathbb E_{\mathbb P^{\otimes n}}\Big[\mathbb E_{\mathbb Q_{n,m}}\left[
        \|\mathbb E_{\hat{\mathbb P}_{n,m}}[m_{\mu}m_{\nu}^{\intercal}]-\mathbb E_{{\mathbb P} }[m_{\mu}m_{\nu}^{\intercal}]\|_{\mathrm{F}}^2|(\mu_i,\nu_i)_{i=1}^n\right]\Big]}             
    \end{aligned}
\] 
and, since 
\iffalse
$\mathbb E_{\mathbb Q_{n,m}}\left[\hat m_{\mu_i,m}\hat m_{\nu_i,m}^{\intercal}|(\mu_i,\nu_i)_{i=1}^n\right]=m_{\mu_i}m_{\nu_i}^{\intercal}$ due to the conditional independence of the samples 
\begin{equation}
    \label{eq:goodbnd4}
    \begin{aligned} 
        &\mathbb E_{\mathbb P^{\otimes n}}\Big[\mathbb E_{\mathbb Q_{n,m}}\left[
        \|\mathbb E_{\hat{\mathbb P}_{n,m}}[m_{\mu}m_{\nu}^{\intercal}]-\mathbb E_{{\mathbb P} }[m_{\mu}m_{\nu}^{\intercal}]\|_{\mathrm{F}}|(\mu_i,\nu_i)_{i=1}^n\right]\Big] 
        \\
        &\leq \frac{1}{\sqrt n}\sqrt{ \mathbb E_{\mathbb P}\Bigg[\Big(\|m_{\mu}\|^2+\frac 1m\tr(\Sigma_{\mu})\Big)\Big(\|m_{\nu}\|^2+\frac 1m\tr(\Sigma_{\nu})\Big)\Bigg]-\|\mathbb E_{\mathbb P}[m_{\mu}m_{\nu}^{\intercal}]\|_{\mathrm{F}}^2}
    \end{aligned}
\end{equation}
where  we have used that $\mathbb E_{\mathbb P^{\otimes n}}\Big[\mathbb E_{\mathbb Q_{n,m}}\left[\hat m_{\mu_i,m}\hat m_{\mu_i,m}^{\intercal}|(\mu_i,\nu_i)_{i=1}^n\right]\Big]=\mathbb E_{\mathbb P}[m_{\mu}m_{\mu}^{\intercal}]+\mathbb E_{\mathbb P}[\Sigma_{\mu}]/m.$
\fi
 
\[
    \mathbb E_{\mathbb Q_{n,m}}\left[\hat m_{\mu_i,m}\hat m_{\nu_i,m}^{\intercal}|(\mu_i,\nu_i)_{i=1}^n\right] = m_{\mu_i}m_{\nu_i}^{\intercal} + \Cov_{\mathbb Q_n}(X_{i,1},Y_{i,1}|\mu_i,\nu_i)/m, 
\]
we have that 
\[  
    \begin{aligned} 
        &\mathbb E_{\mathbb P^{\otimes n}}\Big[\mathbb E_{\mathbb Q_{n,m}}\left[
        \|\mathbb E_{\hat{\mathbb P}_{n,m}}[m_{\mu}m_{\nu}^{\intercal}]-\mathbb E_{{\mathbb P} }[m_{\mu}m_{\nu}^{\intercal}]\|_{\mathrm{F}}|(\mu_i,\nu_i)_{i=1}^n\right]\Big] 
        \\
        &\leq \mathbb E_{\mathbb P^{\otimes n}}\Big[\mathbb E_{\mathbb Q_{n,m}}\left[
        \Big\|\mathbb E_{\hat{\mathbb P}_{n,m}}[m_{\mu}m_{\nu}^{\intercal}]-\mathbb E_{\mathbb P^{\otimes n}}\Big[\mathbb E_{\mathbb Q_{n,m}}\left[
        \mathbb E_{\hat{\mathbb P}_{n,m}}[m_{\mu}m_{\nu}^{\intercal}]|(\mu_i,\nu_i)_{i=1}^n\right]\Big]\Big\|_{\mathrm{F}}|(\mu_i,\nu_i)_{i=1}^n\right]\Big]
        \\
        &+ \frac 1m\|\mathbb E_{\mathbb P^{\otimes n}}[\Cov_{\mathbb Q_n}(X_{i,1},Y_{i,1}|\mu_i,\nu_i)]\|_{\mathrm{F}}
        \\
        &\leq \frac 1{\sqrt n}\sqrt{\mathbb E_{\mathbb P^{\otimes n}}\Big[\mathbb E_{\mathbb Q_{n,m}}\left[
                \big\|\hat m_{\mu_{1},m}\hat m_{\nu_{1},m}^{\intercal}-\mathbb E_{\mathbb P^{\otimes n}}\big[\mathbb E_{\mathbb Q_{n,m}}\left[
        \hat m_{\mu_{1},m}\hat m_{\nu_{1},m}^{\intercal}|(\mu_i,\nu_i)_{i=1}^n\right]\big]\big\|_{\mathrm{F}}^2|(\mu_i,\nu_i)_{i=1}^n\right]\Big]}\\
        &+ \frac 1m\|\mathbb E_{\mathbb P^{\otimes n}}[\Cov_{\mathbb Q_n}(X_{i,1},Y_{i,1}|\mu_i,\nu_i)]\|_{\mathrm{F}}
        \\
        &\leq \frac{1}{\sqrt n}\left({\mathbb E_{\mathbb P^{\otimes n}}\Big[\mathbb E_{\mathbb Q_{n,m}}\left[
\big\|\hat m_{\mu_1,m}\big\|^4|(\mu_i,\nu_i)_{i=1}^n\right]\Big] \mathbb E_{\mathbb P^{\otimes n}}\Big[\mathbb E_{\mathbb Q_{n,m}}\left[
\big\|\hat m_{\nu_1,m}\big\|^4|(\mu_i,\nu_i)_{i=1}^n\right]\Big]}\right)^{1/4}
\\
&+ \frac 1m\|\mathbb E_{\mathbb P^{\otimes n}}[\Cov_{\mathbb Q_n}(X_{i,1},Y_{i,1}|\mu_i,\nu_i)]\|_{\mathrm{F}}.
    \end{aligned}
\]
Applying \eqref{eq:fourthMoment} and the fact that $\|\mathbb E_{\mathbb P^{\otimes n}}[\Cov_{\mathbb Q_n}(X_{i,1},Y_{i,1}|\mu_i,\nu_i)]\|_{\mathrm{F}}\leq \mathbb E_{\mathbb P}\left[ \sqrt{\tr(\Sigma_{\mu})\tr(\Sigma_{\nu})} \right]$, we obtain that 
\begin{equation}
    \label{eq:goodbnd5}
    \begin{aligned}
\mathbb E_{\mathbb P^{\otimes n}}\Big[\mathbb E_{\mathbb Q_{n,m}}\left[
\|\mathbb E_{\hat{\mathbb P}_{n,m}}[m_{\mu}m_{\nu}^{\intercal}]-\mathbb E_{{\mathbb P} }[m_{\mu}m_{\nu}^{\intercal}]\|_{\mathrm{F}}|(\mu_i,\nu_i)_{i=1}^n\right]\Big]&\\&\hspace{-7em}\leq \frac{\left(T_m(\mu)T_m(\nu)\right)^{1/4}}{\sqrt n}+\frac{\sqrt{\mathbb E_{\mathbb P}[\tr(\Sigma_{\mu})]\mathbb E_{\mathbb P}[\tr(\Sigma_{\nu})]}}m
    \end{aligned} 
    \end{equation}

Following a similar logic,
\begin{equation}
    \label{eq:goodbnd6}
    \begin{aligned} 
        &\mathbb E_{\mathbb P^{\otimes n}}\Big[\mathbb E_{\mathbb Q_{n,m}}\left[
        \|\mathbb E_{\hat{\mathbb P}_{n,m}}[m_{\mu}m_{\mu}^{\intercal}]-\mathbb E_{{\mathbb P} }[m_{\mu}m_{\mu}^{\intercal}]\|_{\mathrm{F}}|(\mu_i,\nu_i)_{i=1}^n\right]\Big]
        \\  
%        &\leq \sqrt{\mathbb E_{\mathbb P^{\otimes n}}\Bigg[\mathbb E_{\mathbb Q_{n,m}}\left[
%        \Big\|\mathbb E_{\hat{\mathbb P}_{n,m}}[m_{\mu}m_{\mu}^{\intercal}]-\mathbb E_{\mathbb P^{\otimes n}}\Big[\mathbb E_{\mathbb Q_{n,m}}\Big[\frac{1}{n}\sum_{i=1}^n\hat m_{\mu_i,m}\hat m_{\mu_i,m}^{\intercal}|(\mu_i,\nu_i)_{i=1}^n\Big]\Big]\Big\|_{\mathrm{F}}^2|(\mu_i,\nu_i)_{i=1}^n\right]\Bigg]}            
%        \\
        %&+\frac 1m  \big\|\mathbb E_{\mathbb P}[\Sigma_{\mu}]\big\|_{\mathrm{F}}
        %\\
        &\leq \frac{1}{\sqrt n}\sqrt{\mathbb E_{\mathbb P^{\otimes n}}\Big[\mathbb E_{\mathbb Q_{n,m}}\left[\mathbb E_{\hat{\mathbb P}_{n,m}}[\|m_{\mu}\|^4]|(\mu_i,\nu_i)_{i=1}^n\right]\Big]}
        +\frac 1m  \big\|\mathbb E_{\mathbb P}[\Sigma_{\mu}]\big\|_{\mathrm{F}}
        \\
        &\leq \frac{1}{\sqrt n}\sqrt{B_1(\mu)/m^2+B_2(\mu)/m+B_3(\mu)}
        +\frac 1m  \big\|\mathbb E_{\mathbb P}[\Sigma_{\mu}]\big\|_{\mathrm{F}}.
    \end{aligned}
\end{equation}
Finally, as $\mathbb E_{\mathbb P^{\otimes n}}\Big[\mathbb E_{\mathbb Q_{n,m}}\left[\|\hat m_{\nu_i,m}\|^2|(\mu_i,\nu_i)_{i=1}^n\right]\Big]=\mathbb E_{\mathbb P}[\|m_{\nu}\|^2]+\mathbb E_{\mathbb P}[\tr(\Sigma_{\nu})]/m$ (see Item 1 in \cref{lem:momentsEmpirical})
\begin{equation}
    \label{eq:goodbnd7}
    \begin{aligned}
        &\mathbb E_{\mathbb P^{\otimes n}}\Big[\mathbb E_{\mathbb Q_{n,m}}\left[
        \big|\mathbb E_{\hat{\mathbb P}_{n,m}}[\|m_{\nu}\|^2]-\mathbb E_{{\mathbb P} }[\|m_{\nu}\|^2]\big||(\mu_i,\nu_i)_{i=1}^n\right]\Big]
        \\
        &\leq \mathbb E_{\mathbb P^{\otimes n}}\Big[\mathbb E_{\mathbb Q_{n,m}}\left[
        \big|\mathbb E_{\hat{\mathbb P}_{n,m}}[\|m_{\nu}\|^2]-\mathbb E_{\mathbb P^{\otimes n}}\Big[\mathbb E_{\mathbb Q_{n,m}}\left[\|\hat m_{\nu_i,m}\|^2|(\mu_i,\nu_i)_{i=1}^n\right]\Big]\big||(\mu_i,\nu_i)_{i=1}^n\right]\Big] + \frac 1m|\mathbb E[\tr(\Sigma_{\nu})]|
        \\
        &\leq \frac 1{\sqrt n}\sqrt{\mathbb E_{\mathbb P^{\otimes n}}\Big[\mathbb E_{\mathbb Q_{n,m}}\left[
    \big|\mathbb E_{\hat{\mathbb P}_{n,m}}[\|m_{\nu}\|^4]\big||(\mu_i,\nu_i)_{i=1}^n\right]\Big]} + \frac 1m|\mathbb E[\tr(\Sigma_{\nu})]|        
        \\
        &\leq \frac{1}{\sqrt n}\left(B_1(\nu)/m^2+B_2(\nu)/m+B_3(\nu)  \right)^{1/2}
        + \frac 1m|\mathbb E[\tr(\Sigma_{\nu})]|. 
\end{aligned}
\end{equation}
Items 1 through 6 of the lemma therefore follow from \eqref{eq:goodbnd1}-\eqref{eq:goodbnd7}.

\subsection{Proof of \cref{lem:choleskyBound}}
\label{proof:lem:choleskyBound} 
Following the proof of 
\cref{lem:clusterPoint}, 
\begin{equation}
    \label{eq:choleskyMainBound}
\begin{aligned}
    &\left|\sum_{t=1}^T|(\mathcal K(A\hat \Sigma_{\mu_i,m}A^{\intercal}+\rho\Id)^{\intercal}\mathcal K(\hat \Sigma_{\nu_i,m}+\rho\Id))_{tt}|-\sum_{t=1}^T|(\mathcal K(\Lambda_{\mu_i}(A,\rho))^{\intercal}\mathcal K(\Lambda_{\nu_i}(\rho)))_{tt}|\right|
\\
&\leq  \| \mathcal K(\Lambda_{\nu_i}(\rho))\|_{\mathrm{F}}\| \mathcal K(A\hat \Sigma_{\mu_i,m}A^{\intercal}+\rho\Id)-\mathcal K(\Lambda_{\mu_i}(A,\rho))\|_{\mathrm{F}} 
\\
&+\|  \mathcal K(A\hat \Sigma_{\mu_i,m}A^{\intercal}+\rho\Id)\|_{\mathrm{F}}\|\mathcal K(\hat \Sigma_{\nu_i,m}+\rho\Id)-\mathcal K(\Lambda_{\nu_i}(\rho)) \|_{\mathrm{F}}  
\end{aligned}
\end{equation}
where, applying \cref{prop:derivativeLipschitz},  
\[
\begin{aligned}
    &\| \mathcal K(A\hat \Sigma_{\mu_i,m}A^{\intercal}+\rho\Id)-\mathcal K(\Lambda_{\mu_i}(A,\rho))\|_{\mathrm{F}}
    \\
    &\leq \frac{(K_{\beta}^{\rho})^2}{\rho}{\sqrt{(K_{\beta}^{\rho})^2\max\{\|\hat \Sigma_{\mu_i,m}\|_{\mathrm{F}},\|\Sigma_{\mu_i}\|_{\mathrm{F}}\}+\rho }} \|\hat \Sigma_{\mu_i,m}-\Sigma_{\mu_i}\|_{\mathrm{F}}.
\end{aligned}
\] 
Recall from Item 3 in \cref{lem:momentsEmpirical} that 
\[
\mathbb E_{\mathbb Q_{n,m}}\left[\|\hat \Sigma_{\mu_i,m}-\Sigma_{\mu_i}\|^2_{\mathrm{F}}|(\mu_i,\nu_i)_{i=1}^n\right] = \frac{1}{m-1}\left(\tr(\Sigma_{\mu_i})^2+\|\Sigma_{\mu_i}\|^2_{\mathrm{F}}  \right) \leq \frac{dT+1}{m-1}\|\Sigma_{\mu_i}\|_{\mathrm{F}}^2
\]
using that $\tr(\Sigma_{\mu_i})\leq \|\Id\|_{\mathrm{F}}\|\Sigma_{\mu_i}\|_{\mathrm{F}}$. Moreover, 
\[
    \begin{aligned}
        &\mathbb E_{\mathbb P^{\otimes n}}\left[\mathbb E_{\mathbb Q_{n,m}}\left[\| \mathcal K(\Lambda_{\nu_i}(\rho))\|_{\mathrm{F}}^2{\left({(K_{\beta}^{\rho})^2\max\{\|\hat \Sigma_{\mu_i,m}\|_{\mathrm{F}},\|\Sigma_{\mu_i}\|_{\mathrm{F}}\}+\rho }\right)}|(\mu_i,\nu_i)_{i=1}^n\right]\right]
        \\
        &\leq \mathbb E_{\mathbb P^{\otimes n}}\left[\mathbb E_{\mathbb Q_{n,m}}\left[ \tr(\Lambda_{\nu_i}(\rho)){\left({(K_{\beta}^{\rho})^2(\|\Sigma_{\mu_i}\|_{\mathrm{F}}+\|\hat \Sigma_{\mu_i,m}-\Sigma_{\mu_i}\|_{\mathrm{F}})+\rho }\right)}|(\mu_i,\nu_i)_{i=1}^n\right]\right]
       \\
        &\leq\mathbb E_{\mathbb P^{\otimes n}}\left[ \tr(\Lambda_{\nu_i}(\rho)){\left({(K_{\beta}^{\rho})^2\left(\|\Sigma_{\mu_i}\|_{\mathrm{F}}+\sqrt{\frac{dT+1}{m-1}\|\Sigma_{\mu_i}\|_{\mathrm{F}}^2}\right)+\rho }\right)}\right)
        \\
        &={{(K_{\beta}^{\rho})^2\left(1+\sqrt{\frac{dT+1}{m-1}}\right)\mathbb E_{\mathbb P}\left[ \tr(\Lambda_{\nu}(\rho))\|\Sigma_{\mu}\|_{\mathrm{F}}\right]+\rho\mathbb E_{\mathbb P}\left[ \tr(\Lambda_{\nu}(\rho))\right] }}
        \end{aligned}
\]
whereby 
\begin{equation}
    \label{eq:choleskySuppBound1}
\begin{aligned}
%&\mathbb E_{\mathbb Q_{n,m}}\left[\| (\mathcal K(A\hat \Sigma_{\mu_i,m}A^{\intercal}+\rho\Id)\|_{\mathrm{F}} -\|  (\mathcal K(A \Sigma_{\mu_i}A^{\intercal}+\rho\Id)\|_{\mathrm{F}}|(\mu_i,\nu_i)_{i=1}^n\right] 
    &\mathbb E_{\mathbb P^{\otimes n}}\left[\mathbb E_{\mathbb Q_{n,m}}\left[\| \mathcal K(\Lambda_{\nu_i}(\rho))\|_{\mathrm{F}}{\sqrt{(K_{\beta}^{\rho})^2\max\{\|\hat \Sigma_{\mu_i,m}\|_{\mathrm{F}},\|\Sigma_{\mu_i}\|_{\mathrm{F}}\}+\rho }} \|\hat \Sigma_{\mu_i,m}-\Sigma_{\mu_i}\|_{\mathrm{F}}|(\mu_i,\nu_i)_{i=1}^n\right]\right]
\\
&\leq \sqrt{{{(K_{\beta}^{\rho})^2\left(1+\sqrt{\frac{dT+1}{m-1}}\right)\mathbb E_{\mathbb P}\left[ \tr(\Lambda_{\nu}(\rho))\|\Sigma_{\mu}\|_{\mathrm{F}}\right]+\rho\mathbb E_{\mathbb P}\left[ \tr(\Lambda_{\nu}(\rho))\right] }}}\sqrt{\frac{dT+1}{m-1}}\sqrt{\mathbb E_{\mathbb P}[\|\Sigma_{\mu}\|_{\mathrm{F}}^2]}.
%\\
%&\times 
\end{aligned}
\end{equation}
The remaining term can be analyzed similarly. Indeed, 
\[
\begin{aligned}
    &\| \mathcal K(\hat \Sigma_{\nu_i,m}+\rho\Id)-\mathcal K(\Lambda_{\nu_i}(\rho))\|_{\mathrm{F}}
    \leq \frac{1}{\rho}{\sqrt{\max\{\|\hat \Sigma_{\nu_i,m}\|_{\mathrm{F}},\|\Sigma_{\nu_i}\|_{\mathrm{F}}\}+\rho }} \|\hat \Sigma_{\nu_i,m}-\Sigma_{\nu_i}\|_{\mathrm{F}}.
\end{aligned}
\] 
noting that $\mathbb E_{\mathbb Q_{n,m}}\left[\|\hat \Sigma_{\nu_i,m}-\Sigma_{\nu_i}\|^2_{\mathrm{F}}|(\mu_i,\nu_i)_{i=1}^n\right]  \leq \frac{T+1}{m-1}\|\Sigma_{\nu_i}\|_{\mathrm{F}}^2$ and $\|\mathcal K(A\hat \Sigma_{\mu_i,m}A^{\intercal}+\rho\Id)\|_{\mathrm{F}}=\sqrt{\tr(A\hat \Sigma_{\mu_i,m}A^{\intercal}+\rho\Id)}\leq \sqrt{(K_{\beta}^{\rho})^2\|\hat\Sigma_{\mu_{i,m}}\|_{\mathrm{F}}+\rho T}$. Moreover,    
\[
    \begin{aligned}
        &\mathbb E_{\mathbb Q_{n,m}}\left[{\left((K_{\beta}^{\rho})^2\|\hat\Sigma_{\mu_{i,m}}\|_{\mathrm{F}}+\rho T\right)}{\left(\max\{\|\hat \Sigma_{\nu_i,m}\|_{\mathrm{F}},\|\Sigma_{\nu_i}\|_{\mathrm{F}}\}+\rho \right)}|(\mu_i,\nu_i)_{i=1}^n\right]
        \\
        &\leq\mathbb E_{\mathbb Q_{n,m}}\left[{\left((K_{\beta}^{\rho})^2(\|\Sigma_{\mu_{i}}\|_{\mathrm{F}}+\|\hat\Sigma_{\mu_{i,m}}-\Sigma_{\mu_i}\|_{\mathrm{F}})+\rho T\right)}{\left(\|\hat \Sigma_{\nu_i,m}-\Sigma_{\nu_i}\|_{\mathrm{F}}+\|\Sigma_{\nu_i}\|_{\mathrm{F}}+\rho \right)}|(\mu_i,\nu_i)_{i=1}^n\right] 
        \\
    &\leq \left((K_{\beta}^{\rho})^2\|\Sigma_{\mu_{i}}\|_{\mathrm{F}}+\rho T\right)\left(\|\Sigma_{\nu_{i}}\|_{\mathrm{F}}+\rho \right)
    + \left((K_{\beta}^{\rho})^2 \|\Sigma_{\mu_{i}}\|_{\mathrm{F}}+\rho T\right) \sqrt{\frac{T+1}{m-1}} \|\Sigma_{\nu_i}\|_{\mathrm{F}}
    \\
    &+(K_{\beta}^{\rho})^2\left(\|\Sigma_{\nu_{i}}\|_{\mathrm{F}}+\rho\right) \sqrt{\frac{dT+1}{m-1}} \|\Sigma_{\mu_i}\|_{\mathrm{F}}
    +(K_{\beta}^{\rho})^2\sqrt{\frac{T+1}{m-1}} \|\Sigma_{\nu_i}\|_{\mathrm{F}}\sqrt{\frac{dT+1}{m-1}} \|\Sigma_{\mu_i}\|_{\mathrm{F}}
    \\
    &= \left((K_{\beta}^{\rho})^2\left(1+\sqrt{\frac{dT+1}{m-1}}\right)\|\Sigma_{\mu_{i}}\|_{\mathrm{F}} +\rho T\right)\left(\left( 1+\sqrt{\frac{T+1}{m-1}} \right)\|\Sigma_{\nu_{i}}\|_{\mathrm{F}}+\rho \right)
    \end{aligned}
\]
since $\mathbb E\left[ (a+X)(b+Y)  \right]\leq ab +a\sqrt{\mathbb E[Y^2]}+b\sqrt{\mathbb E[X^2]}+\sqrt{\mathbb E[X^2]}\sqrt{\mathbb E[Y^2]}$. Finally, setting $S_l(m)=1+\sqrt{\frac{l+1}{m-1}}$ for $l\in\mathbb N$,
\begin{equation}
    \label{eq:choleskySuppBound2}
    \begin{aligned}
        &\mathbb E_{\mathbb P^{\otimes n}}\left[ \mathbb E_{\mathbb Q_{n}^{\otimes m}}\left[\sqrt{(K_{\beta}^{\rho})^2\|\hat\Sigma_{\mu_{i,m}}\|_{\mathrm{F}}+\rho T} {\sqrt{\max\{\|\hat \Sigma_{\nu_i,m}\|_{\mathrm{F}},\|\Sigma_{\nu_i}\|_{\mathrm{F}}\}+\rho }}\right.\right.
    \\
    &\hspace{24em}\left.\left.\times\|\hat \Sigma_{\nu_i,m}-\Sigma_{\nu_i}\|_{\mathrm{F}} |(\mu_i,\nu_i)_{i=1}^n\right] \right] 
    \\
    &\leq  \sqrt{\mathbb E_{\mathbb P}\left[\left((K_{\beta}^{\rho})^2S_{dT}(m)\|\Sigma_{\mu}\|_{\mathrm{F}} +\rho T\right)\left(S_{T}(m)\|\Sigma_{\nu}\|_{\mathrm{F}}+\rho \right)\right]}\sqrt{\frac{T+1}{m-1}}\sqrt{\mathbb E_{\mathbb P}[\|\Sigma_{\nu}\|_{\mathrm{F}}^2]} 
\end{aligned}
\end{equation}
%\[
%    \mathcal K(A\hat \Sigma_{\mu_i,m}A^{\intercal}+\rho\Id)\|_{\mathrm{F}}\|\sqrt{(K_{\beta}^{\rho})^2\max\{\|\hat \Sigma_{\nu_i,m}\|_{\mathrm{F}},\|\Sigma_{\nu_i}\|_{\mathrm{F}}\}+\rho }
%\]

Taking expectations in \eqref{eq:choleskyMainBound} and applying \eqref{eq:choleskySuppBound1} and \eqref{eq:choleskySuppBound2}, 
\[
    \begin{aligned}
    &\mathbb E_{\mathbb P^{\otimes n}}\left[\mathbb E_{\mathbb Q_{n,m}}\left[\sup_{(A,b)\in \mathbb L_d^T\cap \mathbb B_{K_{\beta}^{\rho}}\times \mathbb B_{D_{\beta}^{\rho}}}\left|\sum_{t=1}^T|(\mathcal K(A\hat \Sigma_{\mu_i,m}A^{\intercal}+\rho\Id)^{\intercal}\mathcal K(\hat \Sigma_{\nu_i,m}+\rho\Id))_{tt}|\right.\right.\right.
\\
&\hspace{16em}\left.\left.\left.-\sum_{t=1}^T|(\mathcal K(\Lambda_{\mu_i}(A,\rho))^{\intercal}\mathcal K(\Lambda_{\nu_i}(\rho)))_{tt}|\right||(\mu_i,\nu_i)_{i=1}^n\right]\right] 
    \\
    &\leq (m-1)^{-1/2}\left(\frac{\sqrt{{dT+1}}(K_{\beta}^{\rho})^2 }{\rho}L_1(m)+\frac{\sqrt{T+1}}{\rho}L_2(m)  \right)
\end{aligned}
\]
where 
\[
    \begin{aligned}
        L_1(m) &= \sqrt{{{(K_{\beta}^{\rho})^2\left(1+\sqrt{\frac{dT+1}{m-1}}\right)\mathbb E_{\mathbb P}\left[ \tr(\Lambda_{\nu}(\rho))\|\Sigma_{\mu}\|_{\mathrm{F}}\right]+\rho\mathbb E_{\mathbb P}\left[ \tr(\Lambda_{\nu}(\rho))\right] }}}\sqrt{\mathbb E_{\mathbb P}[\|\Sigma_{\mu}\|_{\mathrm{F}}^2]}
        \\
        L_2(m) &= \sqrt{\mathbb E_{\mathbb P}\left[\left((K_{\beta}^{\rho})^2S_{dT}(m)\|\Sigma_{\mu}\|_{\mathrm{F}} +\rho T\right)\left(S_{T}(m)\|\Sigma_{\nu}\|_{\mathrm{F}}+\rho \right)\right]}\sqrt{\mathbb E_{\mathbb P}[\|\Sigma_{\nu}\|_{\mathrm{F}}^2]}.  
\end{aligned}
\]
Here, we have used the fact that bounds derived for expectations are applied to upper bounds on the integrand which are uniform in the choice of $A\in \mathbb L_d^T\cap \mathbb B_{K_{\beta}^{\rho}}$  and do not depend on $b$.

\subsection{Proof of \cref{lem:badEventBnds}}
\label{proof:lem:badEventBnds}
Starting with the first point, we have from Item 1 in \cref{lem:momentsEmpirical} that 
     \[
         \mathbb E_{\mathbb P^{\otimes n}}\Big[\mathbb E_{\mathbb Q_{n,m}}\left[\mathbb E_{\hat{\mathbb P}_{n,m}}[\|m_{\mu}\|^2]|(\mu_i,\nu_i)_{i=1}^n\right]\Big] =\mathbb E_{\mathbb P}[\|m_{\mu}\|^2]+\mathbb E_{\mathbb P}[\tr(\Sigma_{\mu})]/m\leq C_{\mu}/2
     \]
     so that
    \[
        \mathbb E_{\hat{\mathbb P}_{n,m}}[\|m_{\mu}\|^2]\leq \left|\mathbb E_{\hat{\mathbb P}_{n,m}}[\|m_{\mu}\|^2]- \mathbb E_{\mathbb P^{\otimes n}}\Big[\mathbb E_{\mathbb Q_{n,m}}\left[ \mathbb E_{\hat{\mathbb P}_{n,m}}[\|m_{\mu}\|^2] |(\mu_i,\nu_i)_{i=1}^n\right]\Big]\right|+C_{\mu}/2. 
    \]
    Applying Chebyshev's inequality, if $\mathbb E_{\mathbb P}[\|m_{\mu}\|^2+\tr(\Sigma_{\mu})]\neq 0$,
    \[
      %  \label{eq:empBound1}
        \mathbb P\left( \mathbb E_{\hat{\mathbb P}_{n,m}}[\|m_{\mu}\|^2]>C_{\mu}  \right)\leq \frac{\Var(\mathbb E_{\hat{\mathbb P}_{n,m}}[\|m_{\mu}\|^2])}{(\mathbb E_{\mathbb P}[\|m_{\mu}\|^2+\tr(\Sigma_{\mu})])^2}\leq \frac{1}{n}\frac{\mathbb E_{\mathbb P^{\otimes n}}\Big[\mathbb E_{\mathbb Q_{n,m}}\left[\mathbb E_{\hat{\mathbb P}_{n,m}}[\|m_{\mu}\|^4]|(\mu_i,\nu_i)_{i=1}^n\right]\Big]}{{(\mathbb E_{\mathbb P}[\|m_{\mu}\|^2+\tr(\Sigma_{\mu})])^2}}
    \] 
    where we note that $\mathbb E_{\mathbb P^{\otimes n}}\Big[\mathbb E_{\mathbb Q_{n,m}}\left[\mathbb E_{\hat{\mathbb P}_{n,m}}[\|m_{\mu}\|^4]|(\mu_i,\nu_i)_{i=1}^n\right]\Big]\leq B_1(\mu)/m^2+B_2(\mu)/m+B_3(\mu)$ as shown in \cref{lem:momentsEmpirical}.  $B_1(\mu), B_2(\mu)$, $B_3(\mu),$ and $(\mathbb E_{\mathbb P}[\|m_{\mu}\|^2+\tr(\Sigma_{\mu})])^2$  are finite as noted in \eqref{eq:Bfinite} and \eqref{eq:Mfinite}.

         Similarly,
     \[
         \begin{aligned}
%\label{eq:empBound2}
             \mathbb P\left( \mathbb E_{\hat{\mathbb P}_{n,m}}[\|m_{\nu}\|^2+\tr(\Lambda_{\nu}(\rho))]>C_{\nu}  \right)&\leq \frac{\Var(\mathbb E_{\hat{\mathbb P}_{n,m}}[\|m_{\nu}\|^2+\tr(\Lambda_{\nu}(\rho))])}{4(\mathbb E_{\mathbb P}[\|m_{\nu}\|^2+\tr(\Lambda_{\nu}(\rho))])^2}
             \\
             &\leq \frac{1}{n}\frac{\mathbb E_{\mathbb P^{\otimes n}}\Big[\mathbb E_{\mathbb Q_{n,m}}\left[\mathbb E_{\hat{\mathbb
         P}_{n,m}}[\|m_{\nu}\|^4]+\mathbb E_{\hat{\mathbb
         P}_{n,m}}[\tr(\Lambda_{\nu}(\rho))^2]|(\mu_i,\nu_i)_{i=1}^n\right]\Big]}{{2(\mathbb E_{\mathbb P}[\|m_{\nu}\|^2+\tr(\Lambda_{\nu}(\rho))])^2}}.
         \end{aligned} 
         \]
         As before, $\mathbb E_{\mathbb P^{\otimes n}}\Big[\mathbb E_{\mathbb Q_{n,m}}\left[\mathbb E_{\hat{\mathbb
         P}_{n,m}}[\|m_{\nu}\|^4]|(\mu_i,\nu_i)_{i=1}^n\right]\Big]\leq B_1(\nu)/m^2+B_2(\nu)/m+B_3(\nu)$. On the other hand,
         \[
             \mathbb E_{\hat{\mathbb P}_{n,m}}[\tr(\Lambda_{\nu}(\rho))^2]\leq 2\|\Id\|_{\mathrm{F}}^2\left(\frac 1n\sum_{i=1}^n \|\hat \Sigma_{\nu_i,m}\|_{\mathrm{F}}^2+\|\rho\Id\|^2_{\mathrm{F}}\right)
         \]
         where, applying Item 3 in \cref{lem:momentsEmpirical},   
         \[
             \mathbb E_{\mathbb Q_{n,m}}\left[\|\hat \Sigma_{\nu_i,m}\|_{\mathrm{F}}^2|(\mu_i,\nu_i)_{i=1}^n\right] = \mathbb E_{\mathbb Q_{n,m}}\left[\|\hat \Sigma_{\nu_i,m}-\Sigma_{\nu_i}\|_{\mathrm{F}}^2+ \|\Sigma_{\nu_i}\|_{\mathrm{F}}^2|(\mu_i,\nu_i)_{i=1}^n\right]\leq\left(\frac{T+1}{m-1}+1  \right)\|\Sigma_{\nu_i}\|_{\mathrm{F}}^2, 
         \] 
         so that 
         \begin{equation}
             \label{eq:traceBound}
             \mathbb E_{\mathbb P^{\otimes n}}\left[\mathbb E_{\mathbb Q_{n,m}}\left[    \mathbb E_{\hat{\mathbb P}_{n,m}}[\tr(\Lambda_{\nu}(\rho))^2]|(\mu_i,\nu_i)_{i=1}^n\right]\right]\leq 2T\left(\left(\frac{T+1}{m-1}+1  \right)\mathbb E_{\mathbb P}[\|\Sigma_{\nu}\|_{\mathrm{F}}^2]+\rho^2T\right).
         \end{equation}
         Altogether, 
         \[
             \begin{aligned}
&\mathbb P\left( \mathbb E_{\hat{\mathbb P}_{n,m}}[\|m_{\nu}\|^2+\tr(\Lambda_{\nu}(\rho))]>C_{\nu}  \right)
             \\
             &\leq \frac{1}{n}\frac{\frac{B_1(\nu)}{m^2}+\frac{B_2(\nu)}{m}+B_3(\nu)+2T\left( \frac{T+1}{m-1}+1 \right)\mathbb E_{\mathbb P}[\|\Sigma_{\nu}\|_{\mathrm{F}}^2]+2\rho^2T^2}{{2(\mathbb E_{\mathbb P}[\|m_{\nu}\|^2+\tr(\Lambda_{\nu}(\rho))])^2}},
         \end{aligned} 
       \]
       where the denominator is positive as $\Lambda_{\nu}(\rho)$ is positive definite. Following \eqref{eq:Bfinite}, $B_{1}(\nu),B_2(\nu),B_3(\nu)$ are finite once $\mathbb E_{\mathbb P}\left[\|\Sigma_{\nu}\|_{\mathrm{F}}^2  \right]<\infty$ and $\mathbb E_{\mathbb P}\left[\|m_{\nu}\|^4 \right]<\infty$. The former term is finite by assumption whereas
       \[
           \mathbb E_{\mathbb P}\left[\|m_{\nu}\|^4 \right]\leq \mathbb E_{\mathbb P}\left[\left(\|m_{\nu}\|^2+\tr(\rho\Id)+\tr(\Sigma_{\nu})\right)^2 \right]<\infty. 
       \]

     %where  
     %\[
    %\begin{aligned}
    %     K_4'&= \mathbb E_{\mathbb P^{\otimes n}}\left[\mathbb E_{\mathbb Q_{n,m}}\left[ (\|\hat m_{\nu_{1},m}\|^2+\tr(\hat \Sigma_{\nu_{1},m}))^2|(\mu_i,\nu_i)_{i=1}^n\right]\right]
    %     \\
    %     &\leq  2 \mathbb E_{\mathbb P^{\otimes n}}\left[\mathbb E_{\mathbb Q_{n,m}}\left[ \|\hat m_{\nu_{1},m}\|^4+\tr(\hat \Sigma_{\nu_1,m})^2|(\mu_i,\nu_i)_{i=1}^n\right]\right]
    % \end{aligned}
    % \]
    % which is finite by assumption, recalling \eqref{eq:fourthMoment} and \gr{???}. 
    
       For the final term, applying the same logic as in the proof of \cref{thm:sampleComplexity}, 
     \[
         \lambda_{\min}(\Gamma_{\hat{\mathbb P}_{n,m}})\geq \beta-\|\Gamma_{\hat{\mathbb P}_{n,m}}-\Gamma_{\mathbb P}\|_{\mathrm{F}},
     \]
     %Since 
     %\[
     %    \begin{aligned}
     %    &\mathbb E_{\hat{\mathbb P}_{n,m}}[m_{\mu}m_{\mu}^{\intercal}] - \mathbb E_{\hat{\mathbb P}_{n,m}}[m_{\mu}] \mathbb E_{\hat{\mathbb P}_{n,m}}[m_{\mu}]^{\intercal} 
     %    \\
     %    &= \mathbb E_{\hat{\mathbb P}_{n,m}}[(m_{\mu}-\mathbb E_{\mathbb P}[m_{\mu}])(m_{\mu}-\mathbb E_{\mathbb P}[m_{\mu}])^{\intercal}] - \left(\mathbb E_{\hat{\mathbb P}_{n,m}}[m_{\mu}]-\mathbb E_{{\mathbb P}}[m_{\mu}]\right) \left(\mathbb E_{\hat{\mathbb P}_{n,m}}[m_{\mu}]-\mathbb E_{{\mathbb P}}[m_{\mu}]\right)^{\intercal}, 
     %    \end{aligned} 
     %\]
 %it holds that 
 %\[
 %    \begin{aligned}
 %       &\mathbb E_{\mathbb P^{\otimes n}}\left[\mathbb E_{\mathbb Q_{n,m}}\left[\Gamma_{\hat{\mathbb P}_{n,m}} |(\mu_i,\nu_i)_{i=1}^n \right]\right] 
 %       \\
 %       &=  \Gamma_{\mathbb P} +\frac{1}{m}\mathbb E_{\mathbb P}\left[ \Sigma_{\mu}  \right] 
 %   - \mathbb E_{\mathbb P^{\otimes n}}\left[\mathbb E_{\mathbb Q_{n,m}}\left[\left(\mathbb E_{\hat{\mathbb P}_{n,m}}[m_{\mu}]-\mathbb E_{{\mathbb
 %P}}[m_{\mu}]\right) \left(\mathbb E_{\hat{\mathbb P}_{n,m}}[m_{\mu}]-\mathbb E_{{\mathbb
 %P}}[m_{\mu}]\right)^{\intercal}|(\mu_i,\nu_i)_{i=1}^n \right]\right]  
 %       \end{aligned} 
 %    \]
    and 
    \begin{equation}
        \label{eq:lambdaBoundInitial}
         \begin{aligned}
         &\mathbb P\left( \lambda_{\min}(\Gamma_{\hat{\mathbb P}_{n,m}}) < \beta/2   \right)\\ &\leq \mathbb P\left( \|\Gamma_{\hat{\mathbb P}_{n,m}}-\Gamma_{\mathbb P}\|_{\mathrm{F}}>\beta/2    \right)
         \\
         &\leq \frac{4}{\beta^2} \mathbb E_{\mathbb P^{\otimes n}}\left[\mathbb E_{\mathbb Q_{n,m}}\left[\|\Gamma_{\hat{\mathbb P}_{n,m}}-\Gamma_{\mathbb P}\|_{\mathrm{F}}^2 |(\mu_i,\nu_i)_{i=1}^n \right]\right]
         \\
         &\leq \frac{12}{\beta^2} \mathbb E_{\mathbb P^{\otimes n}}\left[\mathbb E_{\mathbb Q_{n,m}}\left[\Big\|\mathbb E_{\hat{\mathbb P}_{n,m}}[m_{\mu}m_{\mu}^{\intercal}]-\mathbb E_{{\mathbb P}}[m_{\mu}m_{\mu}^{\intercal}]\Big\|_{\mathrm{F}}^2 |(\mu_i,\nu_i)_{i=1}^n \right]\right]
         \\
     &+\frac{12}{\beta^2} \mathbb E_{\mathbb P^{\otimes n}}\left[\mathbb E_{\mathbb Q_{n,m}}\left[\left\|\mathbb E_{\hat{\mathbb P}_{n,m}}[m_{\mu}]\mathbb E_{\hat{\mathbb P}_{n,m}}[m_{\mu}]^{\intercal}-\mathbb E_{{\mathbb P}}[m_{\mu}]\mathbb E_{{\mathbb P}}[m_{\mu}]^{\intercal}\right\|_{\mathrm{F}}^2 |(\mu_i,\nu_i)_{i=1}^n \right]\right]
         \\
         &+\frac{12}{\beta^2} \mathbb E_{\mathbb P^{\otimes n}}\left[\mathbb E_{\mathbb Q_{n,m}}\left[\left\|\mathbb E_{\hat{\mathbb P}_{n,m}}[\Sigma_{\mu}]-\mathbb E_{{\mathbb P}}[\Sigma_{\mu}]\right\|_{\mathrm{F}}^2 |(\mu_i,\nu_i)_{i=1}^n \right]\right]
         .
        \end{aligned} 
    \end{equation}  
     It remains to control the terms on the right-hand side. First,  
     \begin{equation}
         \label{eq:lambdaBound1}
         \begin{aligned}
            &\mathbb E_{\mathbb P^{\otimes n}}\left[\mathbb E_{\mathbb Q_{n,m}}\left[\Big\|\mathbb E_{\hat{\mathbb P}_{n,m}}[m_{\mu}m_{\mu}^{\intercal}]-\mathbb E_{{\mathbb P}}[m_{\mu}m_{\mu}^{\intercal}]\Big\|_{\mathrm{F}}^2 |(\mu_i,\nu_i)_{i=1}^n \right]\right] 
            \\
    &\leq 2\mathbb E_{\mathbb P^{\otimes n}}\left[\mathbb E_{\mathbb Q_{n,m}}\left[\Big\|\mathbb E_{\hat{\mathbb P}_{n,m}}[m_{\mu}m_{\mu}^{\intercal}]-\mathbb E_{{\mathbb P}}[m_{\mu}m_{\mu}^{\intercal}+\frac 1m \Sigma_{\mu} ]\Big\|_{\mathrm{F}}^2 + \frac {2}{m^2}\|\mathbb E_{\mathbb P}[\Sigma_{\mu}]\|_{\mathrm{F}}^2 |(\mu_i,\nu_i)_{i=1}^n \right]\right]
    %\\
    %&\leq  2\mathbb E_{\mathbb P^{\otimes n}}\left[\mathbb E_{\mathbb Q_{n,m}}\left[\mathbb E_{\hat{\mathbb P}_{n,m}}\Big[\big\|m_{\mu}m_{\mu}^{\intercal}\big\|_{\mathrm{F}}^2\Big] |(\mu_i,\nu_i)_{i=1}^n \right]\right]+\frac 2{m^2}\|\mathbb E_{\mathbb P}[\Sigma_{\mu}]\|_{\mathrm{F}}^2
    %\\
    \\ 
    &\leq \frac 2n \left( \frac{B_1(\mu)}{m^2}+\frac{B_2(\mu)}{m}+B_3(\mu)  \right) +\frac 2{m^2}\|\mathbb E_{\mathbb P}[\Sigma_{\mu}]\|_{\mathrm{F}}^2
        \end{aligned}  
    \end{equation}
    where we have again used Items 1 and 2 in \cref{lem:momentsEmpirical}. %$\mathbb E_{\mathbb Q_{n,m}}\left[\Big\|\hat m_{\mu_1,m}\hat m_{\mu_1,m}^{\intercal}\|_{\mathrm{F}}^2 |(\mu_i,\nu_i)_{i=1}^n \right]= \mathbb E_{\mathbb Q_{n,m}}\left[\Big\|\hat m_{\mu_1,m}\|^4 |(\mu_i,\nu_i)_{i=1}^n \right]\leq $ by \eqref{eq:fourthMoment}. 
Next,
\[    
    \begin{aligned}
        &\mathbb E_{\mathbb P^{\otimes n}}\left[\mathbb E_{\mathbb Q_{n,m}}\left[\|\mathbb E_{\hat{\mathbb P}_{n,m}}[m_{\mu}]\mathbb E_{\hat{\mathbb P}_{n,m}}[m_{\mu}]^{\intercal}-\mathbb E_{{\mathbb P}}[m_{\mu}]\mathbb E_{{\mathbb P}}[m_{\mu}]^{\intercal}\|_{\mathrm{F}}^2 |(\mu_i,\nu_i)_{i=1}^n \right]\right]
        \\ 
        &\leq 3\mathbb E_{\mathbb P^{\otimes n}}\left[\mathbb E_{\mathbb Q_{n,m}}\left[\|(\mathbb E_{\hat{\mathbb P}_{n,m}}[m_{\mu}]-\mathbb E_{\mathbb P}[m_{\mu}])(\mathbb E_{\hat{\mathbb P}_{n,m}}[m_{\mu}]-\mathbb E_{\mathbb P}[m_{\mu}])^{\intercal}\|_{\mathrm{F}}^2 |(\mu_i,\nu_i)_{i=1}^n \right]\right]
        \\
        &+3\mathbb E_{\mathbb P^{\otimes n}}\left[\mathbb E_{\mathbb Q_{n,m}}\left[\|(\mathbb E_{\hat{\mathbb P}_{n,m}}[m_{\mu}]-\mathbb E_{\mathbb P}[m_{\mu}])\mathbb E_{\mathbb P}[m_{\mu}]^{\intercal}\|_{\mathrm{F}}^2 |(\mu_i,\nu_i)_{i=1}^n \right]\right]
        \\
        &+ 3\mathbb E_{\mathbb P^{\otimes n}}\left[\mathbb E_{\mathbb Q_{n,m}}\left[\|\mathbb E_{\mathbb P}[m_{\mu}](\mathbb E_{\hat{\mathbb P}_{n,m}}[m_{\mu}]-\mathbb E_{\mathbb P}[m_{\mu}])^{\intercal}\|_{\mathrm{F}}^2 |(\mu_i,\nu_i)_{i=1}^n \right]\right]
        \\
        &\leq 3\mathbb E_{\mathbb P^{\otimes n}}\left[\mathbb E_{\mathbb Q_{n,m}}\left[\|\mathbb E_{\hat{\mathbb P}_{n,m}}[m_{\mu}]-\mathbb E_{\mathbb P}[m_{\mu}]\|^4 |(\mu_i,\nu_i)_{i=1}^n \right]\right] 
        \\
        &+ 6\|\mathbb E_{\mathbb P}[m_{\mu}]\|^2\mathbb E_{\mathbb P^{\otimes n}}\left[\mathbb E_{\mathbb Q_{n,m}}\left[\|\mathbb E_{\hat{\mathbb P}_{n,m}}[m_{\mu}]-\mathbb E_{\mathbb P}[m_{\mu}]\|^2 |(\mu_i,\nu_i)_{i=1}^n \right]\right].
    \end{aligned}
\]
On the one hand, 
\[
    \begin{aligned}
        \mathbb E_{\mathbb P^{\otimes n}}\left[\mathbb E_{\mathbb Q_{n,m}}\left[\|\mathbb E_{\hat{\mathbb P}_{n,m}}[m_{\mu}]-\mathbb E_{\mathbb P}[m_{\mu}]\|^2 |(\mu_i,\nu_i)_{i=1}^n \right]\right]=\frac 1{n}\tr(\Cov_{\mathbb P}(m_{\mu}))+\frac 1 {nm} \mathbb E_{\mathbb P}[\tr(\Sigma_{\mu})].
    \end{aligned}
\]
On the other hand,
 observe that any independent and identically distributed centered random vectors $R_1,\dots, R_N\in\mathbb R^d$ satisfy 
\[
     \begin{aligned}
         \mathbb E\Bigg[ \Big\|\sum_{i=1}^NR_i\Big\|^4  \Bigg]&= \mathbb E\Bigg[ \Bigg(\sum_{i=1}^N\|R_i\|^2+\sum_{\substack{i,j=1\\i\neq j}}^N R_i^{\intercal}R_j\Bigg)^2  \Bigg]
         \\
         &=  \sum_{i=1}^N\mathbb E[\|R_i\|^4]+\sum_{\substack{i,j=1\\i\neq j}}^N\mathbb E[\|R_i\|^2]\mathbb E[\|R_j\|^2] + 2\sum_{\substack{i,j=1\\i\neq j}}^N \mathbb E[(R_i^{\intercal}R_j)^2], 
        \end{aligned} 
 \]
 where we have used the fact that the random vectors are independent to obtain that 
 \[
     \begin{aligned}
     \mathbb E\Bigg[ \Big(\sum_{i=1}^N\|R_i\|^2\Big)\Big(\sum_{i=1}^N\|R_i\|^2\Big) \Bigg]&= \sum_{i=1}^N\mathbb E[\|R_i\|^4]+\sum_{\substack{i,j=1\\i\neq j}}^N\mathbb E[\|R_i\|^2]\mathbb E[\|R_j\|^2]
     \\
\mathbb E\Bigg[ \Big(\sum_{i=1}^N\|R_i\|^2\Big)\Big(\sum_{\substack{i,j=1\\i\neq j}}^N R_i^{\intercal}R_j\Big) \Bigg]&= 0 
\\
\mathbb E\Bigg[ \Big(\sum_{\substack{i,j=1\\i\neq j}}^N R_i^{\intercal}R_j\Big) \Big(\sum_{\substack{i,j=1\\i\neq j}}^N R_i^{\intercal}R_j\Big) \Bigg]&= 2\sum_{\substack{i,j=1\\i\neq j}}^N \mathbb E[(R_i^{\intercal}R_j)^2]
\end{aligned} 
 \]
 and so $\mathbb E\Bigg[ \Big\|\sum_{i=1}^NR_i\Big\|^4  \Bigg]\leq N \mathbb E[\|R_1\|^4]+3 N(N-1)\mathbb E[\|R_1\|^2]^2\leq 3N^2\mathbb E[\|R_1\|^4]$. Thus,  
 \[
     \begin{aligned}
    &\mathbb E_{\mathbb P^{\otimes n}}\left[\mathbb E_{\mathbb Q_{n,m}}\left[\|\mathbb E_{\hat{\mathbb P}_{n,m}}[m_{\mu}]-\mathbb E_{{\mathbb
 P}}[m_{\mu}]\|^4 |(\mu_i,\nu_i)_{i=1}^n \right]\right]
 \\
 &\leq\frac 3 {n^2} \mathbb E_{\mathbb P^{\otimes n}}\left[\mathbb E_{\mathbb Q_{n,m}}\left[\|\hat m_{\mu_1,m}-\mathbb E_{{\mathbb
 P}}[m_{\mu}]\|^4 |(\mu_i,\nu_i)_{i=1}^n \right]\right]
 \\
 &\leq  \frac {24} {n^2} \mathbb E_{\mathbb P^{\otimes n}}\left[\mathbb E_{\mathbb Q_{n,m}}\left[\|\hat m_{\mu_1,m}- m_{\mu_1}\|^4 |(\mu_i,\nu_i)_{i=1}^n \right]\right] +\frac {24} {n^2} \mathbb E_{\mathbb P^{\otimes n}}\left[\| m_{\mu_1}-\mathbb E_{{\mathbb
 P}}[m_{\mu}]\|^4 \right]
 \\
 &= \frac {24}{n^2}\left(\frac 1{m^2}\mathbb E_{\mathbb P}[\left(\tr( \Sigma_{\mu})\right)^2]+\frac 2{m^2}\mathbb E_{\mathbb P}[\tr(\Sigma^2_{\mu})]+\mathbb E_{\mathbb P}\left[\| m_{\mu}-\mathbb E_{{\mathbb
 P}}[m_{\mu}]\|^4\right]\right)
\end{aligned} 
 \]
where the formula
 \[
\mathbb E_{\mathbb Q_{n,m}}[\|\frac{1}{m}\sum_{j=1}^mX_{i,j}-m_{\mu_i}\|^4|(\mu_i,\nu_i)_{i=1}^n]=\frac 1{m^2}\left(\tr( \Sigma_{\mu_i})\right)^2+\frac 2{m^2}\tr(\Sigma^2_{\mu_i})
\]
 was established in the proof of  \eqref{eq:fourthMoment}. Altogether, 
 \begin{equation}
\label{eq:lambdaBound2}
    \begin{aligned}
        &\mathbb E_{\mathbb P^{\otimes n}}\left[\mathbb E_{\mathbb Q_{n,m}}\left[\|\mathbb E_{\hat{\mathbb P}_{n,m}}[m_{\mu}]\mathbb E_{\hat{\mathbb P}_{n,m}}[m_{\mu}]^{\intercal}-\mathbb E_{{\mathbb P}}[m_{\mu}]\mathbb E_{{\mathbb P}}[m_{\mu}]^{\intercal}\|_{\mathrm{F}}^2 |(\mu_i,\nu_i)_{i=1}^n \right]\right]
        \\
        &\leq \frac 6 n\|\mathbb E_{\mathbb P}[m_{\mu}]\|^2\left(\tr(\Cov_{\mathbb P}(m_{\mu}))+\frac 1 {m} \mathbb E_{\mathbb P}[\tr(\Sigma_{\mu})]\right)
        \\
        &
        + \frac {72}{n^2}\left(\frac 1{m^2}\mathbb E_{\mathbb P}[\left(\tr( \Sigma_{\mu})\right)^2]+\frac 2{m^2}\mathbb E_{\mathbb P}[\tr(\Sigma^2_{\mu})]+\mathbb E_{\mathbb P}\left[\| m_{\mu}-\mathbb E_{{\mathbb
 P}}[m_{\mu}]\|^4\right]\right).
    \end{aligned}
\end{equation}

Finally, the derivation of \eqref{eq:goodbnd2} implies that  
\begin{equation}
\label{eq:lambdaBound3}
    \begin{aligned}
    \mathbb E_{\mathbb P^{\otimes n}}\left[\left\|\mathbb E_{\mathbb Q_{n,m}}\left[\mathbb E_{\hat{\mathbb P}_{n,m}}[\Sigma_{\mu}]-\mathbb E_{{\mathbb P}}[\Sigma_{\mu}]\right\|_{\mathrm{F}}^2 |(\mu_i,\nu_i)_{i=1}^n \right]\right]&
    \\
&\hspace{-6em}\leq \frac 1{ n}
\left({\frac 1{m-1}\mathbb E_{\mathbb P}[\tr(\Sigma_{\mu})^2+\|\Sigma_{\mu}\|^2_{\mathrm{F}}]+\mathbb E_{\mathbb P}[\|\Sigma_{\mu}-\mathbb E_{\mathbb P}[\Sigma_{\mu}]\|^2_{\mathrm{F}}]} \right)
\end{aligned}
\end{equation}
so that, inserting \eqref{eq:lambdaBound1}-\eqref{eq:lambdaBound3} into \eqref{eq:lambdaBoundInitial}, we obtain 
\[
    \begin{aligned}
         &\mathbb P\left( \lambda_{\min}(\Gamma_{\hat{\mathbb P}_{n,m}}) < \beta/2   \right)
        \\ 
         &\leq \frac{12}{\beta^2} \frac 2n \left( \frac{B_1(\mu)}{m^2}+\frac{B_2(\mu)}{m}+B_3(\mu)  \right) +\frac{12}{\beta^2}\frac 2{m^2}\|\mathbb E_{\mathbb P}[\Sigma_{\mu}]\|_{\mathrm{F}}^2
         \\
     &+\frac{12}{\beta^2} \frac 6 n\|\mathbb E_{\mathbb P}[m_{\mu}]\|^2\left(\tr(\Cov_{\mathbb P}(m_{\mu}))+\frac 1 {m} \mathbb E_{\mathbb P}[\tr(\Sigma_{\mu})]\right)
            \\    
     &+ \frac{12}{\beta^2} \frac {72}{n^2}\left(\frac 1{m^2}\mathbb E_{\mathbb P}[\left(\tr( \Sigma_{\mu})\right)^2]+\frac 2{m^2}\mathbb E_{\mathbb P}[\tr(\Sigma^2_{\mu})]+\mathbb E_{\mathbb P}\left[\| m_{\mu}-\mathbb E_{{\mathbb
 P}}[m_{\mu}]\|^4\right]\right)
         \\
         &+\frac{12}{\beta^2} \frac 1{ n}
\left({\frac 1{m-1}\mathbb E_{\mathbb P}[\tr(\Sigma_{\mu})^2+\|\Sigma_{\mu}\|^2_{\mathrm{F}}]+\mathbb E_{\mathbb P}[\|\Sigma_{\mu}-\mathbb E_{\mathbb P}[\Sigma_{\mu}]\|^2_{\mathrm{F}}]} \right)
         .
     \end{aligned}
\]
Thus, 
$\mathbb P\left( \lambda_{\min}(\Gamma_{\hat{\mathbb P}_{n,m}}) < \beta/2   \right)
\leq \frac{12}{\beta^2}\left(\frac{E_1(m)}{n}+\frac{E_2}{m^2}+\frac {E_3(m)}{n^2}\right)$
       where
        \[
            \begin{aligned}
                E_1(m) &=  2\left( \frac{B_1(\mu)}{m^2}+\frac{B_2(\mu)}{m}+B_3(\mu)  \right) +6\|\mathbb E_{\mathbb P}[m_{\mu}]\|^2\left(\tr(\Cov_{\mathbb P}(m_{\mu}))+\frac 1 {m} \mathbb E_{\mathbb P}[\tr(\Sigma_{\mu})]\right)
                \\
                &+\left({\frac 1{m-1}\mathbb E_{\mathbb P}[\tr(\Sigma_{\mu})^2+\|\Sigma_{\mu}\|^2_{\mathrm{F}}]+\mathbb E_{\mathbb P}[\|\Sigma_{\mu}-\mathbb E_{\mathbb P}[\Sigma_{\mu}]\|^2_{\mathrm{F}}]} \right),
                \\
                E_2&= 2\|\mathbb E_{\mathbb P}[\Sigma_{\mu}]\|_{\mathrm{F}}^2,
                \\
                E_3(m)&= 72\left(\frac 1{m^2}\mathbb E_{\mathbb P}[\left(\tr (\Sigma_{\mu})\right)^2]+\frac 2{m^2}\mathbb E_{\mathbb P}[\tr(\Sigma^2_{\mu})]+\mathbb E_{\mathbb P}\left[\| m_{\mu}-\mathbb E_{{\mathbb
 P}}[m_{\mu}]\|^4\right]\right). 
            \end{aligned} 
        \]
        Conclude by noting that
    $E_1(m)\leq E_1(2)<\infty,E_2<\infty$,  and $E_3(m)\leq E_3(2)<\infty$ since all relevant moments were shown to be finite in \eqref{eq:Bfinite} and \eqref{eq:Mfinite} save for 
        \[
            \mathbb E_{\mathbb P}\left[\|m_{\mu}-\mathbb E_{\mathbb P}[ m_{\mu} ]\|^4  \right]\leq 8\left( \mathbb E_{\mathbb P}\left[\|m_{\mu}\|^4  \right] + \|\mathbb E_{\mathbb P}\left[m_{\mu}  \right]\|^4  \right)<\infty.
        \]

\end{document}